%% file: main.tex
\documentclass[11pt,reqno]{amsart}
\pdfoutput=1
\usepackage[T1]{fontenc}
\usepackage[utf8]{inputenc}
\usepackage{lmodern}
\usepackage{amssymb,amsmath,amsthm,mathtools}
\usepackage[margin=25mm]{geometry}
\usepackage{enumitem}
\usepackage{booktabs,longtable,array,tabularx,multirow}
\usepackage{xcolor}
\usepackage{tikz}
\usetikzlibrary{arrows.meta,positioning,calc,decorations.pathreplacing,backgrounds,shapes.geometric,cd}
\usepackage{needspace}
\usepackage{float}
\usepackage[noadjust]{cite}
\usepackage{hyperref}
\definecolor{linkblue}{RGB}{0,72,186}
\definecolor{ink}{RGB}{40,40,40}
\definecolor{tealblue}{RGB}{0,110,140}
\definecolor{rust}{RGB}{180,80,30}
\hypersetup{colorlinks=true,linkcolor=linkblue,citecolor=linkblue,urlcolor=linkblue,
  pdftitle={The Integers We Thought We Knew: Arithmetic Tensor Geometry through the Proofs of Alp\"oge and OpenAI},pdfauthor={Tokuhiro Eto}}
\usepackage[capitalise,noabbrev,nameinlink]{cleveref}
\crefname{section}{Section}{Sections}\Crefname{section}{Section}{Sections}
\crefname{subsection}{Section}{Sections}\Crefname{subsection}{Section}{Sections}
\crefname{subsubsection}{Section}{Sections}\Crefname{subsubsection}{Section}{Sections}
\crefformat{equation}{#2(#1)#3}\Crefformat{equation}{#2(#1)#3}
\setlist{itemsep=1pt,topsep=3pt}
\newtheorem{theorem}{Theorem}[section]
\newtheorem{proposition}[theorem]{Proposition}
\newtheorem{lemma}[theorem]{Lemma}
\newtheorem{corollary}[theorem]{Corollary}

\newtheorem{question}[theorem]{Question}
\theoremstyle{definition}
\newtheorem{definition}[theorem]{Definition}
\newtheorem{example}[theorem]{Example}
\newtheorem{problem}[theorem]{Problem}
\newtheorem{statement}[theorem]{Statement}
\theoremstyle{remark}
\newtheorem{remark}[theorem]{Remark}
\makeatletter
\def\LT@makecaption#1#2#3{\LT@mcol\LT@cols c{\hbox to\z@{\hss\parbox[t]\LTcapwidth{\@makecaption{#2}{#3}\endgraf\vskip\baselineskip}\hss}}}
\makeatother
\input{macros}

\begin{document}
\sloppy
\makeatletter
\def\@settitle{\begin{center}\baselineskip14\p@\relax\bfseries\@title\end{center}}
\makeatother
\title[The Integers We Thought We Knew]{{\Large\MakeUppercase{The Integers We Thought We Knew}}\\[8pt]
  {\normalfont\normalsize Arithmetic Tensor Geometry through the Proofs of Alp\"oge and OpenAI}}
\author{Tokuhiro Eto}
\address{INSA Lyon, Universit\'{e} Claude Bernard Lyon 1, CNRS, Centrale Lyon, Universit\'{e} Jean Monnet, ICJ UMR5208, 69622 Villeurbanne, France}
\email{eto@math.univ-lyon1.fr}

\begin{abstract}
\input{sections/abstract}
\end{abstract}

\maketitle

{\footnotesize\linespread{0.9}\selectfont\setcounter{tocdepth}{1}
\vspace{-1.6\baselineskip}\tableofcontents}

\input{sections/s1_intro}
\input{sections/s2_tensors}
\input{sections/s3_constructions}
\input{sections/s4_preorders}
\input{sections/s5_erh_inputs}
\input{sections/s6_removing}

\input{sections/s7_square}
\input{sections/s8_force}
\input{sections/s_across}
\input{sections/s9_conclusion}
\input{sections/s10_ai_ack}

\appendix
\input{sections/appA_geom}

\input{sections/appD_examples}
\input{sections/appA_maps}
\input{sections/appF_direct}
\input{sections/appM_minorants}
\input{sections/appR_repro}

\input{sections/appX_across}

\bibliographystyle{amsplain-doi}
{\raggedright
\bibliography{references}\par}

\end{document}

%% file: macros.tex
\newcommand{\Q}{\mathbb{Q}}
\newcommand{\Z}{\mathbb{Z}}
\newcommand{\N}{\mathbb{N}}
\newcommand{\R}{\mathbb{R}}
\newcommand{\C}{\mathbb{C}}
\newcommand{\F}{\mathbb{F}}
\newcommand{\EPR}{\mathrm{EPR}}
\newcommand{\unit}[1]{\langle #1\rangle}
\newcommand{\placed}[2]{(#1;#2)}
\newcommand{\ysq}{y_{\square}}
\newcommand{\ytri}{y_{\triangle}}
\newcommand{\Xsq}[1]{X_{#1}}
\newcommand{\Tk}[1]{T_{#1}}
\newcommand{\TC}{T_{C}}
\newcommand{\rk}{\operatorname{rk}}
\renewcommand{\Re}{\operatorname{Re}}
\newcommand{\GL}{\mathrm{GL}}
\newcommand{\restr}{\le}
\newcommand{\degen}{\trianglelefteq}
\newcommand{\asym}{\lesssim}
\newcommand{\pM}{\preceq_{M}}
\newcommand{\ptwofree}{\preceq_{2}^{\mathrm{free}}}
\newcommand{\pA}{\preceq_{\mathrm{A}}}
\newcommand{\pB}{\preceq_{B}}
\newcommand{\Gcl}{\mathcal{G}}
\newcommand{\Acl}{\mathcal{A}}
\newcommand{\Flat}{\mathsf{Flat}}
\newcommand{\Flathom}{\mathsf{Flat}^{\mathrm{hom}}}
\newcommand{\Flatmod}{\mathsf{Flat}^{\mathrm{mod}}}
\newcommand{\PreFlat}{\mathsf{PreFlat}}
\newcommand{\Spec}{\Delta}
\newcommand{\mw}{\mathrm{w}}
\newcommand{\EUC}{\cite{OAI-EUC}}
\newcommand{\ATG}{\cite{OAI-ATG}}
\newcommand{\ADL}{\cite{OAI-ADL}}
\newcommand{\ERH}{\cite{OAI-ERH}}
\newcommand{\ALP}{\cite{ALP-LEAN}}
\newcommand{\RodI}{\cite{Rodgers-R1}}
\newcommand{\RodII}{\cite{Rodgers-R2}}

\newcommand{\fX}{\mathbf{X}}
\newcommand{\fY}{\mathbf{Y}}
\newcommand{\Tn}[1]{\mathcal{T}_{#1}}
\newcommand{\Tpl}[1]{\mathcal{T}^{\mathrm{pl}}_{#1}}
\newcommand{\supp}{\operatorname{supp}}
\newcommand{\Flathm}{\mathsf{Flat}^{\mathrm{hom,mod}}}

%% file: sections/abstract.tex
The recently announced proofs of the extended Riemann hypothesis by Alp\"oge and collaborators and by OpenAI measure placed tensors by geometric functionals and need one arithmetic estimate for one such functional. We study what the geometric axioms give, how the two theories are connected, and what OpenAI's proofs of several conjectures have in common.
Without the sum law, the axioms imply the mean-width law and determine the value of every functional on a family of square tensors including the four-qubit cluster state; the sum law is equivalent to Strassen's spectral structure. A Crofton-type functional satisfies all axioms but the sum law and violates this estimate for two primes; whether the full axioms imply it is open.
Alp\"oge's preorder coincides with OpenAI's on integral tensors, and his functionals and OpenAI's local functionals at finite places are instances of one definition. For a given functional, the upper-bound form of OpenAI's product inequality implies Alp\"oge's estimate for its restriction to rational tensors; this does not prove that such a functional exists. A positive answer to an open comparison problem for spectral points on nine points would give Alp\"oge's input from any functional satisfying his axioms.
In OpenAI's proofs of this hypothesis, the $abc$ conjecture, the Riemann hypothesis for elliptic curves, the Birch and Swinnerton-Dyer rank equality and Beal's conjecture, arithmetic tensor geometry supplies a product inequality between local and global functionals, applied to tensor powers with errors uniform in their size; the arithmetic constructions differ. It occurs in four forms, which the known implications do not arrange in one order of strength.
Results on the axioms, the preorders and the square are formalized in Lean, partly relative to Alp\"oge's development; the comparison across the proofs is an analysis of the sources.

%% file: sections/s1_intro.tex
\section{Introduction}\label{sec:intro}

\begin{center}
\begin{minipage}{0.82\textwidth}
\itshape
\vspace{0.8em}
We have known the integers for millennia. We know how to count them, how to multiply them, and how to measure their size. Yet something changes when we place them inside a tensor and ask how arithmetic behaves as its dimensions grow.
Perhaps what we had thought we knew about the integers was only the beginning.
\end{minipage}
\end{center}

\bigskip

The title echoes a remark of Alp\"oge. In a post of December 2026 announcing results obtained with an anonymous colleague, among them a new proof of the extended Riemann hypothesis, he wrote that ``the key thing searched for and eventually found was the right definition'' and that ``personally it feels like finally being able to meet the integers for the first time'' \cite{ALP-X}. We ask a question that the published mathematics can answer: which property of the integers do the two proofs carry over to tensors, what does the geometry of placed tensors add, and why is the combination useful?

One of the oldest facts of arithmetic links divisibility to size:
\begin{equation}\label{s1:eq:divsize}
0\neq n\in m\Z\quad\Longrightarrow\quad |n|\ge m\qquad(m\in\Z_{>0}).
\end{equation}
Applied with $m=\prod_p p^{v_p(n)}$, it gives $\sum_p v_p(n)\log p\le\log|n|$, the inequality half of the product formula $\prod_v|n|_v=1$. For matrices, \eqref{s1:eq:divsize} extends through determinants: a nonzero minor of an integral matrix is an integer, so a congruence can lower the rank only as far as the size of the coefficients allows (\cref{s5:prop:minor}). For tensors with three or more indices, whose sizes grow without bound in the proofs, no polynomial invariant is known to give, as the determinant does for matrices, an arithmetic lower bound uniform in the sizes of the index sets. Both recent proofs of the extended Riemann hypothesis go another way. They place the indices of a tensor at points of the plane, measure placed tensors by geometric functionals $F$ that are additive under tensor products and whose normalised exponentials are points of Strassen's asymptotic spectrum, and need in the end an arithmetic estimate for one such functional, of the shape of \eqref{s1:eq:divsize} and uniform in the sizes of the index sets. The OpenAI manuscripts start from \eqref{s1:eq:divsize} explicitly: arithmetic tensor geometry introduces its tensor estimates with the sentence ``a nonzero integer divisible by $2^q$ has absolute value at least $2^q$'' \cite[\S1]{OAI-ATG}, and the OpenAI proof recovers the scalar product formula as the case of a single integer in its adelic comparison \cite[\S2]{OAI-ERH}. This paper asks what replaces \eqref{s1:eq:divsize} for tensors, and whether the replacement follows from geometry or is a genuinely arithmetic input.

\subsection*{A small question}
Put four points at the vertices of a square,
\[
a=(-1,0),\qquad a'=(1,0),\qquad b=(0,-1),\qquad b'=(0,1).
\]
At each point sits an index taking the values $0$ and $1$. A \emph{tensor} with these four \emph{legs} is an array of rational numbers $T(x_a,x_{a'},x_b,x_{b'})$, one entry for each of the $16$ choices of the indices; the positions of the points record where each index lives. Given a $2\times2$ matrix $C=(c_{ij})_{i,j\in\{0,1\}}$, let
\[
T_C(x_a,x_{a'},x_b,x_{b'})=\begin{cases} c_{x_a x_b} & \text{if } x_a=x_{a'} \text{ and } x_b=x_{b'},\\ 0 & \text{otherwise.}\end{cases}
\]
The two ends of each diagonal of the square carry equal indices, and $C$ assigns a weight to each pair formed by an index on the horizontal diagonal and an index on the vertical one (\cref{fig:intro-square}). The matrix $C$ is not itself the tensor; it lists the weights of $T_C$.

\input{figures/fig_intro_square}

Compare
\[
C_{1}=\begin{pmatrix}1&1\\1&1\end{pmatrix}\qquad\text{and}\qquad C_{-1}=\begin{pmatrix}-1&1\\1&1\end{pmatrix}.
\]
For $C_1$ the two diagonals are independent: $T_{C_1}$ is the product of the array $[x_a=x_{a'}]$ on the horizontal diagonal and the array $[x_b=x_{b'}]$ on the vertical one, each a perfectly correlated pair of indices, which quantum information calls an \emph{EPR pair}. For $C_{-1}$ a single sign couples the two diagonals; up to a change of basis on two legs, $T_{C_{-1}}$ is the four-qubit linear \emph{cluster state} (\cref{sec:square}); a qubit is a leg whose index takes two values. Read as $4\times4$ matrices with rows indexed by $(x_a,x_{a'})$ and columns by $(x_b,x_{b'})$, the two tensors have ranks $1$ and $2$, so no invertible change of basis on the legs turns one into the other. Yet their entries agree modulo~$2$.

The functionals of both proofs assign a real number $F(T)$ to such a placed tensor. Roughly, $F$ measures how much correlation the tensor carries and how far it has to travel. Four laws are basic: $F$ does not increase when linear maps are applied to single legs, it is additive over tensor products, it is invariant under regrouping legs that sit at one point, and it gives the value $|p-q|\log d$ to a $d$-dimensional EPR pair between points $p$ and $q$. Since both diagonals have length $2$, these laws give $F(T_{C_1})=4\log 2$, the largest value any such tensor can have at the square (\cref{thm:upper4}). If $F$ is in addition monotone for a certain \emph{arithmetic} preorder, then every integral tensor congruent to $T_{C_1}$ modulo $2$ has the value $4\log2$, in particular $T_{C_{-1}}$ (\cref{thm:exact}). What do functionals that satisfy only the \emph{geometric} laws do? Can geometry distinguish two tensors in the same congruence class?

\subsection*{Two proofs of the extended Riemann hypothesis}
For a number field $L$, the Dedekind zeta function $\zeta_L(s)=\sum_{\mathfrak a}N(\mathfrak a)^{-s}$, summed over the nonzero ideals of the ring of integers of $L$, extends to a meromorphic function of $s\in\C$. The extended Riemann hypothesis (ERH) asserts that its zeros in the strip $0<\Re s<1$ lie on the line $\Re s=\tfrac12$; for $L=\Q$ it is the Riemann hypothesis. In December 2026 two proofs appeared. One is OpenAI's manuscript \ERH, which rests on three companion manuscripts \EUC, \ATG{} and \ADL{} developing what they call \emph{arithmetic tensor geometry}. These are unrefereed preprints; we use the versions of 24 November 2026 (\EUC) and 11 December 2026 (the others). The other is a Lean development \ALP{} by Alp\"oge, an anonymous collaborator and Claude, whose identifiers are obfuscated; we use its December version. The present author has written an introduction to the OpenAI proof \cite{Eto-ERH}, and Rodgers has given an independent account of the axioms in two notes \RodI{} and \RodII{}. We cite these seven sources by the labels shown. Other OpenAI preprints rest on \ATG{} and \ADL{}, directly or through other preprints: those on the $abc$ conjecture \cite{OAI-ABC}, the Riemann hypothesis for elliptic curves over $\Q$ and their symmetric powers \cite{OAI-RHE}, the rank equality in the conjecture of Birch and Swinnerton-Dyer \cite{OAI-BSD} and Beal's conjecture \cite{OAI-Beal}, with the intermediate manuscripts \cite{OAI-SAC,OAI-ASH,OAI-EMW}. They are unrefereed as well; \cref{sec:across} compares how they use the two companion manuscripts.

Both proofs need an arithmetic statement about \emph{one} functional. In Alp\"oge's development it is a Liouville-type inequality, a tensor analogue of \eqref{s1:eq:divsize}: if the powers $x^{\otimes m}$ of an integral tensor $x$ are congruent, modulo prime powers that are large compared with their entries, to tensors of value at most $ms$, then the value of $x$ is at most about $s$, with constants independent of the sizes of the index sets (\cref{def:liouville}(c)). In OpenAI's proof it is an adelic comparison \cite[Thm.~A.1]{OAI-ADL}, an inequality summed over all places of a number field in the manner of the product formula (\cref{s5:thm:input}). The two statements play the same role but are different theorems. Our object is the common ground: which axioms the two constructions share, which parts belong to Strassen's theory of the asymptotic spectrum of tensors \cite{Strassen-1988,WZ-survey}, and which arithmetic statements the proofs actually use.

\subsection*{What arithmetic tensor geometry provides}
\begin{table}[!b]
\centering\footnotesize
\caption{Properties of geometric functionals, their sources and their roles. Roles in the proofs: \cref{across:properties,across:modular} and \cref{s6:fixed}, in our reading of the sources, none shown to be necessary; at the Chinese remainder step: \cref{s6:lem:crt}, a lemma of this paper. Full list: \cref{s6:tab:hierarchy}.}\label{s1:tab:props}
\begin{tabularx}{\textwidth}{@{}>{\raggedright\arraybackslash}p{3.3cm}>{\raggedright\arraybackslash}X>{\raggedright\arraybackslash}X@{}}
\toprule
Property & Source & Role\\
\midrule
additivity on tensor products & law of preflats & the value of $T^{\otimes N}$ is $N$ times that of $T$, so estimates for powers are read per copy\\
mean-width law & theorem for preflats (\hyperref[thmB]{Theorem~I}) & fixes the value of a shared label, and the scale in the bounds for sums\\
monotonicity under degeneration and asymptotic restriction & theorem for preflats (\cref{s3:thm:flatchar}) & relations between tensors give inequalities between values\\
sum law; Strassen's spectral structure & law of flats, violated by a preflat; for a preflat the two are equivalent at each placement of positive mean width (\hyperref[thmB]{Theorem~I}) & bounds sums and direct sums; bounds the value of a combination of congruences at different primes (\cref{s6:lem:crt})\\
homogeneity & additional condition, not known to follow from the laws & scaling of placements\\
\midrule
uniform Liouville-type estimate; product inequality & property of one functional, provided with it by a cited existence theorem; for the estimate: not implied by the preflat laws for several primes, open for geometric functionals (Question~L) & relates divisibility at the finite places to the size at the infinite places, with an error $o(N)$ uniformly in the alphabets, so that the estimate survives division by $N$\\
modularity; minimality & not laws; tools of the existence proofs; for a flat, modularity follows from the $\ell^1$ estimate (Nilsson \cite{Nilsson-PR}, cited) & construction of a functional with the estimate; not used in the number-theoretic arguments of the sources we have checked\\
\bottomrule
\end{tabularx}
\end{table}
The name is that of the OpenAI manuscripts; we use it for the study of geometric functionals on placed tensors and of their arithmetic estimates, in both proofs. In OpenAI's manuscripts, arithmetic tensor geometry does not hand its applications a single theorem but three objects (\cref{across:dep}): a geometric functional $H$ on placed tensors over $\overline{\Q}$; local functionals at the finite places, which measure divisibility at one place compatibly with tensor products, maps on the legs and direct sums; and a product inequality bounding the total saving from divisibility at the finite places by the size of the coefficients at the infinite places (\cref{s5:thm:input}). As we read them, the applications use these objects in a common pattern (\cref{across:properties}, \cref{fig:across-mech}); it is a common structure, not an identity of proofs. A construction specific to the problem produces a tensor $T$. Its powers $T^{\otimes N}$ have larger alphabets, and additivity makes their value exactly $N$ times that of $T$. The sum law, or the direct-sum rule of the local functionals, bounds the value of a sum of several components by the largest value of a component, up to a loss that depends only on the mean width and the number of components. The product inequality, applied to the power or a block of it, bounds the savings from divisibility at the finite places by the size at the infinite places. The errors of the argument are $o(N)$ uniformly in the alphabets, so that after division by $N$ and the limit $N\to\infty$ an estimate per copy remains, and it is compared with lower bounds that come from the arithmetic of the problem. For one integer a power carries no new information, since it multiplies both sides of the product formula by the same factor; for a tensor the alphabets grow with $N$, and the arguments control the error uniformly in them. Geometric functionals take the place of the determinant, which for matrices gives a lower bound uniform in the sizes of the index sets; for tensors on three or more sites no formula of this kind is known (\cref{s3:rem:explicit}).

\Cref{s1:tab:props} sorts the properties of the functionals by their source. Alp\"oge's functionals are his \emph{flats}, which satisfy six laws (\cref{def:flat}). Four of them (the value $0$ at the zero tensor, monotonicity under linear maps on the legs, additivity on tensor products, invariance under regrouping of legs), with the normalisation that a wire costs its Euclidean length, define the \emph{preflats} (\cref{def:preflat}); the sum law (add) is left out. The arithmetic estimate is of another kind: it is a property of one functional, it is not known to follow from the laws of a flat, and in both proofs a functional with this property comes from an existence theorem. In our reading, modularity and minimality serve the construction of such a functional and are not used in the number-theoretic arguments.

\emph{Scope.} The paper does not prove the extended Riemann hypothesis and does not verify either proof. Statements taken from the sources are cited as such, and the few that we have established only by reading Alp\"oge's development are marked where they are used (\cref{s5:inputs}).

\subsection*{Main results}
Fix the positions $y$ of the legs, not all at one point, so that the configuration has positive mean width $\mw(y)$ (\cref{def:meanwidth}), and put $R_y(T)=\exp\big(F(T;y)/\mw(y)\big)$ for $T\ne0$, $R_y(0)=0$. For the functionals of both proofs $R_y$ is a point of Strassen's asymptotic spectrum; this shared spectral core is known (\cite[\S2.2]{OAI-EUC}, \cite[\S4.2]{OAI-ERH}, \cite[Lemma~4.2]{Rodgers-R2}; \cref{s3:thm:core}), and we match it with Alp\"oge's development. Strassen's theory has neither positions nor arithmetic: here the positions of the legs enter through the cost of a wire and the mean width, and the arithmetic through preorders that allow, besides a small real error, an error divisible by a large power of~$2$ (\cref{sec:preorders}), and through the estimates of \cref{sec:erh}. The results are grouped by three questions.

\emph{What the geometric axioms give, and where they stop.}
\begin{enumerate}[wide,labelindent=0pt,itemsep=3pt]
\item[\textbf{Theorem I.}]\phantomsection\label{thmB}\emph{Weaker axioms} (\cref{s3:thm:meanwidth,s3:thm:flatchar}, \cref{appD:laws}). Every preflat satisfies the mean-width law: a label with $q$ values shared by all legs has the value $\mw(y)\log q$. For a preflat and a placement $y$ with $\mw(y)>0$, (add) holds at $y$ if and only if $R_y$ is subadditive on direct sums, if and only if $R_y$ is a spectral point. For flats and for the functionals of both proofs the mean-width law was known, assumed or derived with the sum law or a direct-sum rule; here it follows from the preflat laws. A Crofton-type preflat, the integrated logarithmic rank of \cite[\S2]{OAI-ATG}, violates (add), so the preflats form a strictly larger class than the flats, and the mean-width geometry and Strassen's spectral structure are separated at the level of axioms.
\item[\textbf{Theorem II.}]\phantomsection\label{thmC}\emph{The square} (\cref{thm:copy}). For every preflat, in particular every flat, every nonempty finite set $Q$ and every rational $Q\times Q$ matrix $C$ with no zero entry, $F(T_C)=4\log|Q|$. Hence $F(T_{C_{-1}})=4\log2$, and the four-qubit cluster state has the value $4\log2$, without modularity, homogeneity or the sum law. The proof adapts the copying argument of \cite[Prop.~5.2]{OAI-EUC} with a fifth site at the centre of the square; for the functional of \cite[Thm.~1.1]{OAI-EUC} and character tables of finite abelian groups the value is in \cite[Thm.~2.2, Remark~2.5]{OAI-FFT}.
\end{enumerate}
Monotonicity under degeneration and asymptotic restriction also follows from the preflat laws, whereas joint convexity and translation invariance in the placement are proved with (add) and do not follow from them (\cref{s3:thm:flatchar,app:tiproof,appD:laws}). The small question is answered for the family $T_C$, but not in the way the congruence suggested: the value is $4\log2$ also for weights such as $2$ and $\tfrac12$, where no congruence with $C_1$ is available, and what matters is which entries of $C$ vanish. The arithmetic question moves to integral tensors congruent to $T_{C_1}$ modulo~$2$ with even nonzero entries outside its support; modular flats give them the value $4\log2$, and for general flats this exact form of the square lemma is open (\cref{prob:square}). Explicit restrictions and degenerations at the four vertices are in \cref{app:maps}. We are not aware of an earlier treatment of the square problem for all geometric functionals, of the exact form beyond the support, or of these extraction results, nor of a derivation of the mean-width law without the sum law or a rule for direct or ordinary sums.

Beyond two sites no arithmetic estimate is known to follow from the axioms (\cref{s5:twosites}). The Crofton-type preflat satisfies the estimate for one modulus but not for two primes (\cref{s6:prop:crofton}); it fails at the Chinese remainder step, which combines congruences at different primes but not values, and this is where the sum law is used.

On Alp\"oge's side the input is equivalent to the existence of a single homogeneous flat satisfying a uniform Liouville-type estimate (\cref{s5:thm:lsing,s5:cor:input}); monotonicity for the arithmetic preorder, called modularity, is a tool of the existence proof. On OpenAI's side, \ERH{} takes from \ADL{} only \cite[Thm.~A.1(1)--(3)]{OAI-ADL}. This raises two questions about \emph{all} geometric functionals: whether they satisfy the uniform Liouville-type estimate (Question~L, \cref{prob:central}, asked in essentially this form in \cite[\S14]{Rodgers-R2}), and whether every flat is modular (Question~M, \cref{prob:modular}). By a result of Nilsson \cite{Nilsson-PR}, every flat satisfying the $\ell^1$ form of the estimate is modular (\cref{s8:questions}); so a positive answer to Question~L(a) gives one to the homogeneous clause of Question~M.

\emph{How the two theories are connected.}
\begin{enumerate}[wide,labelindent=0pt,itemsep=3pt]
\item[\textbf{Theorem III.}]\phantomsection\label{thmA}\emph{The preorders} (\cref{thm:preorder-eq}). On integral tensors, Alp\"oge's arithmetic relation with unrestricted growth class (\cref{def:pA}) coincides with the two-error preorder $\pM$ of \ATG{}, which compares tensor powers up to a small real error and an error divisible by a large power of~$2$; the left-hand tensor may be dyadic, and integrality of the right-hand tensor cannot be dropped. Consequently Alp\"oge's modular flats and the modular spectral points of \ATG{} are defined by the same monotonicity condition (\cref{s4:cor:modular}). Inside OpenAI's proof the preorder at work is the blocked comparison of \ADL{}, for tensors over a totally imaginary field; on rational tensors it coincides with $\pM$, the inclusion $\pM\subseteq\pB$ being a recent result of Gehring \cite{Gehring-MB}, a preprint that we cite and do not use in any proof, and that is not part of our Lean library (\cref{s4:sub:blocked}).
\item[\textbf{Theorem IV.}]\phantomsection\label{thmF}\emph{One definition, and an implication between the inputs.} (a) OpenAI's local functionals at finite places and Alp\"oge's flats are instances of one definition, the tensor functionals over a valued field of \cite[Def.~1.2]{OAI-SAC}; over $\Q$ with the trivial valuation they are exactly the flats, and the homogeneous ones are the elements of $\Gcl$ (\cref{s5:def:tf,s3:prop:tfflat}). (b) If a geometric tensor functional over $\overline{\Q}$ has the property of the upper-bound form of OpenAI's input (\cref{s5:thm:input}), its restriction to rational tensors satisfies the uniform $\ell^1$ estimate of \cref{def:liouville}(b), even with the Euclidean norm; hence it lies in $\Acl_{\mathrm{Alp}}$, is modular by the result of Nilsson cited above, and is an input for Alp\"oge's proof in the sense of \cref{s5:cor:input} (\cref{s5:prop:inputA1,s5:cor:inputD}).
\end{enumerate}
Part (b) is an implication for a given functional, not an existence theorem: a functional with the property of \cref{s5:thm:input} is provided by the existence proofs of \ATG{} and \ADL{}. The converse is known only through the notes \cite{Rodgers-R2}, for elements of $\Acl_2$ (\cref{s5:cor:R2equiv}); for $\Acl_{\mathrm{Alp}}$ it is open.

\input{figures/fig_hierarchy}

\emph{The existence problems, and the structure across the proofs.}
\begin{enumerate}[wide,labelindent=0pt,itemsep=3pt]
\item[\textbf{Theorem V.}]\phantomsection\label{thmD}\emph{Modularity at the square} (\cref{thm:sqmod,prop:sqpre}). A flat is modular if and only if it is monotone for every arithmetic relation $S\pA T_1^{\otimes a}\otimes T_2^{\otimes\beta}$ on a square lattice of points, the shape of relation used in Alp\"oge's square lemma, with the exponents allowed to vanish; for homogeneous flats the lattice placement alone suffices. The preorder generated by these relations under the closure rules of Alp\"oge's development is $\pA$ itself on nonzero integral tensors. Since $\beta=0$ is allowed, this is a reformulation of modularity, not a weakening; for the narrower family that the square lemma actually uses, the equivalence is open (\cref{rem:sqnarrow}).
\item[\textbf{Theorem VI.}]\phantomsection\label{thmE}\emph{Modular minorants} (\cref{thm:ErrMod}). Every homogeneous flat lies above a homogeneous modular flat if and only if the pointwise minima of the two families coincide, if and only if every homogeneous flat is monotone for the arithmetic relations whose smaller side is a power of the two EPR pairs on the diagonals of a square, and if and only if every homogeneous flat satisfies the conclusion of the square lemma with errors. In particular a minimal homogeneous flat satisfies that conclusion only if it is modular. The implication from the conclusion of the square lemma to modularity remains open in general. Hence, if $\pA$ coincides with asymptotic restriction on this one family of relations, every flat satisfies the exact form of the square lemma, and under this hypothesis on minorants the existence step of Alp\"oge's proof needs only one homogeneous flat (\cref{s8:prop:MMinput}).
\end{enumerate}
Both conditions follow from a positive answer to a comparison problem for spectral points with nearly Euclidean wire values on nine points (\cref{s8:prop:geo}); a positive answer would supply the input of Alp\"oge's proof from the existence of any flat, without the parity argument. At the square Questions~L and~M meet: a positive answer to Question~M or to Question~L(a) implies the exact form for every flat (\cref{s8:cor:LM}); no converse is known. Across OpenAI's proofs of ERH, $abc$, the Riemann hypothesis for elliptic curves, the BSD rank equality and Beal's conjecture, arithmetic tensor geometry enters through a product inequality in four forms, for which we know no single order of strength, and a common mechanism of amplification and division by the number of copies (\cref{sec:across}).

Theorems~I--VI and the reduction of \cref{s8:prop:geo} are the results of this paper. Theorems~I--III concern every preflat or flat, and so apply to the restrictions of the functionals of both proofs; Theorems~V and~VI and the reduction concern Alp\"oge's existence problem, use theorems of his development as stated there, and say nothing about the comparison theorems of OpenAI's proofs. \Cref{fig:hierarchy} places them in the structure of arithmetic tensor geometry. \phantomsection\label{s1:figconv}\Cref{fig:hierarchy,fig:core,fig:chain,fig:dependency} use one key for links: solid arrows, and double lines for equalities, are proved in this paper (in \cref{fig:hierarchy} grey arrows mark an input used by an application); dotted arrows are theorems of other works, cited, or steps that we prove from such a theorem, which is then named in the text; dashed arrows marked ``?'' are open. \Cref{fig:across-dep,fig:across-mech} describe the sources and have their own keys.

\Cref{fig:hierarchy} is read from the bottom. The general theorems hold for every functional satisfying the axioms below them. No proved arrow leads from the axioms to the third band, which concerns one functional (the condition $(\mathrm A_{\mathrm{geo}})$ on spectral points is placed there for its consequence, and the question marks concern flats): the functionals with these properties come from the cited existence theorems, and so do the forms of the product inequality. Each application receives an arithmetic input, the functional of an existence theorem and a problem-specific input; for \cite{OAI-BSD} the last is its own argument for the rank.

Theorems~I--III are formalized in a Lean library that depends only on Mathlib, for our transcription of the definitions, except the cluster-state clause of \hyperref[thmC]{Theorem~II}. That clause and Theorems~V and~VI are formalized in Lean files that import Alp\"oge's development. Part~(a) of \hyperref[thmF]{Theorem~IV} is partly formalized, and part~(b) is proved on paper only; the comparison of \cref{sec:across} is an analysis of the sources, not a theorem. \Cref{app:repro} gives the scope of each formalization, including the statements formalized conditionally on external theorems. All proofs in this paper and all readings of the sources were produced and cross-checked with AI tools, as described at the end.

This paper is organised as follows: \Cref{sec:tensors,sec:constructions,sec:preorders} set up placed tensors, the geometric axioms and the arithmetic preorders (Theorems~I, III and~V). \Cref{sec:erh} introduces the uniform estimates and then the inputs of the two proofs and their connection (\hyperref[thmF]{Theorem~IV}). \Cref{sec:removing} examines the role of each axiom, \cref{sec:square} the square (\hyperref[thmC]{Theorem~II}), and \cref{sec:force} whether geometry forces arithmetic, with the reduction of Alp\"oge's existence problem (\hyperref[thmE]{Theorem~VI}). \Cref{sec:across} compares the proofs that use arithmetic tensor geometry, and \cref{sec:conclusion} states the open problems. The appendices contain proofs, examples, the formal verification and the details for \cref{sec:across}.

%% file: figures/fig_intro_square.tex
\input{figures/style}
\begin{figure}[tbp]
\centering
\begin{tikzpicture}[fg]
  \begin{scope}[scale=1.25]
    \draw[fg ghost] (-1,0)--(0,-1)--(1,0)--(0,1)--cycle;
    \draw[fg eprA] (-1,0)--(1,0);
    \draw[fg eprB] (0,-1)--(0,1);
    \node[fg leg,label={[font=\small]left:$a$}]  (a)  at (-1,0) {};
    \node[fg leg,label={[font=\small]right:$a'$}] (a') at (1,0) {};
    \node[fg leg,label={[font=\small]below:$b$}]  (b)  at (0,-1) {};
    \node[fg leg,label={[font=\small]above:$b'$}] (b') at (0,1) {};
    \node[fgA,anchor=south east,inner sep=1pt,fill=white] at (-0.1,0.08) {$x_a=x_{a'}$};
    \node[fgB,anchor=west,inner sep=1pt,fill=white] at (0.1,-0.42) {$x_b=x_{b'}$};
  \end{scope}
  \def\fgmat#1#2#3#4#5#6#7{%
    \begin{scope}[shift={(#1,#2)}]
      \draw[ink] (0,0) rectangle (1.2,1.2);
      \draw[fgG] (0.6,0)--(0.6,1.2) (0,0.6)--(1.2,0.6);
      \node at (0.3,0.9) {$#4$}; \node at (0.9,0.9) {$#5$};
      \node at (0.3,0.3) {$#6$}; \node at (0.9,0.3) {$#7$};
      \node[fgA] at (-0.2,0.9) {$0$}; \node[fgA] at (-0.2,0.3) {$1$};
      \node[fgB] at (0.3,1.4) {$0$}; \node[fgB] at (0.9,1.4) {$1$};
      \node[anchor=north] at (0.6,-0.05) {#3};
    \end{scope}}
  \fgmat{2.75}{-0.6}{$C_{1}$}{1}{1}{1}{1}
  \fgmat{5.55}{-0.6}{$C_{-1}$}{-1}{1}{1}{1}
  \node at (4.66,0.12) {$\equiv$};
  \node[fg note] at (4.66,-0.3) {mod $2$};
  \node[anchor=south west,fgB] at (2.4,1.3) {columns: $j=x_b=x_{b'}$};
  \node[anchor=south west,fgA] at (2.4,0.88) {rows: $i=x_a=x_{a'}$};
  \node[anchor=west] at (7.0,0.05)
    {$T_C(x_a,x_{a'},x_b,x_{b'})=\begin{cases}c_{x_a x_b}, & x_a=x_{a'},\ x_b=x_{b'},\\ 0, & \text{otherwise.}\end{cases}$};
  \node[anchor=north west,align=left] at (2.4,-1.3)
    {$T_{C_1}=\EPR_2(a,a')\otimes\EPR_2(b,b')$: value $4\log2$ for every preflat, the largest possible.\\[1pt]
     $T_{C_{-1}}$: value?};
\end{tikzpicture}
\caption{The small question: four legs at the vertices of a square (left) and the coefficient matrices $C_{\pm1}$ of $T_{C_{\pm1}}$ (right).}
\label{fig:intro-square}
\end{figure}
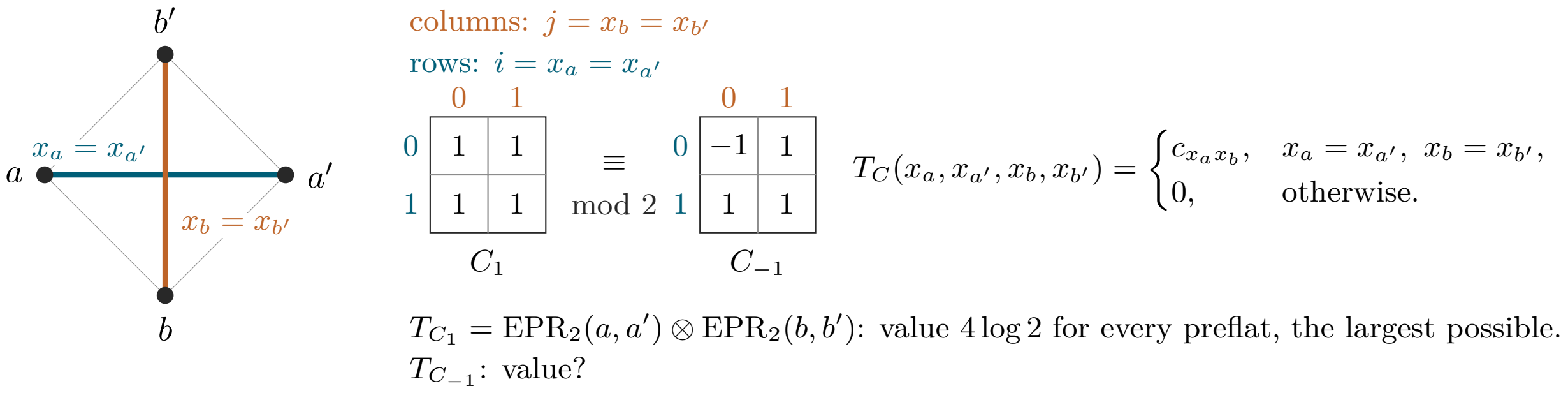

%% file: figures/fig_hierarchy.tex
\input{figures/style}
\usetikzlibrary{patterns}
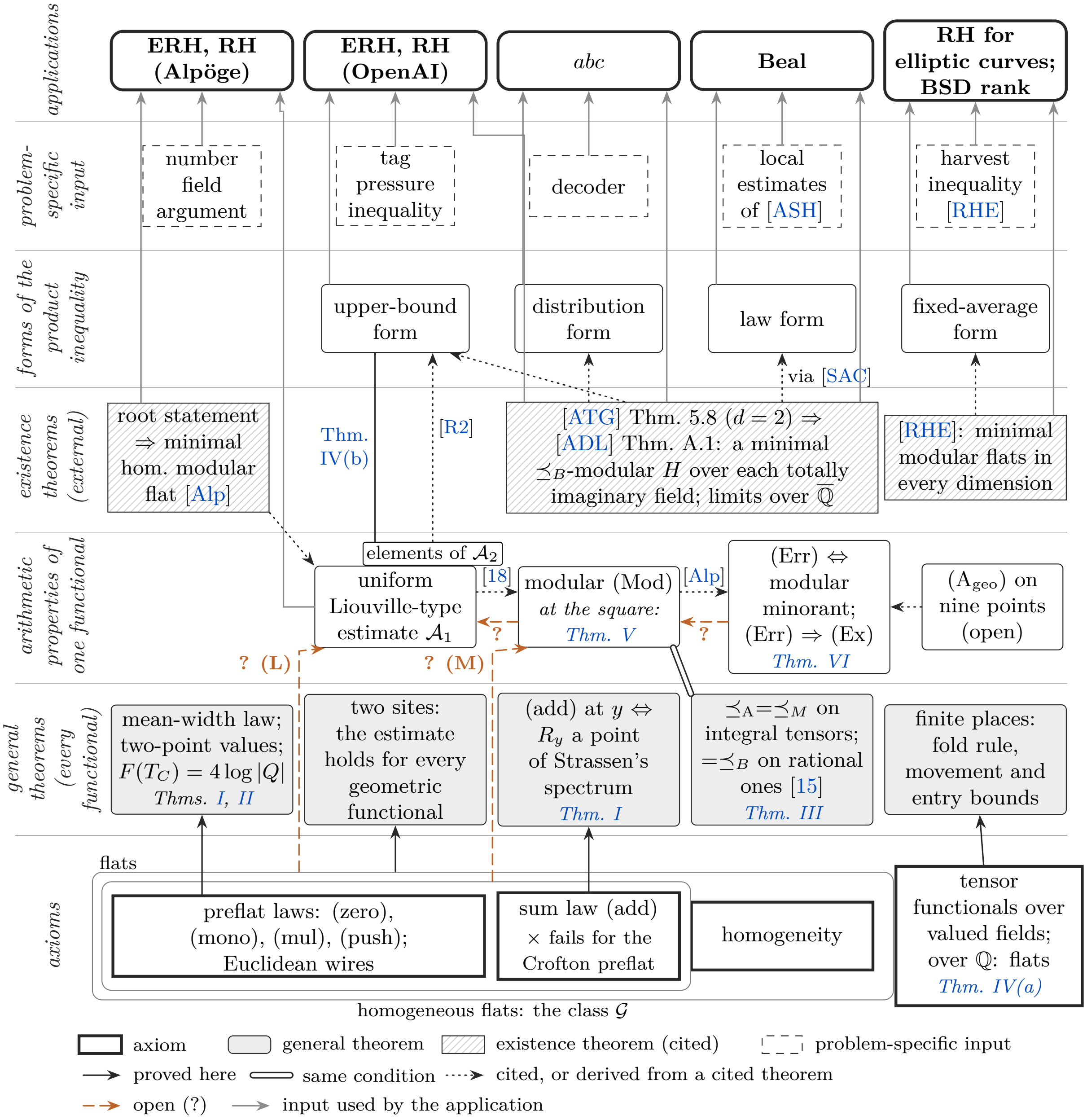
\begin{figure}[tp]
\centering
\begin{tikzpicture}[fg,font=\footnotesize,
  bx/.style={align=center,inner sep=2.5pt,minimum height=1.0cm,text width=#1},
  ax/.style={bx=#1,draw=ink,very thick,fill=white},
  ax/.default=2.5cm,
  th/.style={bx=#1,draw=ink,rounded corners=2pt,fill=fgFill},
  th/.default=2.5cm,
  pr/.style={bx=#1,draw=ink,rounded corners=2pt,fill=white},
  pr/.default=2.5cm,
  ex/.style={bx=#1,draw=ink,pattern=north east lines,pattern color=black!18},
  ex/.default=2.5cm,
  pi/.style={bx=#1,draw=ink,dashed,fill=white,minimum height=0.9cm,inner sep=2pt},
  pi/.default=1.6cm,
  ap/.style={bx=#1,draw=ink,very thick,rounded corners=5pt,fill=white,font=\footnotesize\bfseries,minimum height=0.85cm},
  ap/.default=2.5cm,
  tag/.style={font=\scriptsize\itshape},
  q/.style={->,draw=fgB,semithick,dash pattern=on 4.5pt off 2.5pt},
  qq/.style={font=\scriptsize\bfseries,text=fgB,inner sep=1pt},
  ip/.style={->,draw=black!45,semithick},
  frame/.style={draw=black!50,rounded corners=4pt,thin},
  lab/.style={font=\scriptsize,inner sep=1pt,align=center},
  band/.style={rotate=90,anchor=center,text=black!85,font=\footnotesize\itshape,align=center,text width=#1,inner sep=0pt},
  band/.default=2.1cm]
  \def\ca{2.75}\def\cb{5.6}\def\cc{8.45}\def\cd{11.3}\def\ce{14.15}
  \def\ya{0}\def\yb{2.6}\def\yc{4.85}\def\yd{7.05}\def\ye{9.1}\def\yf{11.05}\def\yg{12.9}
  \foreach \y in {1.48,3.72,5.95,8.08,10.1,12.0}{\draw[fgG,very thin] (0,\y) -- (15.5,\y);}
  \node[band] at (0.55,\ya) {axioms};
  \node[band] at (0.55,\yb) {general theorems\\ (every functional)};
  \node[band] at (0.55,\yc) {arithmetic\\ properties of\\ one functional};
  \node[band] at (0.55,\yd) {existence\\ theorems\\ (external)};
  \node[band=1.9cm] at (0.55,\ye) {forms of the\\ product\\ inequality};
  \node[band=1.8cm] at (0.55,\yf) {problem-\\ specific input};
  \node[band=1.8cm] at (0.55,\yg) {applications};
  \node[ax=5.3cm] (A1) at ({(\ca+\cb)/2},\ya) {preflat laws: (zero), (mono), (mul), (push);\\ Euclidean wires};
  \node[ax] (A2) at (\cc,\ya) {sum law (add)\\[1pt] {\scriptsize$\times$ fails for the Crofton preflat}};
  \node[ax] (A3) at (\cd,\ya) {homogeneity};
  \node[ax=2.5cm,inner sep=3.5pt] (A4) at (\ce+0.2,\ya) {tensor functionals over valued fields; over $\Q$: flats\\ {\scriptsize\itshape \hyperref[thmF]{Thm.~IV(a)}}};
  \node[frame,fit=(A1)(A2),inner sep=4pt] (FL) {};
  \node[frame,fit=(A1)(A2)(A3),inner sep=8pt] (HF) {};
  \node[lab,anchor=south west] at ([xshift=2pt]HF.north west) {flats};
  \node[lab,anchor=north] at (HF.south) {homogeneous flats: the class $\Gcl$};
  \node[th] (T1) at (\ca,\yb) {mean-width law; two-point values; $F(T_C)=4\log|Q|$\\ {\scriptsize\itshape Thms.~\hyperref[thmB]{I}, \hyperref[thmC]{II}}};
  \node[th] (T5) at (\cb,\yb) {two sites: the estimate holds for every geometric functional};
  \node[th] (T2) at (\cc,\yb) {(add) at $y$ $\Leftrightarrow$ $R_y$ a point of Strassen's spectrum\\ {\scriptsize\itshape \hyperref[thmB]{Thm.~I}}};
  \node[th] (T3) at (\cd,\yb) {$\pA=\pM$ on integral tensors; $=\pB$ on rational ones \cite{Gehring-MB}\\ {\scriptsize\itshape \hyperref[thmA]{Thm.~III}}};
  \node[th] (T4) at (\ce,\yb) {finite places: fold rule, movement and entry bounds};
  \node[pr=2.2cm] (L) at (\cb,\yc) {uniform Liouville-type estimate $\Acl_1$};
  \node[pr=2.2cm] (M) at (\cc+0.15,\yc) {modular (Mod)\\ {\scriptsize\itshape at the square: \hyperref[thmD]{Thm.~V}}};
  \node[pr=2.2cm] (E) at (\cd+0.4,\yc) {(Err) $\Leftrightarrow$ modular minorant; (Err) $\Rightarrow$ (Ex)\\ {\scriptsize\itshape \hyperref[thmE]{Thm.~VI}}};
  \node[pr=1.9cm] (G) at (\ce+0.25,\yc) {$(\mathrm A_{\mathrm{geo}})$ on nine points (open)};
  \node[ex=2.2cm] (X1) at (\ca-0.2,\yd) {root statement $\Rightarrow$ minimal hom.\ modular flat \cite{ALP-LEAN}};
  \node[ex=5.3cm] (X2) at ({(\cc+\cd)/2+0.1},\yd) {\ATG{} Thm.~5.8 ($d=2$) $\Rightarrow$ \ADL{} Thm.~A.1: a minimal $\pB$-modular $H$ over each totally imaginary field; limits over $\overline{\Q}$};
  \node[ex] (X3) at (\ce,\yd) {\cite{OAI-RHE}: minimal modular flats in every dimension};
  \node[pr=2.0cm] (F1) at (\cb,\ye) {upper-bound form};
  \node[pr=2.0cm] (F2) at (\cc,\ye) {distribution form};
  \node[pr=2.0cm] (F3) at (\cd,\ye) {law form};
  \node[pr=2.0cm] (F4) at (\ce,\ye) {fixed-average form};
  \node[pi] (Q0) at (\ca,\yf) {number field argument};
  \node[pi] (Q1) at (\cb,\yf) {tag pressure inequality};
  \node[pi] (Q2) at (\cc,\yf) {decoder};
  \node[pi] (Q3) at (\cd,\yf) {local estimates of \cite{OAI-ASH}};
  \node[pi] (Q4) at (\ce,\yf) {harvest inequality \cite{OAI-RHE}};
  \node[ap] (P0) at (\ca,\yg) {ERH, RH (Alp\"oge)};
  \node[ap] (P1) at (\cb,\yg) {ERH, RH (OpenAI)};
  \node[ap] (P2) at (\cc,\yg) {$abc$};
  \node[ap] (P3) at (\cd,\yg) {Beal};
  \node[ap] (P4) at (\ce,\yg) {RH for elliptic curves; BSD rank};
  \draw[fg proved] (A1.north -| T1) -- (T1);
  \draw[fg proved] (HF.north -| T5) -- (T5);
  \draw[fg proved] (A2) -- (T2);
  \draw[fg proved] (A4) -- (T4);
  \draw[q] (HF.north -| 4.18,0) -- (4.18,4.2) -- ([xshift=1.5mm]L.south west);
  \node[qq,anchor=east] at (4.12,4.0) {? (L)};
  \draw[q] (FL.north -| 7.03,0) -- (7.03,4.2) -- ([xshift=1.5mm]M.south west);
  \node[qq,anchor=east] at (6.97,4.0) {? (M)};
  \draw[fg eq] (T3.north west) -- ([xshift=-1mm]M.south east);
  \draw[fg cite] ([yshift=2.2mm]L.east) -- node[lab,above=1pt]{\cite{Nilsson-PR}} ([yshift=2.2mm]M.west);
  \draw[q] ([yshift=-2.2mm]M.west) -- node[qq,below=1pt]{?} ([yshift=-2.2mm]L.east);
  \draw[fg cite] ([yshift=2.2mm]M.east) -- node[lab,above=1pt]{\cite{ALP-LEAN}} ([yshift=2.2mm]E.west);
  \draw[q] ([yshift=-2.2mm]E.west) -- node[qq,below=1pt]{?} ([yshift=-2.2mm]M.east);
  \draw[fg cite] (G) -- (E);
  \draw[fg cite] (X1.south east) -- (L.north west);
  \draw[fg cite] ([xshift=-10mm]X2.north) -- ([xshift=8mm]F1.south);
  \draw[fg cite] (X2.north -| F2) -- (F2);
  \draw[fg cite] (X2.north -| F3) -- node[lab,right=1pt]{via \cite{OAI-SAC}} (F3);
  \draw[fg cite] (X3) -- (F4);
  \draw[fg proved] ([xshift=-3mm]F1.south) -- node[lab,left=1pt,pos=0.45]{\hyperref[thmF]{Thm.}\\ \hyperref[thmF]{IV(b)}} ([xshift=-3mm]L.north);
  \node[draw,rounded corners=1pt,inner sep=1.5pt,font=\scriptsize,fill=white,anchor=south] (L2) at ([xshift=5.5mm]L.north) {elements of $\Acl_2$};
  \draw[fg cite] (L2.north) -- node[lab,right=1pt,pos=0.6]{\cite{Rodgers-R2}} (L2.north |- F1.south);
  \foreach \b/\p in {Q0/P0,Q1/P1,Q2/P2,Q3/P3,Q4/P4}{\draw[ip] (\b) -- (\b |- \p.south);}
  \foreach \f/\p in {F1/P1,F2/P2,F3/P3,F4/P4}{\draw[ip] ([xshift=-9.7mm]\f.north) -- ([xshift=-9.7mm]\f.north |- \p.south);}
  \draw[ip] ([xshift=-9mm]P0.south |- X1.north) -- ([xshift=-9mm]P0.south);
  \draw[ip] (L.west) -- (3.95,\yc) -- (3.95,\yg-0.75) -- ([xshift=11.5mm]P0.south |- 0,\yg-0.75) -- ([xshift=11.5mm]P0.south);
  \draw[ip] (X2.north -| 7.5,0) -- (7.5,\yf+0.75) -- ([xshift=11.5mm]P1.south |- 0,\yf+0.75) -- ([xshift=11.5mm]P1.south);
  \foreach \p/\x in {P2/X2,P3/X2,P4/X3}{\draw[ip] ([xshift=11.5mm]\p.south |- \x.north) -- ([xshift=11.5mm]\p.south);}
  \begin{scope}[shift={(1.0,-1.6)},every node/.append style={anchor=west,font=\scriptsize}]
    \node[ax=0.45cm,minimum height=2.6mm,anchor=center] at (0.25,0) {}; \node at (0.6,0) {axiom};
    \node[th=0.45cm,minimum height=2.6mm,anchor=center] at (2.45,0) {}; \node at (2.8,0) {general theorem};
    \node[ex=0.45cm,minimum height=2.6mm,anchor=center] at (5.6,0) {}; \node at (5.95,0) {existence theorem (cited)};
    \node[pi=0.45cm,minimum height=2.6mm,anchor=center] at (10.3,0) {}; \node at (10.65,0) {problem-specific input};
    \draw[fg proved] (0,-0.45) -- (0.55,-0.45); \node at (0.6,-0.45) {proved here};
    \draw[fg eq] (2.5,-0.45) -- (3.05,-0.45); \node at (3.1,-0.45) {same condition};
    \draw[fg cite] (5.35,-0.45) -- (5.9,-0.45); \node at (5.95,-0.45) {cited, or derived from a cited theorem};
    \draw[q] (0,-0.9) -- (0.55,-0.9); \node at (0.6,-0.9) {open (?)};
    \draw[ip] (2.2,-0.9) -- (2.75,-0.9); \node at (2.8,-0.9) {input used by the application};
  \end{scope}
\end{tikzpicture}
\caption{The structure of arithmetic tensor geometry as used in this paper, from the axioms (bottom) to the applications (top). The frames around the axioms mark the flats and, with homogeneity, the class $\Gcl$; $\times$: the Crofton-type preflat violates the sum law.}\label{fig:hierarchy}
\end{figure}

%% file: sections/s2_tensors.tex
\section{Tensors with a geometry}\label{sec:tensors}

Unless a coefficient ring is named, tensors have coefficients in $\Q$; logarithms are natural.

\subsection{Tensors, legs and alphabets}\label{s2:ssec:tensors}

\begin{definition}[Tensor]\label{def:tensor}
Let $V$ be a finite set of \emph{legs}, and for each $v\in V$ let $X_v$ be a finite nonempty set, the \emph{alphabet} of $v$; $|X_v|$ is the \emph{local dimension} of $v$. The family $\fX=(X_v)_{v\in V}$ is a \emph{format} on $V$. For a commutative ring $k$, a \emph{tensor of format $\fX$ over $k$} is a function $T\colon\prod_{v\in V}X_v\to k$, and
\[
 k^{\fX}:=\bigotimes_{v\in V}k^{X_v}\;\cong\;k^{\prod_{v\in V}X_v}
\]
is the set of these tensors: the tensor product is taken over $k$, and the isomorphism identifies the function $T$ with $\sum_xT(x)\bigotimes_ve_{x_v}$. A \emph{tensor}, without further qualification, is a tensor over $\Q$, an element of $\Q^{\fX}$. It is \emph{integral} if it lies in $\Z^{\fX}$, that is, if all coefficients lie in $\Z$, and \emph{dyadic} if it lies in $\Z[1/2]^{\fX}$. The \emph{support} of $T$ is
\[
 \supp(T):=\Big\{x\in\prod_{v\in V}X_v\;\Big|\;T(x)\ne0\Big\},
\]
and for $T\in k^{\fX}$ with $k\subseteq\C$ we use the norms of the array of coefficients
\[
 \|T\|_1:=\sum_{x}|T(x)|,\qquad \|T\|_2:=\Big(\sum_{x}|T(x)|^2\Big)^{1/2},
\]
with $x$ running over $\prod_{v\in V}X_v$; these are not operator norms.
\end{definition}

For a finite set $V$ of legs and a commutative ring $k$ we write
\[
 \Tn{k}(V):=\bigsqcup_{\fX=(X_v)_{v\in V}}k^{\fX}
\]
for the set of all tensors over $k$ on the legs $V$, of any format. The union is disjoint, and no identification up to isomorphism is made; for a subring $k\subseteq k'$, $\Tn{k}(V)\subseteq\Tn{k'}(V)$. To have a set, alphabets and leg sets are taken in a fixed universe of finite sets that is closed under the finite products, disjoint unions and subsets formed below; nothing depends on its choice. Phrases such as ``a tensor on $V$'' and ``tensors of the same format'' refer to $\Tn{\Q}(V)$ and to a single $\Q^{\fX}$.

A matrix is a tensor with two legs; the $W$-tensor, which is $1$ at $(1,0,0),(0,1,0),(0,0,1)$ and $0$ elsewhere on $\{0,1\}^3$, has three legs of local dimension $2$. The Lean development \cite{ALP-LEAN} uses exactly this definition (\cref{app:dictionary}).

For tensors $S,T$ on the same legs with alphabets $X_v,Y_v$, the \emph{leg-wise} (Kronecker) product $S\otimes T$ has alphabets $X_v\times Y_v$ and coefficients $S(x)T(y)$; on the same legs $\otimes$ always means this product, and $T^{\otimes n}$ has alphabets $X_v^n$. (The leg-wise square of a $2\times2$ matrix is a $4\times4$ matrix.) The \emph{direct sum} $S\oplus T$ has alphabets $X_v\sqcup Y_v$, and $S$ and $T$ occupy separate blocks at every leg; for matrices it is the block-diagonal matrix. The \emph{entrywise sum} $S+T$ of tensors of the same format is the coefficientwise sum.

The \emph{unit tensor} $\unit r=\sum_{i=1}^r\bigotimes_{v\in V}e_i$ has alphabet $[r]$ at every leg; on two legs it is the identity matrix $I_r$, and $\unit r\oplus\unit s\cong\unit{r+s}$, $\unit r\otimes\unit s\cong\unit{rs}$; these are equalities after renaming letters, and in particular instances of the relation $\cong$ of mutual restriction (\cref{def:restriction}), which is the only meaning of $\cong$ between tensors in this paper.

\begin{definition}[EPR tensor]\label{def:EPR}
For legs $u\ne v$ and $d\ge1$, $\EPR_d(u,v)=\sum_{i=1}^de_i(u)\otimes e_i(v)$, with alphabet $[d]$ at $u$ and $v$ and singleton alphabets at the other legs. We call it an \emph{EPR pair} of dimension $d$ between $u$ and $v$.
\end{definition}

As a matrix, $\EPR_d$ is $I_d$; $d^{-1/2}\EPR_d$ is the maximally entangled state of quantum information, and $\EPR_d\otimes\EPR_{d'}\cong\EPR_{dd'}$. For four legs $a,a',b,b'$, the tensor $\EPR_Q(a,a')\otimes\EPR_Q(b,b')$ has coefficient $1$ exactly when $x_a=x_{a'}$ and $x_b=x_{b'}$.

\subsection{Placed tensors}\label{s2:ssec:placements}

\begin{definition}[Placement]\label{def:placement}
A \emph{placement} of the legs $V$ is a map $y\colon V\to\R^2$. A \emph{placed tensor} is a pair $\placed{T}{y}$; two legs may be placed at the same point. The \emph{sites} of $\placed{T}{y}$ are the points of $y(V)$. More generally, for a set $P$ of positions and a commutative ring $k$,
\[
 \Tpl{k}(P):=\bigsqcup_{V,\,\fX}\big(k^{\fX}\times P^V\big)
\]
is the set of all tensors over $k$ placed in $P$, the union being over all finite leg sets $V$ and all formats $\fX$ on $V$. The placed tensors of this definition are the elements of $\Tpl{\Q}(\R^2)$; for a subring $k\subseteq k'$, $\Tpl{k}(P)\subseteq\Tpl{k'}(P)$.
\end{definition}

\input{figures/fig_placed}

The placement is extra data, chosen independently of the coefficients. Three numbers that are sometimes called a dimension are unrelated (\cref{fig:placed}): the number $|V|$ of legs, the local dimensions $|X_v|$, and the dimension $2$ of the plane; a tensor with ten legs may be placed at three points, and two legs may sit at the same point (in \cref{fig:placed}(b), $v_3$ and $v_4$). The OpenAI preprints place indices at sites of a real Hilbert space \cite[\S2]{OAI-EUC} or of the plane \cite[\S A1]{OAI-ADL}.

Legs at the same point behave like a single leg whose alphabet is the product of theirs. This is expressed by \emph{regrouping}: for a map $h\colon V\to V'$ of leg sets, $h_*T$ on $V'$ reads the label of each old leg $v$ from the new leg $h(v)$. In \cite{ALP-LEAN} and \cite[Def.~3.2]{Rodgers-R1} the alphabet of a new leg is the full product $\prod_vX_v$; the components outside the fibre are removed by a projection and restored by repetition, so they are irrelevant for the functionals below.

An EPR pair $\EPR_d(u,v)$ with $u$ at $p$ and $v$ at $q$ is a \emph{wire} of dimension $d$ between $p$ and $q$. All functionals in this paper are normalised so that
\begin{equation}\label{s2:eq:wire}
  F\big(\EPR_d(u,v);\,u\mapsto p,\ v\mapsto q\big)=|p-q|\,\log d .
\end{equation}
A wire moves an index: contracting a leg at $p$ with the $p$-end of a wire from $p$ to $q$ gives the same coefficients with the leg at $q$. The wire normalisation is the sense in which the geometry is Euclidean.

\subsection{Restriction and degeneration}\label{s2:ssec:restriction}

\begin{definition}[Restriction]\label{def:restriction}
Let $S\in\Q^{\fX}$ and $T\in\Q^{\fY}$ for formats $\fX=(X_v)_{v\in V}$ and $\fY=(Y_v)_{v\in V}$ on the same legs $V$. Then $S\restr T$ ($S$ is a \emph{restriction} of $T$) if $S=(\bigotimes_vA_v)T$ for matrices $A_v\in\Q^{X_v\times Y_v}$, that is, $S(x)=\sum_y\prod_vA_v(x_v,y_v)\,T(y)$. If the $A_v$ are integral, $S$ is an \emph{integral restriction} of $T$. If $S\restr T$ and $T\restr S$, we write $S\cong T$. The \emph{tensor rank} $R(T)$ is the least $r$ with $T\restr\unit r$.
\end{definition}

A restriction of a placed tensor keeps the placement fixed. We always write the smaller tensor on the left: $S\restr T$ means that $S$ is obtained \emph{from} $T$, and all functionals and the arithmetic preorders $\pM$, $\pA$ of \cref{sec:preorders} are monotone in this direction, $S\restr T\Rightarrow F(S)\le F(T)$. Every nonzero $T$ satisfies $\unit1\restr T\restr\unit{R(T)}$, and $cT\cong T$ for $c\ne0$. When several legs share a point, the OpenAI preprints and \cite[p.~8]{Rodgers-R2} allow one map on the group of legs at each point (a \emph{point map}); \cite{ALP-LEAN} allows only leg-wise maps but imposes invariance under regrouping. The two conventions give the same constraints on functionals. Restriction is compatible with $\otimes$ and $\oplus$, but not with the entrywise sum; on the other hand $S+T\restr S\oplus T$ (on each leg add the two blocks).

\begin{definition}[Degeneration]\label{def:degeneration}
A tensor $S$ is said to be a \emph{degeneration} of $T$ (written as $S\degen T$) if there are $e\ge0$ and matrices $A_v(\varepsilon)$ over $\Q[\varepsilon]$ with $(\bigotimes_vA_v(\varepsilon))T=\varepsilon^eS+\varepsilon^{e+1}S_1+\varepsilon^{e+2}S_2+\cdots$ for some tensors $S_1,S_2,\dots$ (finitely many nonzero).
\end{definition}

\begin{example}[A degeneration that is not a restriction]\label{s2:ex:W}
Let $W$ be the $W$-tensor on three legs with alphabet $\{0,1\}$, and write $\unit2=f_1^{\otimes3}+f_2^{\otimes3}$, with basis $f_1,f_2$ of $\Q^2$. Then $W\degen\unit2$, but $W\not\restr\unit2$.

\emph{Degeneration.} Let $A_1(\varepsilon)$ send $f_1\mapsto e_0+\varepsilon e_1$ and $f_2\mapsto-e_0$, and let $A_2(\varepsilon)=A_3(\varepsilon)$ send $f_1\mapsto e_0+\varepsilon e_1$ and $f_2\mapsto e_0$. Expanding the product,
\[
(A_1\otimes A_2\otimes A_3)\unit2=(e_0+\varepsilon e_1)^{\otimes3}-e_0^{\otimes3}=\varepsilon W+\varepsilon^2W'+\varepsilon^3e_1^{\otimes3},
\]
where $W'$ is $1$ at $(1,1,0),(1,0,1),(0,1,1)$ and $0$ elsewhere. This is \cref{def:degeneration} with $e=1$.

\emph{No restriction.} A restriction of $\unit2$ has the form $\sum_{k=1}^2a_k\otimes b_k\otimes c_k$, so its two slices along the first leg are $M_x=\sum_ka_k(x)\,b_kc_k^{\mathsf T}$ for $x\in\{0,1\}$, and
\[
\det(sM_0+tM_1)=\det[b_1\,b_2]\det[c_1\,c_2]\,\lambda_1\lambda_2,\qquad\lambda_k=s\,a_k(0)+t\,a_k(1).
\]
For $W$ the slices are $M_0=\left(\begin{smallmatrix}0&1\\1&0\end{smallmatrix}\right)$ and $M_1=\left(\begin{smallmatrix}1&0\\0&0\end{smallmatrix}\right)$, with $\det(sM_0+tM_1)=-s^2$. Comparing, both linear forms $\lambda_k$ are multiples of $s$, so $a_1(1)=a_2(1)=0$ and $M_1=0$, a contradiction.

Thus degeneration is strictly weaker than restriction. Every preflat is nevertheless monotone under it (\cref{s3:thm:flatchar}(a)), so $F(W;y)\le F(\unit2;y)=\mw(y)\log2$ for every placement $y$ with $\mw(y)>0$ (\cref{s3:thm:meanwidth}).
\end{example}

\subsection{Asymptotic restriction and the asymptotic spectrum}\label{s2:ssec:spectrum}

\begin{definition}[Asymptotic restriction]\label{def:asymprestr}
Let $V$ be a finite set and $S,T\in\Tn{\Q}(V)$. Then $S\asym T$ if there are integers $r_n\ge1$ with $r_n=2^{o(n)}$ and $S^{\otimes n}\restr\unit{r_n}\otimes T^{\otimes n}$ for all $n\ge1$. The tensor $S$ is a \emph{catalytic restriction} of $T$ if $S\otimes C\restr T\otimes C$ for some nonzero tensor $C$.
\end{definition}

Equivalently, for every $\eta>0$, $S^{\otimes n}\restr\unit J\otimes T^{\otimes n}$ with $J\le e^{\eta n}$ for all large $n$. In a catalytic restriction the catalyst appears on both sides; the EPR-assisted transformations of \cref{app:maps}, in which an auxiliary EPR pair is used up, are of a different kind. One has $S\restr T\Rightarrow S\degen T\Rightarrow S\asym T$, and catalytic restriction implies $S\asym T$. The second implication is Bini's interpolation argument \cite[Prop.~4.1--4.2]{Bini-1980}, stated there for tensor rank; for arbitrary $T$ see \cite[Prop.~15.26 and Lemma~15.24]{BCS-1997}: if the degeneration has degree at most $D$ in $\varepsilon$, Lagrange interpolation gives $S\restr\unit{D+1}\otimes T$, and for $S^{\otimes n}$ the degree is at most $nD$. Asymptotically the two notions agree \cite[Remark~1.3]{CVZ-2018}. That $S\degen T$ implies $S\asym T$ is also a theorem of \cite{ALP-LEAN} (\cref{app:dictionary}). Over $\Q$ these are Strassen's definitions \cite{Strassen-1987,Strassen-1988}.

\begin{definition}[Spectral points; asymptotic spectrum]\label{def:spectrum}
Fix a finite set $V$ with $|V|\ge2$. A \emph{spectral point} on $V$ is a function $\varphi\colon\Tn{\Q}(V)\to\R_{\ge0}$ that is monotone ($S\restr T\Rightarrow\varphi(S)\le\varphi(T)$), multiplicative on $\otimes$, additive on $\oplus$, and normalised ($\varphi(\unit r)=r$). The set $\Spec(V)$ of spectral points is the \emph{asymptotic spectrum}.
\end{definition}

A spectral point satisfies $\varphi(0)=0$ and $1\le\varphi(T)\le R(T)$ for $T\ne0$, and it is monotone for $\asym$, $\degen$ and catalytic restriction, since $\varphi(S)^n\le r_n\varphi(T)^n$ with $r_n^{1/n}\to1$.

\begin{example}[Spectral points]\label{s2:ex:spectrum}
For $V=A\sqcup B$ with $A,B\ne\emptyset$, the rank $\rk_{A|B}(T)$ of $T$ viewed as a matrix with rows indexed by $\prod_{v\in A}X_v$ is a spectral point, the \emph{flattening rank}. For two legs it is the only one, since every nonzero matrix satisfies $T\cong\unit{\rk T}$; for three or more legs the spectrum is not known explicitly. For the $W$-tensor of \cref{s2:ex:W} every flattening rank is $2$, the two slices along any leg being linearly independent, in accordance with $\varphi(W)\le\varphi(\unit2)=2$ for every spectral point. Over $\C$ the quantum functionals $F^\theta$ of Christandl, Vrana and Zuiddam \cite{CVZ-2018}, indexed by probability vectors $\theta$ on $V$, are spectral points \cite[Cor.~3.31]{CVZ-2018}; we use them only in \cref{app:examples}.
\end{example}

\begin{theorem}[Strassen's duality theorem {\cite{Strassen-1988}}]\label{s2:thm:duality}
Let $V$ be a finite set with $|V|\ge2$. For $S,T\in\Tn{\Q}(V)$, $S\asym T$ if and only if $\varphi(S)\le\varphi(T)$ for every $\varphi\in\Spec(V)$.
\end{theorem}

See \cite{WZ-survey} for an abstract form and \cite{Fritz-2023} for a generalisation.

The constructions compared in this paper work with \emph{log-scale functionals} $f=w\log\varphi$, where $\varphi\in\Spec(V)$, $w>0$ and $f(0)=-\infty$. Such an $f$ is additive on $\otimes$, monotone, satisfies $f(\unit r)=w\log r$, and combines direct summands by the soft maximum
\[
 f(S\oplus T)=\operatorname{soft}_w\big(f(S),f(T)\big),\qquad\operatorname{soft}_w(a,b)=w\log\big(e^{a/w}+e^{b/w}\big),
\]
which lies between $\max(a,b)$ and $\max(a,b)+w\log2$. The OpenAI preprints call such an $f$ (with $\log_2$) a \emph{price} \cite[\S1]{OAI-EUC} or a \emph{spectral functional at scale $w$} \cite[\S A2]{OAI-ADL}. The flats and geometric functionals of \cref{sec:constructions} are, at each placement $y$ with $\mw(y)>0$, log-scale functionals with scale $w=\mw(y)$: $F(\,\cdot\,;y)=\mw(y)\log R_y$ with $R_y\in\Spec(V)$ (\cref{s3:thm:core}). For the larger class of preflats this holds exactly where the sum law holds (\cref{s3:thm:flatchar}).

\subsection{Mean width}\label{s2:ssec:meanwidth}

\begin{definition}[Mean width]\label{def:meanwidth}
For a nonempty compact set $S\subset\R^2$ put $u_\theta=(\cos\theta,\sin\theta)$ and
\[
 \mw(S)=\frac12\int_0^{2\pi}\max_{s\in S}\langle s,u_\theta\rangle\,d\theta
       =\sqrt{2\pi}\;\mathbb E\max_{s\in S}\langle s,g\rangle ,
\]
where $g$ is a standard Gaussian vector in $\R^2$. For a placement $y$ we write $\mw(y)=\mw(y(V))$.
\end{definition}

The integrand is the support function $h_K(u_\theta)$ of $K=\operatorname{conv}S$, so $\mw(S)$ depends only on $\operatorname{conv}S$; $\mw$ is translation invariant, monotone under inclusion, positively homogeneous of degree one and Minkowski additive. The second formula follows from the first by writing $g=Ru_\Theta$ with $\mathbb ER=\sqrt{\pi/2}$. By Steiner's formula, $2\mw(S)$ is the perimeter $P_{\mathrm{conv}}(K)=\int_0^{2\pi}h_K(u_\theta)\,d\theta=\lim_{\varepsilon\downarrow0}(|K+\varepsilon B|-|K|)/\varepsilon$ of $K=\operatorname{conv}S$ ($B$ the unit disc, $|\cdot|$ the area); ``perimeter'' always means $P_{\mathrm{conv}}$, which is $2L$ for a segment of length $L$.

\begin{example}[Mean widths]\label{s2:ex:meanwidth}
Since $2\mw(S)$ is the perimeter of $\operatorname{conv}S$, a point has mean width $0$; a segment of length $L$ has mean width $L$, so the two ends of a wire from $p$ to $q$ have $\mw=|p-q|$, in accordance with \eqref{s2:eq:wire}; a triangle with sides $a,b,c$ has mean width $(a+b+c)/2$; and the four sites $(\pm1,0),(0,\pm1)$ of the square placement (\cref{def:square}) span a square of side $\sqrt2$, so their mean width is $2\sqrt2$.
\end{example}

In convex geometry the mean width is usually $b(K)=P_{\mathrm{conv}}(K)/\pi$, so $\mw(S)=\frac\pi2\,b(\operatorname{conv}S)$, the first intrinsic volume $V_1(\operatorname{conv}S)$ \cite[Ch.~4]{Schneider-2014}. We keep the name ``mean width'' for $\mw$, as the sources do; its normalisation is the same in all sources (\cref{app:dictionary}), and the OpenAI preprints identify it with the mean-width diversity of Bryant and Tupper \cite[Example~10]{BT-2014}. The reason for mean width is the value of one shared label: for $\unit q$ placed at the sites $S$, every preflat, and hence every geometric functional of \cref{sec:constructions}, has the value $\mw(S)\log q$ (\cref{s3:thm:meanwidth}; for the structures of \cite{OAI-EUC} also \cite[Thm.~5.3]{OAI-EUC}). On a triangle this is half the perimeter, while three independent wires of dimension $q$ along the sides have the value $(\text{perimeter})\log q$.

%% file: figures/fig_placed.tex
\input{figures/style}
\begin{figure}[tbp]
\centering
\begin{tikzpicture}[fg]
  \node[fg panel] at (-2.9,2.35) {(a)};
  \node[fg box,minimum size=8mm,font=\small] (T) at (0,0) {$T$};
  \foreach \ang/\v/\d [count=\i] in {150/v_1/2, 30/v_2/3, -30/v_3/2, -150/v_4/2} {
    \draw[ink,semithick] (T) -- ++(\ang:1.35) coordinate (e\i);
    \node[fg site,minimum size=4pt] at (e\i) {};
  }
  \node[anchor=south east,align=center] at (e1) {$v_1$\\ $|X_{v_1}|=2$};
  \node[anchor=south west,align=center]  at (e2) {$v_2$\\ $|X_{v_2}|=3$};
  \node[anchor=north west,align=center]  at (e3) {$v_3$\\ $|X_{v_3}|=2$};
  \node[anchor=north east,align=center] at (e4) {$v_4$\\ $|X_{v_4}|=2$};
  \node[fg note,anchor=north] at (0,-1.45) {$T\colon X_{v_1}\times X_{v_2}\times X_{v_3}\times X_{v_4}\to\Q$};
  \node[fg note,anchor=north,align=left] at (0,-1.95)
    {number of legs: $|V|=4$\\ local dimensions: $|X_v|\in\{2,3\}$};
  \draw[->,semithick] (2.75,0.2) -- node[above,align=center] {placement\\ $y\colon V\to\R^2$} (4.55,0.2);
  \begin{scope}[xshift=7.6cm]
    \node[fg panel] at (-2.9,2.35) {(b)};
    \draw[fgG,->] (-2.9,-1.4) -- (2.7,-1.4) node[right,text=fgG] {$\R^2$};
    \draw[fgG,->] (-2.7,-1.6) -- (-2.7,2.0);
    \coordinate (p1) at (-1.45,1.2);
    \coordinate (p2) at (1.9,1.05);
    \coordinate (p3) at (0.6,-0.85);
    \node[fg box,minimum size=7mm,draw=fgG,text=fgG] (Tp) at (0.15,0.55) {$T$};
    \draw[fgG] (Tp) -- (p1);
    \draw[fgG] (Tp) -- (p2);
    \draw[fgG] (Tp) to[bend right=12] (p3);
    \draw[fgG] (Tp) to[bend left=12] (p3);
    \node[fg leg,label={[align=center]above:$p_1=y(v_1)$}] at (p1) {};
    \node[fg leg,label={[align=center]above:$p_2=y(v_2)$}] at (p2) {};
    \node[fg leg,label={[align=left]right:$p_3=y(v_3)=y(v_4)$}] at (p3) {};
    \node[fg note,anchor=north] at (0.2,-1.95)
      {ambient dimension: $2$\\ sites: $y(V)=\{p_1,p_2,p_3\}$};
  \end{scope}
\end{tikzpicture}
\caption{A tensor (a) and a placed tensor (b); the position of the box labelled $T$ has no meaning.}
\label{fig:placed}
\end{figure}
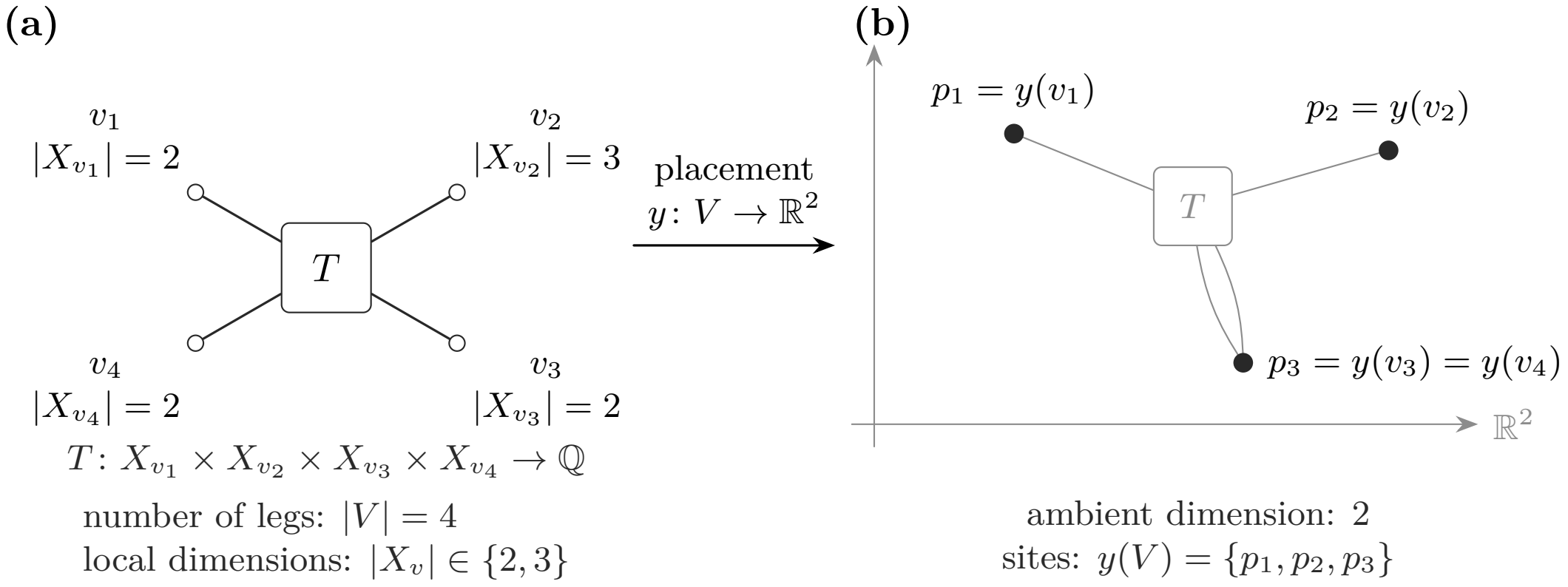

%% file: sections/s3_constructions.tex
\section{Geometric axioms and the spectral core}\label{sec:constructions}

Alp\"oge's flats satisfy six laws; leaving out the sum law gives the preflats (\cref{s3:ssec:alpoge}). The preflat laws already give the mean-width law (\cref{s3:ssec:meanwidth}), and the sum law adds exactly Strassen's spectral structure at each placement (\cref{s3:ssec:sumlaw}). The functionals of the OpenAI proof and of Rodgers' notes are compared with the flats in \cref{s3:ssec:common}; that they all carry a spectral point at every placement $y$ with $\mw(y)>0$ is known, and we include a proof.

\subsection{Flats and preflats}\label{s3:ssec:alpoge}

\begin{definition}[Functional structure; flat]\label{def:flat}
Let $P$ be a set of positions. A \emph{functional structure} on $P$ is a function $F\colon\Tpl{\Q}(P)\to\R$, $\placed{T}{y}\mapsto F(T;y)$, such that:
\begin{enumerate}[label=\textup{(\arabic*)}]
\item[\textup{(zero)}] $F(0;y)=0$;
\item[\textup{(mono)}] if $S\restr T$ and $S\ne0$, then $F(S;y)\le F(T;y)$;
\item[\textup{(mul)}] if $S,T\ne0$ have the same legs, then $F(S\otimes T;y)=F(S;y)+F(T;y)$ (leg-wise product);
\item[\textup{(push)}] if $h\colon V\to V'$, $T\ne0$ is a tensor on $V$ and $y'\colon V'\to P$, then $F(h_*T;y')=F(T;y'\circ h)$, where $(h_*T)(z)=T\big(v\mapsto z_{h(v)}(v)\big)$ and each new leg $v'$ has alphabet $\prod_{v\in V}X_v$;
\item[\textup{(add)}] if $S$, $T$ and $S+T$ are nonzero of the same format, then
\(
 F(S+T;y)\le\max\big(F(S;y),F(T;y)\big)+F(\unit2_V;y);
\)
\item[\textup{(const)}] if $y$ is constant, then $F(T;y)=0$.
\end{enumerate}
Put $g_F(y)=F(\unit2_V;y)/\log 2$ and $d_F(p,q)=g_F\big((p,q)\big)$, the value of the binary wire between $p$ and $q$ divided by $\log2$. A \emph{flat} is a functional structure on $P=\R^2$ with $d_F(p,q)=|p-q|$ for all $p,q$; $\Flat$ is the set of all flats, with the topology of pointwise convergence. A flat is \emph{homogeneous} if $F(T;ty)=tF(T;y)$ for all $t\ge0$; the set of homogeneous flats is $\Flathom$. A flat is \emph{modular} if it is monotone, on nonzero integral tensors, for Alpöge's arithmetic relation $\pA$ (\cref{def:modular}); the set of modular flats is $\Flatmod$. We put $\Flathm:=\Flathom\cap\Flatmod$.
\end{definition}

This is Alpöge's definition in \cite{ALP-LEAN}: the six laws are the six fields of his structure, in this order, and homogeneity and modularity are separate predicates (\cref{app:dictionary}). The same six laws, with the same names $g$ and $d$, are laws (i)--(vi) of \cite[Def.~3.2]{Rodgers-R1}. The name ``flat'' refers to this definition only. The sum law (add) concerns the entrywise sum; for a preflat and a placement of positive mean width it is equivalent to additivity of a rescaled exponential on $\oplus$ (\cref{s3:thm:flatchar}).

The existence proofs are non-constructive (\cref{s3:ssec:existence}) and give no formula for a flat on general placed tensors. The values of every flat are nevertheless explicit in simple cases: a label shared by all legs has the value $\mw(y)\log q$ (\cref{s3:thm:meanwidth}), and at two sites every tensor has the value $|p-q|\log\rk_{A|B}$ (\cref{s3:thm:twopoint}).

\begin{definition}[Preflat]\label{def:preflat}
A \emph{preflat} is a function $F\colon\Tpl{\Q}(\R^2)\to\R$, $\placed{T}{y}\mapsto F(T;y)$, such that the laws (zero), (mono), (mul) and (push) of \cref{def:flat} hold and wires are normalised by Euclidean distance: $d_F(p,q)=|p-q|$ for all $p,q\in\R^2$, with $d_F$ defined as in \cref{def:flat}. We write $\PreFlat$ for the set of all preflats.
\end{definition}

A preflat is thus a flat without the sum law, and every flat is a preflat. The law (const) follows from (mono), (mul) and (push): with all legs at one point the tensor regroups to a nonzero vector, all nonzero vectors are restrictions of each other, so the value is a constant $c$, and $c=2c$ by (mul). Similarly $F(\unit1;y)=0$, since $\unit1\otimes\unit1=\unit1$; hence $F\ge0$ on nonzero tensors, because $\unit1\restr T$; and $F(cT;y)=F(T;y)$ for $c\in\Q^\times$, by (mono) in both directions. Homogeneity, rotation invariance and modularity are not imposed; whether they follow is open (\cref{s6:fixed}, \cref{prob:modular}). Translation invariance holds for every flat (\cref{app:tiproof}) but not for every preflat (\cref{s6:fixed}). The preflat laws suffice for \cref{s7:lem:cluster,s7:lem:normal}, \cref{thm:value-X,thm:upper4,thm:copy} and \cref{s7:cor:transfer} in \cref{sec:square}; whether any of them can be dropped there is not known.

Alpöge's development also proves an inequality between wire values, used in \cref{app:examples} to test functionals that are not flats.

\begin{theorem}[Four-point inequality; \ALP{}, see \cref{app:dictionary}]\label{s3:thm:fourpoint}
Let $F$ be a functional structure on a set $P$ and $d=d_F$. For all $a,b,c,e\in P$,
\[
 d(a,c)^2+d(b,e)^2\ \le\ d(a,b)^2+d(b,c)^2+d(c,e)^2+d(e,a)^2 .
\]
\end{theorem}

For a flat, $d$ is Euclidean and this is the classical quadrilateral inequality.

\subsection{The mean-width law}\label{s3:ssec:meanwidth}

\begin{theorem}[Mean-width law for preflats]\label{s3:thm:meanwidth}
Let $F\in\PreFlat$, let $V\ne\emptyset$ and $y\colon V\to\R^2$. Then $g_F(y)=\mw(y)$. Consequently $F(\unit q_V;y)=\mw(y)\log q$ for every integer $q\ge1$. In particular, both identities hold for every flat.
\end{theorem}

The law itself is known. For flats it is a theorem of Alp\"oge's development, whose proof uses (add) (\cref{app:dictionary}). For the structures of \cite{OAI-EUC} it is \cite[Thm.~5.3]{OAI-EUC}, whose proof uses the additivity of spectral points on direct sums; in \cite[\S2.2]{OAI-ERH} and \cite[Thm.~A.1]{OAI-ADL} it is built into the direct-sum rule, and in \cite[Def.~3.1]{Rodgers-R2} it is an axiom ((G7) below). What \cref{s3:thm:meanwidth} adds is that the preflat laws suffice: the proof (\cref{app:meanwidth}) uses only (mono), (mul), (push) and the wire law for pairs of points anywhere in the plane.

With $\delta(S)$ the value of $g_F$ at one leg on each point of a finite set $S$, three tensor arguments bound $\delta$: chains of wires on collinear sets; the copying construction of \cite[Prop.~5.2]{OAI-EUC}, realised over $\Q$ by Bini's interpolation, which makes $\delta$ submodular and insensitive to points of the convex hull; and Strassen's restriction of three wires along a triangle through a Behrend set, as in \cite{OAI-EUC}. Cutting along lines and adding two far points then give $\delta=\mw$.

\subsection{The sum law and the spectral structure}\label{s3:ssec:sumlaw}

At a placement $y\colon V\to\R^2$ with $\mw(y)>0$ define $R_y\colon\Tn{\Q}(V)\to\R_{\ge0}$ by
\[
 R_y(T)=\exp\big(F(T;y)/\mw(y)\big)\quad(T\ne0),\qquad R_y(0)=0 .
\]

\begin{theorem}[Flats among preflats]\label{s3:thm:flatchar}
Let $F\in\PreFlat$ and let $y\colon V\to\R^2$ be a placement with $\mw(y)>0$.
\begin{enumerate}[label=\textup{(\alph*)}]
\item $R_y$ is monotone under restriction, multiplicative on $\otimes$, normalised by $R_y(\unit r)=r$, and superadditive on $\oplus$. Moreover $F(\,\cdot\,;y)$ is monotone under degeneration, asymptotic restriction and catalytic restriction.
\item The following are equivalent: \textup{(i)} the sum law \textup{(add)} holds at $y$, for all formats on $V$; \textup{(ii)} $R_y(S\oplus T)\le R_y(S)+R_y(T)$ for all tensors $S,T$ on $V$; \textup{(iii)} $R_y\in\Spec(V)$; \textup{(iv)} $F(S\oplus T;y)=\operatorname{soft}_{\mw(y)}\big(F(S;y),F(T;y)\big)$ for all $S,T\ne0$ on $V$.
\end{enumerate}
Consequently a preflat is a flat if and only if it satisfies \textup{(add)}, if and only if $R_y$ is subadditive on $\oplus$ at every placement $y$ with $\mw(y)>0$, if and only if $R_y\in\Spec(V)$ at every such placement.
\end{theorem}

\begin{proof}
Write $w=\mw(y)$. (a) Normalisation is \cref{s3:thm:meanwidth}; monotonicity and multiplicativity are (mono) and (mul), with $R_y(0)=0$ for the zero cases. For superadditivity let $S,T\neq0$, $a=F(S;y)$ and $b=F(T;y)$. Fix $n$ and $0\le k\le n$, and let $m=\binom nk$. We claim that
\[
 U_k=S^{\otimes k}\otimes T^{\otimes(n-k)}\otimes\unit m\ \restr\ (S\oplus T)^{\otimes n}.
\]
Enumerate the words $\sigma_1,\dots,\sigma_m\in\{0,1\}^n$ with exactly $k$ ones. On each leg $v$ use the map that sends a triple $(x,x',j)$ (with $x\in X_v^k$, $x'\in Y_v^{n-k}$, $j\in[m]$) to the word of length $n$ that has the letters of $x$, in the first block, at the positions where $\sigma_j$ is $1$, and the letters of $x'$, in the second block, at the positions where $\sigma_j$ is $0$. The coefficient of the image vanishes unless the same $j$ is used at all legs, because otherwise some position mixes the two blocks, and when all legs use the same $j$ it equals $S^{\otimes k}(x)T^{\otimes(n-k)}(x')$. This proves the claim. By (mono), (mul) and the unit values, $nF(S\oplus T;y)\ge ka+(n-k)b+w\log\binom nk$ for $0\le k\le n$. The sum $\sum_k\binom nk e^{(ka+(n-k)b)/w}=(e^{a/w}+e^{b/w})^n$ has $n+1$ terms, so its largest term is at least $(n+1)^{-1}$ times the sum, and
\[
 F(S\oplus T;y)\ \ge\ w\log\big(e^{a/w}+e^{b/w}\big)-\tfrac{w}{n}\log(n+1).
\]
Letting $n\to\infty$ gives $R_y(S\oplus T)\ge R_y(S)+R_y(T)$. For a degeneration of degree $D$, Bini's interpolation gives $S^{\otimes n}\restr\unit{nD+1}\otimes T^{\otimes n}$ (\cref{s2:ssec:spectrum}), so $nF(S;y)\le w\log(nD+1)+nF(T;y)$; asymptotic restriction is the same with $\log r_n=o(n)$, and a catalyst $C\ne0$ cancels by (mul).

(b) (i)$\Rightarrow$(ii). Let $S,T\ne0$ and $a,b$ as above. Write $(S\oplus T)^{\otimes n}=\sum_{\sigma\in\{0,1\}^n}P_\sigma$, where $P_\sigma$ uses the block of $S$ at the positions with $\sigma_i=1$ and that of $T$ elsewhere. At every leg the block pattern of a letter determines $\sigma$, so the $P_\sigma$ have disjoint supports and every partial sum is nonzero, as (add) requires; moreover $P_\sigma\cong S^{\otimes|\sigma|}\otimes T^{\otimes(n-|\sigma|)}$. Splitting a sum of $M$ such terms into halves, (add) and $F(\unit2_V;y)=w\log2$ (\cref{s3:thm:meanwidth}) give by induction $F(\sum_jU_j;y)\le\max_jF(U_j;y)+\lceil\log_2M\rceil\, w\log2$. Applied to the $\binom nk$ terms with $|\sigma|=k$ and then to the $n+1$ resulting sums,
\begin{align*}
 nF(S\oplus T;y)&\le\max_k\Big(ka+(n-k)b+w\log\tbinom nk\Big)+w\log\big(4(n+1)\big)\\
 &\le n\,w\log\big(e^{a/w}+e^{b/w}\big)+w\log\big(4(n+1)\big).
\end{align*}
Divide by $n$ and let $n\to\infty$; zero summands are trivial. (ii)$\Rightarrow$(iii) is (ii) together with (a), and (iii)$\Leftrightarrow$(iv) is the definition of $\operatorname{soft}_w$. (iii)$\Rightarrow$(ii) is additivity on $\oplus$. (ii)$\Rightarrow$(i): $S+T\restr S\oplus T$, so $R_y(S+T)\le R_y(S)+R_y(T)\le2\max(R_y(S),R_y(T))$, which is (add) because $F(\unit2_V;y)=w\log2$.

For the last statement, a flat is a preflat satisfying (add) and (const), and every preflat satisfies (const) (\cref{s3:ssec:alpoge}). At a placement with $\mw(y)=0$ all legs are at one point, and (add) holds there by (const). At the other placements apply (b).
\end{proof}

The binomial grouping is that of \cite[\S2.2]{OAI-EUC}, used again in \cite[\S A8]{OAI-ADL}; the derivation of subadditivity from the sum law, by a balanced binary tree and grouping of words by type, is in \cite[\S2.1]{Rodgers-R2}. What \cref{s3:thm:flatchar} adds is the statement for preflats.

\begin{remark}[Equivalent sum laws]\label{s3:rem:sumlaws}
The proof of \cref{s3:thm:flatchar}(b) uses only (mono), (mul) and $g_F(y)=\mw(y)>0$; under these hypotheses at $y$, (add), the soft sum bound at scale $\mw(y)$, additivity of $R_y$ on $\oplus$ and $R_y\in\Spec(V)$ are equivalent. Thus Alpöge's inequality (add) for $+$ and the $\oplus$ rule $\operatorname{soft}_{\mw(y)}$ of \cite{OAI-ERH,OAI-ADL} define the same class. The scale of the $\oplus$ identity must be exactly $\mw(y)$: for a larger scale, additivity on $\oplus$ fails already for $S\oplus S$. As a bound, the soft sum bound at any scale $G\ge\mw(y)$ is again equivalent to (add) (\cref{s3:prop:weaksum}).
\end{remark}

The sum law cannot be weakened usefully in the forms in which the proofs of ERH use it: any bound for a direct sum by its largest term, with a loss that grows subexponentially in the number of terms, already implies it.

\begin{proposition}[Weakened sum laws]\label{s3:prop:weaksum}
Let $F\in\PreFlat$, let $y$ be a placement with $w=\mw(y)>0$, and $R=R_y$. Let $L\colon\N\times[1,\infty)\to[1,\infty)$ be nondecreasing in its second argument with $\frac1n\log L(n+1,e^{cn})\to0$ for every $c>0$. If
\[
R(U_1\oplus\dots\oplus U_M)\le L\bigl(M,\max_jR(U_j)\bigr)\,\max_jR(U_j)
\]
for all $M\ge1$ and all nonzero $U_1,\dots,U_M$ on $V$, then $R$ is subadditive on $\oplus$, so \textup{(add)} holds at $y$. In particular each of the following, imposed on all tensors on $V$ at $y$, is equivalent to \textup{(add)} at $y$: \textup{(add)} with a constant $c\ge F(\unit2_V;y)$ in place of $F(\unit2_V;y)$; $R(S\oplus T)\le C\max(R(S),R(T))$ with a constant $C\ge2$; the soft sum bound $e^{F(S\oplus T)/G}\le e^{F(S)/G}+e^{F(T)/G}$ at a scale $G\ge w$; and $F(T_1+\dots+T_M;y)\le\max_jF(T_j;y)+G\log M$ with a constant $G\ge w$. With smaller constants these laws still imply \textup{(add)}, but no preflat satisfies them, since $\unit2_V=\unit1\oplus\unit1$. It suffices that the bound hold, with a loss $e^{o(n)}$, for the $n+1$ binomial blocks of $(S\oplus T)^{\otimes n}$.
\end{proposition}

\begin{proof}
Let $S,T\ne0$, $a=R(S)$, $b=R(T)$; then $a,b\ge1$. By the binomial grouping in the proof of \cref{s3:thm:flatchar}(b), $(S\oplus T)^{\otimes n}$ is restriction-equivalent to $U_0\oplus\dots\oplus U_n$ with $U_k\cong S^{\otimes k}\otimes T^{\otimes(n-k)}\otimes\unit{\binom nk}$, and $R(U_k)=\binom nka^kb^{n-k}\le(a+b)^n\le e^{cn}$ for $c=\log(a+b)+1$, by \cref{s3:thm:flatchar}(a). Hence $R(S\oplus T)^n\le L(n+1,e^{cn})(a+b)^n$; take $n$-th roots and let $n\to\infty$. A two-term bound with factor $K\ge1$ gives, by a balanced binary tree, the $M$-term bound with $L=K^{\lceil\log_2M\rceil}\le(2M)^{\log_2K}$; since $S\oplus T=\iota S+\iota'T$, where $\iota S$ and $\iota'T$ are $S$ and $T$ padded by zeros to the alphabets $X_v\sqcup Y_v$, bounds for entrywise sums give bounds for direct sums with the same constants. Conversely, (add) at $y$ makes $R$ a spectral point (\cref{s3:thm:flatchar}), and $\operatorname{soft}_w\le\max+w\log M$.
\end{proof}

The proof uses only monotonicity, multiplicativity and the unit values $R(\unit r)=r$. For functionals at finite places, such as the $P_v$ of \cref{s5:oai}, or for functionals over finite fields, it applies when these unit values are assumed explicitly; in \cite[\S4.2]{OAI-ERH} they are derived from the direct-sum rule itself. Genuinely weaker laws do not imply (add): every preflat satisfies $R(S\oplus T)\le2R(S)R(T)$, because $S\restr S\otimes T$ and $T\restr S\otimes T$ for nonzero $S,T$, so that $S\oplus T\restr(S\otimes T)\otimes\unit2$. The proposition concerns bounds imposed on all tensors at a placement. The proofs of ERH apply sum bounds to particular families, for instance to the approximants combined by the Chinese remainder theorem in the $\ell^1$ estimate (\cref{s6:crofton}).

The preflats form a strictly larger class than the flats: a Crofton-type integral of logarithms of flattening ranks, the integrated logarithmic rank of \cite[\S2]{OAI-ATG}, is a preflat that violates (add) (\cref{appD:laws}). At an equilateral triangle its $R_y$ is superadditive but not additive on $\oplus$, so it is not a spectral point there, and it violates each of the weakened laws of \cref{s3:prop:weaksum}. Monotonicity for the arithmetic preorders $\pA$ and $\pM$ is not part of the spectral structure; it is the extra condition ``modular'' (\cref{def:modular}), and whether every flat satisfies it is Question~M (\cref{prob:modular}).

\subsection{The functionals of the two proofs}\label{s3:ssec:common}\label{s3:ssec:openai}\label{s3:ssec:core}

None of the OpenAI preprints has been refereed, and the existence results quoted from them are cited, not reproved.

\emph{Spectral spaces \textup{\cite{OAI-EUC}}.} A \emph{spectral space} \cite[\S2.2]{OAI-EUC} is a metric space with a price $H(T;x)$ for every nonzero tensor over a field $k$ with indices at finitely many points (legs at one point grouped). Trivial slots leave prices unchanged, a binary wire costs the distance between its ends, and on each finite set $S$ of positive diameter all prices are $\delta(S)\log_2F_S(T)$ for one spectral point $F_S$, where $\delta(S)$ is the price of $\unit2$ at $S$. Nonzero tensors at one site cost $0$, and $H(0)=-\infty$. Homogeneity is not required. By \cite[Thm.~1.1]{OAI-EUC}, for every field and every real Hilbert space there is such a system in which $\unit q$ at $S$ has price $\mw(S)\log_2q$, prices depend only on labelled distances, and $H(T;tx)=tH(T;x)$. The proof is non-constructive, no uniqueness is claimed \cite[\S6]{OAI-EUC}, and it is not known whether this system is modular.

\emph{Geometric tensor functionals \textup{\cite{OAI-ERH,OAI-ADL}}.} In \cite[\S4.2]{OAI-ERH} a \emph{geometric tensor functional} is a function $p$ on nonzero placed tensors (value $-\infty$ at zero) that respects grouping and trivial legs, is additive on products, combines a direct sum on a finite set $S$ by $\operatorname{soft}_{\mw(S)}$ (\cref{s2:ssec:spectrum}), is homogeneous of degree one, and cannot increase under local linear maps. The same list, over a totally imaginary number field and with invariance under nonzero scalars, is clause~(1) of \cite[Thm.~A.1]{OAI-ADL}. The functional $H$ of \cite[Thm.~A.1]{OAI-ADL} is constructed in \cite[\S A2]{OAI-ADL} from the modular plane of \cite{OAI-ATG} as a pointwise minimal member that is modular for the blocked comparison $\pB$.

\emph{Modular spectral points \textup{\cite{OAI-ATG}}.} \cite[\S1]{OAI-ATG} works with \emph{compatible ordinary spectral functionals} on complex tensors at finite subsets of the plane: on each $S$ with $\mw(S)>0$ they are $\mw(S)\log\varphi_S$ for a spectral point $\varphi_S$. \cite[\S5]{OAI-ATG} introduces \emph{modular spectral points}, spectral points over $\Q$ that are also monotone for the two-error preorder $\pM$ (\cref{def:pM}), and proves the existence of a modular spectral $d$-flat for every $d$ \cite[Thm.~5.8]{OAI-ATG} and of a modular, isometry-invariant, homogeneous functional on any real Hilbert space \cite[Cor.~5.9]{OAI-ATG}, redoing the proof of \cite{OAI-EUC} inside the modular spectrum. No statement there asserts that an ordinary Euclidean system is modular.

The most economical common formulation is that of Rodgers \cite[\S2.1 and Def.~3.1]{Rodgers-R2}, stated for nonzero rational tensors with legs placed in the plane.

\begin{definition}[Geometric functional]\label{def:geomfunctional}
A \emph{geometric functional} is a function $F\colon\Tpl{\Q}(\R^2)\to\R\cup\{-\infty\}$, real on nonzero tensors and with $F(0;y)=-\infty$, whose restriction to nonzero tensors satisfies, for all formats and all placements:
\begin{enumerate}[label=\textup{(G\arabic*)}]
\item $F$ is invariant under reindexing of legs, grouping of legs placed at the same point, insertion of trivial legs, and multiplication by nonzero rationals;
\item $F\ge0$, and $F$ is additive on products (paired at each site);
\item $F(T;y)=0$ whenever $\mw(y)=0$, i.e.\ all legs are at one point;
\item if $\mw(y)>0$, then $R_F(T)=\exp\big(F(T;y)/\mw(y)\big)$ (with $R_F(0)=0$) satisfies $R_F(T+U)\le R_F(T)+R_F(U)$ for $T,U$ of the same format;
\item $F$ cannot increase under rational point maps (one matrix acting on the grouped legs at one site);
\item $F(T;ty)=tF(T;y)$ for $t>0$;
\item \emph{label law}: $F(D_S(d))=\mw(S)\log d$, where $D_S(d)$ is the unit tensor $\unit d$ with one leg at each point of the finite set $S$.
\end{enumerate}
We write $\Gcl=\Gcl_{\mathrm{R2}}$ for the class of geometric functionals.
\end{definition}

Laws (G1)--(G4) are the laws preceding and including \cite[(2.1)]{Rodgers-R2}; (G5)--(G7) are \cite[Def.~3.1]{Rodgers-R2}, where $\mw(S)$ is written $G(S)$ (PDF pp.~4 and~9). Rodgers adds: ``No arithmetic minimality is imposed in Definition~3.1.''

\input{figures/fig_core}

\begin{theorem}[Spectral core; {\cite[\S2.2]{OAI-EUC}}, {\cite[\S4.2]{OAI-ERH}}, {\cite[Lemma~4.2]{Rodgers-R2}}]\label{s3:thm:core}
Let $F$ be a flat \textup{(}homogeneity and modularity are not needed\textup{)} or an element of $\Gcl$, and let $y\colon V\to\R^2$ be a placement with $\mw(y)>0$. Then $R_y$ is a spectral point on $V$ over $\Q$ \textup{(}\cref{def:spectrum}\textup{)}; equivalently, $F(\,\cdot\,;y)$ is the log-scale functional $\mw(y)\log R_y$. Consequently, for $S,T\in\Tn{\Q}(V)$ with $S\ne0$,
\[
 S\restr T\ \text{ or }\ S\degen T\ \text{ or }\ S\asym T\ \text{ or }\ S\otimes C\restr T\otimes C\ (C\ne0)\quad\Longrightarrow\quad F(S;y)\le F(T;y),
\]
and $R_y(S\oplus T)=R_y(S)+R_y(T)$, i.e.\ $F(S\oplus T;y)=\operatorname{soft}_{\mw(y)}\big(F(S;y),F(T;y)\big)$ for $S,T\ne0$.
\end{theorem}

\begin{proof}
For a flat this is \cref{s3:thm:flatchar}(b) and the discussion after \cref{def:spectrum}. For $F\in\Gcl$: $R_y(\unit r)=r$ by (G7) after grouping the legs at each site by (G1); monotonicity is (G5), with $R_y(0)=0$ covering $S=0$, and multiplicativity is (G2). The proof of superadditivity in \cref{s3:thm:flatchar}(a) uses only these three properties. For subadditivity, $S\oplus T=\iota S+\iota'T$ with $\iota S\cong S$ and $\iota'T\cong T$ (zero padding), and (G4) gives $R_y(S\oplus T)\le R_y(S)+R_y(T)$.
\end{proof}

The lower bound is the binomial grouping of \cite[\S2.2]{OAI-EUC}. For flats the unit values come from \cref{s3:thm:meanwidth} and the upper bound from \cref{s3:thm:flatchar}, so no lemma of Alp\"oge's development is needed. \Cref{fig:core} shows how this common layer sits above Strassen's theory; the vertical arrow to the spectral layer is the passage from $F$ to $R_y$, and the inclusions of classes are \cref{s3:thm:flatchar,s3:prop:classes,s3:prop:preflat}. The only equality between the two arithmetic sides, which are placed in \cref{fig:hierarchy}, is that of the preorders on integral tensors (\cref{thm:preorder-eq}). The key for links is that of the introduction (after \cref{fig:hierarchy}); dashed lines mark open questions and links in the sources that we have not traced.

Let $\Gcl_{\mathrm{Alp}}:=\Flathom$; we use the name $\Gcl_{\mathrm{Alp}}$ when the classes of the different sources are compared, and $\Flathom$ otherwise. A \emph{spectral-space structure on the plane over $\Q$} is a system of prices on $\R^2$ with its Euclidean metric, for rational tensors, in the sense of \cite[\S2.2]{OAI-EUC}, written with natural logarithms; let $\Gcl_{\mathrm{EUC}}$ be the set of those that are homogeneous of degree one.

\begin{proposition}[Three descriptions of the class $\Gcl$]\label{s3:prop:classes}
Compare functions on $\Tpl{\Q}(\R^2)$ through their values on nonzero tensors; a function with value $-\infty$ at $0$ is turned into one with value $0$ at $0$, and conversely.
\begin{enumerate}[label=\textup{(\alph*)}]
\item $\Gcl_{\mathrm{Alp}}=\Gcl_{\mathrm{R2}}$: every element of $\Gcl_{\mathrm{R2}}$, with $F(0):=0$, is a homogeneous flat, and every homogeneous flat, with $F(0):=-\infty$, is in $\Gcl_{\mathrm{R2}}$.
\item Every spectral-space structure on the plane over $\Q$, homogeneous or not, is a flat after setting $F(0):=0$, and $\Gcl_{\mathrm{EUC}}=\Gcl_{\mathrm{R2}}$.
\item If $p$ is a geometric tensor functional over a number field in the sense of \cite[\S4.2]{OAI-ERH} or \cite[Thm.~A.1(1)]{OAI-ADL}, its restriction to rational tensors in the plane is in $\Gcl_{\mathrm{R2}}$.
\end{enumerate}
\end{proposition}

Part (a) is stated by Rodgers \cite[p.~9, after Def.~3.1]{Rodgers-R2}. Both statements of (b) are proved from the definitions of \cite[\S2.2]{OAI-EUC}; the second uses in addition \cref{s3:thm:meanwidth} and the case of $\Gcl$ in \cref{s3:thm:core}, so neither \cite[Thm.~5.3]{OAI-EUC} nor \cite[Lemma~4.2]{Rodgers-R2} is needed. Both rest on our reading of the definition of \cite{OAI-EUC}. Part (c) uses the consequences of the laws that \cite[\S4.2]{OAI-ERH} states. The proofs, which compare the laws one by one, are in \cref{app:classes}.

The proposition is about \emph{classes}, not about the functionals that the existence proofs produce; whether $\Gcl$ has more than one element is open. Two one-way inclusions remain: $\Flathom\subseteq\Flat$, where equality is unknown, and $\Flathm\subseteq\Gcl$; whether the second is an equality is Question~M (\cref{prob:modular}). The converse of (c) requires extending an element of $\Gcl$ to a larger field; such extensions exist on finite families \cite[Lemma~2.3]{OAI-EUC}, \cite[\S4.2]{Rodgers-R2} and are not canonical \cite[Prop.~4.5]{Rodgers-R2}.

The definition of a tensor functional over a valued field in \cite[Def.~1.2]{OAI-SAC} (\cref{s5:def:tf}) contains the flats as the case of $\Q$ with the trivial valuation. The following proposition restates \cref{s3:thm:flatchar}(b) and \cref{s3:prop:classes}(a) in those terms; no extension of the field is needed.

\begin{proposition}[Flats as tensor functionals over $\Q$]\label{s3:prop:tfflat}
Let $F$ be a function on $\Tpl{\Q}(\R^2)$, with the convention of \cref{s3:prop:classes} for the value at $0$.
\begin{enumerate}[label=\textup{(\alph*)}]
\item $F$ is a flat if and only if it is a tensor functional over $\Q$ with the trivial valuation.
\item $F\in\Gcl$ if and only if it is a geometric tensor functional over $\Q$.
\item $F$ is a preflat if and only if it satisfies rules \textup{(i)} and \textup{(ii)} of \cref{s5:def:tf}, and rule \textup{(iii)} for the binary unit tensor on two points.
\end{enumerate}
In particular, the restriction to rational tensors of a geometric tensor functional over $\overline{\Q}$ in the sense of \cite[\S1.2]{OAI-SAC} is in $\Gcl$.
\end{proposition}

\begin{proposition}[The classes lie in $\PreFlat$]\label{s3:prop:preflat}
The following three classes of functionals consist of preflats.
\begin{enumerate}[label=\textup{(\alph*)}]
\item Every flat is a preflat.
\item Every element of $\Gcl_{\mathrm{R2}}$, with $F(0):=0$, is a preflat.
\item Every spectral-space structure on the plane over $\Q$, homogeneous or not, with $H(0):=0$, is a preflat.
\end{enumerate}
\end{proposition}

\Cref{s3:prop:tfflat,s3:prop:preflat} are proved in \cref{app:classes}. The existence of spectral-space structures is \cite[Thm.~1.1]{OAI-EUC}, restricted to rational tensors and to a plane in the Hilbert space, which we cite. Apart from this existence theorem, every comparison of this section is proved from the definitions; only \cref{s3:prop:classes}(c) uses, in addition, consequences of the definitions stated in \cite[\S4.2]{OAI-ERH} (an alternative route is \cref{s3:prop:tfflat}).

Statements proved for every preflat therefore hold for every flat, every element of $\Gcl_{\mathrm{R2}}$, every spectral-space structure on the plane over $\Q$, and the restriction of every geometric tensor functional of \cite{OAI-ERH,OAI-ADL}; \cref{s3:rem:transfer} records exactly which inclusions this uses and which statements do not transfer.

\subsection{Two sites}\label{s3:ssec:twopoint}

On two sites the spectral core leaves no freedom, because the asymptotic spectrum of two-leg tensors consists of the rank alone (\cref{s2:ssec:spectrum}).

\begin{theorem}[Two-point values]\label{s3:thm:twopoint}
Let $F$ be a preflat \textup{(}for instance a flat\textup{)} or an element of $\Gcl$, let $T\in\Tn{\Q}(V)$ be nonzero, and let $y\colon V\to\R^2$ be a placement whose image consists of two points $p\ne q$. Let $A=y^{-1}(p)$ and $B=y^{-1}(q)$. Then
\[
 F(T;y)=|p-q|\,\log\rk_{A|B}(T).
\]
In particular a nonzero matrix of rank $r$ with its two legs at $p$ and $q$ has value $|p-q|\log r$.
\end{theorem}

\begin{proof}
Regroup the legs at $p$ into one leg $u$ and those at $q$ into one leg $v$ ((push), resp.\ (G1)). The regrouped tensor is the flattening $M$ of $T$ along $A|B$, up to repeated rows and columns, which leave its rank $r$ unchanged. By rank factorisation $M$ and $\EPR_r(u,v)$ are restrictions of each other, so by monotonicity in both directions $F(T;y)$ equals the value of a wire of dimension $r$ between $p$ and $q$. For $\Gcl$ this value is $|p-q|\log r$ by (G7). For a preflat, $\EPR_s\restr\EPR_t$ for $s\le t$, and $\EPR_2^{\otimes k}$ is $\EPR_{2^k}$ after relabelling, so
\[
\EPR_2^{\otimes\lfloor n\log_2r\rfloor}\ \restr\ \EPR_r^{\otimes n}\ \restr\ \EPR_2^{\otimes\lceil n\log_2r\rceil}\qquad(n\ge1);
\]
by (mono), (mul) and the wire law $F(\EPR_2;(p,q))=|p-q|\log2$, dividing by $n$ and letting $n\to\infty$ gives $F(\EPR_r;(p,q))=|p-q|\log r$. The mean-width law is not used.
\end{proof}

The statement is known: \cite[\S A1]{OAI-ADL} makes the same observation, and \cite[\S1]{Rodgers-R2} notes that on two distinct sites $R_H$ is the ordinary rank.

\begin{remark}[Three or more sites]\label{s3:rem:explicit}
For collinear sites the value of every tensor is again forced: for any number of sites by Zhou \cite[Thm.~4.3]{Zhou-2611}, whose proof relies on further unrefereed preprints, and for three sites also by Alman--Li--Pratt \cite[Thm.~1.6]{ALP-ALP}. On a non-degenerate triangle many values are forced, but we do not know whether the value of the $W$-tensor is; edge weights alone do not determine a spectral point there \cite[\S4.3]{Zhou-2611}. For four or more sites in general position no formula is known; \cite[\S1.1]{OAI-EUC} shows that the geometric mean of the ranks across the two midline cuts of a square is not additive on direct sums. This is the regime of \cref{sec:square}.
\end{remark}

%% file: figures/fig_core.tex
\input{figures/style}
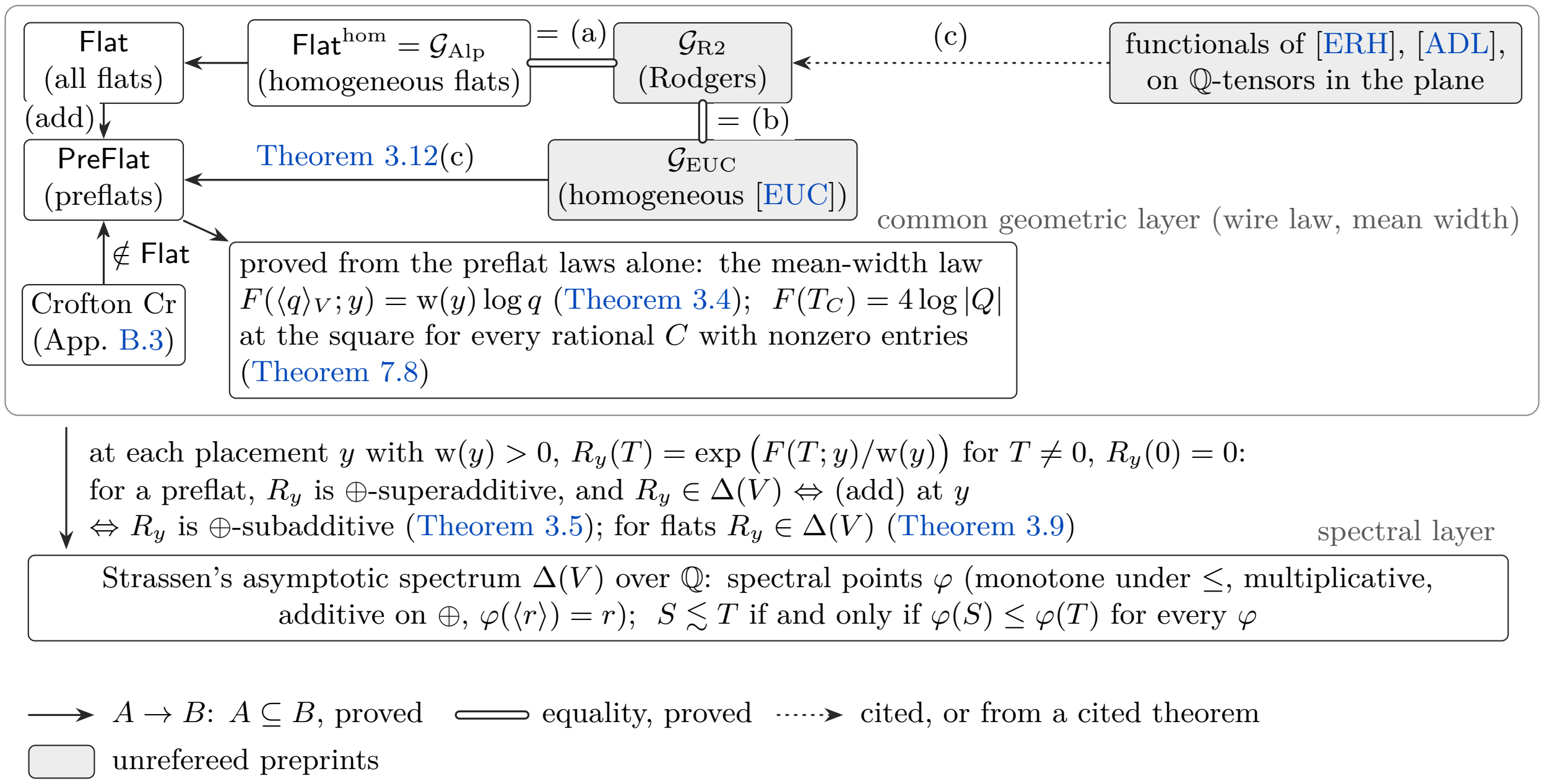
\begin{figure}[tbp]
\centering
\begin{tikzpicture}[fg,
  n/.style={fg box,minimum width=#1,inner sep=2.5pt},n/.default=2.45cm,
  lbl/.style={font=\footnotesize,fill=white,inner sep=1pt}]
  \node[n=1.7cm] (Fl)  at (1.0,4.0) {$\Flat$\\ (all flats)};
  \node[n=2.5cm] (Fh)  at (4.05,4.0) {$\Flathom=\Gcl_{\mathrm{Alp}}$\\ (homogeneous flats)};
  \node[n=1.9cm,fill=fgFill] (R2)  at (7.4,4.0) {$\Gcl_{\mathrm{R2}}$\\ (Rodgers)};
  \node[n=3.0cm,fill=fgFill] (EU) at (7.4,2.75) {$\Gcl_{\mathrm{EUC}}$\\ (homogeneous \EUC)};
  \node[n=4.4cm,fill=fgFill] (OE) at (13.95,4.0) {functionals of \ERH, \ADL,\\ on $\Q$-tensors in the plane};
  \node[n=1.7cm] (PF)  at (1.0,2.75) {$\PreFlat$\\ (preflats)};
  \node[n=1.7cm] (Cr)  at (1.0,1.2) {Crofton $\mathrm{Cr}$\\ (App.~\ref{appD:laws})};
  \node[fg box,text width=8.2cm,align=left,inner sep=3pt] (PFc) at (6.55,1.25)
    {proved from the preflat laws alone: the mean-width law $F(\unit q_V;y)=\mw(y)\log q$ (\cref{s3:thm:meanwidth}); \
     $F(T_C)=4\log|Q|$ at the square for every rational $C$ with nonzero entries (\cref{thm:copy})};
  \draw[fg incl] (Fh) -- (Fl);
  \draw[fg incl] (Fl) -- node[lbl,left=1pt,pos=0.45] {(add)} (PF);
  \draw[fg incl] (Cr) -- node[lbl,right=1pt] {$\notin\Flat$} (PF);
  \draw[fg proved] (PF.south east) -- (PFc.north west);
  \draw[fg incl] (EU) -- node[lbl,above=1pt] {\cref{s3:prop:preflat}(c)} (PF);
  \draw[fg eq] (Fh) -- node[lbl,above=3pt] {$=$ (a)} (R2);
  \draw[fg eq] (R2) -- node[lbl,right=3pt] {$=$ (b)} (EU);
  \draw[fg cite] (OE) -- node[lbl,above=2pt] {(c)} (R2);
  \node[fg box,text width=15.6cm] (St) at (8.1,-1.72)
    {Strassen's asymptotic spectrum $\Spec(V)$ over $\Q$: spectral points $\varphi$ (monotone under $\restr$, multiplicative,\\
     additive on $\oplus$, $\varphi(\unit r)=r$); \ $S\asym T$ if and only if $\varphi(S)\le\varphi(T)$ for every $\varphi$};
  \begin{scope}[on background layer]
    \node[fg layer,fit=(Fl)(OE)(R2)(EU)(PF)(Cr)(PFc)] (L2) {};
  \end{scope}
  \node[anchor=east,text=black!65,inner sep=1pt] at ($(L2.east |- EU.south)+(-0.15,0)$) {common geometric layer (wire law, mean width)};
  \draw[fg proved] (0.6,0.1) -- node[right=3pt,align=left] {at each placement $y$ with $\mw(y)>0$, $R_y(T)=\exp\big(F(T;y)/\mw(y)\big)$ for $T\neq0$, $R_y(0)=0$:\\
     for a preflat, $R_y$ is $\oplus$-superadditive, and $R_y\in\Spec(V)$ $\Leftrightarrow$ (add) at $y$\\
     $\Leftrightarrow$ $R_y$ is $\oplus$-subadditive (\cref{s3:thm:flatchar}); for flats $R_y\in\Spec(V)$ (\cref{s3:thm:core})} (0.6,-1.2);
  \node[anchor=south east,text=black!65,inner sep=1pt] at ($(St.north east)+(-0.1,0.05)$) {spectral layer};
  \begin{scope}[shift={(0.2,-2.97)}]
    \draw[fg incl] (0,0) -- (0.7,0); \node[anchor=west] at (0.75,0) {$A\to B$: $A\subseteq B$, proved};
    \draw[fg eq] (4.6,0) -- (5.3,0); \node[anchor=west] at (5.35,0) {equality, proved};
    \draw[fg cite] (8.0,0) -- (8.7,0); \node[anchor=west] at (8.75,0) {cited, or from a cited theorem};
    \node[fg box,fill=fgFill,minimum width=7mm,minimum height=3.5mm,inner sep=0pt] at (0.35,-0.5) {};
    \node[anchor=west] at (0.75,-0.5) {unrefereed preprints};
  \end{scope}
\end{tikzpicture}
\caption{The common spectral core (bottom) and the classes of geometric functionals (top). Arrows between classes point to the larger class; (a)--(c) refer to \cref{s3:prop:classes}. The arithmetic conditions of the two constructions are placed in \cref{fig:hierarchy}.}
\label{fig:core}
\end{figure}

%% file: sections/s4_preorders.tex
\providecommand{\htt}{\operatorname{ht}}
\providecommand{\pO}[1]{\preceq_{#1}}
\providecommand{\Oall}{\mathsf{O}_{\mathrm{all}}}
\providecommand{\Opoly}[1]{\mathsf{O}^{\mathrm{poly}}_{#1}}

\section{Arithmetic preorders}\label{sec:preorders}

Both existence proofs compare tensors up to two errors at once: an error that is small in the real sense and an error that is divisible by a high power of~$2$. \ATG{} formalises this as a two-error preorder $\pM$; Alp\"oge's development uses a relation $\pA$ that tests every real multiple $\theta S$ of a tensor modulo~$\Z$. The two agree on integral tensors (\cref{thm:preorder-eq}, \hyperref[thmA]{Theorem~III}), and the common relation contains asymptotic restriction; whether it equals it is open (\cref{s4:q:ordinary}). As in \cref{sec:tensors}, $S\preceq T$ means that the target $S$ is obtained from the supply~$T$.

\subsection{Two kinds of error}\label{s4:sub:example}

On one-point alphabets a tensor is a number $a$, written $a\unit1$. Over $\Q$, $\unit1\restr3\unit1$ by the scalar $\frac13$. If at the $n$-th power the local maps must be dyadic of height $O(n)$, then $\unit1$ is not $d\cdot3^n\unit1$ for such a $d$, but it is so approximately in two ways: $1=d_n3^n+L_n$ with $d_n$ a dyadic rounding of $3^{-n}$ and $|L_n|\le2^{-cn}$ (a real error), and $1=d'_n3^n+G_n$ with $d'_n$ an inverse of $3^n$ modulo $2^{cn}$ and $G_n\in2^{cn}\Z$ (a $2$-adic error). The definitions below allow both errors at every entry simultaneously.

\subsection{The two definitions}\label{s4:sub:defs}

Fix a nonempty finite leg set $V$, formats $\fX=(X_v)_{v\in V}$ and $\fY=(Y_v)_{v\in V}$ on $V$, and tensors $S\in\Q^{\fX}$ and $T\in\Q^{\fY}$ (\cref{def:tensor}); $\fX^n=(X_v^n)_{v\in V}$ is the format of $S^{\otimes n}$. We write $\unit{m}\otimes T$ for the direct sum of $m$ copies of $T$: its alphabets are $[m]\times Y_v$, its entry is $T(y)$ when all copy labels agree and $0$ otherwise, and $\unit0\otimes T=0$. The tensor $(\bigotimes_vA_v)T$ is the restriction of \cref{def:restriction}. A dyadic number $a\in\Z[1/2]$ has \emph{height at most $h$}, written $\htt(a)\le h$, if its reduced denominator and $|a|$ are both at most $2^h$ \cite[\S5.1]{OAI-ATG}.

\begin{definition}[OpenAI's two-error preorder]\label{def:pM}
In this setting, $S\pM T$ if for every real $\varepsilon>0$ and every integer $c\ge1$ there are $K,N\in\N$ such that for every $n\ge N$ there are an integer $0\le m\le2^{\varepsilon n}$, matrices $M_v\in\Z[1/2]^{X_v^n\times([m]\times Y_v^n)}$ with all entries of height at most $Kn$, and tensors $G_n,L_n\in\Q^{\fX^n}$ with
\begin{equation}\label{s4:eq:pM}
S^{\otimes n}=\Big(\bigotimes_vM_v\Big)\big(\unit{m}\otimes T^{\otimes n}\big)+G_n+L_n,\qquad G_n(x)\in2^{cn}\Z,\qquad |L_n(x)|\le2^{-cn}\quad\text{for all }x.
\end{equation}
We call $G_n$ the \emph{high} (congruence) error and $L_n$ the \emph{low} (real) error.
\end{definition}

This is the definition of \cite[\S5.1]{OAI-ATG}, read in two specific ways. We read ``height $O_{X,Y,c,\varepsilon}(n)$'' as ``at most $Kn$, with $K$ chosen before $N$''. \ATG{} states the definition for dyadic tensors on at least two points; we use \eqref{s4:eq:pM} literally for rational tensors and also for one leg. On the domain of \ATG{} the two versions agree. (\ATG{} then extends $\pM$ to rational tensors up to mutual restriction; we do not use that extension.)

Alp\"oge's relation depends on a \emph{growth class}: a set $\mathsf O$ of functions $\R\to\R$ that contains the constants, contains with any two members one that dominates both on $[1,\infty)$, and contains, for every $f\in\mathsf O$ and $K\ge1$, some $h$ with $Kf(KC)+KC\le h(C)$ for $C\ge1$. We use the class $\Oall$ of all functions and the polynomial classes $\Opoly A=\{f:\exists a\ \forall C\ge1,\ f(C)\le aC^A\}$. A \emph{sign map} is a family of matrices with entries in $\{-1,0,1\}$, one for each leg.

\begin{definition}[Alp\"oge's arithmetic relation]\label{def:pA}
In this setting, $S\pO{\mathsf O}T$ if for every $\eta>0$ there is $n_0\in\mathsf O$ such that for every real $C\ge1$, every $n\in\N$ with $n\ge n_0(C)$ and every $\theta\in\R$ there are $J\le e^{\eta n}$, sign maps $B_1,\dots,B_J$ from the alphabets $(Y_v^n)$ to $(X_v^n)$, exponents $h_1,\dots,h_J\in\N$ and an integral tensor $Z\in\Z^{\fX^n}$ with
\begin{equation}\label{s4:eq:pA}
\Big|\,\theta S^{\otimes n}(x)-\sum_{j=1}^J2^{-h_j}\Big(\Big(\bigotimes_vB_{j,v}\Big)T^{\otimes n}\Big)(x)-Z(x)\Big|\le e^{-Cn}\qquad\text{for all }x.
\end{equation}
We write $S\pA T$ for $S\pO{\Oall}T$. For $\Oall$ the first quantifiers simply read ``for every $\eta>0$ and $C\ge1$ there is $N$ such that for all $n\ge N$''.
\end{definition}

The two definitions differ in every clause: $\pM$ uses $m\le2^{\varepsilon n}$ copies, dyadic maps of height at most $Kn$ and no multiplier, while $\pA$ uses $J\le e^{\eta n}$ sign maps times $2^{-h_j}$ with $h_j$ unbounded, a multiplier $\theta$ chosen after $n$, and an integral error after multiplying by $\theta$. The bound $e^{\eta n}$ on the number of terms in \eqref{s4:eq:pA} must hold uniformly in~$\theta$.

\subsection{The equivalence theorem}\label{s4:sub:thm}

\begin{theorem}[The two arithmetic preorders agree on integral tensors]\label{thm:preorder-eq}
Let $V\neq\emptyset$ be finite, let $\fX,\fY$ be formats on $V$, and let $S\in\Q^{\fX}$ and $T\in\Q^{\fY}$.
\begin{enumerate}[label=\textup{(\alph*)}]
\item For every growth class $\mathsf O$, $S\pO{\mathsf O}T$ implies $S\pM T$. No integrality is assumed.
\item If $S$ and $T$ are integral, then $S\pM T$ implies $S\pA T$. Hence $S\pA T\iff S\pM T$ for $S\in\Z^{\fX}$, $T\in\Z^{\fY}$.
\item The equivalence also holds for $T\in\Z^{\fY}$ and $S\in\Z[1/2]^{\fX}$ ($2^dS$ integral for some $d\in\N$).
\item The integrality of $T$ cannot be dropped: for $V=\{1,2\}$, one-point alphabets, $S=\unit1$ and $T=\frac12\unit1$, one has $S\pM T$, but $S\pO{\mathsf O}T$ fails for every growth class~$\mathsf O$.
\end{enumerate}
For $|V|\ge2$ and integral $S,T$, the relation in \textup{(b)} is \ATG's $\pM$ on its own domain.
\end{theorem}

\noindent All parts are proved from the definitions and assume no unrefereed result; so are the other comparisons of this section, except the implication ``$\Leftarrow$'' of \cref{s4:prop:ordasym}, which is a theorem of Alp\"oge's development, and, in \cref{s4:tab:variants}, the inclusion $\pM\subseteq\pB$ and the invariance of $\pM$ under rational rescaling used for $\pB\subseteq\pM$, which are due to Gehring \cite{Gehring-MB}. The proof uses four elementary facts. Fix a leg $v_0$.

\begin{enumerate}[label=(E\arabic*), leftmargin=*]
\item $\sum_{i<m}(\bigotimes_vA_{i,v})T$ is the restriction of $\unit m\otimes T$ by the maps $M_v(x,(i,y))=A_{i,v}(x,y)$.
\item A scalar in front of a restriction can be absorbed into the map at $v_0$ (this uses $V\ne\emptyset$).
\item For a sign map $B$, $|((\bigotimes_vB_v)T)(x)|\le\|T\|_1$; moreover $\|T^{\otimes n}\|_1=\|T\|_1^n$ and $\|S^{\otimes n}\|_\infty=\|S\|_\infty^n$.
\item If $\htt(a)\le H$, then $a=\sum_{t=-H}^H2^ts_t$ with $s_t\in\{-1,0,1\}$ (expand the integer $|a|2^H<2^{2H+1}$ in binary). Hence a matrix with entries of height at most $H$ is $\sum_{t=-H}^{H}2^tB_t$ with sign matrices $B_t$, and $(\bigotimes_vA_v)T=\sum_{\tau\in[-H,H]^V}2^{|\tau|}(\bigotimes_vB_{\tau_v,v})T$, where $|\tau|=\sum_v\tau_v$.
\end{enumerate}

\begin{proof}[Proof of \textup{(a)}]
Let $\varepsilon,c$ be given. Put $\eta=\varepsilon\ln2$, so that $e^{\eta n}=2^{\varepsilon n}$, and take $n_0$ from the hypothesis. Let $\beta=\log_2\max(1,\|T\|_1)$, $b=c+1+\varepsilon+\beta$, $C=\max(1,(2c+1)\ln2)$, $K=\lceil c+b\rceil$ and $N=\max(1,\lceil n_0(C)\rceil)$. For $n\ge N$ apply the hypothesis with $\theta=2^{-cn}$ and multiply by $2^{cn}$:
\[
S^{\otimes n}=\textstyle\sum_{j\le J}2^{cn-h_j}(\bigotimes_vB_{j,v})T^{\otimes n}+2^{cn}Z+E,\qquad |E|\le2^{cn}e^{-Cn}\le2^{-(c+1)n}.
\]
The terms with $h_j>(c+b)n$ have coefficient $<2^{-bn}$ and contribute at most $2^{\varepsilon n}2^{-bn}2^{\beta n}=2^{-(c+1)n}$ by (E3). Put them, together with $E$, into $L_n$, so that $|L_n|\le2^{-cn}$, and put $G_n=2^{cn}Z$. The remaining coefficients $2^{cn-h_j}$, $0\le h_j\le(c+b)n$, have absolute value at most $2^{cn}$ and denominator at most $2^{bn}$, hence height at most $Kn$. Absorbing them at $v_0$ (E2) and collecting the at most $2^{\varepsilon n}$ terms (E1) gives \eqref{s4:eq:pM}. Only $\theta=2^{-cn}$ and the value $n_0(C)$ were used.
\end{proof}

\begin{proof}[Proof of \textup{(b)}]
Let $\eta>0$ be given. Put $\varepsilon=\eta/(2\ln2)$, so that $2^{\varepsilon n}=e^{\eta n/2}$; let $M=\max(1,\|S\|_\infty)$ and $d=|V|$. For $C\ge1$ let $c=\lceil\log_2M+C/\ln2\rceil+1$, so that $2(M2^{-c})^n\le e^{-Cn}$ for $n\ge1$. Take $K,N$ from $S\pM T$ at $(\varepsilon,c)$, and $N_1\ge\max(N,1)$ with $cn(2Kn+1)^d\le e^{\eta n/2}$ for $n\ge N_1$. Since every function belongs to $\Oall$, we may put $n_0(C)=N_1$. Fix $n\ge n_0(C)$, $\theta\in\R$, and the decomposition \eqref{s4:eq:pM}; call its first term $P_n$.

Write $\theta=\lfloor\theta\rfloor+\theta_0$ with $\theta_0\in[0,1)$. Then $Z_1=\lfloor\theta\rfloor S^{\otimes n}$ is integral because $S$ is. Let $\theta_1=k2^{-cn}$ with $k=\lfloor2^{cn}\theta_0\rfloor=\sum_{u\in U}2^u$, $U\subseteq\{0,\dots,cn-1\}$. Then
\[
\theta S^{\otimes n}=Z_1+\theta_1P_n+\theta_1G_n+E,\qquad |E|=|\theta_1L_n+(\theta_0-\theta_1)S^{\otimes n}|\le2^{-cn}(1+M^n)\le e^{-Cn},
\]
and $Z_2=\theta_1G_n=k\,G_n/2^{cn}$ is integral. By (E1) and (E4), $\theta_1P_n=\sum_{i,u,\tau}2^{u-cn+|\tau|}R_{i,u,\tau}$ with $i<m$, $u\in U$, $\tau\in[-Kn,Kn]^V$, where each $R_{i,u,\tau}$ is a sign restriction of $T^{\otimes n}$. Since $T$ is integral, so is every $R_{i,u,\tau}$, and the terms with nonnegative exponent add up to an integral tensor $Z_3$. The other terms have the form $2^{-h}(\bigotimes_vB_v)T^{\otimes n}$ required in \eqref{s4:eq:pA}. With $Z=Z_1+Z_2+Z_3$ this is \eqref{s4:eq:pA}, with $J\le m\cdot cn\cdot(2Kn+1)^d\le e^{\eta n}$ terms, independently of $\theta$.
\end{proof}

\begin{proof}[Proof of \textup{(c)} and \textup{(d)}]
(c) Suppose $S\pM T$. Apply the definition with rate $c+d$ and multiply by $2^{dn}$, absorbed at $v_0$ (heights grow by $dn$); this gives $2^dS\pM T$. By (b), $2^dS\pA T$. The test \eqref{s4:eq:pA} for $S$ at $\theta$ is the test for $2^dS$ at $2^{-dn}\theta$, so $S\pA T$. The converse is (a).

(d) Exactly, $S^{\otimes n}=\unit1=2^n\cdot T^{\otimes n}$, with one copy and maps $2^n$ and $1$ of height $n$; so $S\pM T$. Suppose $S\pO{\mathsf O}T$. Take $\eta=\frac1{10}$, $C=1$, $\theta=\frac12$ and $n\ge\max(n_0(1),3)$. A sign restriction of $T^{\otimes n}=2^{-n}\unit1$ is $0$ or $\pm2^{-n}$, so the sum in \eqref{s4:eq:pA} has absolute value at most $e^{n/10}2^{-n}<\frac14$, while $|\frac12-Z|\ge\frac12$. The left side of \eqref{s4:eq:pA} is therefore at least $\frac14>e^{-n}$, a contradiction. No property of $\mathsf O$ was used.
\end{proof}

Part (a) uses only $V\ne\emptyset$. Part (b) uses the integrality of $S$ and $T$, the height bound, and $\mathsf O=\Oall$ (see \cref{s4:tab:variants}). The example in (d) applies the two definitions literally to the same arrays. In \ATG{}, $\unit1$ and $\frac12\unit1$ are identified, and in Alp\"oge's development the monotonicity condition of \cref{def:modular} and the lemmas on $\pA$ assume integral tensors; so neither source is affected, and the example shows that the common domain of the two relations is ``$T$ integral'', not ``$S,T$ dyadic''. With $\theta=2^{n-1}$ the same estimate shows that even $\frac12\unit1\pA\frac12\unit1$ fails.

\subsection{Modular flats}\label{s4:sub:modular}

\begin{definition}[Modular flat]\label{def:modular}
A flat $F$ (\cref{def:flat}) is \emph{modular} if for every finite leg set $V$, every placement $y\colon V\to\R^2$ and all nonzero $S,T\in\Tn{\Z}(V)$, $S\pA T$ implies $F\placed{S}{y}\le F\placed{T}{y}$. We write $\Flatmod$ for the set of modular flats. With $\pO{\mathsf O}$ in place of $\pA$ we call $F$ \emph{$\mathsf O$-monotone}.
\end{definition}

Alp\"oge's development states both notions for functional structures on an arbitrary point set. Some relations there are proved in the stronger form $\pO{\Opoly3}$, which implies $\pA$.

\begin{corollary}[Modularity in OpenAI's terms]\label{s4:cor:modular}
A flat $F$ is modular if and only if for every nonempty finite $V$, every placement $y\colon V\to\R^2$ and all nonzero $S,T\in\Tn{\Z}(V)$, $S\pM T$ implies $F\placed{S}{y}\le F\placed{T}{y}$.
\end{corollary}
\begin{proof}
For $V\ne\emptyset$ this is \cref{thm:preorder-eq}(b). For $V=\emptyset$ all points of the placement coincide, so all values vanish by (const).
\end{proof}

Thus Alp\"oge's modularity is the condition that defines the modular spectral points of \ATG{} \cite[\S5.1]{OAI-ATG}. This is an equivalence of preorders, and hence of classes of functionals; it does not identify OpenAI's distinguished functional with Alp\"oge's minimal flat (\cref{sec:erh}). Both sources also prove a duality: $X\pM Y$ if and only if $\varphi(X)\le\varphi(Y)$ for every modular spectral point \cite[\S5.1]{OAI-ATG}, and, for integral $T\ne0$, $S\pO{\mathsf O}T$ if and only if $F(S)\le F(T)$ at the identity placement for every $\mathsf O$-monotone functional structure $F$ (Alp\"oge's development).

\subsection{Modularity at the square}\label{s4:sub:square}

Alp\"oge's square lemma (\cref{s5:prop:square}) applies modularity to relations whose right side is a product of powers of two tensors on a lattice of points (\cref{app:sources}). This subsection shows that monotonicity for all relations of that shape is the same as modularity. \Cref{thm:sqmod} identifies two \emph{classes of functionals}, and \cref{prop:sqpre} identifies two \emph{preorders}.

For $m\ge1$ let $\Lambda_m=\{0,1,\dots,4m\}^2$, regarded as a finite leg set, and let $\lambda_m\colon\Lambda_m\to\R^2$, $\lambda_m(p)=(p_1/m-2,\,p_2/m-2)$, be the \emph{lattice placement} of mesh $1/m$ in $[-2,2]^2$.

\begin{definition}[Square pairs]\label{def:sqpair}
A \emph{square pair} on $\Lambda_m$ is a pair $(S,R)$ of tensors on the leg set $\Lambda_m$ with
\[
R=T_1^{\otimes a}\otimes T_2^{\otimes\beta},\qquad S\pA R,
\]
where $S$ is rational, $T_1,T_2$ are nonzero integral tensors on $\Lambda_m$ and $a,\beta\in\N$; here $T^{\otimes0}$ is the tensor with one-point alphabets and entry $1$. A flat $F$ is \emph{square-monotone} if $F\placed{S}{y}\le F\placed{R}{y}$ for every square pair $(S,R)$ on every $\Lambda_m$ and every placement $y\colon\Lambda_m\to\R^2$, and \emph{lattice square-monotone} if this holds for $y=\lambda_m$.
\end{definition}

\begin{theorem}[Modularity at the square]\label{thm:sqmod}
Modularity can be tested on square pairs, in the following sense.
\begin{enumerate}[label=\textup{(\alph*)}]
\item A flat is modular if and only if it is square-monotone.
\item A homogeneous flat is modular if and only if it is lattice square-monotone.
\item If a flat $F$ is lattice square-monotone, then $F\placed{S}{y}\le F\placed{T}{y}$ for all nonzero integral $S\pA T$ on a nonempty leg set and every placement $y$ with image in $[-2,2]^2$.
\end{enumerate}
\end{theorem}

Since square pairs may have $a=1$ and $\beta=0$, they include every $\pA$-relation between nonzero integral tensors once its legs are moved into a lattice (\cref{s4:lem:sqpush} below). \Cref{thm:sqmod} is therefore a reformulation of modularity, not a weakening of it. Alp\"oge's square lemma uses a narrower family, and for that family the analogue is open (\cref{rem:sqnarrow}).

For tensors $T,U$ on the same legs, $T^{\otimes1}\otimes U^{\otimes0}$ and $T$ are restrictions of each other, through the bijections $X_v\times\{\ast\}\cong X_v$, so every flat takes the same value on them at every placement.

\begin{lemma}[Regrouping]\label{s4:lem:sqpush}
Let $h\colon V\to V'$ be a map of finite leg sets. If $S\pA T$ then $h_*S\pA h_*T$, and $F\placed{h_*T}{y'}=F\placed{T}{y'\circ h}$ for every flat $F$, nonzero $T$ and placement $y'$ of $V'$.
\end{lemma}
\begin{proof}
The first statement is a lemma of Alp\"oge's development (\cref{app:dictionary}); the second is the law (push).
\end{proof}

\begin{lemma}[Continuity in the placement]\label{s4:lem:sqcont}
If every nonzero entry of $T$ has its $v$-th index in a set $A_v$, then $|F\placed{T}{y}-F\placed{T}{y'}|\le\sum_v|y_v-y'_v|\log|A_v|$ for every flat $F$.
\end{lemma}
\begin{proof}
Apply \ref{s7:F:move} of \cref{s7:sec:toolkit} in both directions.
\end{proof}

\begin{proof}[Proof of \cref{thm:sqmod}]
(a) Let $F$ be modular and $(S,R)$ a square pair. If $S=0$, then $F\placed{S}{y}=0\le F\placed{R}{y}$. Otherwise choose an integer $q\ge1$ with $qS$ integral. Then $qS\pA R$ (a lemma of Alp\"oge's development), $R$ is nonzero and integral, and modularity and scalar invariance \ref{s7:F:mul} give $F\placed{S}{y}=F\placed{qS}{y}\le F\placed{R}{y}$.

Conversely, let $F$ be square-monotone, let $S\pA T$ be nonzero integral tensors on $V$, and let $y$ be a placement of $V$. If $V=\emptyset$, both values vanish by (const). Otherwise choose $m$ with $(4m+1)^2\ge|V|$, an injection $\iota\colon V\to\Lambda_m$ and a placement $y'$ of $\Lambda_m$ with $y'\circ\iota=y$. Put $T_1=\iota_*T$, a nonzero integral tensor. By \cref{s4:lem:sqpush}, $\iota_*S\pA T_1$. Since $T_1$ is a restriction of $T_1^{\otimes1}\otimes T_1^{\otimes0}$ and $\pA$ is closed under restriction of the right side (a lemma of Alp\"oge's development), $(\iota_*S,\,T_1^{\otimes1}\otimes T_1^{\otimes0})$ is a square pair with $a=1$ and $\beta=0$. Square-monotonicity at $y'$ and \cref{s4:lem:sqpush} give
\[
F\placed{S}{y}=F\placed{\iota_*S}{y'}\le F\placed{T_1^{\otimes1}\otimes T_1^{\otimes0}}{y'}=F\placed{T_1}{y'}=F\placed{T}{y}.
\]

(c) Let $S\pA T$ be nonzero integral on $V\ne\emptyset$ and let $y$ have image in $[-2,2]^2$. Suppose first that all coordinates of $y$ are rational, with common denominator $m$. Then $y=\lambda_m\circ\varphi$ for a map $\varphi\colon V\to\Lambda_m$, not necessarily injective, and the argument of (a) with $\varphi$ in place of $\iota$ and $\lambda_m$ in place of $y'$ gives $F\placed{S}{y}\le F\placed{T}{y}$. For general $y$, approximate $y$ by rational placements with image in $[-2,2]^2$ and apply \cref{s4:lem:sqcont} to $S$ and to $T$.

(b) A modular flat is square-monotone by (a), in particular lattice square-monotone. Conversely, let $F$ be homogeneous and lattice square-monotone, and let $y$ be any placement. For small $t>0$ the placement $ty$ has image in $[-2,2]^2$, so (c) gives $F\placed{S}{ty}\le F\placed{T}{ty}$, and homogeneity gives $F\placed{S}{y}\le F\placed{T}{y}$.
\end{proof}

The proof of (a) uses no property of the plane, so (a) holds for functional structures on any point set, with placements into that set; this is the form used in the proof of \cref{prop:sqpre}.

Let $\preceq_{\mathrm{sq}}$ be the smallest family of relations on nonzero integral tensors, one for each nonempty leg set, that contains
\begin{itemize}
\item[(G1)] restriction over $\Q$, and
\item[(G2)] the square pairs, after clearing the denominator of the left side,
\end{itemize}
and is closed under transitivity, products with a nonzero integral tensor, direct sums, regrouping along maps of leg sets, the asymptotic closure (if for every $\eta>0$ there are $m\ge1$ and $J\le e^{\eta m}$ with $S^{\otimes m}\preceq\unit J\otimes T^{\otimes m}$, then $S\preceq T$), and the type-class amplification rule by which Alp\"oge's development passes from one relation to a relation between powers. Each of these rules preserves $\pA$ by a lemma of his development, so $\preceq_{\mathrm{sq}}$ is contained in $\pA$.

\begin{proposition}[The preorder generated by square pairs]\label{prop:sqpre}
For nonzero integral tensors $S,T$ on a nonempty leg set, $S\preceq_{\mathrm{sq}}T$ if and only if $S\pA T$.
\end{proposition}
\begin{proof}
The implication ``$\Rightarrow$'' was just noted. For ``$\Leftarrow$'' we use a duality theorem for $\preceq_{\mathrm{sq}}$: for nonzero integral $S,T$ on a nonempty finite set $V$, $S\preceq_{\mathrm{sq}}T$ holds if $f\placed{S}{\mathrm{id}}\le f\placed{T}{\mathrm{id}}$ for every functional structure $f$ on the point set $V$ that is monotone for $\preceq_{\mathrm{sq}}$. Its proof follows Alp\"oge's proof of the corresponding duality theorem for $\pA$, with the rules above in place of the lemmas on $\pA$ that it uses. Now let $S\pA T$ and let $f$ be monotone for $\preceq_{\mathrm{sq}}$. Then $f$ is monotone for all square pairs at all placements into $V$, and the proof of \cref{thm:sqmod}(a), applied to $f$ on the point set $V$, gives $f\placed{S}{\mathrm{id}}\le f\placed{T}{\mathrm{id}}$. Hence $S\preceq_{\mathrm{sq}}T$.
\end{proof}

The duality theorem for $\preceq_{\mathrm{sq}}$ and \cref{thm:sqmod,prop:sqpre} are formalized against Alp\"oge's development (\cref{app:repro}). If the generating rules are enlarged by pull-back along injective maps of leg sets ($h_*S\preceq h_*T\Rightarrow S\preceq T$), the implication ``$\Leftarrow$'' follows from \cref{s4:lem:sqpush} without duality; we have not formalized this variant.

\begin{remark}[The narrow family]\label{rem:sqnarrow}
Inside the proof of the square lemma, modularity is applied only to relations $S\pA T_1^{\otimes(2m+1)}\otimes T_2^{\otimes\beta}$ whose left side $S$ is a fixed network of chords and diagonals of the lattice square, with $\beta$ above a threshold (\cref{app:sources}). Call a flat \emph{narrowly square-monotone} if it is monotone for all $\pA$-relations of this shape, at all placements. The left side is obtained by regrouping a product of EPR pairs, so by \ref{s7:F:pairs} and the law (push) its value at each placement is a Euclidean quantity, the same for every flat. Narrow square-monotonicity is therefore a family of lower bounds for $F\placed{R}{y}$, and it passes from a flat to every flat above it. In particular every flat that lies above a modular flat is narrowly square-monotone. Whether every narrowly square-monotone homogeneous flat is modular is open. A positive answer to the homogeneous clause of \cref{prob:modular} would give it, and if every homogeneous flat lies above a modular flat (property $(\mathrm{MM})$ of \cref{s8:mm}), the two are equivalent; without that hypothesis we do not know an equivalence. A narrowly square-monotone homogeneous flat that is not modular would answer \cref{prob:modular} negatively and, like every non-modular flat, would separate $\pM$ from $\asym$ on integral tensors (\cref{s4:q:ordinary}), since every flat is monotone for $\asym$. The proof of \cref{thm:sqmod} uses $\beta=0$ and the regrouping of arbitrary relations into the lattice, and does not apply to the narrow family.
\end{remark}

\subsection{Variants and asymptotic restriction}\label{s4:sub:ordinary}

These variants bear on Question~M: if $\pM$ coincides with asymptotic restriction on nonzero integral tensors, every flat is modular (\cref{s4:q:ordinary,s4:prop:ordasym}), and the case of the two diagonals is the condition $(\mathrm{Q}_X)$ of \cref{sec:force}. \Cref{s4:tab:variants} records what happens when the ingredients of the two definitions are changed; the arguments are in \cref{appD:variants,s4:sub:blocked}.

\begin{table}[ht]
\centering\footnotesize
\renewcommand{\arraystretch}{1.1}
\caption{Variants of the arithmetic preorders (\cref{s4:rem:variants,s4:sub:blocked}).}
\label{s4:tab:variants}
\begin{tabularx}{\textwidth}{@{}>{\raggedright\arraybackslash}p{3.6cm}>{\raggedright\arraybackslash}X@{}}
\toprule
Variant & Result \\
\midrule
multiplier $\theta$ in \eqref{s4:eq:pA} & testing all real $\theta$ is equivalent to testing $\theta\in\{2^{-kn}\}$; integer $\theta$ alone gives an empty test \\
growth class $\Opoly A$ & equivalent to a uniform version of $\pM$ ($N\le a_\varepsilon c^A$, $K\le K_\varepsilon c$); whether $\pA$ implies $\pO{\Opoly A}$ for some $A$ is open \\
no height bound & the relation collapses: every $X$ is below every $Y\ne0$; with heights, $\unit2\not\pM\unit1$ on two legs \\
heights below the precision & if $|V|K<c$, the real error vanishes \\
one error only & asymptotic restriction implies the low-error variant, and for dyadic tensors the high-error variant (\cref{s4:prop:ordinary}); whether, at heights $O(n)$, the relation with both errors is strictly stronger than the relations with one error is open \\
low error at one archimedean place only & the relation becomes total when $\sqrt2\in L$ and $v_0(\sqrt2)=\sqrt2$ (unit $\sqrt2-1$) \\
function fields $k[t,t^{-1}]$ & the two-error relation equals asymptotic restriction (interpolation in $t$); no analogue over $\Z[1/2]$, and no separation follows \\
blocked comparison $\pB$ of \ADL{} & $\pB\subseteq\pM$, and $\pM\subseteq\pB$ by Gehring \cite{Gehring-MB}, over every number field: on rational tensors on at least two points the two coincide (\cref{s4:sub:blocked}) \\
\bottomrule
\end{tabularx}
\end{table}

For $T\ne0$, $S\asym T$ is equivalent to: for every $\eta>0$ and all large $n$, $S^{\otimes n}\restr\unit J\otimes T^{\otimes n}$ over $\Q$ for some $J\le e^{\eta n}$.

\begin{proposition}[Asymptotic restriction implies the arithmetic preorder]\label{s4:prop:ordinary}
Let $S,T$ be rational tensors with $T\ne0$. If $S\asym T$, then $S\pM T$, and even $S$ is below $T$ in the variant of $\pM$ with only a low error. If $S$ and $T$ are dyadic, $S$ is also below $T$ in the variant with only a high error.
\end{proposition}

A proof sketch is in \cref{app:examples}. For integral $T\ne0$ the inclusion of $\asym$ in $\pO{\mathsf O}$ holds for every growth class $\mathsf O$, in particular for the polynomial classes $\Opoly A$; this is proved by a different route in the source-dependent Lean files (\cref{app:repro}), and we give no paper proof of it.

\begin{question}\label{s4:q:ordinary}
On rational tensors with at least three legs, is $\pM$ equal to $\asym$? 
\end{question}

For two legs the answer is yes: $\pM$ respects matrix rank by a determinant argument \cite[\S5.1]{OAI-ATG}, $\asym$ is the rank order, and \cref{s4:prop:ordinary} gives the other inclusion. For three legs Gehring \cite{Gehring-Q47} answers it (numbered Question~4.7 in the earlier versions of this paper) positively in two cases: when all three flattening ranks of one of the two tensors are at most $2$, and when the target is a diagonal tensor and the supply has tight support. We cite this preprint as an external result and do not use it. For three legs in general, and for four or more legs, the question is open. By Strassen's duality (\cref{s2:thm:duality}), a positive answer would mean that every spectral point over $\Q$ is monotone for $\pM$. A special case already decides the square problem: if $\pA$ and $\asym$ agree on the relations whose smaller side is a power of $\Xsq2$, then \cref{prob:square} has a positive answer (\cref{s8:cor:Q47R}).

Asymptotic restriction has its own duality in terms of functional structures. A \emph{functional structure on a finite set $\Lambda\ne\emptyset$} is as in \cref{def:flat}, with $P=\Lambda$; it need not be related to Euclidean distance.

\begin{proposition}[Duality for asymptotic restriction]\label{s4:prop:ordasym}
Let $S,T$ be rational tensors on the leg set $\Lambda$, with $T\neq0$. Then $S\asym T$ if and only if $F\placed{S}{\mathrm{id}}\le F\placed{T}{\mathrm{id}}$ for every functional structure $F$ on $\Lambda$.
\end{proposition}

\noindent The implication ``$\Rightarrow$'' holds for every point set and every placement. The implication ``$\Leftarrow$'' is a theorem of Alp\"oge's development.

If $\pA\subseteq\asym$ on nonzero integral tensors, then by ``$\Rightarrow$'' of \cref{s4:prop:ordasym} every flat is modular. How the two proofs use these relations is described in \cref{s5:alp,s5:oai}. 

%% file: sections/s5_erh_inputs.tex
\section{Arithmetic estimates and the two proofs}\label{sec:erh}

\Cref{s5:divisibility,s5:liouville} follow \eqref{s1:eq:divsize} through minors and tensor powers to the uniform Liouville-type estimates, with complete proofs. \Cref{s5:inputs,s5:steps,s5:interp} state the inputs of the two proofs, prove the connection between them (\hyperref[thmF]{Theorem~IV}), and show where they do number-theoretic work; the statements about the sources are cited or derived from cited statements, with their conditions (details in \cref{app:sources}).

\subsection{From divisibility to asymptotic arithmetic}\label{s5:divisibility}

\subsubsection*{Integers.} For $x\in\Q^\times$ let $|x|_p=p^{-v_p(x)}$ and let $|x|_\infty$ be the usual absolute value. With this normalisation $\prod_v|x|_v=1$. For $0\ne n\in\Z$ and exponents $b_p\ge0$ with $p^{b_p}\mid n$ for $p$ in a finite set $P$ of primes, \eqref{s1:eq:divsize} with $m=\prod_{p\in P}p^{b_p}$ gives
\begin{equation}\label{s5:eq:intPF}
\sum_{p\in P}b_p\log p\ \le\ \log|n|_\infty ,
\end{equation}
the inequality half of the product formula.

\subsubsection*{Matrices.} For matrices, \eqref{s1:eq:divsize} passes through minors. Rodgers \cite[p.~1]{Rodgers-R2} starts from the following inequality: for integral matrices with $X\equiv B \bmod Q$ and $1\le\|X\|_2<Q$,
\begin{equation}\label{s5:eq:matrix}
\frac{\rk B}{\rk X}\;\ge\;1-\frac{\log\|X\|_2}{\log Q}.
\end{equation}
No constant depending on the size of the matrices enters, because all three quantities scale with the rank.

\begin{proposition}[Divisibility of minors]\label{s5:prop:minor}
Let $M\ge1$ be an integer and $X,B$ integral matrices of the same size with $X\equiv B\pmod M$ entrywise; put $s=\rk B$.
\begin{enumerate}[label=\textup{(\alph*)}]
\item Every minor of $X$ of order $k$ is divisible by $M^{\max(k-s,0)}$.
\item Let $X\neq0$, $r=\rk X$ and $s<r$, and let $\|X\|$ be either the Euclidean norm of the array of coefficients or the operator norm. Then $M^{r-s}\le\|X\|^r$. Consequently, if $M\ge2$, inequality \eqref{s5:eq:matrix} holds with $Q=M$ and either norm; it holds trivially if $s\ge r$.
\end{enumerate}
\end{proposition}

\begin{proof}
(a) Write a square submatrix of order $k$ as $X_I=B_I+ME_I$ with $E_I$ integral and expand $\det X_I$ multilinearly in the columns. A term that takes $j$ columns from $ME_I$ carries the factor $M^j$, and it vanishes if its $k-j$ columns from $B_I$ are linearly dependent, in particular if $k-j>s$. (b) Choose $X_I$ of order $r$ with $\det X_I\ne0$. By (a), $\det X_I/M^{r-s}$ is a nonzero integer, so $|\det X_I|\ge M^{r-s}$; Hadamard's inequality gives $|\det X_I|\le\prod_j\|X_Ie_j\|_2\le\|X\|_2^r$, and $|\det X_I|$, the product of the singular values of $X_I$, is at most $\|X\|_{\mathrm{op}}^r$. A nonzero integral matrix has $\|X\|\ge1$, so the right-hand side of \eqref{s5:eq:matrix} is at most $1$.
\end{proof}

For $s=0$ the proposition says that a nonzero integral matrix divisible by $M$ has norm at least $M$; for a $1\times1$ matrix this is \eqref{s1:eq:divsize}. The arithmetic enters at one point: a nonzero integer has absolute value at least $1$. Part (a) holds for composite moduli, which is used in \cref{appD:arith}.

\subsubsection*{Placed tensors.} For tensors the rank is replaced by a geometric functional. The logarithm of the absolute value is additive, $\log|ab|=\log|a|+\log|b|$, as a geometric functional is on tensor products. Unlike $\log|\cdot|$, a geometric functional is invariant under nonzero scalars, $F(cT)=F(T)$, and a tensor with one nonzero entry has the value $0$ whatever that entry is; so $F$ does not distinguish the integer $1$ from a large integer, and it is not a generalised absolute value. The size of the coefficients is measured by norms ($\|\cdot\|_1$, $\|\cdot\|_2$, the largest entry), the structure by $F$, and congruences by divisibility of coefficients; the estimates below connect the three. The same coefficients have different values at different placements: by the mean-width law the unit tensor $\unit q$ on three legs has the value $\log q$ at $(0,0),(\frac12,0),(1,0)$, $2\log q$ at $(0,0),(1,0),(2,0)$, and $\frac32\log q$ at the vertices of an equilateral triangle of side $1$, where three wires along the sides would cost $3\log q$. The Euclidean distance enters through the wire normalisation.

\subsubsection*{Tensor powers.} If the legs of $T$ have alphabets of sizes $d_v$, those of $T^{\otimes n}$ have sizes $d_v^n$, and the number of entries is $(\prod_vd_v)^n$. Several quantities scale exactly linearly in $n$: $F(T^{\otimes n};y)=nF(T;y)$ by (mul), $\log\|T^{\otimes n}\|_1=n\log\|T\|_1$, likewise for the Euclidean norm and the largest entry. A congruence $T\equiv Y\pmod{p^b}$ gives $T^{\otimes n}\equiv Y^{\otimes n}\pmod{p^b}$: powering keeps the precision, and approximants of $T^{\otimes n}$ whose precision grows linearly in $n$ are a separate arithmetic input. The estimates compare, per copy, the precision $\frac1n\sum_pb_{p,n}\log p$ of congruences of $T^{\otimes n}$ with the size $\log\|T\|_1$. After division by $n$, losses of size $o(n)$ disappear: the logarithm of the number $n+1$ of types in a binomial grouping, of an interpolation degree $nD+1$, and fixed constants such as $\mw(y)\log4$ in \cref{s5:thm:A1}. Losses of order $n$ do not disappear. The typical one is the logarithm $n\sum_v\log d_v$ of the number of entries, which separates the $\ell^1$ norm from the largest entry; the example of $H_2$ in \cref{s5:liouville} shows that it must be paid. For the same reason a constant that depends on the format is not enough: an estimate with constant $c(d)$ for alphabets of sizes $d=(d_v)$ gives, for $T^{\otimes n}$, the constant $c(d^n)$, and $c(d^n)/n$ need not tend to $0$. This is why the estimates below quantify over all alphabets; both proofs apply them to tensor powers with the number of copies tending to infinity (\cref{s5:steps}). This shows that the proofs use uniformity, not that ERH requires it.

\subsection{The uniform Liouville-type estimates}\label{s5:liouville}

Let $F$ be a geometric functional (\cref{def:geomfunctional}) and $y$ a placement with $\mw(y)>0$. For a nonzero rational tensor $T$ on the legs of $y$ put $R_F(T)=\exp\bigl(F\placed{T}{y}/\mw(y)\bigr)$, $R_F(0)=0$. At two sites $R_F$ is the ordinary rank (\cref{s3:thm:twopoint}), and at every placement it is a spectral point (\cref{s3:thm:core}). For integral tensors $X,B$ of the same format, a prime $p$ and $J\ge1$ with $X\equiv B\bmod p^J$ entrywise, write
\[
\delta=1-\frac{\log\|X\|}{J\log p},\qquad u=\frac{R_F(B)}{R_F(X)},
\]
where $\|\cdot\|$ is a norm on the coefficient vector. The number $\delta$ measures how far the modulus exceeds the size of $X$, and $u$ measures how much the functional drops when $X$ is replaced by the congruent tensor $B$.

\begin{definition}[Uniform Liouville-type estimates]\label{def:liouville}
Let $F$ be a geometric functional on rational tensors placed in the plane.
\begin{enumerate}[label=(\alph*)]
\item ($\ell^2$ version, $\Acl_2$.) Fix a prime $p$. The functional $F$ lies in $\Acl_2$ if for every placement $y\colon V\to\R^2$ with $\mw(y)>0$, every format $\fY$ on $V$, all $X,B\in\Z^{\fY}$ and all $J\ge1$ with $X\equiv B \pmod{p^J}$ and $1\le\|X\|_2<p^J$,
\begin{equation}\label{s5:eq:26}
2^{\delta}\le 1+3u .
\end{equation}
\item ($\ell^1$ version, $\Acl_1$.) The functional $F$ lies in $\Acl_1$ if the following holds for every nonzero integral $X$ at a placement $y$, every finite set $P$ of primes and every real $s<F\placed{X}{y}$. Whenever there are infinitely many $m$ for which there exist exponents $b_{p,m}\ge0$ and integral tensors $Y_{p,m}\equiv X^{\otimes m}\pmod{p^{b_{p,m}}}$ $(p\in P)$ with $F\placed{Y_{p,m}}{y}\le ms$ whenever $Y_{p,m}\neq0$, then
\[
\limsup_{m}\ \frac1m\sum_{p\in P}b_{p,m}\log p\;\le\;\log\|X\|_1 ,
\]
where $\|X\|_1$ is the $\ell^1$ norm of \cref{def:tensor} and the $\limsup$ is taken along the infinitely many $m$ for which exponents and tensors have been chosen, for that choice.
\item (Alp\"oge's version, $\Acl_{\mathrm{Alp}}$.) The functional $F$ lies in $\Acl_{\mathrm{Alp}}$ (Alp\"oge's Liouville estimate for $F$) if for every $\vartheta>0$ there is $C$ with the following property. Let $x$ be a nonzero integral tensor whose legs lie in the closed unit disc; let $N\ge1$ be such that $\supp(x)$ lies in a box $\prod_v A_v$ with $\sum_v\log|A_v|\le N$; let $P$ be a finite set of primes and $s,h$ real numbers. Suppose that for infinitely many $m$ there are exponents $b_p$ and integral tensors $Y_p$ $(p\in P)$ with entries bounded by $e^{hm}$, with $x^{\otimes m}\equiv Y_p\pmod{p^{b_p}}$, with $F(Y_p)\le sm$ whenever $Y_p\ne0$, and with
\[
|x^{\otimes m}(z)|\,e^{CNm}\le\prod_{p\in P}p^{b_p}\quad\text{for every entry } z .
\]
Then $F(x)-\vartheta N\le\max(s,0)$.
\end{enumerate}
\end{definition}

In words, (b) says that if $X^{\otimes m}$ is congruent, modulo $p^{b_{p,m}}$, to a tensor whose value is lower by $m(F(X)-s)$, an amount linear in $m$, then the precision per copy is at most the size per copy. If all legs of $X$ sit at one point, then $F(X)=0$, the hypothesis forces $Y_{p,m}=0$, and the conclusion is \eqref{s5:eq:intPF} applied to one nonzero entry of $X^{\otimes m}$. Version (a) is condition (2.6) of \cite{Rodgers-R2}; by \cite[Thm.~2.2]{Rodgers-R2} it is independent of $p$ and is equivalent to the global condition (2.3) there, which says that a sum over all places of local defects is nonnegative. Version (b) is introduced here as an intermediate form. Nilsson \cite[Thm.~1]{Nilsson-PR} shows, for an arbitrary spectral point $\varphi$ in place of $R_F$ at a fixed placement $y$ (that is, with $F=\mw(y)\log\varphi$), that it suffices to require (b) for $P=\{2\}$, and that this is equivalent to monotonicity for a restricted comparison: $S$ is below $T$ if for every $n$ a single local image of $T^{\otimes n}$ by $0$-$1$ matrices with at most one $1$ per column is congruent to $S^{\otimes n}$ modulo $2^{n(\lfloor\log_2\|S\|_1\rfloor+1)}$. Version (c) is the estimate in Alp\"oge's development, specialised to a single functional (\cref{def:liouville-family}). The three versions differ in how the size of $X$ at the infinite place is measured: the Euclidean norm in (a), the $\ell^1$ norm in (b), and in (c) the largest entry multiplied by $e^{CN}$ per copy, a correction for the number of entries since $\|x\|_1\le e^N\max_z|x(z)|$ (the loss $\vartheta N$ is of the same kind; no bound on the height $h$ enters the conclusion). In all three versions the constants may not depend on the alphabets, on $J$, on the tensor or on~$m$; in (c), $C$ depends only on $\vartheta$.

\begin{example}[Scalars]\label{s5:ex:scalar}
For a scalar, that is, a nonzero integer $X=n$ with one-letter alphabets at all legs, $(\Acl_1)$ is the divisibility inequality \eqref{s1:eq:divsize}. Indeed $n\cong\unit1$, so $F(n;y)=0$ and $s<0$; since $F\ge0$ on nonzero tensors, every $Y_{p,m}$ vanishes, and the hypothesis says that $p^{b_{p,m}}$ divides $n^m$ for $p\in P$. Then $\prod_{p\in P}p^{b_{p,m}}$ divides $n^m$, and \eqref{s1:eq:divsize} gives $\sum_{p\in P}b_{p,m}\log p\le m\log|n|=m\log\|X\|_1$. So every functional satisfies $(\Acl_1)$ at scalars; the content of the estimate lies in tensors with several entries.
\end{example}

The size at the infinite place must contain a correction for the number of entries: if the $\ell^1$ norm in (b) is replaced by the largest entry, the resulting class is empty already for matrices.

\begin{example}[The largest entry is not enough]\label{s5:ex:H2}
Let $H_2=\begin{psmallmatrix}1&1\\1&-1\end{psmallmatrix}=J_2+2E$ with $J_2$ the all-ones matrix and $E=\mathrm{diag}(0,-1)$, at two legs at distance $1$, where every geometric functional is $\log\rk$ (\cref{s3:thm:twopoint}); so $F(H_2)=\log2$. Fix $0<\rho<\frac12$ and $h(\rho)\log2<s<\log2$, with $h$ the binary entropy. In $H_2^{\otimes m}=\sum_{A\subseteq[m]}2^{|A|}J_2^{\otimes A^c}\otimes E^{\otimes A}$ the terms with $|A|\ge\rho m$ are divisible by $2^{\lceil\rho m\rceil}$, and the others add up to a matrix $Y_m\equiv H_2^{\otimes m}\pmod{2^{\lceil\rho m\rceil}}$ of rank at most $\sum_{j<\rho m}\binom mj\le2^{h(\rho)m}$, so $F(Y_m)\le ms$. With $b_{2,m}=\lceil\rho m\rceil$ the left-hand side of (b) is at least $\rho\log2>0$, while the logarithm of the largest entry of $H_2$ is $0$; so the largest-entry version fails for every geometric functional. Since $\|H_2\|_2=2$ and $\|H_2\|_1=4$, (a) and (b) are not violated, in accordance with \cref{s5:prop:twosites}. 
\end{example}

\begin{proposition}[Two sites]\label{s5:prop:twosites}\phantomsection\label{s5:twosites}
Let $F$ be a geometric functional and $y$ a placement whose image consists of two points. Then $F$ satisfies \eqref{s5:eq:26} at $y$, for every prime $p$, and the conclusion of $\Acl_1$ at $y$, for every finite set $P$ of primes, even with $\|X\|_2$ in place of $\|X\|_1$.
\end{proposition}

\begin{proof}
Let $d$ be the distance between the two sites. By \cref{s3:thm:twopoint}, $F$ is $d\log\rk$ of the flattening between them, and $\mw(y)=d$, so $R_F$ is the rank. \Cref{s5:prop:minor} with $M=p^J$ gives $u\ge\delta$, and $2^\delta\le1+\delta\le1+3u$ for $\delta\in[0,1]$. For $\Acl_1$, choose one nonzero minor $\Delta$ of $X^{\otimes m}$ of order $R=\rk(X)^m$. By \cref{s5:prop:minor}(a) it is divisible by $\prod_{p\in P}p^{\,b_{p,m}\max(R-\rk Y_{p,m},0)}$, and Hadamard's inequality bounds it by $\|X\|_2^{mR}$. Since $F(Y_{p,m})\le ms<mF(X)$, every nonzero $Y_{p,m}$ has $\rk Y_{p,m}/R\le e^{-m(F(X)-s)/d}$, which tends to $0$ independently of the prime. Hence $\sum_pb_{p,m}\log p\,(1-o(1))\le m\log\|X\|_2$, and the $\limsup$ in $\Acl_1$ is at most $\log\|X\|_2\le\log\|X\|_1$.
\end{proof}

At two sites the inequality $u\ge\delta$ is \cite[Prop.~2.6]{Rodgers-R2}, which also shows that the coefficient one is optimal; \eqref{s5:eq:26} follows from it as above. The second statement, for $\Acl_1$ with all primes of $P$ at once, is proved here from \cref{s5:prop:minor}: a single minor absorbs the divisibility at all primes, as one determinant does in \cite[\S2.1]{OAI-ERH}. Membership in $\Acl_2$ or $\Acl_1$ quantifies over all placements $y$ with $\mw(y)>0$, so the proposition does not give it. With three or more sites the argument fails in two ways. Different primes may lower the rank across different cuts, so that no one minor sees all of them; this happens for the Crofton-type preflat, which violates $\Acl_1$ although it satisfies the estimate for one modulus (\cref{s6:crofton}). And beyond two sites no formula is available to replace the cut-by-cut minor argument: on a non-degenerate triangle not all values of a flat are known to be forced, and for four or more sites in general position no formula expressing a flat through the ranks of its flattenings is known (\cref{s3:rem:explicit}).

\subsection{The inputs of the two proofs and their connection}\label{s5:inputs}\label{s5:target}

For a number field $L$ with ring of integers $\mathcal O_L$, the Dedekind zeta function $\zeta_L(s)=\sum_{\mathfrak a}N(\mathfrak a)^{-s}$ ($\Re s>1$), summed over the nonzero ideals of $\mathcal O_L$ with $N(\mathfrak a)=|\mathcal O_L/\mathfrak a|$, has a meromorphic continuation to $\C$ with a single pole at $s=1$ (Hecke).

\begin{statement}[Extended Riemann hypothesis for Dedekind zeta functions]\label{s5:thm:ERH}
For every number field $L$, every zero of $\zeta_L(s)$ in the strip $0<\Re s<1$ lies on the line $\Re s=\tfrac12$.
\end{statement}

This is the statement of \cite[Thm.~1.1]{OAI-ERH} and of \cite{ALP-LEAN}, as claimed by their authors (the form in \cite{ALP-LEAN}, for an entire function $Z(s)=(s-1)\zeta_L(s)$, is equivalent because $\zeta_L$ has no zeros on $\Re s\ge1$). Both proofs reduce \cref{s5:thm:ERH} to a one-sided bound for a smoothed count of prime ideals and derive that bound from an auxiliary structure built out of tensors. On each side the tensor part delivers one functional with an arithmetic estimate; we state that estimate and the conditions under which it applies, and then (\cref{s5:steps}) one step in which it does number-theoretic work.

\subsubsection*{Alp\"oge's side}\phantomsection\label{s5:alp}
The tensor part of Alp\"oge's proof delivers the following structure.

\begin{definition}[Liouville family]\label{def:liouville-family}
A \emph{Liouville family} is a triple $(\mathcal K,F,\Lambda)$ consisting of
\begin{enumerate}[label=(\roman*)]
\item a closed set $\mathcal K\subseteq\Flat$ (in the topology of pointwise convergence) all of whose members are homogeneous;
\item a member $F\in\mathcal K$ that is \emph{minimal} in $\mathcal K$: if $G\in\mathcal K$ and $G\le F$ pointwise, then $G=F$;
\item the \emph{envelope estimate} $\Lambda$: for every finite list $\mathcal L$ of placed tensors with legs in the unit disc and all $\varepsilon,\vartheta>0$ there is $C$ such that the conclusion $v-\vartheta N\le\max(s,0)$ of \cref{def:liouville}(c) holds, under the hypotheses of \cref{def:liouville}(c) for $F$, for every real $v$ with $v\le G(x)$ for all $G\in\mathcal K$ satisfying $G\le F+\varepsilon$ on $\mathcal L$.
\end{enumerate}
We call $F$ the \emph{distinguished member}.
\end{definition}

The envelope estimate has the same height, norm and uniformity as \cref{def:liouville}(c), but its conclusion is about the lower envelope of the members of $\mathcal K$ close to $F$ on $\mathcal L$; for $\mathcal K=\{F\}$ it becomes the condition $F\in\Acl_{\mathrm{Alp}}$, and minimality is trivial.

\begin{theorem}[$\ell^1$ estimate for a Liouville family; specialised from \ALP{}]\label{s5:thm:A1}
Let $(\mathcal K,F,\Lambda)$ be a Liouville family. Let $X$ be a nonzero integral tensor on a nonempty finite leg set, $y$ a placement, $m\ge1$, $P$ a finite set of primes, $s$ real and $\vartheta\in(0,1)$. Suppose that for each $p\in P$ there is an integral $U_p\equiv X^{\otimes m}\pmod{p^{b_p}}$ with $F\placed{U_p}{y}\le ms$ whenever $U_p\ne0$, and that $\mw(y)\log4<\vartheta\, m\,(F\placed{X}{y}-s)$. Then
\[
(1-\vartheta)\sum_{p\in P}b_p\log p\;\le\;m\log\|X\|_1 .
\]
Liouville families exist, so there is a homogeneous flat with this property.
\end{theorem}

This is the specialisation of two theorems of Alp\"oge's development, a general form of the estimate (\cref{app:sources}) and the existence of a Liouville family (\cref{s3:thm:existence}); we give no proof, and every statement below that uses \cref{s5:thm:A1} depends on this external input, which is an explicit hypothesis wherever the independent library uses it (\cref{app:repro}). Letting $m\to\infty$ along the given powers and then $\vartheta\to0$ shows that the distinguished member lies in $\Acl_1$; so $\Acl_1\neq\emptyset$, while $\Acl_2\ne\emptyset$ rests on \cite[Thm.~7.1]{Rodgers-R2}.  

\begin{theorem}[The input as a single functional; uses \cref{s5:thm:A1}]\label{s5:thm:lsing}
For every homogeneous flat $F$ the following are equivalent:
\begin{enumerate}[label=(\roman*)]
\item $F\in\Acl_{\mathrm{Alp}}$;
\item $F$ is the distinguished member of some Liouville family;
\item the strong form: for every nonzero integral placed tensor $x$, every $N>0$ bounding the logarithmic box size of $x$ and every finite set $P$ of primes, the hypotheses of \cref{def:liouville}(c) with $C=2$ imply $F(x)\le s$; there is no loss $\vartheta N$, no maximum with $0$, and no condition that the legs lie in the unit disc.
\end{enumerate}
In particular a Liouville family exists if and only if some homogeneous flat lies in $\Acl_{\mathrm{Alp}}$.
\end{theorem}

\begin{proof}
(i)$\Rightarrow$(ii): take $\mathcal K=\{F\}$, which is closed. (ii)$\Rightarrow$(iii): in a box of logarithmic size $N$, $\|x^{\otimes m}\|_1\le e^{Nm}\max|x^{\otimes m}|$, so the hypothesis with $C=2$ makes the modulus exceed $\|x^{\otimes m}\|_1e^{Nm}$. If $F(x)>s$, \cref{s5:thm:A1} gives $(1-\vartheta)(m\log\|x\|_1+Nm)\le m\log\|x\|_1$ for all $\vartheta\in(0,1)$, a contradiction. (iii)$\Rightarrow$(i) is immediate.
\end{proof}

Thus the allowance $\vartheta N$ in \cref{def:liouville}(c) is not a genuine weakening for homogeneous flats.

\begin{remark}[Alp\"oge's input]\label{s5:cor:input}
Every theorem of Alp\"oge's development that uses the tensor part takes an arbitrary Liouville family as hypothesis. By \cref{s5:thm:lsing}, the input of his ERH proof is therefore equivalent to the existence of one homogeneous flat in $\Acl_{\mathrm{Alp}}$, and neither modular monotonicity nor minimality needs to be assumed (by the result of Nilsson cited after \cref{prob:modular}, such a flat is in fact modular; minimality is not known to follow). The equivalence is a theorem; that the downstream proof uses the tensor part only through a Liouville family is a statement about the structure of the development, established by reading it, not by a formal proof. 
\end{remark}

Alp\"oge's development proves, with all steps machine-checked there, that a Liouville family exists (\cref{s3:thm:existence}); the existence proof starts from an arithmetic root statement about two EPR pairs on a four-cycle and uses modular monotonicity. In our reading of the development, modularity is used there essentially once, in the following lemma (\cref{app:sources}).  

\begin{theorem}[Alp\"oge's square lemma; \ALP{}]\label{s5:prop:square}
For every $k\in\R$ and $\varepsilon>0$ there is $q_0$ such that the following holds. Let $Q$ be a finite set with $|Q|\ge q_0$ and let $F$ be a modular flat. Let $D$ be a rational and $Z$ an integral tensor on the four legs $a,a',b,b'$ of the square placement $\ysq$ (\cref{def:square}), each with alphabet $Q$, and let $\Xsq{Q}=\EPR_Q(a,a')\otimes\EPR_Q(b,b')$ be the product of the two EPR pairs on the diagonals (\cref{s7:sec:defs}). Suppose that for every entry $z$
\[
\Bigl|\tfrac12\Xsq{Q}(z)-D(z)-Z(z)\Bigr|\le|Q|^{-6},\qquad |D(z)|\le|Q|^{k}.
\]
Then $F\placed{D}{\ysq}\ge(4-\varepsilon)\log|Q|$.
\end{theorem}

Since $4\log|Q|=F\placed{\Xsq{Q}}{\ysq}$ is the largest value at $\ysq$ with this alphabet (\cref{thm:value-X,thm:upper4}), the lemma says that a rational tensor close to $\tfrac12\Xsq{Q}$ modulo $\Z$, with controlled height, almost attains the maximal value. Its proof amplifies the single congruence modulo $2$ to high $2$-adic precision on a grid of translated squares, and modularity turns the resulting arithmetic relation into an inequality between values (\cref{app:sources}). Whether the conclusion holds for non-modular flats is open (\cref{sec:square,sec:force}). The lemma is not a special case of $F\in\Acl_{\mathrm{Alp}}$ or of \eqref{s5:eq:26}: those estimates require a modulus exceeding the size of the tensor, whereas the lemma uses one congruence modulo $2$ for a tensor with $\|\Xsq{Q}\|_2=|Q|>2$, and an approximate congruence for a rational $D$. Neither implication between the lemma, with its error term, and the uniform estimates is known; for exact inputs the $\ell^1$ estimate does imply the conclusion (\cref{prop:chain}(b)). 

\subsubsection*{OpenAI's side}\phantomsection\label{s5:oai}
For a place $v$ of a number field $L$ let $L_v$ be the completion, $v_0$ the place of $\Q$ below $v$, and $n_v=[L_v:\Q_{v_0}]/[L:\Q]$, so that $\sum_vn_v\log|x|_v=0$ for $x\in L^\times$. For a tensor $T\in L^{\fX}$ and a finite place $v$,
\[ \|T\|_v:=\max_{x\in\prod_{u\in V}X_u}|T(x)|_v ; \]
for an infinite place $v$, $\|T\|_v$ is the Euclidean norm of the coefficient array for the absolute value $|\cdot|_v$, which for $L=\Q$ is the norm $\|T\|_2$ of \cref{def:tensor}. Both are norms of the array of coefficients, not operator norms of maps.

The local functionals of \ERH{} and of the comparison theorems below are instances of one definition, which we take from \cite[Def.~1.2]{OAI-SAC}. Let $k$ be a field with a real-valued nonarchimedean valuation $\nu$, possibly trivial, with $\nu(0)=+\infty$; a matrix over $k$ is \emph{integral} if all its entries $a$ have $\nu(a)\ge0$. Placed tensors over $k$ are the elements of $\Tpl{k}(\R^2)$ (\cref{def:tensor,def:placement}); a scalar is a placed tensor with no legs. Legs may be reordered, legs at one point may be grouped into one leg with the product alphabet, and legs with a one-letter alphabet may be inserted or removed; the product $T\otimes U$ of placed tensors keeps all placements. A \emph{point map} at $x$ is one matrix acting on the grouped legs at $x$ (\cref{s2:ssec:restriction}). Following \cite[\S1.1]{OAI-SAC}, let $S\subset\R^2$ be a finite \emph{nonempty} set, possibly a single point, containing the positions of all nontrivial legs of nonzero tensors $T_1,\dots,T_m$ ($m\ge1$). The \emph{direct sum on $S$} groups the legs at each point of $S$, with a trivial leg at a point that carries none, takes at every point of $S$ the direct sum of the spaces there, and places the summands in disjoint blocks at every point of $S$; it is a tensor with one leg at each point of $S$, of dimension the sum of the dimensions of the summands there. We write $\operatorname{soft}_w(a_1,\dots,a_m)=w\log\sum_je^{a_j/w}$ for $w>0$ and $\operatorname{soft}_0=\max$, with $e^{-\infty}=0$.

\begin{definition}[Tensor functional; {\cite[Def.~1.2 and \S1.2]{OAI-SAC}}]\label{s5:def:tf}
A \emph{tensor functional} over $(k,\nu)$ is a function $P\colon\Tpl{k}(\R^2)\to\R\cup\{-\infty\}$ that is real on nonzero placed tensors, has the value $-\infty$ at zero tensors, and obeys three rules.
\begin{enumerate}[label=\textup{(\roman*)}]
\item Values add under products, $P(T\otimes U)=P(T)+P(U)$, and $P(c)=-\nu(c)$ for scalars $c\ne0$.
\item An integral point map cannot increase the value.
\item The direct sum on $S$ of $T_1,\dots,T_m$ has the value $\operatorname{soft}_{\mw(S)}\big(P(T_1),\dots,P(T_m)\big)$.
\end{enumerate}
A \emph{geometric tensor functional} is a tensor functional for the trivial valuation that is homogeneous, $P(T;ty)=tP(T;y)$ for $t>0$. Let $L$ be a number field, $v$ a \emph{finite} place of $L$ above the prime $p$, $|\cdot|_v$ the absolute value on $L$ that extends the $p$-adic one, $|p|_v=p^{-1}$, and $\lambda>0$. A \emph{tensor functional at $v$ with parameter $\lambda$} is a tensor functional over $(L,-\lambda\log|\cdot|_v)$. Thus $P(cT)=P(T)+\lambda\log|c|_v$ for $c\in L^\times$, only point maps with $v$-integral entries are required not to increase $P$, and no dilation law is imposed.
\end{definition}

Since $S$ is nonempty and the direct sum enlarges the space at every point of $S$ \cite[\S1.1]{OAI-SAC}, the direct sum of scalars is never a scalar: on a one-point set $S=\{x\}$ the direct sum of $a,b\in k$ is the vector $ae_1+be_2$ at $x$, of value $\max(P(a),P(b))$ by (iii), whereas the scalar $a+b$ is its image under the point map $(1\ 1)$; reading (iii) for legless tensors as a sum of scalars would contradict (i), for instance for $a=1$, $b=p-1$ at a place above $p$, where it would give $P(p)=\max(P(1),P(p-1))=0$ instead of $-\lambda\log p$.

Without the direct-sum rule (iii) the definition would admit a trivial choice: $P=H+\lambda\log\|\cdot\|_v$ satisfies (i) and (ii) for every geometric $H$, but not (iii), and with it \eqref{s5:eq:PF} below would follow from the product formula for every $H$. For instance, for $\operatorname{diag}(1,p)$ with its two legs at distance $d>0$, rule (iii) requires the value $d\log(1+p^{-\lambda/d})$, while $H+\lambda\log\|\cdot\|_v$ gives $d\log2$.

\begin{remark}\label{s5:rem:tf}
(a) For a finite place this is the class of functionals of \cite[\S4.2]{OAI-ERH}. The rules listed there in addition, joint convexity in the positions and the movement bound, follow from (i)--(iii) (\cref{s5:lem:tfrules}), as \cite[\S4.2]{OAI-ERH} itself notes. At a finite place a point map has operator norm at most one for the maximum norm exactly when it is integral, so the local functionals at finite places in \cite[Thm.~A.1(2)]{OAI-ADL} and \cite[Thm.~9.1(ii)]{OAI-ABC} are tensor functionals over $(K_v,-\lambda\log|\cdot|_v)$, and their restrictions to tensors over $K$ are tensor functionals at $v$ (\cref{s5:lem:tfrules}(f)). The tensor functionals of \cite[Def.~3.25]{OAI-RHE} obey the same three rules, with an abstract width $w(S)$ in place of $\mw(S)$, arbitrary sets of points and logarithms to base $2$.

(b) The definition concerns finite places only, and only finite places occur in \cref{s5:thm:input}. At an infinite place the rules (i)--(iii), with ``integral'' read as ``entries of absolute value at most one'' or as ``operator norm at most one'', admit no function: the vector $e_1+e_2$ at one point is a direct sum of two units on a one-point set and has the value $0$, while the point map $(1\ 1)$, or $(1\ 1)/\sqrt2$, sends it to a scalar of positive value. Accordingly, the local functionals at infinite places in \cite[Thm.~A.1(2)]{OAI-ADL} and \cite[Thm.~9.1(ii)]{OAI-ABC} obey other rules, operator norm at most one for the Euclidean norm and the direct-sum rule $\operatorname{soft}_{\mw(S)+\lambda/2}$; \ADL{} explains the correction $\lambda/2$ by a parity construction. They enter this paper only through the comparison in \cref{sec:across}.

(c) For $k=\Q$ with the trivial valuation the tensor functionals are the flats, and the homogeneous ones are the elements of $\Gcl$ (\cref{s3:prop:tfflat}); this restates \cref{s3:thm:flatchar}(b) (part of \hyperref[thmB]{Theorem~I}) and \cref{s3:prop:classes}(a).

(d) The definition contains no arithmetic preorder. The functional $H$ of \ADL{} is constructed with two further properties, monotonicity for the blocked comparison $\pB$ and pointwise minimality \cite[Lemma~A.5]{OAI-ADL}; neither occurs in the statement of \cite[Thm.~A.1]{OAI-ADL} or of \cref{s5:thm:input}.
\end{remark}

In the following lemma $P$ is a tensor functional over $(k,\nu)$, $\|T\|_\nu:=\max_{x\in\prod_{u\in V}X_u}e^{-\nu(T(x))}$ for a tensor $T\in k^{\fX}$ placed at $y$ with set of sites $S=y(V)$, and $N(T)$ is the number of nonzero entries of $T$. For the trivial valuation $\|T\|_\nu=1$ for $T\ne0$; for a local functional at $v$, $\log\|T\|_\nu=\lambda\log\|T\|_v$.

\begin{lemma}[Consequences of the rules]\label{s5:lem:tfrules}
\begin{enumerate}[label=\textup{(\alph*)}]
\item $P(1)=0$. The unit tensor $\unit q$ with one leg at each point of $S$ has the value $\mw(S)\log q$; in particular a wire of dimension $q$ between $p\ne p'$ has the value $|p-p'|\log q$, and $\sum_je_j\otimes e_j$ with both legs at one point has the value $0$. A basis tensor $\bigotimes_ve_{x_v}$ has the value $0$.
\item \emph{(Sums and entries.)} For nonzero $T_1,\dots,T_M$ of one format at $y$, $P(\sum_jT_j)\le\operatorname{soft}_{\mw(S)}(P(T_j))\le\max_jP(T_j)+\mw(S)\log M$. For $T\ne0$, $\log\|T\|_\nu\le P(T)\le\log\|T\|_\nu+\mw(S)\log N(T)$. If all legs are at one point, $P(T)=\log\|T\|_\nu$.
\item \emph{(Movement bound.)} $|P(T;y)-P(T;y')|\le\sum_v|y(v)-y'(v)|\log|X_v|$.
\item \emph{(Joint convexity and translation invariance; \cite[Lemma~2.1]{OAI-SAC}, \cite[Lemma~4.4]{OAI-ERH}, \cite[Prop.~10.1]{OAI-ABC}.)} For fixed $T\ne0$, $y\mapsto P(T;y)$ is convex and invariant under translations of all legs by one vector.
\item \emph{(Forms of monotonicity.)} Let $v$ be a finite place and $P$ a tensor functional at $v$. A restriction $\bigotimes_xf_x$ of operator norm at most one for the maximum norm does not increase $P$.
\item \emph{(Restriction and completion.)} Let $E/L$ be a finite extension and $w\mid v$. The restriction to tensors over $L$ of a tensor functional at $w$ with parameter $\lambda$ is a tensor functional at $v$ with parameter $\lambda$. A tensor functional at $v$ extends uniquely to a tensor functional over $(L_v,-\lambda\log|\cdot|_v)$, and for $\omega=\mw(S)>0$
\[
\big|e^{P(T)/\omega}-e^{P(T')/\omega}\big|\le N(T-T')\,\|T-T'\|_v^{\lambda/\omega}
\]
for $T,T'$ of one format at $y$, uniformly in $P$.
\item \emph{(Integral and general tensors.)} Let $H$ be a geometric tensor functional over $L$ and $P$ a tensor functional at $v$ with $P(T)\le H(T)$ for all nonzero $T$ with entries in the ring of integers $\mathcal O_L$. Then $P(T)\le H(T)+\lambda\log\|T\|_v$ for all nonzero $T$ over $L$.
\end{enumerate}
\end{lemma}

\begin{proof}
(a) $P(1)=-\nu(1)=0$. The unit tensor $\unit q$ on $S$ is the direct sum on $S$ of $q$ copies of the scalar $1$, so (iii) gives $\operatorname{soft}_{\mw(S)}(0,\dots,0)=\mw(S)\log q$; for $S=\{p,p'\}$, $\mw(S)=|p-p'|$. With both legs at $p$, the point maps $1\mapsto\sum_je_j\otimes e_j$ and $e_i\otimes e_j\mapsto\delta_{i1}\delta_{j1}$ have entries $0,1$, so (ii) in both directions gives the value of $1$. A basis tensor is obtained from $1$ by point maps with entries $0,1$ and is mapped back to $1$ by coordinate projections.

(b) Form the direct sum of the $T_j$ on $S$ and apply at each point of $S$ the map that adds the $M$ blocks; its entries are $0,1$, and the result is $\sum_jT_j$, because the summands occupy matching blocks at every point. Zero terms may be omitted. For the second claim write $T=\sum_xT(x)\bigotimes_ve_{x_v}$ and use (i), (a) and the first claim; for the lower bound project at each point onto the coordinate of an entry of largest absolute value. If all legs are at one point, $\mw(S)=0$.

(c) Move one leg $u$ of dimension $q$ from $p$ to $p'$. The tensor $T\otimes\EPR_q(u',u'')$, with $u'$ at $p$ and $u''$ at $p'$, has the value $P(T;y)+|p-p'|\log q$ by (i) and (a); contracting $u$ with $u'$ at $p$ by $e_i\otimes e_j\mapsto\delta_{ij}$, an integral point map, gives $T$ with $u$ at $p'$. The reverse inequality is the same argument.

(d) The cited proofs use, besides (i), the rule (ii) only for point maps with entries in $\{0,\pm1\}$, which are integral for every nonarchimedean valuation, together with (a)--(c); they do not use homogeneity. Translation invariance follows from convexity, since $a\mapsto P(T;y+a)$ is convex on $\R^2$ and bounded by (b), because $\mw$ is translation invariant.

(e) For the maximum norm at a finite place the operator norm of a matrix is the largest absolute value of its entries, and that of $\bigotimes_xf_x$ is the product of those of the $f_x$. Write $f_x=e_xg_x$ with $e_x$ an entry of $f_x$ of largest absolute value and $g_x$ integral; then $P((\bigotimes_xf_x)T)=\lambda\log|\prod_xe_x|_v+P((\bigotimes_xg_x)T)\le P(T)$.

(f) The absolute value $|\cdot|_w$ extends $|\cdot|_v$ with the same normalisation, and $v$-integral maps are $w$-integral. For the estimate apply (b) with $M=2$ to $T=T'+(T-T')$: $e^{P(T)/\omega}\le e^{P(T')/\omega}+e^{P(T-T')/\omega}$, and exchange $T$ and $T'$; then bound $P(T-T')$ by (b). The functionals are therefore uniformly continuous in the coefficients and extend uniquely to $L_v$. Rules (i) and (iii) pass to the limit. For (ii), approximate an integral point map over $L_v$ by $v$-integral maps over $L$; $P(fT)$ is continuous in $f$, because the coefficients of $fT$ are, and the estimate is uniform.

(g) Let $T\ne0$, let $c$ be an entry of largest $v$-adic absolute value and $T_0=T/c$, so that $T_0$ is $v$-integral with $\|T_0\|_v=1$. By the Chinese remainder theorem in $\mathcal O_L$ there is an element $a\in\mathcal O_L$ with $a\equiv1$ modulo the prime ideal of $v$ that lies in a sufficiently high power of every other prime ideal at which an entry of $T_0$ is not integral; then $|a|_v=1$ and $aT_0$ has entries in $\mathcal O_L$. By (i), $P(T)=\lambda\log|c|_v+P(T_0)=\lambda\log|c|_v+P(aT_0)$, and the hypothesis applied to $aT_0$ gives $P(T)\le\lambda\log\|T\|_v+H(aT_0)$; finally $H(aT_0)=H(T)$ by (i) for the trivial valuation.
\end{proof}

Parts (a)--(c) are the computations of \cite[\S1]{OAI-SAC}, \cite[\S4.2]{OAI-ERH} and \cite[\S9]{OAI-ABC}; parts (e)--(g) are elementary consequences of the rules that we add. For (d) we cite the sources. Part (g) shows that the local bound of \cite[Thm.~1.3]{OAI-SAC}, stated for tensors with algebraic integer entries, gives the form \eqref{s5:eq:pupper} used below.

\begin{theorem}[Adelic comparison; {\cite[Thm.~4.2]{OAI-ERH}}, from {\cite[Thm.~A.1]{OAI-ADL}}]\label{s5:thm:input}
There is a geometric tensor functional $H\colon\Tpl{\overline{\Q}}(\R^2)\to\R\cup\{-\infty\}$ with the following property. For every number field $L\subset\overline{\Q}$, every $\lambda>0$ and every finite place $v$ of $L$ there are tensor functionals $P_v$ at $(v,\lambda)$ with
\begin{equation}\label{s5:eq:pupper}
P_v(T)\le H(T)+\lambda\log\|T\|_v\qquad\text{for all nonzero }T;
\end{equation}
and, writing $B_v(T)$ for the supremum of $P_v(T)$ over all such $P_v$,
\begin{equation}\label{s5:eq:PF}
0\;\le\;\sum_{v\ \mathrm{finite}}n_v\bigl(B_v(T)-H(T)\bigr)+\lambda\sum_{v\mid\infty}n_v\log\|T\|_v
\end{equation}
for every nonzero tensor $T$ over $L$.
\end{theorem}

The inequality \eqref{s5:eq:PF} is a product formula for tensors: the defects at the finite places are bounded below by minus the sizes at the infinite places. For integral $T$ each finite term $H(T)-B_v(T)$ is nonnegative, a saving at $v$; for the scalar $p^a$ the saving is $\lambda a\log p$ and the archimedean term is the same \cite[\S4.2]{OAI-ERH}, so \eqref{s5:eq:PF} is the product formula, with equality. For the matrix $\begin{psmallmatrix}1&1\\1&1+p\end{psmallmatrix}$, all of whose entries are units at $p$, the local functional already detects a saving that the greatest common divisor of the entries does not see \cite[\S2.5]{OAI-ERH}. As noted in \cref{s5:rem:tf}(d), no arithmetic preorder occurs in \eqref{s5:eq:PF}, and \ERH{} itself uses none of $\pM$, $\pB$ or modular monotonicity. \ERH{} stresses that ``$H$ is chosen once, before the field, the parameter $\lambda$ and the tensor.''

\subsubsection*{The connection between the two inputs}\phantomsection\label{s5:connection}
\Cref{s5:thm:input} asserts the existence of a functional. The following proposition concerns a given functional with the property stated there, and its proof uses nothing else about it.

\begin{proposition}[The upper-bound input gives the uniform estimate]\label{s5:prop:inputA1}
Let $H\colon\Tpl{\overline{\Q}}(\R^2)\to\R\cup\{-\infty\}$ be a geometric tensor functional with the property stated in \cref{s5:thm:input}, and let $H_\Q=H|_{\Tpl{\Q}(\R^2)}$ be its restriction to rational tensors, through the inclusion $\Tpl{\Q}(\R^2)\subseteq\Tpl{\overline{\Q}}(\R^2)$, with the value at zero tensors changed from $-\infty$ to $0$ as in the convention of \cref{s3:prop:classes}. Then $H_\Q$ is a homogeneous flat, and it satisfies the condition of \cref{def:liouville}(b) with $\log\|X\|_1$ replaced by $\log\|X\|_2$, the logarithm of the Euclidean norm of the array of entries. In particular $H_\Q\in\Acl_1$.
\end{proposition}

\begin{proof}
The functional $H_\Q$ is a homogeneous flat by \cref{s3:prop:tfflat}, which is stated with the same convention for the value at $0$; only values at nonzero tensors are used below. Let $X$, $y$, $P$, $s<H_\Q(X;y)$ and $Y_{p,m}\equiv X^{\otimes m}\pmod{p^{b_{p,m}}}$ be as in \cref{def:liouville}(b); write $H_\Q(\cdot)$ for $H_\Q(\cdot\,;y)$ and put $w=\mw(y)$. Fix $\lambda>0$, to be chosen below depending on $X$ and $s$ but not on $m$, and apply \cref{s5:thm:input} with $L=\Q$; then $n_v=1$ at every place, and at the infinite place $\|X\|_v=\|X\|_2$.

Let $p\in P$, let $P_p$ be a tensor functional at $(p,\lambda)$ satisfying \eqref{s5:eq:pupper}, and put $E=X^{\otimes m}-Y_{p,m}$. If $E\ne0$, then $E/p^{b_{p,m}}$ is integral, so the scalar rule, \eqref{s5:eq:pupper} and the invariance of $H$ under scalars give $P_p(E)\le H_\Q(E)-\lambda b_{p,m}\log p$; and $H_\Q(E)\le mH_\Q(X)+w\log2$ by the sum law (add) of the flat $H_\Q$, since $H_\Q(-Y_{p,m})=H_\Q(Y_{p,m})<mH_\Q(X)$ (if $Y_{p,m}=0$, then $E=X^{\otimes m}$). If $Y_{p,m}\ne0$, then $P_p(Y_{p,m})\le H_\Q(Y_{p,m})\le ms$ by \eqref{s5:eq:pupper}, because $Y_{p,m}$ is integral. Zero terms have the value $-\infty$ and are omitted. By the fold bound (\cref{s5:lem:tfrules}(b)), $P_p(X^{\otimes m})\le\operatorname{soft}_w\bigl(P_p(Y_{p,m}),P_p(E)\bigr)$, and $\operatorname{soft}_w(a,b)\le\max(a,b)+w\log2$. Since $P_p(X^{\otimes m})=mP_p(X)$ and the admissible functionals do not depend on the tensor, dividing by $m$ and taking the supremum over $P_p$ gives, with $\beta_p=b_{p,m}\log p/m$,
\[
B_p(X)\le\max\bigl(H_\Q(X)-\lambda\beta_p,\ s\bigr)+\frac{2w\log2}{m}.
\]
Since $X$ is integral, $B_q(X)-H_\Q(X)\le\lambda\log\|X\|_q\le0$ for every prime $q$ by \eqref{s5:eq:pupper}, so \eqref{s5:eq:PF} gives $\sum_{p\in P}\bigl(H_\Q(X)-B_p(X)\bigr)\le\lambda\log\|X\|_2$, and hence
\[
\sum_{p\in P}\min\bigl(\lambda\beta_p,\ H_\Q(X)-s\bigr)\le\lambda\log\|X\|_2+\frac{2|P|\,w\log2}{m}.
\]
Choose $\lambda$ with $\lambda(\log\|X\|_2+1)<H_\Q(X)-s$; here $\log\|X\|_2\ge0$. For $m$ with $2|P|\,w\log2/m<\lambda$ the right-hand side is less than $H_\Q(X)-s$, and since all terms on the left are nonnegative, no minimum equals $H_\Q(X)-s$. Hence $\sum_{p\in P}\beta_p\le\log\|X\|_2+2|P|\,w\log2/(\lambda m)$ for large $m$, and the $\limsup$ is at most $\log\|X\|_2\le\log\|X\|_1$.
\end{proof}

\begin{corollary}[The upper-bound input gives Alp\"oge's input]\label{s5:cor:inputD}
In the situation of \cref{s5:prop:inputA1}, $H_\Q\in\Acl_{\mathrm{Alp}}$ and $H_\Q$ is modular. Hence $H_\Q$ is the distinguished member of a Liouville family, and in the sense of \cref{s5:cor:input} it is an input for Alp\"oge's proof.
\end{corollary}

\begin{proof}
The inclusion $\Acl_1\subseteq\Acl_{\mathrm{Alp}}$ is the part of \cref{s6:prop:versions} whose proof uses neither \cref{s5:thm:A1} nor \cite{Rodgers-R2}, and the result of Nilsson cited after \cref{prob:modular} applies to every flat in $\Acl_1$. For the Liouville family take $\{H_\Q\}$, as in the implication (i)$\Rightarrow$(ii) of \cref{s5:thm:lsing}.
\end{proof}

\Cref{s5:prop:inputA1,s5:cor:inputD} are results of this paper. Besides the property stated in \cref{s5:thm:input}, their only external input is the theorem of Nilsson, which we cite and which is formalised in the form used here (\cref{s8:questions}); they use neither \cref{s5:thm:A1} nor \cite{Rodgers-R2}. The last clause of the corollary rests, like \cref{s5:cor:input}, on our reading of Alp\"oge's development. Combined with the existence statement of \cref{s5:thm:input}, which we cite from \ERH{} and \ADL{}, they give a homogeneous flat in $\Acl_{\mathrm{Alp}}$; this rests on the unrefereed existence proofs of \ATG{} and \ADL{} and is not a second proof of \cref{s3:thm:existence}. The reductions of \cref{sec:force}, and the square problem of \cref{sec:square}, concern how to obtain Alp\"oge's input without the existence proofs of \ATG{} and \ADL{} and without the parity argument behind the root statement, and are not affected. Since the case $P=\{p\}$ of \cref{s5:prop:inputA1} is condition (ii) of \cite[Thm.~2.2]{Rodgers-R2}, that theorem shows that $H_\Q$ also satisfies condition (2.3) of \cite{Rodgers-R2} and lies in $\Acl_2$.

Rodgers \cite[Thm.~3.3]{Rodgers-R2} shows that, for a fixed $H$ satisfying \cite[Def.~3.1]{Rodgers-R2}, condition (2.3) of \cite{Rodgers-R2}, and hence membership in $\Acl_2$, is equivalent to the existence, over some totally imaginary field, of a comparison with all four clauses of \cite[Thm.~A.1]{OAI-ADL} extending $H$ \cite[Def.~3.2]{Rodgers-R2}, and that it then gives one extension of $H$ to $\overline{\Q}$ with such comparisons over every number field and at every price \cite[Thm.~3.3(c)]{Rodgers-R2}. He does not compare (2.3) with \cref{s5:thm:input}. The comparison follows from his theorem; the next two statements depend on these unrefereed notes.

\begin{proposition}[From Rodgers' condition to the upper-bound input; uses \cite{Rodgers-R2}]\label{s5:prop:R2input}
Let $H$ satisfy \cite[Def.~3.1]{Rodgers-R2} and condition (2.3) of \cite{Rodgers-R2}, and let $h$ be the extension of $H$ to $\overline{\Q}$ given by \cite[Thm.~3.3(c)]{Rodgers-R2}, which is unique up to one Galois substitution \cite[Prop.~4.5]{Rodgers-R2}. Then $h$ has the property stated in \cref{s5:thm:input}.
\end{proposition}

\begin{proof}
By \cite[Def.~3.2(i)]{Rodgers-R2}, $h$ is a geometric tensor functional (\cref{s5:def:tf}), chosen before the field and the price. Fix a number field $L$, $\lambda>0$ and a finite place $v$. By \cite[Def.~3.2(ii),(iii)]{Rodgers-R2}, every function in the support of the law at $v$, restricted to tensors over $L$, is a tensor functional at $(v,\lambda)$ satisfying \eqref{s5:eq:pupper}; at a finite place the point maps of operator norm at most one are the integral ones (\cref{s5:lem:tfrules}(e)). The law gives full measure to its support, so $\mathbb EP_v(T)\le B_v(T)$. At an infinite place the first inequality of \cite[Def.~3.2(iii)]{Rodgers-R2} gives $\mathbb EP_v(T)-h(T)\le\lambda\log\|T\|_v$. Inserting both bounds into the summed inequality of \cite[Def.~3.2(iii)]{Rodgers-R2} gives \eqref{s5:eq:PF}; the finite-place terms are nonpositive at the places where $T$ is integral, so the sum converges.
\end{proof}

\begin{corollary}[Uses \cite{Rodgers-R2}]\label{s5:cor:R2equiv}
For $H$ satisfying \cite[Def.~3.1]{Rodgers-R2}, condition (2.3) of \cite{Rodgers-R2} holds if and only if some extension of $H$ to a geometric tensor functional on placed tensors over $\overline{\Q}$ has the property stated in \cref{s5:thm:input}.
\end{corollary}

\begin{proof}
If (2.3) holds, \cref{s5:prop:R2input} applies. Conversely, \cref{s5:prop:inputA1}, applied to such an extension, whose restriction is $H$, gives for $P=\{p\}$ condition (ii) of \cite[Thm.~2.2]{Rodgers-R2}, and that theorem gives (2.3).
\end{proof}

Whether every element of $\Acl_{\mathrm{Alp}}$ extends to a functional with the property of \cref{s5:thm:input}, as the elements of $\Acl_2$ do through \cite{Rodgers-R2} (\cref{s5:cor:R2equiv}), is open; it would follow from $\Acl_1=\Acl_2$ (\cref{s6:prop:versions}). On rational tensors in the plane, the functional $H_{\mathrm{EUC}}$ of \cite[Thm.~1.1]{OAI-EUC} lies in $\Gcl$ and is a homogeneous flat (\cref{s3:prop:classes}(a),(b)); its construction uses no arithmetic preorder.   

\subsubsection*{Existence}\phantomsection\label{s3:ssec:existence}\label{s3:ssec:arith}\label{s5:one}
The existence results considered here do not provide an explicit formula for a flat, or for an element of the class $\Gcl$ of \cref{sec:constructions}, on general placed tensors (the Crofton-type preflat is explicit, but not a flat); each source proves existence non-constructively: Alp\"oge's development from the root statement on the four-cycle (\cref{s3:thm:existence}), \cite[Thm.~1.1]{OAI-EUC} through finite fields and iterated limits, \cite[Thm.~5.8]{OAI-ATG} among modular spectral points, and \cite[\S A2]{OAI-ADL} as a minimal $\pB$-modular functional. Rodgers \cite{Rodgers-R2} constructs no new rational functional: \cite[Thm.~7.1]{Rodgers-R2} shows that the distinguished member obtained from Alp\"oge's family, in the formulation of \cite{Rodgers-R2}, lies in $\Acl_2$, and its extension to $\overline{\Q}$ then has the property stated in \cref{s5:thm:input} (\cref{s5:prop:R2input}). Whether this extension agrees with the functional of \ADL{} is not known. Thus at least three existence proofs produce elements of $\Gcl$ that are not known to be equal; no source claims uniqueness. \Cref{fig:dependency} in \cref{app:sources} shows the two dependency chains.

\subsection{The estimates at work}\label{s5:steps}

Both proofs use, at one point, an inequality of the shape of \eqref{s5:eq:intPF} for a single integral tensor, a single functional and all primes at once. \Cref{fig:twosteps} sets the two steps side by side.

\emph{Alp\"oge's side.} Let $F$ be the distinguished member of a Liouville family; by \cref{s5:thm:lsing} this amounts to a homogeneous flat in $\Acl_{\mathrm{Alp}}$. For a prime $p$ let $F_p$ be the local functional of the development: an infimum, over decompositions $T=\sum_jt_j$, of a log-sum-exp of the values $F(t_j)$ corrected by the $p$-adic sizes of the $t_j$, regularised over tensor powers (\cref{app:sources}); for a nonzero integer $a$, viewed as a tensor with one entry, $F_p(a)=-v_p(a)$, so $F-F_p$ plays the role of a valuation. For an integral tensor $O$ with a size certificate $e^h$ (a bound of each entry by $e^h$ times a product of sub-probability weights), Alp\"oge's development derives
\begin{equation}\label{s5:eq:alpPF}
\sum_{p\in P}\log p\,\bigl(F(O;y)-F_p(O;y)\bigr)\ \le\ h+j
\end{equation}
for every finite set $P$ of primes, under an \emph{expansion hypothesis} with slack $j\ge0$, a lower bound for the values of flats close to $F$ at copies of $O$ placed at translated points (\cref{app:sources}). The proof applies the general form of \cref{s5:thm:A1} to $O^{\otimes n}$, with approximants of lower value at all primes at once, divides by $n$ and lets $n\to\infty$; the uniformity of the estimate in the alphabets is what allows $n\to\infty$. For a one-entry tensor $a\ne0$ the expansion hypothesis holds with $j=0$, and \eqref{s5:eq:alpPF} with $e^h=|a|$ is \eqref{s5:eq:intPF}. The inequality \eqref{s5:eq:alpPF} then becomes an axiom of the abstract arithmetic model on which the number-field argument runs.

\emph{OpenAI's side.} \ERH{} starts from the integer model \cite[\S\S1.2, 2.1]{OAI-ERH}: the Vandermonde determinant of $M+1$ integers in $[0,H]$, with Fermat's congruence applied separately at each prime, gives an instance of \eqref{s5:eq:intPF}. To count primes with multiplicity $m$, a power $n^m$ does not help, since it multiplies both sides by $m$ \cite[\S1.2]{OAI-ERH}. \ERH{} instead records the values of integer-valued functions as labels of a tensor, places its factors in the plane, and gives each prime a saving per power from the congruence $z^p\equiv z\pmod p$. In the proof of the activation inequality \cite[Thm.~11.2]{OAI-ERH}, one integral tensor $A$, a sector of tensor powers, is inserted into \eqref{s5:eq:PF} at all places at once, with $N$ copies, and the inequality is divided by $N$. With \cite[Cor.~11.3, Lemma~3.3]{OAI-ERH} this yields the upper bound \cite[Thm.~5.5]{OAI-ERH} that contradicts the construction of \cite[Thm.~5.6]{OAI-ERH}.

\input{figures/fig_twosteps}

The links that we have not traced are listed in \cref{app:sources}.

\subsection{Interpretation and open questions}\label{s5:interp}

The two local quantities, $F_p$ on Alp\"oge's side and $B_v$ on OpenAI's, have the same form: an infimum over decompositions of a log-sum-exp of values corrected by divisibility, regularised over tensor powers \cite[\S A7]{OAI-ADL}. We do not claim that the two local quantities, or the two inequalities \eqref{s5:eq:alpPF} and \eqref{s5:eq:PF}, are equivalent; the inputs are compared in \cref{s5:connection}.

The arithmetic estimates of the sources are attached to different objects. In \cite{ALP-LEAN} the Liouville-type estimate is a property of the minimal member of a family $\mathcal K$; in \cite{OAI-ADL} the product inequality of Thm.~A.1(3) is a property of the constructed minimal modular $H$. In \cite{OAI-ATG} the main estimate \cite[Thm.~1.1]{OAI-ATG} concerns the supremum $\mathcal P$ of $H$ over all compatible complex systems on the plane, and later estimates there concern suprema over systems on $\R^k$ \cite[Thm.~8.1]{OAI-ATG} or averages over systems \cite[Cor.~8.4]{OAI-ATG}; none concerns an individual system. Rodgers \cite{Rodgers-R2} treats (2.3) as a property of a given $H$. Assuming Lemmas~2.3 and~5.1 of \cite{OAI-EUC}, the supremum $\mathcal P_2$ coincides, on rational tensors in the plane, with the pointwise supremum of $\Gcl$ (\cref{s3:prop:envelope}). In this sense the estimate of \cite{OAI-ATG} is an arithmetic property of the \emph{upper envelope} of $\Gcl$.

Neither proof needs the estimate for every geometric functional, and neither needs to know which functional it has. Whether every element of $\Gcl$ satisfies a uniform Liouville-type estimate is Question~L (\cref{prob:central}); whether every element is modular is Question~M (\cref{prob:modular}).

%% file: figures/fig_twosteps.tex
\input{figures/style}
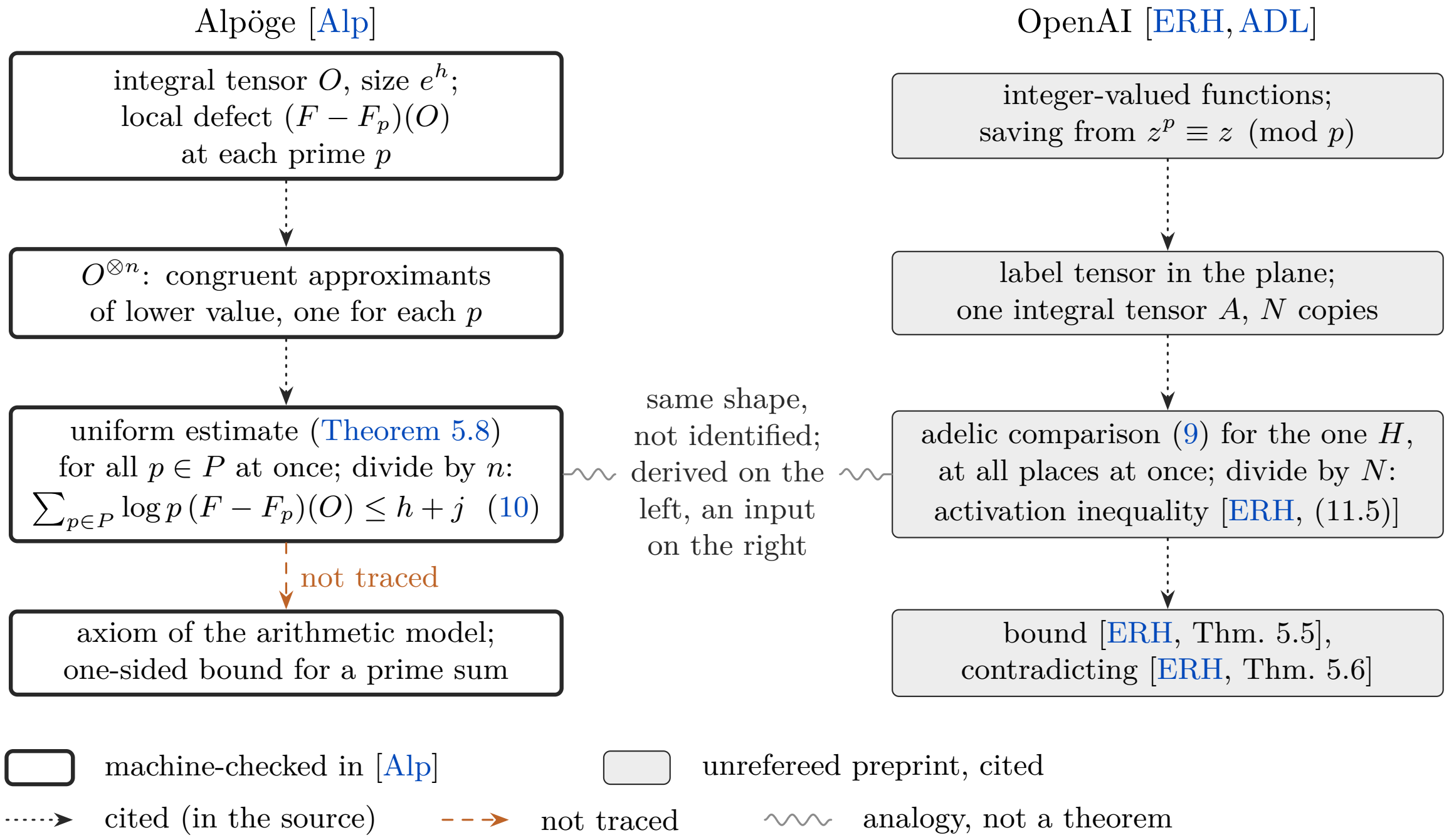
\begin{figure}[tbp]
\centering
\begin{tikzpicture}[fg,
  al/.style={fg lean,text width=5.6cm},
  oa/.style={fg cited,text width=5.6cm},
  row/.style={rotate=90,anchor=center,text=black!65,font=\footnotesize\itshape}]
  \node[al] (a1) at (3.45,0) {integral tensor $O$, size $e^h$;\\ local defect \mbox{$(F-F_p)(O)$} at each prime $p$};
  \node[al,below=7mm of a1] (a2) {$O^{\otimes n}$: congruent approximants of lower value, one for each $p$};
  \node[al,below=7mm of a2] (a3) {uniform estimate (\cref{s5:thm:A1}) for all $p\in P$ at once; divide by $n$:\\[1pt]
    $\sum_{p\in P}\log p\,(F-F_p)(O)\le h+j$\ \ \eqref{s5:eq:alpPF}};
  \node[al,below=7mm of a3] (a4) {axiom of the arithmetic model;\\ one-sided bound for a prime sum};
  \coordinate (xO) at (12.75,0);
  \node[oa] (o1) at (a1 -| xO) {integer-valued functions;\\ saving from $z^p\equiv z\pmod p$};
  \node[oa] (o2) at (a2 -| xO) {label tensor in the plane;\\ one integral tensor $A$, $N$ copies};
  \node[oa] (o3) at (a3 -| xO) {adelic comparison \eqref{s5:eq:PF} for the one $H$, at all places at once; divide by $N$:\\[1pt]
    activation inequality \cite[(11.5)]{OAI-ERH}};
  \node[oa] (o4) at (a4 -| xO) {bound \cite[Thm.~5.5]{OAI-ERH}, contradicting \cite[Thm.~5.6]{OAI-ERH}};
  \node[font=\small,above=2mm of a1,anchor=base] (hA) {Alp\"oge \cite{ALP-LEAN}};
  \node[font=\small,anchor=base] at (hA.base -| o1) {OpenAI \cite{OAI-ERH,OAI-ADL}};
  \foreach \u/\v in {a1/a2,a2/a3,o1/o2,o2/o3,o3/o4} \draw[fg cite] (\u) -- (\v);
  \draw[fg open] (a3) -- node[right=3pt,fill=white,inner sep=1pt,font=\footnotesize,text=fgB] {not traced} (a4);
  \node[fg note,text width=2.1cm] (src) at ($(a3.east)!0.5!(o3.west)$) {same shape,\\ not identified;\\ derived on the left, an input on the right};
  \draw[fg interp] (src.west) -- (a3.east);
  \draw[fg interp] (src.east) -- (o3.west);
  \begin{scope}[shift={($(a4.south)+(-2.95,-0.75)$)}]
    \node[fg lean,minimum width=7mm,minimum height=3.5mm,inner sep=0pt] at (0.35,0) {};
    \node[anchor=west] at (0.9,0) {machine-checked in \cite{ALP-LEAN}};
    \node[fg cited,minimum width=7mm,minimum height=3.5mm,inner sep=0pt] at (6.65,0) {};
    \node[anchor=west] at (7.2,0) {unrefereed preprint, cited};
    \draw[fg cite] (0,-0.55) -- (0.7,-0.55); \node[anchor=west] at (0.9,-0.55) {cited (in the source)};
    \draw[fg open] (4.6,-0.55) -- (5.3,-0.55); \node[anchor=west] at (5.5,-0.55) {not traced};
    \draw[fg interp] (8.0,-0.55) -- (8.7,-0.55); \node[anchor=west] at (8.9,-0.55) {analogy, not a theorem};
  \end{scope}
\end{tikzpicture}
\caption{One step of each proof in which an inequality of the shape of \eqref{s5:eq:intPF} does number-theoretic work; \cref{fig:across-mech} shows the general form of this step across the applications.}
\label{fig:twosteps}
\end{figure}

%% file: sections/s6_removing.tex
\section{The role of the axioms}\label{sec:removing}

For each assumption on a geometric functional we ask where it is used, whether it follows from the others, and what fails without it. That a proof uses an assumption does not mean that it is necessary; we claim necessity only where a counterexample to a stated property exists. The counterexamples are in \cref{appD:laws} unless another place is named, and \cref{s6:tab:hierarchy} collects the results.

\subsection{Two axiom systems}\label{s6:systems}

The \emph{abstract system} consists of the six laws of a functional structure on an arbitrary set $P$ of positions (\cref{def:flat}). Its theorems include the four-point inequality (\cref{s3:thm:fourpoint}) for $d_F$, invariance under nonzero rational scalars, and the derivation of (const) from (mono), (mul) and (push). The \emph{concrete system} adds the Euclidean normalisation $d_F(p,q)=|p-q|$ on $P=\R^2$, which makes $F$ a flat, and possibly homogeneity, which makes it an element of $\Gcl_{\mathrm{Alp}}=\Gcl_{\mathrm{R2}}$ (\cref{s3:prop:classes}(a)). Its theorems include the two-point values (\cref{s3:thm:twopoint}), joint convexity of $y\mapsto F\placed{T}{y}$ (\cite[Lemma~4.4]{OAI-ERH}; \cref{app:tiproof}) and the movement bound \ref{s7:F:move}; the preflats are the concrete system without (add). A counterexample in the abstract system says nothing about flats unless it also satisfies the Euclidean normalisation.

\subsection{The laws}\label{s6:fixed}

\emph{(zero) and (const).} The law (zero) is a convention (OpenAI puts $H(0)=-\infty$), and (const) follows from (mono), (mul) and (push) (\cref{s3:ssec:alpoge}).

\emph{(mono).} This law is used by every construction: scalar invariance, the two-point values, the contraction arguments and Alp\"oge's substitution lemma rest on it. Whether it follows from the other laws is open; no functional is known that satisfies the other laws and the Euclidean normalisation but violates a theorem such as the four-point inequality.

\emph{(mul).} This law is used for tensor powers and exact products everywhere. It does not follow from the other laws of the abstract system: the maximum of two quantum functionals on four abstract points satisfies the other laws and violates $\oplus$-additivity, the value of a product of two wires and the four-point inequality. 
We know no such example among flats. If two flats $F$ and $G$ are incomparable, that is, neither $F\le G$ nor $G\le F$ pointwise, then $\max(F,G)$ satisfies (zero), (mono), (push), (add), (const) and the Euclidean normalisation, since $F$ and $G$ agree on wires and on unit tensors by the mean-width law, and it violates (mul) on the product of two tensors that $F$ and $G$ order in opposite ways, placed on disjoint sets of legs and regarded, by (push), as tensors on their union; whether two incomparable flats exist is open.

\emph{(push).} This law is used to regroup legs in all constructions. It does not follow from the other laws: a two-leg functional $\delta(y_a,y_b)\log\rk T$, extended by $0$, satisfies the others, and with $\delta$ the distance it violates the mean-width law at three points.

\emph{(add).} This law is what makes $R_y$ a spectral point: among preflats, the flats are exactly those whose $R_y$ is a spectral point at every placement $y$ with $\mw(y)>0$, and weakened sum bounds with subexponential loss are equivalent to (add) (\cref{s3:thm:flatchar,s3:prop:weaksum}). It does not follow from the other laws, even in the concrete system: the Crofton-type functional $\mathrm{Cr}$ satisfies all other laws, the mean-width law and homogeneity, and violates (add). The proofs of ERH use it. In Alp\"oge's development, by our reading, downstream of the input (add) enters through the soft sum bound and through one estimate of a sum by a maximum, and directly once, in a contraction step on the way to the $\ell^1$ estimate of \cref{s5:thm:A1}; these bounds serve the extension of the functional to new abstract points, an inequality of CAT(0) type for the extended functional, convexity in the placement, and a required bound of the local functionals. In \ERH{} the direct-sum rule is a defining law. Three statements have to be kept apart:
\begin{enumerate}[label=(\roman*)]
\item an existing proof uses (add);
\item a particular universal intermediate statement does not follow from the other laws; $\mathrm{Cr}$ shows this for sum bounds with sublinear loss, the soft sum bound, joint convexity and the uniform estimate at several primes (\cref{s6:crofton});
\item every proof of ERH needs (add); this is not established, since $\mathrm{Cr}$ says nothing about proofs that avoid these intermediate statements.
\end{enumerate}

\emph{Euclidean normalisation.} Without it, $F\equiv0$ is admissible and satisfies every Liouville-type estimate trivially; this normalisation is what makes the arithmetic question nontrivial.

\emph{Mean-width law.} It is a theorem for preflats (\cref{s3:thm:meanwidth}), so it needs neither (add) nor homogeneity.

\emph{Homogeneity} is a condition on Alp\"oge's family, not a law of a flat, and an axiom in \cite{OAI-ERH} and \cite[Def.~3.1]{Rodgers-R2}. We do not know whether it follows from the other laws. It is not needed for existence, since it can be imposed by homogenisation (\cite{OAI-EUC}, and a lemma of Alp\"oge's development); downstream it is used to scale placements. \emph{Translation invariance} holds for every flat; it follows from joint convexity and the transport bound, without homogeneity (Alp\"oge's development, \cite{OAI-EUC}, \cite[Prop.~3.8 and Lemma~4.1]{Rodgers-R1}), and \cref{app:tiproof} gives a self-contained proof along the lines of \cite[Lemma~4.4]{OAI-ERH}. It does not follow from the preflat laws, even for homogeneous preflats invariant under rotations and reflections. \emph{Rotation invariance} is an axiom of no version and is not used in the ERH proofs; whether every element of $\Gcl$ has it is open.

\begin{table}[tp]
\centering\scriptsize\renewcommand{\arraystretch}{0.96}
\caption{The laws and what they give. ``Follows'': for every preflat, with preflats as witnesses, unless flats are named; ``does not follow'': some preflat violates the property; ``independent'': some functional satisfies the other laws and violates this one; ``cited'': from another source. For the tensor functionals of \cref{s5:def:tf} see \cref{s5:lem:tfrules}.}\label{s6:tab:hierarchy}
\begin{tabularx}{\textwidth}{@{}>{\raggedright\arraybackslash}p{4.1cm}>{\raggedright\arraybackslash}p{1.5cm}>{\raggedright\arraybackslash}X>{\raggedright\arraybackslash}p{3.1cm}@{}}
\toprule
Property & Kind & Status & Reference\\
\midrule
\multicolumn{4}{@{}l}{\emph{Laws}}\\
(zero) & --- & a convention; OpenAI puts $-\infty$ & \cref{s6:fixed}\\
(mono) & --- & law; independence open & \cref{s6:fixed}\\
(mul) & --- & law; independent in the abstract system; in the concrete system, independent if two incomparable flats exist (open) & \cref{appD:laws}, \cref{s6:fixed}\\
(push) & --- & law; independent & \cref{appD:laws}\\
(add) & spectral & law of flats, not of preflats; independent, even for homogeneous preflats invariant under motions (Cr) & \cref{appD:laws}\\
(const) & --- & follows from (mono), (mul), (push) & \cref{s3:ssec:alpoge}\\
Euclidean normalisation of binary wires & geometric & law of flats and preflats; without it $F\equiv0$ is admissible & \cref{def:flat,def:preflat}\\
\multicolumn{4}{@{}l}{\emph{Consequences and further properties}}\\
invariance under nonzero scalars; $F\ge0$ & --- & follows & \cref{s3:ssec:alpoge}\\
mean-width law & geometric & follows & \cref{s3:thm:meanwidth}\\
two-point values & geometric & follows & \cref{s3:thm:twopoint}\\
movement bound & geometric & follows & \ref{s7:F:move}, \cref{app:tiproof}\\
four-point inequality & geometric & holds in the abstract system (cited) & \cref{s3:thm:fourpoint}, \ALP{}\\
$F(T_C)=4\log|Q|$ at the square, all entries of $C$ nonzero & geometric & follows & \cref{thm:copy}\\
$\oplus$-superadditivity of $R_y$; monotonicity under $\degen$ and $\asym$ & spectral & follows & \cref{s3:thm:flatchar}(a)\\
$\oplus$-subadditivity of $R_y$; $R_y$ a spectral point & spectral & does not follow (Cr); each equivalent to (add) at $y$ & \cref{s3:thm:flatchar}(b), \cref{appD:laws}\\
sum bounds with subexponential loss & spectral & each equivalent to (add) at $y$ & \cref{s3:prop:weaksum}\\
joint convexity in the placement & geometric & does not follow (Cr, even for one leg); holds for flats & \cref{appD:laws}, \cref{app:tiproof}\\
translation invariance & geometric & does not follow ($F_{\mathrm{rot}}$, homogeneous and $O(2)$-invariant); holds for flats & \cref{appD:laws}, \cref{app:tiproof}\\
homogeneity & geometric & not a law; not known to follow; can be imposed by homogenisation (cited) & \cref{s3:ssec:alpoge}, \cref{s6:fixed}\\
rotation invariance & geometric & not a law; not known & \cref{s6:fixed}\\
Liouville-type estimate for one modulus & arithmetic & holds for Cr; not known for preflats or flats in general & \cref{s6:prop:crofton}(a), (b)\\
uniform estimate at several primes ($\Acl_1$, $\Acl_{\mathrm{Alp}}$) & arithmetic & does not follow (Cr); open for flats (Question~L); Alp\"oge's input (cited); implied by OpenAI's input for the restriction of its functional & \cref{s6:prop:crofton}(c), \cref{prob:central}, \cref{s5:prop:inputA1}\\
modularity & arithmetic & not a law; open for flats (Question~M); follows from membership in $\Acl_1$ (cited, Nilsson) & \cref{prob:modular}, \cref{s8:questions}, \cref{s5:cor:inputD}\\
minimality & --- & a property of a chosen element; a tool of the existence proofs & \cref{s6:arith}\\
\bottomrule
\end{tabularx}
\end{table}

\subsection{The arithmetic assumptions}\label{s6:arith}
Besides the geometric laws, the sources use four assumptions: integrality, modular monotonicity, minimality, and the estimate itself.

\emph{Integrality.} The estimates concern integral tensors; without integrality they are false.

\emph{Modular monotonicity} (\cref{def:modular}) is not part of the ERH input (\cref{s5:cor:input}). The existence proofs use it: Alp\"oge's essentially once, in the square lemma (\cref{s5:prop:square}), and \ATG{}, \ADL{} and \cite{OAI-RHE} through their modular flats, in \ADL{} for the blocked comparison $\pB$ (\cref{across:modular}). No element of $\Gcl$ is known to be non-modular; the functional of \cite{OAI-EUC} is the natural test case (\cref{prob:modular}). If $\pM$ coincides with $\asym$ on nonzero integral tensors (\cref{s4:q:ordinary}), every flat is modular, by \cref{thm:preorder-eq}(a) and \cref{s4:prop:ordasym}.  The height bound in $\pM$ cannot be dropped here: without it every pair of nonzero tensors is related (\cref{s4:tab:variants}), and a flat monotone for that relation would vanish on all nonzero tensors.

\emph{Minimality.} The distinguished element $F$ of Alp\"oge's family $\mathcal K$ is minimal for the pointwise order, and the proof of the $\ell^1$ estimate uses this once, through the isolation lemma (\cref{app:sources}). Under homogeneity and compactness of $\mathcal K$, isolation at every point is equivalent to minimality; for $\mathcal K=\{F\}$ it is trivial. Whether a non-minimal modular homogeneous flat can violate the estimate is open.

Minimality and the block conditions of \ADL{} are tools for proving $\Acl\neq\emptyset$; they are not known to be necessary for it, and not known to be redundant. Modular monotonicity is nevertheless implied by the arithmetic input: by the result of Nilsson cited after \cref{prob:modular}, every flat in $\Acl_1$ is modular, and so is the restriction of every functional with the property of \cref{s5:thm:input} (\cref{s5:cor:inputD}).

\emph{The estimate itself} is the only arithmetic statement in Alp\"oge's input; OpenAI's input implies it for the restriction of its functional (\cref{s5:prop:inputA1}). Both proofs use it in uniform form (\cref{s5:divisibility}); the fixed-format version is automatic, and a failure of the uniform version would have to occur along families with exponentially growing numbers of entries (\cref{appD:free}).

\begin{proposition}[Comparison of the versions]\label{s6:prop:versions}
Within $\Gcl_{\mathrm{Alp}}$, $\Acl_{\mathrm{Alp}}=\Acl_1\supseteq\Acl_2$ (the inclusion $\Acl_{\mathrm{Alp}}\subseteq\Acl_1$ uses \cref{s5:thm:A1}, which is derived from Alp\"oge's development; the inclusion $\Acl_2\subseteq\Acl_1$ is granted \cite[Thm.~2.2 and (2.3)]{Rodgers-R2}).
\end{proposition}
\begin{proof}
The inclusion $\Acl_{\mathrm{Alp}}\subseteq\Acl_1$ holds: by \cref{s5:thm:lsing} an element of $\Acl_{\mathrm{Alp}}$ is the distinguished member of a Liouville family, so \cref{s5:thm:A1} applies to it; let $m\to\infty$ and then $\vartheta\to0$. The inclusion $\Acl_1\subseteq\Acl_{\mathrm{Alp}}$ holds: the argument for (ii)$\Rightarrow$(iii) in \cref{s5:thm:lsing} uses only the $\ell^1$ estimate and so applies to any $F\in\Acl_1$. The inclusion $\Acl_2\subseteq\Acl_1$ holds by \cite[(2.3)]{Rodgers-R2}, as in \cite[p.~36]{Rodgers-R2}, and $\|X\|_2\le\|X\|_1$. Within $\Gcl_{\mathrm{Alp}}$, Rodgers' condition makes sense because $\Gcl_{\mathrm{Alp}}=\Gcl_{\mathrm{R2}}$ (\cref{s3:prop:classes}(a)).
\end{proof}

Whether $\Acl_1=\Acl_2$ is open. Outside $\Gcl$ the inclusion $\Acl_2\subseteq\Acl_1$ fails: the Crofton-type preflat satisfies the condition of $\Acl_2$ but not that of $\Acl_1$ (\cref{s6:prop:crofton}); this does not bear on the question within $\Gcl$. Since every element of $\Gcl$ satisfies \eqref{s5:eq:26} at every two-site placement, membership in $\Acl_1\setminus\Acl_2$ would have to be decided by values at three or more points.

\subsection{The Crofton-type preflat and the arithmetic estimates}\label{s6:crofton}

The conditions of \cref{def:liouville} make sense, unchanged, for every real function on placed rational tensors. We apply them to the Crofton-type functional $\mathrm{Cr}$ of \cref{appD:laws}, the integrated logarithmic rank of \cite[\S2]{OAI-ATG}: $\mathrm{Cr}(T;y)$ is the integral, over the lines of the plane with the motion-invariant measure, of the logarithm of the rank of the flattening of $T$ that separates the legs on the two sides of the line. It is a preflat, homogeneous and invariant under motions, but it violates (add); so it is neither a flat nor an element of $\Gcl$.

\begin{proposition}[The Crofton-type preflat and the Liouville-type estimates]\label{s6:prop:crofton}
The Crofton-type preflat $\mathrm{Cr}$ has the following properties.
\begin{enumerate}[label=\textup{(\alph*)}]
\item \textup{(One modulus.)} Let $y$ be a placement, $X$ a nonzero integral tensor on its legs, $m\ge1$, $M\ge2$ an integer and $Y\equiv X^{\otimes m}\pmod M$ integral. If $\lambda=m\log\|X\|_2/\log M<1$, then $Y\ne0$ and
\[
\mathrm{Cr}\placed Yy\ \ge\ m\,\mathrm{Cr}\placed Xy+\mw(y)\log(1-\lambda).
\]
\item Consequently $\mathrm{Cr}$ satisfies the condition of $\Acl_1$ when $|P|=1$, even with $\|X\|_2$ in place of $\|X\|_1$, and also when one tensor $Y_m$ is congruent to $X^{\otimes m}$ modulo a composite modulus $\prod_{p\in P}p^{b_{p,m}}$. For every finite $P$ its hypotheses imply $\limsup_m\frac1m\max_{p\in P}b_{p,m}\log p\le\log\|X\|_2$, so that the conclusion of $\Acl_1$ holds with the constant $|P|$. The functional $\mathrm{Cr}$ satisfies the condition of $\Acl_2$ for every prime, with $u\ge\delta$, and the condition of $\Acl_1$ at every placement with two sites.
\item \textup{(Several primes.)} The functional $\mathrm{Cr}$ satisfies neither the condition of $\Acl_1$ nor that of $\Acl_{\mathrm{Alp}}$. For instance, at the equilateral triangle of side $1$, with the tensors $S,T$ of \cref{appD:laws} for $n=10$, the tensor $X=3^8S+2^8T$ has $\|X\|_1=68170$, and for $P=\{2,3\}$ there are $s<\mathrm{Cr}(X)$ and, for all large $m$, integral $Y_{p,m}\equiv X^{\otimes m}\pmod{p^{8\lceil4m/5\rceil}}$ with $\mathrm{Cr}(Y_{p,m})\le ms$, although $\frac1m\sum_pb_{p,m}\log p\to\frac{32}5\log6>\log68170$. For $\Acl_{\mathrm{Alp}}$ the same construction works for some $\vartheta>0$ and every $C$.
\item For $|P|=2$ the constant $2$ in \textup{(b)} cannot be lowered.
\item The functional $\mathrm{Cr}$ is not jointly convex in the placement, not even in one leg, and it violates each of the weakened sum laws of \cref{s3:prop:weaksum}.
\end{enumerate}
\end{proposition}

The proofs are in \cref{appD:arith}. Part (a) is proved line by line: on each line a nonzero minor of maximal order of the flattening of $X^{\otimes m}$ is divisible by a power of $M$ and bounded by Hadamard's inequality, as in \eqref{s5:eq:matrix}, and integration over the lines gives (a). This is the method of \cite[\S2]{OAI-ATG}, which bounds cut ranks in this way for products of shared indices, applied to a general integral tensor $X^{\otimes m}$ and an arbitrary modulus. It is not a consequence of the preflat laws, and we do not know whether every preflat, or every flat, satisfies (a) or its consequences (b).

The difference between (b) and (c) lies in how precisions at different primes are combined. With one prime power modulus and one approximant $Y$, (a) applies. With one composite modulus $M=\prod_pp^{b_p}$ and one common approximant, the divisibility of minors holds for composite moduli, so (a) applies again and bounds $\sum_pb_p\log p=\log M$. In $\Acl_1$ and $\Acl_{\mathrm{Alp}}$, however, each prime $p$ has its own approximant $Y_p$ of low value, and the precisions are summed. On a line $\ell$ the minor argument then gives only $\sum_p\beta_p(1-t_{p,\ell})\le\log\|X\|_2$, with $\beta_p=b_p\log p/m$ and $t_{p,\ell}$ the ratio of the ranks of $Y_p$ and $X^{\otimes m}$ across $\ell$, while the hypothesis on $Y_p$ is only an average over the lines. If $Y_p$ loses rank on one set of lines and $Y_q$ on another, each line sees one ratio close to $1$, and $\sum_p\beta_p$ can approach $2\log\|X\|_2$; part (c) shows that this happens. The Chinese remainder theorem does produce from the $Y_p$ a single tensor $Z=\sum_pe_pY_p$ congruent to $X^{\otimes m}$ modulo $\prod_pp^{b_p}$, which would return us to the composite case. But congruence says nothing about the value of $Z$; to bound it by the values of the $Y_p$ one needs a sum law.

\begin{lemma}[The Chinese remainder step]\label{s6:lem:crt}
Let $F$ be a real function on placed rational tensors, invariant under nonzero rational scalars, and $y$ a placement with $\mw(y)>0$ at which $R(T)=\exp(F\placed Ty/\mw(y))$, $R(0)=0$, satisfies $R(T+U)\le R(T)+R(U)$ for tensors of the same format; for instance $F\in\Gcl$, by \textup{(G4)}, or $F$ a flat, by \cref{s3:thm:flatchar}. Suppose that $X$, $P$, $s$ and $Y_{p,m}$ satisfy the hypotheses of $\Acl_1$ at $y$, and let $e_p$ be positive integers with $e_p\equiv1\pmod{p^{b_{p,m}}}$ and $e_p\equiv0\pmod{p'^{b_{p',m}}}$ for $p'\ne p$. Then $Z_m=\sum_pe_pY_{p,m}\equiv X^{\otimes m}\pmod{\prod_pp^{b_{p,m}}}$ and $R(Z_m)\le|P|\,e^{ms/\mw(y)}$. Hence, at $y$, the condition of $\Acl_1$ for $(X,P)$ is equivalent to its form with one tensor congruent modulo $\prod_{p\in P}p^{b_{p,m}}$.
\end{lemma}

For $\mathrm{Cr}$, the one-modulus form holds by (b) and the condition of $\Acl_1$ fails by (c); so for $\Acl_1$ the failure of $\mathrm{Cr}$ lies exactly in this step. In the example of (c), $Z_m$ is $X^{\otimes m}$ with its blocks rescaled, and adding the $Y_{p,m}$ restores the ranks that each of them had lost, by the same mechanism as the failure of (add). The bound of the lemma is a sum bound with a loss independent of $m$; any loss $e^{o(m)}$ would do, and such bounds, imposed on all tensors at $y$, are equivalent to (add) (\cref{s3:prop:weaksum}). Whether the particular families of approximants that arise in the two proofs need less is not known.

Consequently the multi-prime estimate does not follow from the preflat laws alone, even together with homogeneity, invariance under motions and the mean-width law. Since $\mathrm{Cr}$ is not a flat, it is not a counterexample to Question~L (\cref{prob:central}), nor evidence that the sum law is necessary (item (iii) of \cref{s6:fixed}). For flats the line-by-line argument behind (a) is not available, since their values are not integrals of flattening ranks.

\phantomsection\label{s6:organisation}

%% file: sections/s7_square.tex
\section{A square, four legs, and one coefficient}\label{sec:square}

This section answers the small question of the introduction. Adapting the copying argument of \cite[Prop.~5.2]{OAI-EUC}, we prove that every preflat, in particular every flat, modular or not, homogeneous or not, satisfies $F(T_C)=4\log|Q|$ whenever all entries of the rational matrix $C$ are nonzero (\cref{thm:copy}); the congruence modulo~$2$ plays no role. The theorem does not settle the square test problem (\cref{prob:square}), which concerns integral tensors congruent to two diagonal EPR pairs modulo~$2$ with even nonzero entries outside their support; its relation to Questions~L and~M is the subject of \cref{sec:force}.

Throughout, $F$ is a preflat (\cref{def:preflat}); modularity (\cref{def:modular}), the sum law and homogeneity are assumed only where stated. Modularity is used only in \cref{s7:sec:exact} and in the last sentence of \cref{s7:rem:twopoint}, and the sum law only for the upper bound on $F(W_Q)$ in \cref{s7:rem:twopoint}.

\subsection{The square and the tensors \texorpdfstring{$T_C$}{T\_C}}\label{s7:sec:defs}

Let $Q$ be a finite set with $|Q|\ge 2$. On four legs $a,a',b,b'$, each with alphabet $Q$, put
\[
  \Xsq{Q}=\EPR_Q(a,a')\otimes\EPR_Q(b,b'),\qquad
  \Xsq{Q}(x_a,x_{a'},x_b,x_{b'})=\begin{cases}1,& x_a=x_{a'}\text{ and }x_b=x_{b'},\\ 0,&\text{otherwise},\end{cases}
\]
the tensor product of two EPR pairs (\cref{def:EPR}). More generally
$\Xsq{M_1,M_2}=\EPR_{M_1}(a,a')\otimes\EPR_{M_2}(b,b')$, so that $\Xsq{Q}=\Xsq{|Q|,|Q|}$.

\begin{definition}[Square placement]\label{def:square}
The \emph{square placement} is the map $\ysq\colon\{a,a',b,b'\}\to\R^2$,
\[
  \ysq(a)=(-1,0),\quad \ysq(a')=(1,0),\quad \ysq(b)=(0,-1),\quad \ysq(b')=(0,1).
\]
The pairs $\{a,a'\}$ and $\{b,b'\}$ are the diagonals, of length~$2$. The four pairs $\{a,b\},\{a,b'\},
\{a',b\},\{a',b'\}$ are the edges, of length $\sqrt2$. Every leg is at distance~$1$ from the origin.
In this section the placement is always $\ysq$, and we write $F(T)$ for $F\placed{T}{\ysq}$.
\end{definition}

This is the placement of Alp\"oge's square lemma (\cref{s5:prop:square}); the correspondence of leg names is in
\cref{app:dictionary}.

\input{figures/fig_square}

\begin{definition}[The tensors $T_C$ and $T_\kappa$]\label{def:Tkappa}
Let $C=(c_{ij})_{i,j\in Q}$ be a $Q\times Q$ matrix with entries in~$\Q$. The tensor $T_C$ on the legs
$a,a',b,b'$, all with alphabet~$Q$, is
\[
  T_C=\sum_{i,j\in Q}c_{ij}\,e_i(a)\otimes e_i(a')\otimes e_j(b)\otimes e_j(b'),\qquad
  T_C(x_a,x_{a'},x_b,x_{b'})=\begin{cases}c_{x_ax_b},& x_a=x_{a'}\text{ and }x_b=x_{b'},\\0,&\text{otherwise}.\end{cases}
\]
For $\kappa\in\Q$ put $C_\kappa=\left(\begin{smallmatrix}\kappa&1\\1&1\end{smallmatrix}\right)$, with $\kappa$ at
the position $(0,0)$, and $\Tk{\kappa}=T_{C_\kappa}$.
\end{definition}

The legs $a,a'$ both carry the row index of~$C$ and the legs $b,b'$ both carry the column index, so $T_C$ is $C$
written along the two diagonals (\cref{fig:square}); the auxiliary EPR pair of \cref{thm:B} lies on the edge from $a'$ to $b'$. The leg-wise product satisfies $T_C\otimes T_{C'}=T_{C\otimes
C'}$; in particular $\Tk{\kappa}^{\otimes n}=T_C$ with $C=C_\kappa^{\otimes n}$. We write $v_2$ for the $2$-adic
valuation on $\Q^\times$.

\begin{example}[Special values of $\kappa$]\label{s7:ex:Tkappa}
For $\kappa=1$, $\Tk{1}=\Xsq{2}$; in general $\Tk{\kappa}=\Xsq{2}+(\kappa-1)e_{0000}$, so
that $\Tk3=\Xsq{2}+2e_{0000}$. For $\kappa=-1$, exchanging the two basis vectors on every leg gives the CZ tensor
\[
  T_{\mathrm{CZ}}=\sum_{x,y\in\{0,1\}}(-1)^{xy}\,e_x(a)\otimes e_x(a')\otimes e_y(b)\otimes e_y(b'),
\]
named after the controlled-$Z$ gate. Such permutations are restrictions in both directions, so
$F(T_{\mathrm{CZ}})=F(\Tk{-1})$.
\end{example}

\begin{lemma}[The CZ tensor and the linear cluster state]\label{s7:lem:cluster}
Let $$|P_4\rangle=\sum_{s\in\{0,1\}^4}(-1)^{s_{a'}s_a+s_as_b+s_bs_{b'}}e_{s}$$ be the four-qubit linear cluster
state, the graph state of the path $a'\!-\!a\!-\!b\!-\!b'$, and let
$H=\left(\begin{smallmatrix}1&1\\1&-1\end{smallmatrix}\right)$. Then
\begin{equation}\label{s7:eq:cluster}
  (\mathrm{id}_a\otimes H_{a'}\otimes\mathrm{id}_b\otimes H_{b'})\,|P_4\rangle=4\,T_{\mathrm{CZ}} .
\end{equation}
Hence $|P_4\rangle$ and $T_{\mathrm{CZ}}$ are restrictions of each other, and $F(|P_4\rangle)=F(T_{\mathrm{CZ}})$.
\end{lemma}

\begin{proof}
Apply $H$ at $a'$: $\sum_{t}H_{st}(-1)^{ts_a}=\sum_t(-1)^{t(s+s_a)}=2\,[s=s_a]$, and likewise at~$b'$. Since
$H^2=2\cdot\mathrm{id}$, applying $H$ again recovers $|P_4\rangle$ up to a nonzero scalar.
\end{proof}

\begin{lemma}[Normal form by scaling]\label{s7:lem:normal}
Let $C$ be a $2\times2$ rational matrix with nonzero entries, and put $\kappa=c_{00}c_{11}/(c_{01}c_{10})$.
Then $F(T_C)=F(\Tk{\kappa})$.
\end{lemma}

\begin{proof}
Scaling $e_i$ on leg $a'$ by $\lambda_i$ and $e_j$ on leg $b'$ by $\mu_j$ multiplies $c_{ij}$ by $\lambda_i\mu_j$.
With $\lambda_0=1/c_{01}$, $\lambda_1=1/c_{11}$, $\mu_0=c_{11}/c_{10}$, $\mu_1=1$ the result is $C_\kappa$. Invertible
diagonal maps on single legs are restrictions in both directions.
\end{proof}

\subsection{What every preflat knows at the square}\label{s7:sec:toolkit}

Besides the laws of \cref{def:preflat} we use the following facts. Here $S,T$ are tensors on the same legs and $y$ is a placement.
\begin{enumerate}[label=(T\arabic*)]
\item\label{s7:F:mono} If $S\restr T$ and $S\ne0$, then $F\placed{S}{y}\le F\placed{T}{y}$; the alphabets may
  differ (the law (mono)).
\item\label{s7:F:mul} $F\placed{S\otimes T}{y}=F\placed{S}{y}+F\placed{T}{y}$ for $S,T\ne0$ (the law (mul)).
  Hence $F\placed{T^{\otimes n}}{y}=nF\placed{T}{y}$, and $F\placed{\lambda T}{y}=F\placed{T}{y}$ for
  $\lambda\in\Q^\times$.
\item\label{s7:F:pairs} For a tensor product of EPR pairs $\EPR_{d_e}(u_e,v_e)$ along pairwise disjoint pairs
  of legs, $F=\sum_e|y(u_e)-y(v_e)|\log d_e$. In particular $F(\Xsq{M_1,M_2})=2\log M_1+2\log M_2$ and
  $F(\EPR_r(a',b'))=\sqrt2\log r$.
\item\label{s7:F:move} \emph{Moving legs.} If every nonzero entry of $T$ has its $v$-th index in a set
  $A_v\subseteq X_v$, then $F\placed{T}{y'}\le F\placed{T}{y}+\sum_v|y_v-y'_v|\log|A_v|$. If all legs sit at one point, $F=0$ (the law (const)).
\item\label{s7:F:degen} If $S\degen T$ (\cref{def:degeneration}) and $S\ne0$, then
  $F\placed{S}{y}\le F\placed{T}{y}$.
\end{enumerate}
These facts hold for every preflat. (T3): a tensor on two disjoint sets of legs is the leg-wise product of the two factors, each padded by trivial legs, which do not change values by (push); so (mul) reduces (T3) to a single pair, which is \cref{s3:thm:twopoint} if its two points differ and has value $0$ by (const) if they coincide. (T4): $T$ at $y'$ is obtained from $T\otimes\bigotimes_v\EPR_{A_v}(v^\circ,v')$, with $v$ and $v^\circ$ at $y_v$ and $v'$ at $y'_v$, by contracting at each point $y_v$ the letter of $v$ with that of $v^\circ$ (the entries of $T$ vanish outside $\prod_vA_v$); this is a regrouping (push) followed by a restriction (mono), so (mul), (push) and (T3) give the bound; with all legs at one point, (const) gives $F=0$. (T5) is \cref{s3:thm:flatchar}(a), proved through a restriction $S^{\otimes n}\restr\unit{Dn+1}\otimes T^{\otimes n}$, where $D$ is the degree of the degeneration; the unit factor costs only $O(\log n)$, since $\unit k\restr\unit2^{\otimes\lceil\log_2k\rceil}$, so the mean-width law is not needed for (T5). For flats, (T3)--(T5) are also theorems of Alp\"oge's development, whose proof of (T5) passes through (add) (\cref{app:dictionary}). None of these facts uses invariance of $F$ under rotations or reflections of the plane.

\subsection{The copying theorem}\label{s7:sec:copy}\label{s7:sec:transfer}

\begin{theorem}[Value of two diagonal EPR pairs]\label{thm:value-X}
For every preflat $F$ and every finite set $Q\neq\emptyset$, $F(\Xsq{Q})=4\log|Q|$.
\end{theorem}
\begin{proof}
By~\ref{s7:F:pairs}, $F(\Xsq{Q})=|a-a'|\log|Q|+|b-b'|\log|Q|=4\log|Q|$.
\end{proof}

\begin{theorem}[Upper bound at the square]\label{thm:upper4}
For every preflat $F$ and every rational tensor $T$ on $a,a',b,b'$ whose four alphabets all equal $Q$,
$F(T)\le 4\log|Q|$.
\end{theorem}
\begin{proof}
Start with all four legs at the origin, where $F=0$, and move each leg to its position in $\ysq$, at
distance~$1$, using~\ref{s7:F:move} with $A_v=Q$. The cost is at most $4\log|Q|$.
\end{proof}

\noindent Thus $4\log 2$ is the largest value of a tensor with alphabet $\{0,1\}$ on each leg at the square, and
$\Xsq{2}$ attains it.

\begin{theorem}[The values of $T_C$]\label{thm:copy}
Let $Q$ be a nonempty finite set and $C$ a $Q\times Q$ matrix with entries in~$\Q$, all of them nonzero. Then
$F(T_C)=4\log|Q|$ for every preflat $F$, in particular for every flat, modular or not, homogeneous or not. Hence
$F(\Tk{\kappa})=4\log2$ for every $\kappa\in\Q^\times$, $F(T_{\mathrm{CZ}})=F(|P_4\rangle)=4\log2$, and
$F(T_{H_n})=4n\log2$ for the Walsh--Hadamard matrices $H_n(x,y)=(-1)^{x\cdot y}$ on $\{0,1\}^n$, $n\ge1$.
\end{theorem}

The proof adapts the copying argument of \cite[Prop.~5.2]{OAI-EUC}. There it proves an inequality for the prices
of \EUC: a basis label shared by several sites can be copied to a further site at a price bounded by the growth of
the perimeter. That inequality is not a law of flats, but its proof
consists of restrictions, one degeneration and the value of wires, and this construction is what we use. We apply
it, in the case of two sites, on both diagonals at once, with the centre of the square as the new site, and we
remove the weights $c_{hk}$ at the centre.

\begin{proof}
The upper bound is \cref{thm:upper4}. For the lower bound identify $Q$ with $\{0,\dots,n\}$, where $n=|Q|-1$, and
put $L=4n+1$. Since the matrix $(\ell^j)_{0\le\ell,j\le 4n}$ is an invertible Vandermonde matrix, there are
$\omega_0,\dots,\omega_{4n}\in\Q$ with
\[
  \textstyle\sum_{\ell=0}^{4n}\omega_\ell\,\ell^{\,j}=[\,j=2n\,]\qquad(0\le j\le 4n).
\]
Add a fifth leg $O$ placed at the origin, which is at distance~$1$ from each vertex of~$\ysq$.

\emph{The source.} Let $S$ be the tensor on $a,a',b,b',O$ with alphabets $Q\times[L]$ at the four vertices and
$[L]\times[L]$ at~$O$,
\[
  S=\sum_{h,k\in Q}\ \sum_{\ell,m\in[L]}c_{hk}\;e_{(h,\ell)}(a)\otimes e_{(h,\ell)}(a')\otimes e_{(k,m)}(b)\otimes
  e_{(k,m)}(b')\otimes e_{(\ell,m)}(O).
\]
It is a restriction of $T_C\otimes\EPR_L(O,a)\otimes\EPR_L(O,a')\otimes\EPR_L(O,b)\otimes\EPR_L(O,b')$, where $T_C$
carries a trivial leg at~$O$: at $O$ keep only the terms in which the two wires to $a,a'$ carry the same label and
the two wires to $b,b'$ carry the same label. Each wire has length~$1$. By (mono), (mul), (push) and the wire law,
$F(S)\le F(T_C)+4\log L$.

\emph{The degeneration.} Define maps on single legs, polynomial in a parameter~$\varepsilon$, by
\begin{align*}
  a&:\ e_{(h,\ell)}\mapsto \textstyle\sum_{v\in Q}\omega_\ell\,\ell^{\,n-h+v}\,\varepsilon^{2hv}\,e_{(h,v)}, &
  a'&:\ e_{(h,\ell)}\mapsto \textstyle\sum_{v\in Q}\ell^{\,n-v}\,\varepsilon^{3n^2-h^2-2hv}\,e_{(h,v)},\\
  O&:\ e_{(\ell,m)}\mapsto \textstyle\sum_{g,g'\in Q}c_{gg'}^{-1}\,\ell^{\,g}m^{g'}\varepsilon^{g^2+g'^2},
\end{align*}
and at $b,b'$ the maps of $a,a'$ with $(k,m)$ in place of $(h,\ell)$. All exponents are natural numbers, since
$h,v\le n$. The map at $O$ goes to a one-letter alphabet. Apply these maps to $S$. The output has a nonzero entry
only at $(h,v_1),(h,v_2),(k,u_1),(k,u_2)$, with coefficient
\[
  \sum_{g,g'}c_{hk}c_{gg'}^{-1}\Bigl(\sum_\ell \omega_\ell\,\ell^{\,2n+g-h+v_1-v_2}\Bigr)
  \Bigl(\sum_m \omega_m\,m^{2n+g'-k+u_1-u_2}\Bigr)\varepsilon^{E},
\]
where $E=6n^2+2hv_1-h^2-2hv_2+g^2+2ku_1-k^2-2ku_2+g'^2$. The exponents of $\ell$ and $m$ lie between $0$ and
$4n$, so the inner sums vanish unless $g=h+v_2-v_1$ and $g'=k+u_2-u_1$. On these terms
$E=6n^2+(g-h)^2+(g'-k)^2$, because $g^2-h^2-2h(g-h)=(g-h)^2$. Hence every coefficient of $\varepsilon^i$ with
$i<6n^2$ vanishes. The coefficient of $\varepsilon^{6n^2}$ comes from $g=h$ and $g'=k$, which forces $v_1=v_2$ and
$u_1=u_2$, and it equals $c_{hk}c_{hk}^{-1}=1$. Hence the coefficient of $\varepsilon^{6n^2}$ is
$\EPR_{Q\times Q}(a,a')\otimes\EPR_{Q\times Q}(b,b')$ with a trivial leg at~$O$, and this tensor is a degeneration
of~$S$ (\cref{def:degeneration}). Here we used that every entry of $C$ is nonzero.

\emph{The values.} The output has value $2\cdot2\log|Q|^2=8\log|Q|$ by (push) and~\ref{s7:F:pairs}. By~\ref{s7:F:degen},
\[
  8\log|Q|\ \le\ F(S)\ \le\ F(T_C)+4\log(4|Q|-3).
\]
Apply this to $T_C^{\otimes r}=T_{C^{\otimes r}}$, whose matrix has $|Q|^r$ rows and nonzero entries. By~\ref{s7:F:mul},
$8r\log|Q|\le rF(T_C)+4\log(4|Q|^r)$. Divide by $r$ and let $r\to\infty$. The special cases follow, with \cref{s7:lem:cluster} for $|P_4\rangle$.
\end{proof}

The proof uses (mono), (mul), (push), the wire law, and~\ref{s7:F:degen} in the form valid for preflats. It does not use the sum law, homogeneity, the mean-width law, rotation invariance or
modularity. The fifth site~$O$ is the reason the bound $2\sqrt2\log|Q|$ of \cref{s7:rem:twopoint} below is passed:
the four wires to $O$ are paid for in the source, at $4\log L=4\log(4|Q|-3)$; the output recovers $8\log|Q|$, so the
net gain is $4\log|Q|$ up to the constant $4\log4$, which tensor powers make negligible. In \cite{OAI-EUC} the label
is copied in separate steps with Laurent monomials in $\varepsilon$; here the two copying
steps and the contraction at $O$ form a single degeneration, and the exponents are shifted to make the maps
polynomial.

\begin{remark}[Relation to the prices of \EUC]\label{s7:rem:fourier}
For the functional $H$ constructed in \cite[Thm.~1.1]{OAI-EUC} and for the character table $M=F_G$ of a finite abelian group
$G$, the tensor $T_M$ is the tensor $C_M$ of the unrefereed preprint \cite[\S2]{OAI-FFT} (version of 24 November
2026). Its price on a rectangle with like labels on the sides is computed in \cite[Thm.~2.2]{OAI-FFT}, and on
four sites $A,B,A',B'$ in convex position \cite[Remark~2.5]{OAI-FFT} gives it as
$\tfrac12\log|G|\,(|A-A'|+|B-B'|+d_1+d_2)$, with $d_1,d_2$ the diagonals of the hull, including the case in which
like labels sit on the diagonals; this case uses the copying inequality \cite[Prop.~5.2]{OAI-EUC}. At $\ysq$ this is
$4\log|G|$. Thus for that one functional, and for $G=\Z/2$ and $(\Z/2)^n$, the values $H(T_{\mathrm{CZ}})=4\log2$ and
$H(T_{H_n})=4n\log2$ are in \cite{OAI-FFT}. \Cref{thm:copy} concerns every preflat and every rational $C$ without
zero entries.
\end{remark}

\begin{corollary}[Transfer to $\Gcl_{\mathrm{R2}}$ and $\Gcl_{\mathrm{EUC}}$]\label{s7:cor:transfer}
By \cref{s3:prop:preflat}(b),(c), every $G\in\Gcl_{\mathrm{R2}}$, and every spectral-space structure $G$ on the
plane over~$\Q$ (in particular every $G\in\Gcl_{\mathrm{EUC}}$), is a preflat after setting $G(0):=0$, that is,
satisfies (zero), (mono), (mul), (push) and the wire law $d_G=\mathrm{dist}$. Hence, writing
$G(T)=G\placed{T}{\ysq}$, $G(T)\le4\log|Q|$ for every nonzero rational $T$ with alphabet $Q$ on all four legs, and
$G(T_C)=4\log|Q|$ for every rational $Q\times Q$ matrix $C$ without zero entries. In particular
$G(\Xsq{Q})=4\log|Q|$ and $G(\Tk{\kappa})=4\log2$ for every $\kappa\in\Q^\times$.
\end{corollary}
\begin{proof}
This is \cref{s3:rem:transfer} applied to \cref{thm:upper4,thm:copy}. With the convention fixed in the definition of $\Gcl_{\mathrm{EUC}}$ (natural logarithms),
all classes give $\EPR_d$ between $p$ and $q$ the value $|p-q|\log d$, so no rescaling enters.
\end{proof}

\subsection{The exact form for modular flats}\label{s7:sec:exact}

Alp\"oge's square lemma (\cref{s5:prop:square}) has an error term and a size condition. For modular flats tensor powers remove both, and the conclusion extends to the whole congruence class of $\Xsq Q$.

\begin{theorem}[Exact form of the square lemma]\label{thm:exact}
Let $Q$ be finite with $|Q|\ge2$ and let $F$ be a modular flat. Let $U$ be an integral tensor with alphabet $Q$ on
all four legs and $U\equiv\Xsq{Q}\pmod 2$, i.e.\ $U=\Xsq{Q}-2Z$ for an integral tensor $Z$. Then
$F(U)=4\log|Q|$.
\end{theorem}
\begin{proof}
The upper bound is \cref{thm:upper4}. For the lower bound let $l\ge1$. The power $U^{\otimes l}$ is an integer
tensor, and $U^{\otimes l}\equiv\Xsq{Q}^{\otimes l}=\Xsq{Q^l}\pmod 2$, since products of integers congruent
modulo~$2$ are congruent. Put $D=\tfrac12U^{\otimes l}$ and $Z'=\tfrac12(\Xsq{Q^l}-U^{\otimes l})$. Then $Z'$ is an
integral tensor and $\tfrac12\Xsq{Q^l}-D-Z'=0$ exactly. With $M=1+\sum_z|U(z)|$ we have $|D|\le M^l=(|Q|^l)^{K}$
for $K=\log_{|Q|}M$, independent of~$l$. Given $\varepsilon>0$, choose $l$ with $|Q|^l\ge q_0(K,\varepsilon)$.
The square lemma gives $(4-\varepsilon)\,l\log|Q|\le F(D)=F(U^{\otimes l})=l\,F(U)$ by~\ref{s7:F:mul}. Divide
by~$l$ and let $\varepsilon\to0$.
\end{proof}

\noindent A statement of the same shape for a supremum is the last sentence of the theorem ``Modular
approximation of shared labels'' of \cite{OAI-ATG}, assuming that a modular spectral $k$-flat exists;
\cref{thm:exact} concerns each modular flat separately. It does not transfer to the other classes: modularity is
defined only for flats, and no other functional here is known to be modular.

\begin{corollary}[Coefficient matrices with odd entries]\label{s7:cor:odd}
Let $F$ be a modular flat.
\begin{enumerate}[label=(\alph*)]
\item If $C$ is a $Q\times Q$ integral matrix with all entries odd and $|Q|\ge2$, then $F(T_C)=4\log|Q|$.
\item $F(T_{\mathrm{CZ}})=4\log2$, and $F(T_{H_n})=4n\log 2$ for the Walsh--Hadamard matrices $H_n$, $n\ge1$.
\item If $v_2(\kappa)=0$, i.e.\ $\kappa=r/s$ with $r,s$ odd integers, then $F(\Tk{\kappa})=4\log2$.
\end{enumerate}
\end{corollary}
\begin{proof}
(a) $T_C-\Xsq{Q}$ has even entries; apply \cref{thm:exact}. (b) is (a) for $\pm1$ matrices. (c)
$sC_\kappa=\left(\begin{smallmatrix}r&s\\s&s\end{smallmatrix}\right)$ has odd entries; apply (a) and
$F(s\Tk{\kappa})=F(\Tk{\kappa})$.
\end{proof}

\Cref{thm:copy} contains \cref{s7:cor:odd} without the modular hypothesis, and it also covers $\Tk{2}$ and $\Tk{1/2}$. If $v_2(\kappa)\ne0$, no scaling as in \cref{s7:lem:normal} makes $\Tk{\kappa}$ congruent to $\Xsq{2}$
modulo~$2$, because the cross-ratio $c_{00}c_{11}/(c_{01}c_{10})$ is invariant under such scalings. What matters is $\supp(T_C)$, not its class modulo~$2$.

\subsection{The square test problem}\label{s7:sec:problem}

Let $\mathfrak C$ be one of the classes $\Flat$, $\Gcl_{\mathrm{Alp}}=\Flathom$, $\Gcl_{\mathrm{R2}}$ or
$\Gcl_{\mathrm{EUC}}$ (\cref{def:flat,def:geomfunctional}).

\begin{problem}[The square test problem]\label{prob:square}
Is it true that for every $F\in\mathfrak C$, every finite $Q$ with $|Q|\ge2$, and every integral tensor
$U\equiv\Xsq{Q}\pmod2$ with alphabet $Q$ on all four legs,
\[
  F\placed{U}{\ysq}=4\log|Q| \ ?
\]
\end{problem}

Every such $U$ can be written as $U=T_C+2R$, where $C$ is a $Q\times Q$ matrix with odd integer entries (the entries
of $U$ on $\supp(\Xsq{Q})$) and $R$ is an integral tensor vanishing on that support. If $R=0$, the answer is
yes for all four classes, by \cref{thm:copy,s7:cor:transfer}; in particular $F(\Tk{\kappa})=4\log 2$ for every flat
and every $\kappa\ne0$, which answers the small question of the introduction. Whether the answer is yes for every
$U$ with $R\ne0$ is open for each of the four classes, and also for the larger class $\PreFlat$. It is yes for modular flats (\cref{thm:exact}), and some
tensors with $R\ne0$ are settled by degenerations (\cref{s8:converses}(b)). A negative answer would need a flat that
distinguishes such a $U$ from $\Xsq{Q}$; by \cref{thm:copy}, it could not do so through the entries of $U$ on $\supp(\Xsq{Q})$ alone. If $C$ has a zero entry, for instance $\kappa=0$, the weights
$c_{gg'}^{-1}$ in the proof of \cref{thm:copy} are not defined, and we do not know $F(\Tk0)$. If $U$ has nonzero entries outside $\supp(\Xsq{Q})$, the two ends of a diagonal need not carry the same label, and the copying step has nothing to copy. The following example shows what the known methods give when $R\ne0$.

\begin{remark}[The two-point bound and the tensor $W_Q$]\label{s7:rem:twopoint}
Let $U$ have alphabet $Q$ on every leg and suppose its flattening with rows indexed by $(x_a,x_b)$ and columns by
$(x_{a'},x_{b'})$ is invertible, as it is whenever $U\equiv\Xsq{Q}\pmod 2$. Move $a'$ and $b'$ to a common far point
$c$. There the inverse flattening is a map on the merged leg $\{a',b'\}$ that turns $U$ into $\Xsq{Q}$ with $a',b'$
at~$c$, so by \ref{s7:F:pairs} and~\ref{s7:F:move}
$F(U)\ge(|a-c|+|b-c|-|a'-c|-|b'-c|)\log|Q|$. As $c\to\infty$ along $(1,1)/\sqrt2$ this gives
$F(U)\ge2\sqrt2\log|Q|$ for every preflat. This is the limit of the method: $\EPR_Q(a,b')\otimes\EPR_Q(b,a')$ also has an invertible
flattening, and its value is exactly $2\sqrt2\log|Q|$.

Let $W_Q=\EPR_Q(a,b)\otimes\EPR_Q(a',b')+\EPR_Q(a,b')\otimes\EPR_Q(a',b)$ be the sum of the two edge-pair tensors.
Every flattening rank of $W_Q$ is at least that of $\Xsq{Q}$, but for a flat the law (add), \ref{s7:F:pairs} and
\cref{thm:upper4} for $\unit2$ give $F(W_Q)\le2\sqrt2\log|Q|+4\log2$, which is less than $4\log|Q|$ for $|Q|\ge11$.
For $|Q|=2$, exchanging $0\leftrightarrow1$ on $a'$ and $b'$ turns $W_2$ into the integral tensor
$W_2'=\Xsq2+2e_{0101}+2e_{1010}$, which is congruent to $\Xsq2$ modulo~$2$ and has nonzero entries outside $\supp(\Xsq2)$; it has the same value as $W_2$, whereas $W_2$ itself is not congruent to $\Xsq2$. Hence modular flats give $W_2$ the value
$4\log2$ (\cref{thm:exact}), \cref{thm:copy} does not apply, and for general flats only
$2\sqrt2\log2\le F(W_2)\le4\log2$ is known.
\end{remark}

\Cref{fig:bounds} summarises the known values: the tensors $T_C$ without zero entries have the value $4\log2$ under every preflat, whether or not the entries are odd (black dot, \cref{thm:copy}); for $W_2'$ and the other integral tensors congruent to $\Xsq2$ with entries outside its support, the value is $4\log2$ for modular flats (white dot, \cref{thm:exact}), and for general preflats and flats only the interval $[2\sqrt2\log2,4\log2]$ is known.

\input{figures/fig_bounds}

\subsection{Beyond the copying theorem}\label{s8:rate-known}\label{s8:obstructions}

\emph{Exact extraction at the four vertices.} \Cref{thm:copy} is proved with a fifth site at the centre and auxiliary wires. Extraction at the four legs alone is measured by the \emph{extraction rate}: with $\unit J$ the unit tensor on the four legs,
\[
r(\kappa)=\lim_{\eta\to0^+}\ \sup\Bigl\{\tfrac1n\log_2(M_1M_2)\ :\ n\ge1,\ 1\le J\le2^{\eta n},\
\Xsq{M_1,M_2}\restr\unit J\otimes\Tk{\kappa}^{\otimes n}\Bigr\},
\]
with restriction over $\Q$; the supremum decreases with $\eta$, so the limit exists. It is a property of tensors
alone. We have $r(\kappa)\le2$, $F(\Tk\kappa)\ge2r(\kappa)\log2$ for every flat, and $r(\kappa)=2$ if and only if
$\Xsq2\asym\Tk\kappa$ (\cref{s8:prop:rate}). Exact restrictions give $r(\kappa)\ge\tfrac13\log_220\approx1.441$ for
$\kappa\in\Q\setminus\{0,-1\}$ and $r(-1)\ge\tfrac14\log_244\approx1.365$ (\cref{thm:A,thm:cz4x11}), three copies are optimal for this kind of restriction (\cref{cor:three-copy}), and restrictions that do not merge basis vectors gain nothing (\cref{s8:nomerge}); no proof of
$r(\kappa)<2$ is known for any $\kappa\ne1$. \Cref{thm:copy} does not bound $r(\kappa)$, and a proof of
$r(\kappa)<2$ would need a spectral point $\psi$ on the four legs that is not of the form $R_{\ysq}$ for a flat; by \cref{s8:rem:copyspec}, $\psi$ also cannot be the restriction of a spectral point on five legs in which a fifth leg $O$ is a midpoint of both diagonals. Flattening ranks and the quantum functionals of \cite{CVZ-2018} are not such witnesses (directly or through such an extension), and if every spectral point on the four legs had such an extension, then $r(\kappa)=2$ for every $\kappa\ne0$. These results are in \cref{app:maps}.

\emph{Why the copying argument stops.} Two observations, proved with exact computations in \cref{app:sec:stops}, explain why the methods of this paper do
not decide $W_2'$. No degeneration within the format $2\times2\times2\times2$, even over $\overline{\Q}$, takes $W_2'$
to any $T_C$ (\cref{s8:rem:samefmt}), so a proof of \cref{prob:square} for $W_2'$ along the lines of \cref{thm:copy}
would need auxiliary sites or an asymptotic restriction. And the known spectral points of the four legs (flattening
ranks, quantum functionals, Strassen's upper support functionals) give every integral $U\equiv\Xsq Q\pmod 2$ at least
the value of $\Xsq Q$ (\cref{s8:rem:cone}); a counterexample to the exact form would have to be a flat that is not
modular and whose restriction to the square lies outside the cone they generate.

%% file: figures/fig_square.tex
\input{figures/style}
\begin{figure}[tbp]
\centering
\begin{tikzpicture}[fg,baseline=(current bounding box.center)]
  \begin{scope}[scale=1.45]
    \draw[fg ghost] (-1,0)--(0,-1)--(1,0)--(0,1)--cycle;
    \draw[fg aux] (1,0)--(0,1);
    \node[text=fgG,anchor=south west,align=left,inner sep=1pt] at (0.52,0.52) {auxiliary pair\\ of \cref{thm:B}};
    \draw[fg eprA] (-1,0)--(1,0);
    \draw[fg eprB] (0,-1)--(0,1);
    \node[text=fgG] at (-0.62,-0.62) {$\sqrt2$};
    \node[fgA,anchor=south,fill=white,inner sep=1pt] at (-0.55,0.05) {$2$};
    \node[fgB,anchor=west,fill=white,inner sep=1pt] at (0.06,-0.55) {$2$};
    \fill[fgG] (0,0) circle (0.9pt);
    \node[text=fgG,anchor=north east,inner sep=2pt] at (0,0) {$0$};
    \node[fg leg,label={[font=\small]left:$a=(-1,0)$}] at (-1,0) {};
    \node[fg leg,label={[font=\small]right:$a'=(1,0)$}] at (1,0) {};
    \node[fg leg,label={[font=\small]below:$b=(0,-1)$}] at (0,-1) {};
    \node[fg leg,label={[font=\small]above:$b'=(0,1)$}] at (0,1) {};
  \end{scope}
\end{tikzpicture}
\hspace{0.6cm}
\begin{tikzpicture}[fg,baseline=(current bounding box.center)]
  \node[anchor=west] at (0,1.3) {$C=(c_{ij})_{i,j\in Q}$};
  \node[anchor=west,fgA] at (0,0.75) {row index $i$: shared by the legs $a,a'$};
  \node[anchor=west,fgB] at (0,0.3) {column index $j$: shared by the legs $b,b'$};
  \node[anchor=west] at (0,-0.45) {$\displaystyle T_C=\sum_{i,j\in Q} c_{ij}\,
     {\color{fgA}e_i(a)\otimes e_i(a')}\otimes{\color{fgB}e_j(b)\otimes e_j(b')}$};
  \node[anchor=west] at (0,-1.35) {$C=\begin{pmatrix}1&1\\1&1\end{pmatrix}\colon\ T_C=\Xsq{2}$,
     \qquad $C=\begin{pmatrix}\kappa&1\\1&1\end{pmatrix}\colon\ T_C=\Tk{\kappa}$};
\end{tikzpicture}
\caption{The square placement $\ysq$ with the EPR pairs of $\Xsq Q$ on the diagonals (left), and a coefficient matrix $C$ with the tensor $T_C$ (right).}
\label{fig:square}
\end{figure}

%% file: figures/fig_bounds.tex
\input{figures/style}
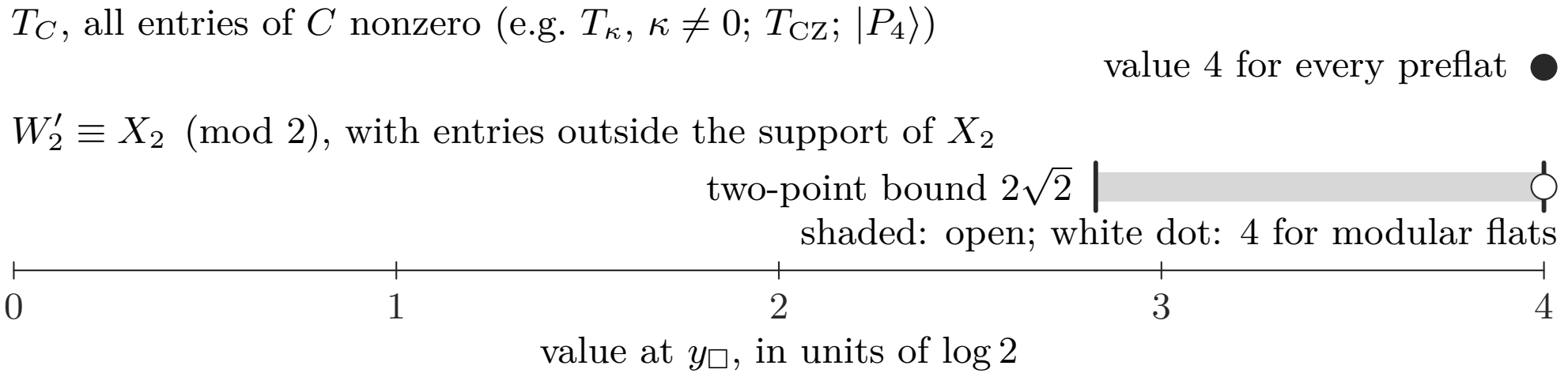
\begin{figure}[tbp]
\centering
\begin{tikzpicture}[fg,x=1cm,y=1cm,
  lb/.style={draw=ink,line width=1.1pt},
  band/.style={fill=fgG!35,draw=none},
  lab/.style={align=left,inner sep=1pt}]
  \begin{scope}[x=3.2cm]
    \draw[ink] (0,0) -- (4,0);
    \foreach \u in {0,1,2,3,4}
      \draw[ink] (\u,0.07) -- (\u,-0.07) node[below] {$\u$};
    \node[anchor=north] at (2,-0.42) {value at $\ysq$, in units of $\log 2$};
    \node[lab,anchor=west] at (-0.02,2.05) {$T_C$, all entries of $C$ nonzero (e.g.\ $\Tk\kappa$, $\kappa\ne0$; $T_{\mathrm{CZ}}$; $|P_4\rangle$)};
    \node[fg leg,minimum size=6pt] at (4,1.7) {};
    \node[lab,anchor=east] at (3.92,1.7) {value $4$ for every preflat};
    \node[lab,anchor=west] at (-0.02,1.15) {$W_2'\equiv\Xsq2 \pmod 2$, with entries outside the support of $\Xsq2$};
    \fill[band] (2.828427,0.58) rectangle (4,0.82);
    \draw[lb] (2.828427,0.5) -- (2.828427,0.9) (4,0.5) -- (4,0.9);
    \node[fg site,minimum size=6pt] at (4,0.7) {};
    \node[lab,anchor=east] at (2.78,0.7) {two-point bound $2\sqrt2$};
    \node[lab,anchor=north east] at (4.05,0.48) {shaded: open; white dot: $4$ for modular flats};
  \end{scope}
\end{tikzpicture}
\caption{Known values at the square, in units of $\log2$.}
\label{fig:bounds}
\end{figure}

%% file: sections/s8_force.tex
\section{Does geometry force arithmetic?}\label{sec:force}

Both proofs need one functional with an arithmetic property. This section asks whether the geometric axioms give that property to every functional (Questions~L and~M) and relates both questions to the square test problem (\cref{prob:square}) through two chains of implications between properties of a single flat (\cref{prop:chain,s8:cor:LM}).

\subsection{Questions L and M}\label{s8:questions}\label{s6:central}

Rodgers \cite[\S14]{Rodgers-R2} asks essentially Question~L below for the class of his Definition~3.1: which structural law on the geometry would force the estimate, uniformly in the alphabets and in the depth, without assuming an equivalent arithmetic estimate.

\begin{problem}[Question L: the uniform Liouville-type estimate]\label{prob:central}
Let $\Gcl$ be one of $\Gcl_{\mathrm{Alp}}$ (homogeneous flats), $\Gcl_{\mathrm{R2}}$ (\cite[Def.~3.1]{Rodgers-R2}) or $\Gcl_{\mathrm{EUC}}$ (\cite{OAI-EUC} over $\Q$, restricted to the plane), and let $\Acl$ be one of $\Acl_{\mathrm{Alp}}$, $\Acl_1$, $\Acl_2$ (\cref{def:liouville}). Is $\Gcl\subseteq\Acl$, that is, does every geometric functional satisfy the uniform Liouville-type estimate? In particular:
\begin{enumerate}[label=(\alph*)]
\item (Alp\"oge's form.) Does every homogeneous flat lie in $\Acl_{\mathrm{Alp}}$, that is, satisfy Alp\"oge's Liouville estimate? Equivalently (\cref{s6:prop:versions}), is $\Gcl_{\mathrm{Alp}}\subseteq\Acl_1$?
\item (Rodgers' form, \cite[\S14]{Rodgers-R2}.) For $H\in\Gcl_{\mathrm{R2}}$, a placement $y$ with $\mw(y)>0$ and $0<\delta_0\le1$, is
\[
\inf\Bigl\{\tfrac{R_H(B)}{R_H(X)}:\ X\equiv B \bmod 2^J,\ 1\le\|X\|_2\le2^{J(1-\delta_0)},\ J\ge1\Bigr\}>0,
\]
the infimum running over integral $X,B$ of the same format and all finite alphabets?
\item (The test case.) Does the functional of \cite{OAI-EUC}, constructed without any arithmetic condition, lie in $\Acl_1$ or $\Acl_2$?
\end{enumerate}
\end{problem}

For no choice of versions is there a proof of $\Gcl\subseteq\Acl$ or an element of $\Gcl\setminus\Acl$; nor is $|\Gcl|=1$ excluded. The evidence of \cref{app:examples} lies entirely where matrices or small formats control the tensor. 

Question~L is stated for functionals in the plane and was motivated by Alp\"oge's input. In its $\Acl_2$ form it also has a reading on OpenAI's side: by \cite[Thm.~3.3]{Rodgers-R2}, for a fixed $H\in\Gcl_{\mathrm{R2}}$, membership in $\Acl_2$ is equivalent to the existence, over some totally imaginary field, of a comparison with all four clauses of \cite[Thm.~A.1]{OAI-ADL} extending $H$ \cite[Def.~3.2]{Rodgers-R2} (\cref{s5:oai}). A positive answer in that form would therefore say that every element of $\Gcl_{\mathrm{R2}}$ admits such a comparison over some totally imaginary field, and, by \cref{s5:cor:R2equiv}, that it extends to a functional with the property stated in \cref{s5:thm:input}; this depends on \cite{Rodgers-R2}. Conversely, every functional with that property restricts to an element of $\Acl_1$ (\cref{s5:prop:inputA1}), so Question~L in its $\Acl_1$ form asks whether all elements of $\Gcl$ behave as the restrictions of such functionals do. The law form of \cite[Thm.~1.3]{OAI-SAC} and the fixed-average form of \cite[Thm.~3.5]{OAI-RHE} are not stated in \cite{Rodgers-R2} (\cref{across:forms}).

The second question concerns the tool of the existence proofs rather than the input.

\begin{problem}[Question M: modularity]\label{prob:modular}
Is every flat modular, that is, monotone for $\pA$ (equivalently, by \cref{s4:cor:modular}, for $\pM$) on nonzero integral tensors? In particular, is every homogeneous flat modular, and is the functional of \cite{OAI-EUC} modular?
\end{problem}

A positive answer to \cref{prob:modular} would follow from $\pM={}\asym$ on nonzero integral tensors (\cref{s4:q:ordinary}), and it would make the modular hypothesis in Alp\"oge's existence proof automatic. By \cref{thm:sqmod}, modularity can be tested on the square pairs of \cref{def:sqpair} alone, but this is a reformulation; whether the narrower family used inside the square lemma suffices is open (\cref{rem:sqnarrow}). A weaker hypothesis, that every homogeneous flat lies above a homogeneous modular one, is studied in \cref{s8:mm}. One implication between the two questions is known for the $\ell^1$ version. Nilsson \cite[Lemma~2 and \S4]{Nilsson-PR} shows that a spectral point satisfying the condition of \cref{def:liouville}(b) for $P=\{2\}$ is monotone for the two-error comparison on integral tensors; his hypothesis follows from $S\pM T$ for nonzero integral $S,T$, since the height bound makes $2^{|V|Kn}$ times the restricted term integral. Applied to $R_F$ at every placement $y$ with $\mw(y)>0$ (\cref{s3:thm:core}), together with \cref{s4:cor:modular}, this gives $(\Acl_1)\Rightarrow(\mathrm{Mod})$ for flats (\cref{s8:chain}); at placements of mean width $0$ both sides vanish by (const). So a positive answer to Question~L(a) would give a positive answer to the homogeneous clause of Question~M (in its $\Acl_1$ form; for the $\Acl_{\mathrm{Alp}}$ form this uses \cref{s6:prop:versions}). It is used in this paper only in \cref{s5:cor:inputD} and in statements that quote it; it is also formalized in the independent library, for flats and in the per-placement form for the prime $2$ (\cref{app:repro}). Whether modularity implies a uniform Liouville-type estimate is open.

Question~M concerns flats in the plane and the preorder $\pA$; where modularity occurs in OpenAI's proofs is described in \cref{across:modular}. On OpenAI's side a positive answer would not remove the blocked comparison over a number field or the minimality used in \cite[Lemmas~A.5 and~A.6]{OAI-ADL}: on rational tensors $\pB$ and $\pM$ coincide by \cite{Gehring-MB}, but \ADL{} applies $\pB$ to tensors over a number field.

\subsection{The chains}\label{s8:chain}

Throughout, $F$ is a flat (\cref{def:flat}); homogeneity and modularity are not assumed unless stated. The
placement is always $\ysq$ and $F(T)=F\placed{T}{\ysq}$, as in \cref{sec:square}, except in the properties
$(\mathrm{Mod})$, $(\mathrm{Mod}_2^{\mathrm{free}})$ and $(\Acl_1)$ below, which concern all placements.

\begin{definition}[The height-free $2$-adic preorder]\label{def:p2free}
Let $S,T$ be rational tensors on the same legs. Then $S\ptwofree T$ if for every $\varepsilon>0$ and every integer
$c\ge1$ there is $N$ such that for every $n\ge N$
\[
  S^{\otimes n}=\Bigl(\bigotimes_vM_v\Bigr)\bigl(\unit m\otimes T^{\otimes n}\bigr)+E
\]
with an integer $1\le m\le2^{\varepsilon n}$ (allowing $m=0$ would change nothing, since then the first term vanishes and $0$ is also a restriction of $\unit1\otimes T^{\otimes n}$), matrices $M_v$ with entries in~$\Q$ (no height condition) and a tensor $E$
with $E\in2^{cn}\Z$ entrywise.
\end{definition}

Compared with $\pM$ (\cref{def:pM}), the real error is absent and the local maps are arbitrary rational matrices.
Asymptotic restriction is contained in $\ptwofree$ (take $E=0$). We do not know how $\ptwofree$ compares with $\pM$
in general: dropping the real error strengthens the requirement, dropping the heights weakens it.

For a flat $F$ consider the following properties.

\smallskip
\noindent$(\mathrm{Mod})$ $F$ is modular (\cref{def:modular}), i.e.\ monotone for $\pA$; by \cref{s4:cor:modular},
equivalently for $\pM$, on nonzero integral tensors.

\noindent$(\Acl_1)$ $F\in\Acl_1$, the uniform $\ell^1$ Liouville-type estimate of \cref{def:liouville}(b).

\noindent$(\mathrm{Mod}_2^{\mathrm{free}})$ For every placement $y$, every nonzero integral $S$ and every nonzero
rational $T$ on the same legs, $S\ptwofree T$ implies $F\placed{S}{y}\le F\placed{T}{y}$.

\noindent$(\mathrm{Err})$ $F$ satisfies the conclusion of the square lemma (\cref{s5:prop:square}), with $q_0$
allowed to depend on $F$: for every $k\in\R$ and $\varepsilon>0$ there is $q_0$ such that
$F(D)\ge(4-\varepsilon)\log|Q|$ whenever $|Q|\ge q_0$ and $D$, $Z$ (rational, integral) satisfy the hypotheses of
\cref{s5:prop:square}.

\noindent$(\mathrm{Ex})$ For every $Q$ with $|Q|\ge2$ and every integral $U$ on $Q^4$ with
$U\equiv\Xsq{Q}\pmod 2$, $F(U)=4\log|Q|$.

\noindent$(\mathrm{Sq})$ $F(\Tk{\kappa})=4\log 2$ for every $\kappa\in\Q^\times$ with $v_2(\kappa)=0$.
\smallskip

By \cref{thm:copy}, $(\mathrm{Sq})$ holds for every flat; it is kept to show where \cref{thm:copy} sits in the chain. In $(\mathrm{Err})$ the modulus is fixed at~$2$, so $(\mathrm{Err})$ is not a special case
of the uniform estimates of \cref{def:liouville}, which require a modulus larger than the size of the tensor.

\begin{proposition}[The chains]\label{prop:chain}
For every flat $F$ the following implications hold:
\begin{enumerate}[label=\textup{(\alph*)}]
\item $(\mathrm{Mod})\Longrightarrow(\mathrm{Err})\Longrightarrow(\mathrm{Ex})\Longrightarrow(\mathrm{Sq})$;
\item $(\Acl_1)\Longrightarrow(\mathrm{Ex})$;
\item $(\Acl_1)\Longrightarrow(\mathrm{Mod}_2^{\mathrm{free}})$, and $(\mathrm{Mod}_2^{\mathrm{free}})\Longrightarrow(\mathrm{Ex})$ given the value bound of the cell-subdivision step in the proof of Alp\"oge's square lemma, a theorem of his development (\cref{app:sources}).
\end{enumerate}
\end{proposition}

Part (b) is the main route; it is proved in full in \cref{app:direct}. Part (c) passes through a property of the functional alone, monotonicity for a preorder, and so carries further information: given the external input of (c), a flat violating $(\mathrm{Ex})$ violates $(\mathrm{Mod}_2^{\mathrm{free}})$ (\cref{s8:cor:LM}(c)), and such a flat would separate $\ptwofree$ from $\asym$ (\cref{s8:touchstone}).

\begin{proof}
(a) The implication $(\mathrm{Mod})\Rightarrow(\mathrm{Err})$ is Alp\"oge's square lemma, \cref{s5:prop:square}.

The implication $(\mathrm{Err})\Rightarrow(\mathrm{Ex})$ is the power argument of the proof of \cref{thm:exact}, with
$(\mathrm{Err})$ in place of the square lemma: for integral $U\equiv\Xsq{Q}\pmod2$ with $\|U\|_\infty\le|Q|^k$, the
tensors $D=\tfrac12U^{\otimes n}$ and $Z=\tfrac12(\Xsq{Q^n}-U^{\otimes n})$ satisfy the hypotheses of
\cref{s5:prop:square} at $Q^n$ with error~$0$, so $nF(U)=F(D)\ge(4-\varepsilon)\,n\log|Q|$ for large $n$; the reverse
inequality is \cref{thm:upper4}.

For $(\mathrm{Ex})\Rightarrow(\mathrm{Sq})$, write $\kappa=r/s$ with $r,s$ odd. The matrix
$C=\begin{psmallmatrix}r&s\\s&s\end{psmallmatrix}$ has odd integer entries, so $\TC$ is integral and
$\TC\equiv T_{J}=\Xsq{2}\pmod2$, where $J$ is the all-ones matrix. Hence $F(\TC)=4\log2$ by $(\mathrm{Ex})$. Now
$s\Tk{\kappa}=\TC$, and $F$ is invariant under nonzero scalars, so $F(\Tk{\kappa})=4\log2$.

(b) is \cref{app:direct:cor}(a): fix one $g\times g$ grid of translated unit squares, expand the grid tensor into words, and apply $(\Acl_1)$ once at the grid placement. The proof uses only the preflat laws, (add) once, and translation invariance of flats (\cref{app:tiproof}).

(c) For $(\Acl_1)\Rightarrow(\mathrm{Mod}_2^{\mathrm{free}})$, let $S\ptwofree T$ with $S$ nonzero integral, $T\ne0$, and
suppose $F\placed{S}{y}>F\placed{T}{y}$. Put $\delta=F\placed{S}{y}-F\placed{T}{y}$ and $s=F\placed{T}{y}+\delta/2$,
choose $\varepsilon>0$ with $\mw(y)\,\varepsilon\log2<\delta/2$ and an integer $c$ with $c\log2>\log\|S\|_1$. For
large $n$ write $S^{\otimes n}=P_n+E_n$ as in \cref{def:p2free}, with $E_n\in2^{cn}\Z$. Then $Y_n=P_n=S^{\otimes n}-E_n$ is integral and
congruent to $S^{\otimes n}$ modulo $2^{cn}$. If $Y_n\ne0$, then (mono), (mul) and the mean-width law
(\cref{s3:thm:meanwidth}) give $F\placed{Y_n}{y}\le\mw(y)\log m+nF\placed{T}{y}\le ns$. The estimate $(\Acl_1)$ with
$P=\{2\}$ and $b_{2,n}=cn$ gives $c\log2\le\log\|S\|_1$, a contradiction.

For $(\mathrm{Mod}_2^{\mathrm{free}})\Rightarrow(\mathrm{Ex})$, it suffices, by the power argument of (a), to prove the
conclusion of \cref{s5:prop:square} for exact inputs, $\tfrac12\Xsq{Q}-D-Z=0$. Follow Alp\"oge's proof (\cref{app:sources}). There
$2D=\Xsq{Q}-L_1-L_2$ with $L_1$ small and $L_2=2Z$, and for an exact input $L_1=0$. In the cell-subdivision step every
word containing the letter $L_1$ vanishes, the words with many letters $L_2$ add up to $2^A$ times an integral
tensor, and the remaining words are, by the lemmas used in that step, exact sums of rational restrictions of copies of
$T_1^{\otimes(2m+1)}\otimes T_2^{\otimes\beta}$. No approximation of a real parameter is needed. Counting the copies
and the precision as in Alp\"oge's proof gives $S\ptwofree T_1^{\otimes(2m+1)}\otimes T_2^{\otimes\beta}$ for the
lattice tensor $S$ of the proof. Property $(\mathrm{Mod}_2^{\mathrm{free}})$ turns this relation into the value inequality
that modularity provides in the original proof, and the remaining steps, which use the value bound of the cell-subdivision step, are independent of~$F$.
\end{proof}

\input{figures/fig_chain}

In \cref{fig:chain}, solid arrows are proved here, among them the direct route of (b) and the implication $(\mathrm{Err})\Rightarrow(\mathrm{Mod}^X)$ of \cref{thm:ErrMod}. Dotted arrows rest on theorems of Alp\"oge's development (his square lemma, applied to a modular minorant; the step of (c); his duality theorem and the extension step behind \cref{thm:MMR} and the implications towards and from $(\mathrm{MM})$) or, for $(\Acl_1)\Rightarrow(\mathrm{Mod})$, on the result of Nilsson. Dashed arrows are open.

The certificate built in the proof of $(\mathrm{Mod}_2^{\mathrm{free}})\Rightarrow(\mathrm{Ex})$ has rational
local maps whose denominators are not powers of $2$ and whose heights are not bounded, so it is not a certificate
for $\pA$ or $\pM$, and we do not claim $(\mathrm{Mod})\Rightarrow(\mathrm{Mod}_2^{\mathrm{free}})$. This proof
follows steps of Alp\"oge's square lemma that are private in his development; in
the independent formalization (\cref{app:repro}) it is conditional on Strassen's duality theorem
(\cref{s2:thm:duality}) and on the value bound of the cell-subdivision step. The direct route (b) needs neither; its use of translation invariance brings in (add) a second time, through joint convexity in the placement (\cref{app:tiproof}). By the result of Nilsson cited after \cref{prob:modular}, $(\Acl_1)$ implies $(\mathrm{Mod})$ and hence $(\mathrm{Err})$ by (a); within this paper neither $(\Acl_1)$ nor $(\mathrm{Mod}_2^{\mathrm{free}})$ is shown to imply $(\mathrm{Err})$, and for $(\mathrm{Mod}_2^{\mathrm{free}})$ no such implication is known.\phantomsection\label{s8:rem:direct}

\begin{corollary}[Questions L and M and the square; the $\Acl_{\mathrm{Alp}}$ clause of (a) uses \cref{s5:thm:A1}, (b) uses \cref{s5:prop:square}]\label{s8:cor:LM}
Questions~L and~M bear on the exact form at the square as follows.
\begin{enumerate}[label=\textup{(\alph*)}]
\item If every homogeneous flat lies in $\Acl_1$, or every homogeneous flat lies in $\Acl_{\mathrm{Alp}}$, then every
  flat satisfies $(\mathrm{Ex})$.
\item If every homogeneous flat is modular, then every flat satisfies $(\mathrm{Ex})$.
\item If some flat $F$ violates $(\mathrm{Ex})$, then there is a homogeneous flat $F_0\le F$ that violates
  $(\mathrm{Ex})$, is not modular and lies neither in $\Acl_1$ nor in $\Acl_{\mathrm{Alp}}$; given the external input of \cref{prop:chain}(c), $F_0$ also violates
  $(\mathrm{Mod}_2^{\mathrm{free}})$. In particular Question~L(a), in both of its forms, and Question~M have
  negative answers.
\end{enumerate}
\end{corollary}

\begin{proof}
Property $(\mathrm{Ex})$ passes upward: if $F_0\le F$ at every placed tensor and $F_0$ satisfies $(\mathrm{Ex})$, then
$4\log|Q|=F_0(U)\le F(U)\le4\log|Q|$ by \cref{thm:upper4}. By a lemma of Alp\"oge's development
(\cref{app:dictionary}), which also follows from the laws of a flat through convexity in the placement, every flat $F$ lies above a homogeneous flat $F_0$. So it suffices to prove $(\mathrm{Ex})$ for
homogeneous flats. For $\Acl_1$ this is \cref{prop:chain}(b). For $\Acl_{\mathrm{Alp}}$, a homogeneous
$F_0\in\Acl_{\mathrm{Alp}}$ is the distinguished member of the Liouville family $(\{F_0\},F_0,\Lambda)$
(\cref{s5:thm:lsing}), and \cref{s5:thm:A1} gives the $\ell^1$ estimate at the tensors used in the proof of
\cref{app:direct:thm}; this route avoids the equality $\Acl_{\mathrm{Alp}}=\Acl_1$ of \cref{s6:prop:versions}.
(b) follows from \cref{prop:chain}(a). (c) is the contrapositive of (a), (b) and \cref{prop:chain}(c), applied to the homogeneous flat
below~$F$.
\end{proof}

Part (b) concerns the homogeneous clause of Question~M; the flat in (c) refutes the full question as well. With $\Acl_2\subseteq\Acl_1$ (\cref{s6:prop:versions}),
whose proof uses \cite{Rodgers-R2}, a flat violating $(\mathrm{Ex})$ would also answer Rodgers' form L(b) in the
negative.

\begin{remark}[The converses]\label{s8:converses}
No converse in \cref{prop:chain} is known. (a) $(\mathrm{Ex})\Rightarrow(\mathrm{Err})$? With error $0$ the power
argument works because $U^{\otimes n}$ stays integral and congruent; with a real error
$L=\tfrac12\Xsq{Q}-D-Z\ne0$, the error of $D^{\otimes n}$ is multiplied by roughly $\|D\|^{n}$ and the argument
breaks down. This does not show that $(\mathrm{Err})$ is strictly stronger. (b) $(\mathrm{Sq})\Rightarrow(\mathrm{Ex})$?
Since $(\mathrm{Sq})$ holds for every flat, this is \cref{prob:square}. By \cref{thm:copy}, $(\mathrm{Ex})$ holds at
every $U$ without nonzero entries outside $\supp(\Xsq{Q})$. Changing one of the $12$ entries outside $\supp(\Xsq2)$ by $2$ gives a tensor $U$ with $\Xsq2\degen U$, hence $F(U)=4\log2$ for every flat. Most of the
congruence class with entries outside the support is not settled by any argument we know. (c) For
$(\mathrm{Err})\Rightarrow(\mathrm{Mod})$ in general (for minimal elements of $\Flathom$ it holds, and for homogeneous flats $(\mathrm{Err})$ gives a modular minorant, \cref{thm:ErrMod,s8:cor:ErrMod}), $(\mathrm{Ex})\Rightarrow(\mathrm{Mod}_2^{\mathrm{free}})$,
$(\mathrm{Mod}_2^{\mathrm{free}})\Rightarrow(\Acl_1)$ and $(\mathrm{Err})\Rightarrow(\Acl_1)$ we know of no argument. (d) If $(\mathrm{Err})$ held for every
flat (the minimal element of the family of all homogeneous flats and its similarity transforms would suffice),
Alp\"oge's existence proof would go through without the modular axiom (\cref{app:sources}). Whether $(\mathrm{Ex})$, the error-free case, could replace $(\mathrm{Err})$ there is not
known.
\end{remark}

\subsection{Modular lower bounds}\label{s8:mm}

Modularity is used in Alp\"oge's existence proof only through lower bounds for values (\cref{app:sources}), and a flat that lies above a modular flat inherits every such bound. This suggests a hypothesis weaker than a positive answer to \cref{prob:modular}. The set $\Flathm=\Flathom\cap\Flatmod$ of homogeneous modular flats is closed in the compact space $\Flat$ and nonempty (\cref{app:sources}). In this subsection $x=\placed Ty$ denotes a placed tensor, an element of $\Tpl{\Q}(P)$ with $P=\R^2$ unless another set of positions is named, and $F(x):=F(T;y)$; for functional structures $F,G$ on $P$, in particular for $F,G\in\Flat$, we write $G\le F$ if $G(x)\le F(x)$ for every $x\in\Tpl{\Q}(P)$.

\begin{definition}[Modular minorants]\label{def:MM}
Property $(\mathrm{MM})$ holds if every homogeneous flat has a modular minorant: for every $G\in\Flathom$ there is $H\in\Flathm$ with $H\le G$. For $x\in\Tpl{\Q}(\R^2)$ put
\[
m_{\mathrm{mod}}(x)=\min_{H\in\Flathm}H(x),\qquad m_{\mathrm{hom}}(x)=\min_{G\in\Flathom}G(x);
\]
the minima exist because $\Flathm$ and $\Flathom$ are compact and evaluation at $x$ is continuous.
\end{definition}

A positive answer to the homogeneous clause of \cref{prob:modular} gives $(\mathrm{MM})$ with $H=G$. Whether $(\mathrm{MM})$ holds is open.

\begin{lemma}[Pointwise minorants suffice]\label{s8:lem:max}
Let $P$ be a set, let $\mathcal C$ be a nonempty set of functional structures on $P$ that is compact for pointwise convergence, and let $G$ be a functional structure on $P$. Then some $H\in\mathcal C$ satisfies $H\le G$ if and only if for every $x\in\Tpl{\Q}(P)$ some $H\in\mathcal C$ satisfies $H(x)\le G(x)$.
\end{lemma}
\begin{proof}[Idea of proof]
By compactness finitely many placed tensors witness $H>G$ uniformly on $\mathcal C$; a direct sum of suitable powers of them separates $G$ from every $H\in\mathcal C$ by the sum law (\cref{app:mm:minorants}).
\end{proof}

\begin{theorem}[Modular minorants pointwise]\label{thm:MM}
The following are equivalent: \textup{(i)} $(\mathrm{MM})$; \textup{(ii)} $G(x)\ge m_{\mathrm{mod}}(x)$ for every homogeneous flat $G$ and every placed tensor $x$; \textup{(iii)} $m_{\mathrm{hom}}=m_{\mathrm{mod}}$. More precisely, a homogeneous flat $G$ has a modular minorant if and only if $G\ge m_{\mathrm{mod}}$.
\end{theorem}
\begin{proof}
The last statement is \cref{s8:lem:max} with $P=\R^2$ and $\mathcal C=\Flathm$, since $m_{\mathrm{mod}}(x)$ is attained. It gives (i)$\Leftrightarrow$(ii). Since $\Flathm\subseteq\Flathom$, always $m_{\mathrm{hom}}\le m_{\mathrm{mod}}$, and (ii) is the reverse inequality.
\end{proof}

Thus the difficulty of $(\mathrm{MM})$ lies entirely in the lower bound at one placed tensor at a time; the passage to a single minorant valid everywhere costs nothing beyond the sum law. The set of homogeneous flats with a modular minorant is closed and upward closed, and a minimal element of $\Flathom$ has a modular minorant if and only if it is modular.

The pointwise condition can be put in arithmetic form. Let $c_1,c_2,c_3,c_4$ be the vertices of $\ysq$, in cyclic order, so that the diagonals are $\{c_1,c_3\}$ and $\{c_2,c_4\}$. For a finite set $\Lambda\subset\R^2$ containing them we regard $\Xsq2^{\otimes k}$ as a tensor on the leg set $\Lambda$, with one-point alphabets at the other points, and place every tensor on $\Lambda$ by the identity; then $F\placed{\Xsq2^{\otimes k}}{\mathrm{id}}=4k\log2$ for every flat~$F$ \ref{s7:F:pairs}.

\noindent$(\mathrm{Mod}^{X})$ For every finite $\Lambda\supseteq\{c_1,\dots,c_4\}$, every $k\in\N$ and every nonzero integral tensor $T$ on $\Lambda$, $\Xsq2^{\otimes k}\pA T$ implies $G\placed{T}{\mathrm{id}}\ge4k\log2$.

\smallskip
This is monotonicity of $G$ for the $\pA$-relations whose smaller side is a power of $\Xsq2$. Since the value of the smaller side is the same for all flats, $(\mathrm{Mod}^X)$ passes from a flat to every flat above it, and every modular flat satisfies it. For homogeneous flats it does not change if $\ysq$ is replaced by its image under a map $p\mapsto tp+u$ with $t>0$, by homogeneity and translation invariance (\cref{app:tiproof}).

\begin{theorem}[Modular minorants and the two diagonals]\label{thm:MMR}
A homogeneous flat has a modular minorant if and only if it satisfies $(\mathrm{Mod}^X)$. Hence $(\mathrm{MM})$ holds if and only if every homogeneous flat satisfies $(\mathrm{Mod}^X)$.
\end{theorem}

The proof uses two theorems of Alp\"oge's development: the duality theorem for $\pA$ recalled after \cref{s4:cor:modular}, and the \emph{extension step} of his existence proof. To state the latter, use the square of the development, with vertices $c'_j=8c_j+(0,-3)$ and diagonals of length $16$. For a finite set $\Lambda\supseteq\{c'_1,\dots,c'_4\}$ and $\gamma>0$ let $\mathcal K_{\Lambda,\gamma}$ be the set of modular functional structures $f$ on $\Lambda$ with $d_f(p,q)\le|p-q|$ for all pairs other than the two diagonals and $d_f(c'_1,c'_3)+d_f(c'_2,c'_4)\ge32-\gamma$. The extension step states: for every $\kappa>0$ there is $\gamma>0$ such that every $f\in\mathcal K_{\Lambda,\gamma}$ yields a homogeneous modular flat $F'$ with $F'\placed Ty\le f\placed Ty+\kappa N(T)$ for every nonzero $T$ and every placement $y$ into $\Lambda$ with image in the closed unit disc, where $N(T)$ depends only on the alphabets of $T$. In the development, this step turns the modular functional structure obtained from the root statement into a modular flat.

\begin{lemma}[Finite minorants]\label{s8:lem:ext}
A homogeneous flat $G$ has a modular minorant if and only if for every finite $\Lambda\supseteq\{c'_1,\dots,c'_4\}$, every $\gamma>0$, every tensor $x$ placed into $\Lambda$ and every $\kappa'>0$ there is $f\in\mathcal K_{\Lambda,\gamma}$ with $f(x)\le G(x)+\kappa'$.
\end{lemma}
\noindent The proof is in \cref{app:mm:minorants}.

\begin{proof}[Idea of proof of \cref{thm:MMR}]
A modular minorant $H\le G$ gives $(\mathrm{Mod}^X)$ at once. Conversely, if the condition of \cref{s8:lem:ext} fails, the duality theorem for $\pA$ gives, for a positive integer $B$ and finitely many tensors $L_i$ built from binary EPR pairs and the failing tensor, a relation $\Xsq2^{\otimes nB}\pA\bigoplus_iL_i^{\otimes n}$ on which $G$ violates $(\mathrm{Mod}^X)$ by the sum law (\cref{app:mm:minorants}).
\end{proof}

\begin{remark}[Where the extension route stops]\label{s8:rem:FMMpt}
\Cref{s8:lem:ext} is the least that has to be added to the extension step to obtain $(\mathrm{MM})$: for each placed tensor separately, a modular functional structure on a finite set, with distances at most Euclidean and almost Euclidean diagonals, below the given flat at that one tensor. The witness need not be the restriction of a flat. If no witness exists, the proof of \cref{thm:MMR} gives the relations $\Xsq2^{\otimes nB}\pA\bigoplus_iL_i^{\otimes n}$ for all $n$: the two diagonals of the square against a direct sum of edges and of a power of $x$. A proof of $(\mathrm{MM})$ along this route would therefore have to refute such relations, one placed tensor $x$ at a time. Without the summand $x$ they resemble the relations whose failure Alp\"oge derives from the root statement by a parity argument (\cref{app:sources}).
\end{remark}

The error-tolerant square lemma characterises the same class.

\begin{theorem}[The error-tolerant square lemma and modular minorants]\label{thm:ErrMod}
Let $G$ be a homogeneous flat. If $G$ satisfies $(\mathrm{Err})$, then $G$ satisfies $(\mathrm{Mod}^X)$. Consequently the following are equivalent:
\begin{enumerate}[label=\textup{(\roman*)}]
\item $G$ satisfies $(\mathrm{Err})$;
\item $G$ satisfies $(\mathrm{Err})$ with the $q_0$ of \cref{s5:prop:square}, which does not depend on $G$;
\item $G$ satisfies $(\mathrm{Mod}^X)$;
\item $G$ has a modular minorant.
\end{enumerate}
\end{theorem}
\begin{proof}[Idea of proof]
If $\Xsq q\pA T$, the definition of $\pA$ writes $\tfrac12\Xsq q^{\otimes n}$ as a short signed sum $D_n$ of restrictions of $T^{\otimes n}$ plus an integral and a tiny term; $(\mathrm{Err})$ bounds $G(D_n)$ below by about $4n\log q$ and the laws bound it above by about $nG(T)$. Only the integrality of the error is used, not its $2$-adic precision (\cref{app:mm:err}).
\end{proof}

\begin{corollary}[Consequences]\label{s8:cor:ErrMod}
\Cref{thm:ErrMod} has the following consequences.
\begin{enumerate}[label=\textup{(\alph*)}]
\item $(\mathrm{MM})$ holds if and only if every homogeneous flat satisfies $(\mathrm{Err})$.
\item Let $G_0$ be a minimal element of $\Flathom$ (minimal among all homogeneous flats for the pointwise order). Then $G_0$ satisfies $(\mathrm{Err})$ if and only if $G_0$ is modular.
\item The homogeneous flats satisfying $(\mathrm{Err})$ are exactly those with a modular minorant; they form a closed set, on which $(\mathrm{Err})$ holds with the $q_0$ of \cref{s5:prop:square}. Moreover, let $\mathcal K'\subseteq\Flathom$ contain $\Flathm$, and let $F$ be a minimal element of $\mathcal K'$ (for the pointwise order) that satisfies $(\mathrm{Err})$. Then $F$ is modular and a minimal element of $\Flathm$; property $(\mathrm{MM})$ is not assumed.
\end{enumerate}
\end{corollary}
\begin{proof}
(a) is \cref{thm:ErrMod} for every homogeneous flat. (b) If $G_0$ satisfies $(\mathrm{Err})$, it has a modular minorant $H\in\Flathm$, and minimality gives $H=G_0$. The converse is \cref{prop:chain}(a). (c) The first statement is \cref{thm:ErrMod}; by \cref{thm:MM} the set is $\{G\in\Flathom:G\ge m_{\mathrm{mod}}\}$, which is closed. For the second, $F$ has a modular minorant $H\in\Flathm\subseteq\mathcal K'$, so $H=F$ by minimality; and every $G'\in\Flathm$ with $G'\le F$ lies in $\mathcal K'$, so $G'=F$.
\end{proof}

Thus, whatever family $\mathcal K'\supseteq\Flathm$ of homogeneous flats Alp\"oge's existence proof is run in (\cref{app:sources}), a minimal element for which the gap described there is closed is already a minimal element of $\Flathm$.

For a homogeneous flat $G$ the chain of \cref{prop:chain} thus becomes
\[
(\mathrm{Mod})\Longrightarrow(\mathrm{Mod}^X)\Longleftrightarrow\exists H\in\Flathm,\ H\le G\Longleftrightarrow(\mathrm{Err})\Longrightarrow(\mathrm{Ex}),
\]
with $(\mathrm{Err})$ holding with a uniform $q_0$ on this class.

\begin{corollary}[The case of the two diagonals in \cref{s4:q:ordinary}]\label{s8:cor:Q47R}
Consider the condition
\begin{itemize}
\item[$(\mathrm{Q}_X)$] for every finite $\Lambda\supseteq\{c_1,\dots,c_4\}$, every $k\in\N$ and every nonzero integral $T$ on $\Lambda$, $\Xsq2^{\otimes k}\pA T$ implies $\Xsq2^{\otimes k}\asym T$.
\end{itemize}
Then $(\mathrm{Q}_X)\Rightarrow(\mathrm{MM})$, and $(\mathrm{MM})$ implies that every flat satisfies $(\mathrm{Err})$ with $q_0$ independent of the flat, hence $(\mathrm{Ex})$; so $(\mathrm{Q}_X)$ implies a positive answer to \cref{prob:square}. Conversely, if some flat violates $(\mathrm{Ex})$, then there are $\Lambda$, $k$ and $T$ with $\Xsq2^{\otimes k}\pA T$ but not $\Xsq2^{\otimes k}\asym T$.
\end{corollary}
\begin{proof}
Every flat is monotone for $\asym$ (\cref{s4:prop:ordasym}, ``$\Rightarrow$''), so under $(\mathrm{Q}_X)$ every flat satisfies $(\mathrm{Mod}^X)$, and \cref{thm:MMR} gives $(\mathrm{MM})$. Every flat lies above a homogeneous flat (\cref{app:dictionary}), hence above some $H\in\Flathm$, and the square lemma for $H$ gives $(\mathrm{Err})$ with the $q_0$ of \cref{s5:prop:square}; \cref{prop:chain}(a) gives $(\mathrm{Ex})$. The last statement is the contrapositive.
\end{proof}

$(\mathrm{Q}_X)$ is the case of \cref{s4:q:ordinary} in which the smaller tensor is a power of $\Xsq2$ (on integral tensors $\pA=\pM$ by \cref{thm:preorder-eq}). The implication from the full equality $\pM={}\asym$ is already in \cref{s8:touchstone}; the corollary shows that this one family of relations suffices.

The relations needed for the square lemma itself can be confined to eight points. Let $\Lambda_8=\{c'_1,\dots,c'_4\}\cup\{c_1,\dots,c_4\}$, the vertices of the square of the development together with those of $\ysq$, and call the $26$ pairs of points of $\Lambda_8$ other than the diagonals $\{c'_1,c'_3\}$, $\{c'_2,c'_4\}$ the \emph{non-diagonal pairs}. Let $X'=\Xsq2$ placed on $c'_1,\dots,c'_4$, so that $F(X')=32\log2$ for every flat.

\begin{theorem}[Square-lemma certificates on eight points]\label{s8:thm:eight}
Let $k\in\R$ and $\varepsilon>0$, and let $q_0$ be as in \cref{s5:prop:square}. Let $|Q|\ge q_0$, let $D,Z$ satisfy the hypotheses of \cref{s5:prop:square}, with $D$ placed on $c_1,\dots,c_4$, and let $0<s<(4-\varepsilon)\log|Q|$ be rational. Then there are natural numbers $B$, $a$ and $a_{pq}$, for the non-diagonal pairs $\{p,q\}$, with $a_{pq}|p-q|<32B$ and $(a/B)\,s\le32\log2$, such that for every $n\ge1$
\[
X'^{\otimes nB}\pA\bigoplus_{\{p,q\}}\EPR_2(p,q)^{\otimes a_{pq}n}\oplus(dD)^{\otimes an}
\]
on the leg set $\Lambda_8$, where $d\ge1$ is an integer with $dD$ integral.
\end{theorem}
\begin{proof}[Idea of proof]
A failing relation gives, by duality for $\pA$, a modular functional structure in $\mathcal K_{\Lambda_8,\gamma}$, which the extension step turns into a counterexample to the square lemma (\cref{app:mm:eight}).
\end{proof}

\begin{corollary}[A finite family that suffices for the square lemma]\label{s8:cor:eight}
Let $\mathcal R^{\mathrm{sq}}$ be the family of relations of \cref{s8:thm:eight}, for all admissible $k,\varepsilon,Q,D,Z,s$ and $n$.
\begin{enumerate}[label=\textup{(\alph*)}]
\item A flat monotone for every relation in $\mathcal R^{\mathrm{sq}}$ satisfies $(\mathrm{Err})$ with the $q_0$ of \cref{s5:prop:square}. Monotonicity for $\mathcal R^{\mathrm{sq}}$ passes from a flat to every flat above it, and every modular flat has it.
\item Consider the condition $(\mathrm{Q}_{\mathrm{sq}})$: every relation in $\mathcal R^{\mathrm{sq}}$ also holds for $\asym$. Then $(\mathrm{Q}_{\mathrm{sq}})$ implies that every flat satisfies $(\mathrm{Err})$ with a uniform $q_0$, hence $(\mathrm{MM})$ and a positive answer to \cref{prob:square}. If, moreover, some flat exists, then some homogeneous flat lies in $\Acl_{\mathrm{Alp}}$, by an argument that uses neither the parity argument behind the root statement nor the existence of a modular flat.
\item $(\mathrm{Q}_X)$ implies $(\mathrm{Q}_{\mathrm{sq}})$, and so does a positive answer to \cref{s4:q:ordinary}. Whether $(\mathrm{Q}_{\mathrm{sq}})$ holds is open.
\end{enumerate}
\end{corollary}
\noindent The proof is in \cref{app:mm:eight}.

By Strassen's duality, $(\mathrm{Q}_{\mathrm{sq}})$ can be read as a spectral form of the square problem: roughly, every point of the asymptotic spectrum of tensors on $\Lambda_8$ whose wires satisfy the metric conditions of $\mathcal K_{\Lambda_8,\gamma}$ should give $D$ almost the value of the square lemma. We expect these two statements to be equivalent but have not proved it; the spectral form would not require the spectral point to extend to a flat, and would therefore be stronger than \cref{prob:square}. A spectral point that is monotone for $\pA$ respects every relation in $\mathcal R^{\mathrm{sq}}$ by \cref{s8:thm:eight}, so a counterexample to $(\mathrm{Q}_{\mathrm{sq}})$ would have to come from a spectral point that is not.

A variant of $(\mathrm{Q}_{\mathrm{sq}})$ on nine points has an exact spectral form (\cref{s8:prop:geo}). For a finite set $V$, call a function $\varphi$ from tensors on $V$ to $\R_{\ge0}$ a \emph{subadditive spectral point} if it is monotone under restriction, multiplicative on $\otimes$, normalised by $\varphi(\unit1)=1$, and subadditive on direct sums, $\varphi(S\oplus T)\le\varphi(S)+\varphi(T)$; let $\Spec^{\le}(V)\supseteq\Spec(V)$ be the set of them. Subadditivity gives $\varphi(\unit r)\le r$, and $\varphi(T)\ge1$ for $T\ne0$, since $\unit1\restr T$; the function $\varphi(S)=[S\ne0]$ belongs to the class. This is the class used for duality in Alp\"oge's development; compare \cref{s3:thm:flatchar}, where subadditivity of $R_y$ is the sum law. A subadditive spectral point is monotone for $\asym$, since $\varphi(\unit r\otimes T)\le r\varphi(T)$ by subadditivity, and $\varphi(\EPR_n(p,q))=n^{d}$ for some $d\ge0$, since $n\mapsto\varphi(\EPR_n(p,q))$ is monotone and completely multiplicative.

Let $\Lambda^+=\Lambda_8\cup\{O\}$ with $O=(0,0)$, the centre of $\ysq$, and call the $34$ pairs of points of $\Lambda^+$ other than $\{c'_1,c'_3\}$, $\{c'_2,c'_4\}$ the \emph{non-diagonal pairs} of $\Lambda^+$. For $\varphi\in\Spec^{\le}(\Lambda^+)$ put $d_\varphi(p,q)=\log_2\varphi(\EPR_2(p,q))$ and $t_\varphi=(d_\varphi(c'_1,c'_3)+d_\varphi(c'_2,c'_4))/32$, and, if $t_\varphi>0$, $\hat f_\varphi=\log\varphi/t_\varphi$. For $\eta\ge0$ let $\Gamma_\eta$ be the set of $\varphi$ with $t_\varphi>0$,
\[
d_\varphi(p,q)\le(1+\eta)\,t_\varphi|p-q|\ \text{for the non-diagonal pairs},\qquad d_\varphi(c_1,c_3),\,d_\varphi(c_2,c_4)\ge(1-\eta)\,2t_\varphi .
\]
For a homogeneous flat $G$, the spectral point $R_{\mathrm{id}}$ of \cref{s3:thm:flatchar} at the identity placement of $\Lambda^+$ lies in $\Gamma_0$, and $\hat f$ is then $G$; let $\Phi_{\mathrm{flat}}\subseteq\Gamma_0$ be the set of these points $R_{\mathrm{id}}$ of homogeneous flats. Whether $\Gamma_0=\Phi_{\mathrm{flat}}$ is not known.

\noindent$(\mathrm{A}_{\mathrm{geo}})$ For every $\varepsilon>0$ there is $\eta>0$ such that for every $k$ there is $q_0$ with the following property: if $\varphi\in\Gamma_\eta$, $|Q|\ge q_0$ and $D,Z$ satisfy the hypotheses of \cref{s5:prop:square} with this $k$, then $\hat f_\varphi(D)\ge(4-\varepsilon)\log|Q|$, where $D$ sits on $c_1,\dots,c_4$.

\smallskip
The family $\mathcal R^{\mathrm{sq}+}$ adds to the constraints of \cref{s8:thm:eight} the pairs involving $O$ and lower bounds for the two diagonals of $\ysq$. It depends on rationals $\gamma,\gamma'$ with $\gamma/32<\gamma'\le\varepsilon/4$, on $s>0$ and on $Q,D$ as in \cref{s8:thm:eight}; its relations have the form $W^{\otimes n}\preceq\bigoplus_iA_i^{\otimes n}\oplus\bigoplus_jA'^{\otimes n}_j$ on $\Lambda^+$, for all $n$, where $W$, $A_i$ and $A'_j$ are tensor products of powers of $X'$, of the binary EPR pairs of $\Lambda^+$ and of $dD$. The construction is in \cref{app:mm:sqplus}. Let $(\mathrm{Q}_{\mathrm{sq}^+})$ be the condition: for every $\varepsilon>0$ there is $\gamma_0>0$ such that for every $k$ there is $q_0$ for which all relations of $\mathcal R^{\mathrm{sq}+}$ with $\gamma,\gamma'\le\gamma_0$, $s\le(4-\varepsilon)\log|Q|$ and $|Q|\ge q_0$ hold for $\asym$.

\begin{proposition}[Geometric spectral points]\label{s8:prop:geo}
With the notation above, the following hold.
\begin{enumerate}[label=\textup{(\alph*)}]
\item Let $\gamma\le\gamma(\varepsilon/9)$, where $\gamma(\varepsilon/9)\le1$ is given by the extension step, $0<s\le(4-\varepsilon)\log|Q|$, and let $|Q|$ be at least the $q_0$ of \cref{s5:prop:square} for $k$ and $\varepsilon/2$. Then every relation of $\mathcal R^{\mathrm{sq}+}$ holds for $\pA$.\footnote{The uniformity of the data in (a), with $\kappa=\varepsilon/9$ for all $D$, uses that the error term $N(D)$ of the extension step, the sum of the logarithms of the alphabet sizes, equals $4\log|Q|$ for $D$ on four legs with alphabet $Q$.}
\item A flat that is monotone for every relation of $\mathcal R^{\mathrm{sq}+}$ satisfies $(\mathrm{Err})$ with the $q_0$ of \cref{s5:prop:square}.
\item $(\mathrm{Q}_{\mathrm{sq}^+})$ holds if and only if $(\mathrm{A}_{\mathrm{geo}})$ holds.
\end{enumerate}
Consequently $(\mathrm{A}_{\mathrm{geo}})$ implies that every flat satisfies $(\mathrm{Err})$, hence $(\mathrm{MM})$ and a positive answer to \cref{prob:square}; and if some flat exists, it gives a homogeneous flat in $\Acl_{\mathrm{Alp}}$ without the parity argument behind the root statement and without the existence of a modular flat, as in \cref{s8:cor:eight}(b).
\end{proposition}
\begin{proof}[Idea of proof]
A term on the right of a relation exceeds $W$ exactly when a defining constraint fails; then (a) follows as in \cref{s8:thm:eight}, (b) from the sum law and (c) from Strassen's duality (\cref{app:mm:eight}).
\end{proof}

The proof of (c) works for any class $\mathcal C$ with $\Spec(\Lambda^+)\subseteq\mathcal C\subseteq\Spec^{\le}(\Lambda^+)$: one direction of its first step uses only monotonicity for $\asym$ and subadditivity, the other only $\Spec\subseteq\mathcal C$ and Strassen's duality. Hence $(\mathrm{A}_{\mathrm{geo}})$ is the same condition whether $\varphi$ ranges over $\Spec(\Lambda^+)$ or over $\Spec^{\le}(\Lambda^+)$. In short,
\[
(\mathrm{A}_{\mathrm{geo}})\Longleftrightarrow(\mathrm{Q}_{\mathrm{sq}^+})\Longrightarrow(\mathrm{MM})\Longleftrightarrow\text{every homogeneous flat satisfies }(\mathrm{Err}).
\]
Whether $(\mathrm{A}_{\mathrm{geo}})$ holds is open. Restricted to the points $R_{\mathrm{id}}$ of homogeneous flats (the set $\Phi_{\mathrm{flat}}$, not all of $\Gamma_0$), it is equivalent to $(\mathrm{MM})$, by \cref{s8:cor:ErrMod}(a) and \cref{thm:ErrMod}(ii).

The reduction of \cref{s8:prop:geo} turns the hypothesis of modular minorants, and with it the existence of a homogeneous flat in $\Acl_{\mathrm{Alp}}$ without the parity argument behind the root statement, into a condition on subadditive spectral points on nine points. This reduction and \hyperref[thmE]{Theorem~VI} (\cref{thm:MM,thm:MMR,thm:ErrMod,s8:cor:ErrMod}), with \cref{s8:prop:MMinput} below, concern homogeneous flats in the plane and Alp\"oge's existence problem; they say nothing about the comparison theorems of \ADL{}, \cite{OAI-SAC} or \cite{OAI-RHE}.

The following table relates $(\mathrm{A}_{\mathrm{geo}})$ to the open questions of this paper.
\begin{center}\small
\begin{tabular}{@{}ll@{}}
\toprule
Question & relation to $(\mathrm{A}_{\mathrm{geo}})$\\
\midrule
\cref{prob:square}, in particular for $W_2'$ (\cref{s8:rem:geo-rest}) & $(\mathrm{A}_{\mathrm{geo}})$ implies a positive answer\\
\cref{s8:converses}(a) & under $(\mathrm{A}_{\mathrm{geo}})$ every flat satisfies $(\mathrm{Err})$\\
$r(\kappa)=2$ (\cref{s8:prop:rate}) & no implication known in either direction\\
\cref{s4:q:ordinary} & a positive answer implies $(\mathrm{A}_{\mathrm{geo}})$\\
\cref{prob:modular} & no implication known; each of the two implies $(\mathrm{MM})$\\
\bottomrule
\end{tabular}
\end{center}

The existence of a modular minorant also bears on the input of Alp\"oge's ERH proof.

\begin{proposition}[The input under $(\mathrm{MM})$]\label{s8:prop:MMinput}
Assume $(\mathrm{MM})$. Then every minimal element of $\Flathom$ is modular and lies in $\Acl_{\mathrm{Alp}}$. In particular, if some homogeneous flat exists, then some homogeneous flat lies in $\Acl_{\mathrm{Alp}}$.
\end{proposition}
\begin{proof}
$\Flathom$ is closed in the compact space $\Flat$, so if it is nonempty it has minimal elements by Zorn's lemma (as in \cref{app:sources}). Let $F$ be one. By $(\mathrm{MM})$ there is $H\in\Flathm$ with $H\le F$, and minimality gives $H=F$. So $F$ is modular, and it is a minimal element of $\Flathm\subseteq\Flathom$. From this point Alp\"oge's existence proof (\cref{app:sources}) applies to $F$ and shows that $F$ is the distinguished member of a Liouville family; by \cref{s5:thm:lsing}, $F\in\Acl_{\mathrm{Alp}}$.
\end{proof}

Alp\"oge's development already provides a homogeneous modular flat without hypotheses, from the root statement and its parity argument (\cref{s3:thm:existence}). What the proposition adds is that under $(\mathrm{MM})$ the existence step reduces to the existence of a single homogeneous flat, with no arithmetic condition. Such a flat is provided, for instance, by the existence theorem of \cite[Thm.~1.1]{OAI-EUC}, which we cite, through \cref{s3:prop:classes}(b) and the lemma that every flat lies above a homogeneous flat. The gap described at the end of \cref{app:sources} for the family of all homogeneous flats disappears under $(\mathrm{MM})$. Since $(\mathrm{MM})$ is open and implies $(\mathrm{Ex})$ for every flat, the proposition is a statement about where arithmetic enters, not another route to the input.
\subsection{What the square problem would decide}\label{s8:touchstone}

\Cref{prob:square} asks whether $(\mathrm{Ex})$ holds for every flat. It fixes the placement, the format ($Q^4$) and
the arithmetic condition (one congruence modulo~$2$). By \cref{thm:copy}, only the tensors $U=T_C+2R$ with $R\ne0$
remain; the smallest format is $|Q|=2$, and $W_2'$ of \cref{s7:rem:twopoint} is an example.

\emph{A negative answer} answers Questions~M and~L(a) negatively (\cref{s8:cor:LM}(c)) and would refute the claim
that the geometric axioms force the square lemma, with or without error. Since $\pM={}\asym$ on nonzero integral tensors would make every flat modular
(\cref{thm:preorder-eq}(a) and \cref{s4:prop:ordasym}), it would also prove $\pM\ne\asym$; and since every flat is
monotone for $\asym$, the failure of $(\mathrm{Mod}_2^{\mathrm{free}})$, which follows given the external input of \cref{prop:chain}(c), would give tensors $S\ptwofree T$ with
$S\not\asym T$. More precisely, by \cref{s8:cor:Q47R} a negative answer refutes property $(\mathrm{MM})$ of \cref{s8:mm} and gives a separating pair whose smaller side is a power of $\Xsq2$: $\Xsq2^{\otimes k}\pA T$ but not $\Xsq2^{\otimes k}\asym T$.

\emph{A positive answer} would make the modular hypothesis in \cref{thm:exact} unnecessary; by \cref{s8:converses}
it is not known to answer Question~M or Question~L, or to remove modularity from the existence proof. Conversely, a flat
violating $(\mathrm{Ex})$ would not show that the modular step of that proof is needed, since the proof uses
$(\mathrm{Err})$ only for the functional it minimises and its similarity transforms.

Certificates for $\Xsq2\pM\Tk\kappa$ with diagonal leg maps, and the reading of $(\mathrm{Ex})$ as a lifting
statement, are discussed in \cref{s8:snf}.

%% file: figures/fig_chain.tex
\input{figures/style}
\begin{figure}[tbp]
\centering
\begin{tikzpicture}[fg,
  pr/.style={fg box,text width=2.5cm,minimum height=1.05cm},
  q/.style={fg question,text width=3.3cm}]
  \node[pr] (mod) at (0,0) {$(\mathrm{Mod})$\\ monotone for $\pA$};
  \node[pr] (err) at (3.7,0) {$(\mathrm{Err})$\\ square lemma with error};
  \node[pr,very thick] (ex) at (7.5,-1.0) {$(\mathrm{Ex})$\\ exact form};
  \node[pr] (sq) at (11.2,-1.0) {$(\mathrm{Sq})$\\ $F(\Tk\kappa)=4\log2$, $v_2(\kappa)=0$};
  \node[pr] (a1) at (0,-2.0) {$(\Acl_1)$\\ uniform $\ell^1$ estimate};
  \node[pr] (m2) at (3.7,-2.0) {$(\mathrm{Mod}_2^{\mathrm{free}})$\\ monotone for $\ptwofree$};
  \draw[fg cite] (mod) -- (err);
  \draw[fg proved] (err) -- (ex);
  \draw[fg proved] (ex) -- (sq);
  \draw[fg proved] ([yshift=2.5mm]a1.east) -- ([yshift=2.5mm]m2.west);
  \draw[fg open] ([yshift=-2.5mm]m2.west) -- node[below,font=\scriptsize] {?} ([yshift=-2.5mm]a1.east);
  \draw[fg cite] (m2) -- (ex);
  \draw[fg cite] (a1.north) -- node[left,font=\scriptsize] {\cite{Nilsson-PR}} (mod.south);
  \draw[fg proved] ([xshift=8mm]a1.south) .. controls +(0,-0.9) and +(0,-1.6) .. node[pos=0.5,below,font=\scriptsize] {direct route (\cref{app:direct})} (ex.south);
  \draw[fg open] (ex.north) to[bend right=30] node[above,font=\scriptsize] {?} (err.east);
  \node[q] (qm) at (0,2.2) {Question~M: is every homogeneous flat $(\mathrm{Mod})$?};
  \node[q] (ql) at (0,-3.85) {Question~L(a): is every homogeneous flat in $\Acl_1$ ($=\Acl_{\mathrm{Alp}}$)?};
  \draw[fgB,dashed,semithick] (qm) -- (mod);
  \draw[fgB,dashed,semithick] (ql) -- (a1);
  \node[fg note,text width=3.9cm,anchor=north] at (11.2,-1.7) {$(\mathrm{Sq})$ holds for every preflat, and $(\mathrm{Ex})$ at every $U$ vanishing off the support of $\Xsq Q$ (\cref{thm:copy}); open in general (\cref{prob:square})};
  \node[fg note,text width=3.4cm] at (0,3.55) {a positive answer to M or to L(a) gives $(\mathrm{Ex})$ for every flat (\cref{s8:cor:LM})};
  \node[pr] (modx) at (3.7,2.2) {$(\mathrm{Mod}^X)$\\ monotone when $\Xsq2^{\otimes k}\pA T$};
  \node[pr] (minor) at (7.5,2.2) {modular minorant\\ $H\le G$, $H\in\mathcal K$};
  \node[pr] (mm) at (11.2,2.2) {$(\mathrm{MM})$: every homogeneous flat has one};
  \draw[fg proved] (mod) -- (modx);
  \draw[fg cite,<->] (modx) -- node[above,font=\scriptsize] {Thm.~\labelcref{thm:MMR}} (minor);
  \draw[fg cite] (minor) -- (err);
  \draw[fg proved] ([xshift=3mm]err.north) -- node[right,font=\scriptsize] {Thm.~\labelcref{thm:ErrMod}} ([xshift=3mm]modx.south);
  \draw[fg open] ([yshift=-3mm]err.west) to[bend left=25] node[below,font=\scriptsize] {?} ([yshift=-3mm]mod.east);
  \draw[fgG,semithick] (minor) -- node[above,font=\scriptsize] {all $G$} (mm);
  \draw[fg cite] (mm.south) to[bend left=20] node[right,font=\scriptsize] {every flat} (ex.north east);
  \node[pr] (qx) at (3.7,4.1) {$(\mathrm{Q}_X)$\\ $\pA=\asym$ from $\Xsq2^{\otimes k}$};
  \node[pr] (qsq) at (7.5,4.1) {$(\mathrm{Q}_{\mathrm{sq}})$\\ eight points};
  \node[pr] (ageo) at (11.2,4.1) {$(\mathrm{A}_{\mathrm{geo}})$\\ geometric spectral points};
  \draw[fg proved] (qx) -- (qsq);
  \draw[fg cite] (qsq) -- node[left,font=\scriptsize,pos=0.35] {Cor.~\labelcref{s8:cor:eight}} (mm);
  \draw[fg cite] (ageo) -- node[right,font=\scriptsize] {Prop.~\labelcref{s8:prop:geo}} (mm);
  \node[fg note,text width=3.0cm] at (8.0,0.65) {for homogeneous $G$:\\ $(\mathrm{Mod}^X)\Leftrightarrow$ minorant $\Leftrightarrow(\mathrm{Err})$};
  \begin{scope}[shift={(3.0,-4.85)}]
    \draw[fg proved] (0,0) -- (0.7,0); \node[anchor=west] at (0.75,0) {proved here};
    \draw[fg cite] (2.7,0) -- (3.4,0); \node[anchor=west] at (3.45,0) {cited, or from a cited theorem};
    \draw[fg open] (8.2,0) -- (8.9,0); \node[anchor=west] at (8.95,0) {open};
  \end{scope}
\end{tikzpicture}
\caption{The chains of \cref{prop:chain} for a single flat, the equivalences of \cref{s8:mm} for a homogeneous flat (middle row), conditions implying $(\mathrm{MM})$ (top row), and Questions~M and~L(a) (dashed boxes). The arrow $(\Acl_1)\Rightarrow(\mathrm{Mod})$ is a result of Nilsson \cite{Nilsson-PR}.}
\label{fig:chain}
\end{figure}
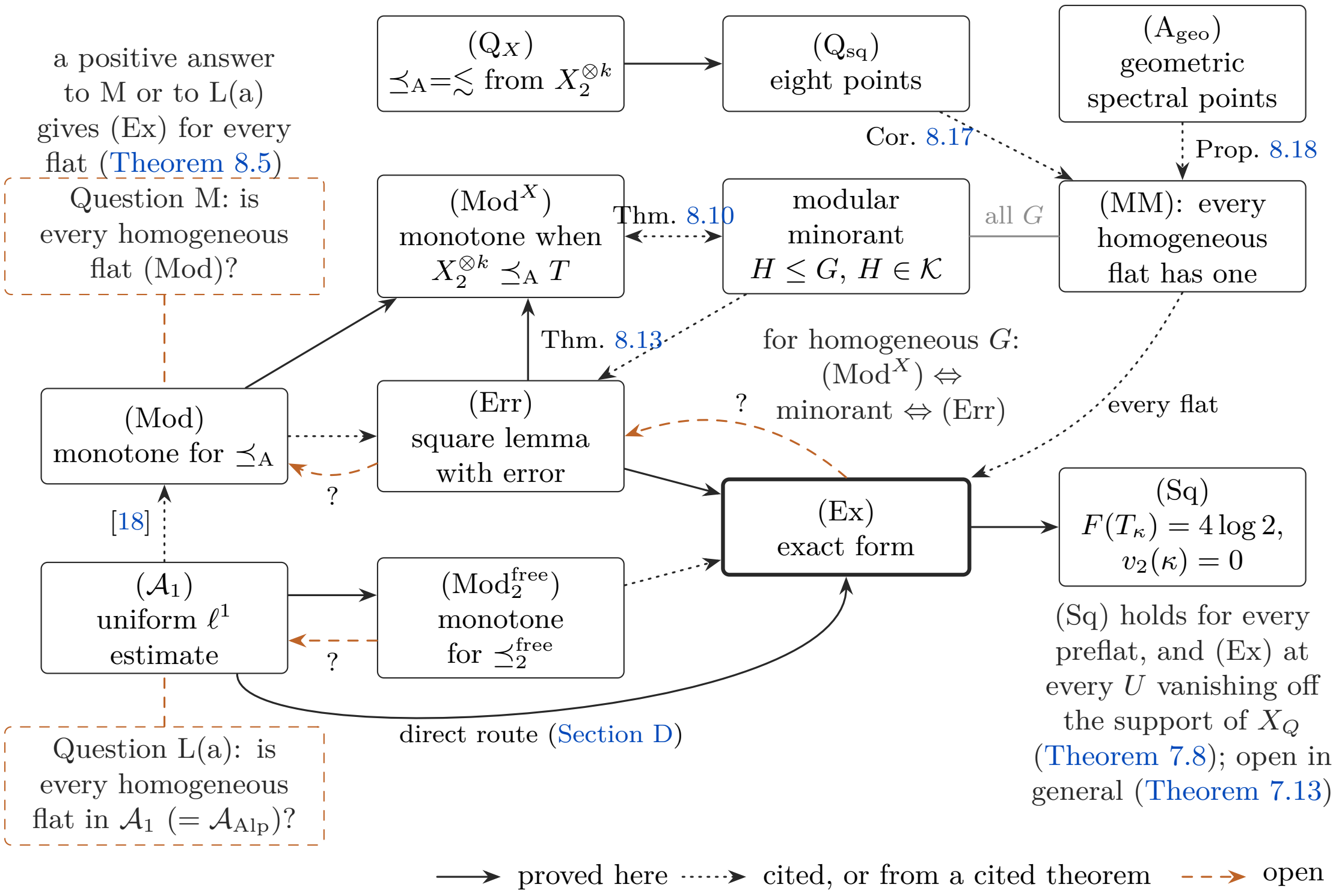

%% file: sections/s_across.tex
\section{Arithmetic tensor geometry across the proofs}\label{sec:across}

The OpenAI manuscripts use arithmetic tensor geometry beyond \ERH{}: in the proofs of the $abc$ conjecture \cite{OAI-ABC}, of the Riemann hypothesis for elliptic curves over $\Q$ and their symmetric powers \cite{OAI-RHE}, of the rank equality of Birch and Swinnerton-Dyer \cite{OAI-BSD} and of Beal's conjecture \cite{OAI-Beal}, and in three intermediate manuscripts on the comparison theorem and its applications \cite{OAI-SAC,OAI-ASH,OAI-EMW}. The Riemann hypothesis is the case $L=\Q$ of \ERH{} and has no separate proof there; even in this case the proof uses a functional over $\overline{\Q}$: ``Even for RH, the local arguments require us to adjoin roots to the coefficient field'' \cite[\S2.5]{OAI-ERH}. For accounts of the individual proofs see \cite{Eto-ERH} (ERH), \cite{Eto-ABC} ($abc$) and \cite{Eto-BSD} (the Riemann hypothesis for elliptic curves and BSD); there is no such account for Beal's conjecture. This section shows what these proofs take from \ATG{} and \ADL{}, and what they have in common. It is an analysis of the sources and proves no theorem: as in \cref{sec:erh}, we describe the sources and their citations without verifying the proofs, and whatever is not a quotation or a cited statement, in particular what an application uses and why, is our reading. \Cref{app:across} gives the detailed tables and quotations.

\subsection{Dependencies across the proofs}\label{across:dep}

A proof can depend on \ATG{} in three ways. A \emph{direct citation} names a result for attribution, for a definition or for comparison, without using it as a step. A \emph{direct mathematical use} takes a cited result as a step of the proof. An \emph{indirect logical dependence} runs through the proof of another cited theorem: \ERH{} uses \cite[Thm.~A.1]{OAI-ADL}, whose proof uses \cite[Thm.~5.8]{OAI-ATG}. \Cref{fig:across-dep} shows the principal paths; \cref{appX:tab:dep} lists the results in detail.

\input{figures/fig_across_dep}

Only two manuscripts use the existence theorem of \ATG{} directly: \ADL{}, in dimension two, and \cite{OAI-RHE}, in every dimension, where it constructs its own comparison theorem. The others receive \ATG{} through a comparison theorem; \cite{OAI-SAC,OAI-ASH} cite the bound \cite[Cor.~4.1]{OAI-ATG} for copies but prove and use their own version \cite[Props.~3.5 and~3.17]{OAI-SAC}, and \cite{OAI-ABC}, \cite{OAI-EMW} and \cite{OAI-Beal} do not cite \ATG{} at all. What the applications receive is therefore not a statement of \ATG{} but three objects: a geometric functional $H$, local functionals at the finite places (and, in \cite{OAI-ABC}, at the infinite ones), and a product inequality relating them. \ATG{} itself presents its main result as a lower bound for approximations with two kinds of error \cite[Thm.~1.1]{OAI-ATG}; \ERH{} and \cite{OAI-ABC} call arithmetic tensor geometry a theory ``developed with AI'' and do not present the product inequality as their own contribution.

\subsection{Four forms of the product inequality}\label{across:forms}

The product inequality comes in four forms: the \emph{upper-bound form} \cite[Thm.~4.2]{OAI-ERH}, which is \cref{s5:thm:input}; the \emph{distribution form} \cite[Thm.~9.1]{OAI-ABC}, a restatement of \cite[Thm.~A.1(1)--(3)]{OAI-ADL}; the \emph{law form} \cite[Thm.~1.3]{OAI-SAC}; and the \emph{fixed-average form} \cite[Thm.~3.5]{OAI-RHE}. \Cref{across:tab:forms} separates what each theorem guarantees from what the applications use (full statements: \cref{appX:tab:forms}); the forms differ in their objects and order of choices, and we do not identify them.

\begin{table}[ht]
\centering\footnotesize
\caption{The four forms of the product inequality, in brief. The upper part is what each theorem guarantees; the last row is what the applications citing it use; the sources do not compare the forms. Full statements: \cref{appX:tab:forms}.}\label{across:tab:forms}
\begin{tabularx}{\textwidth}{@{}>{\raggedright\arraybackslash}p{2.1cm}>{\raggedright\arraybackslash}X>{\raggedright\arraybackslash}X>{\raggedright\arraybackslash}X>{\raggedright\arraybackslash}X@{}}
\toprule
& upper-bound & distribution & law & fixed-average\\
\midrule
local side & a set of admissible functionals per finite place and scale; $B_v(T)$ its supremum & a distribution at each place & one law per prime & a family and a fixed average per place and scale\\
order of choices & $H$ before field, scale and $T$; the set before $T$, $B_v$ at $T$ & $K$, then $H$, then distributions & $H$ and the laws before $K$, $\lambda$, $T$ & $K$, then $H$, then families, before $T$\\
scale & each $\lambda$ separately; no dilation law & each $\theta$ separately; $H$ independent of $\theta$ & all $\lambda>0$ at once, $P_\lambda(T;\mathbf x)=\lambda P_1(T;\mathbf x/\lambda)$ & $1/t$, $t\in\Z_{\ge1}$\\
placements & plane & plane & plane & Euclidean space of any dimension $\times$ tripods\\
local functionals at & finite places & all places & finite places & finite places\\
tensors & all nonzero, over $L$ & all nonzero, over $K$ & algebraic integer entries & all nonzero over $K$; $S_f$ contains the places where $T$ is not integral\\
\midrule
used by\phantomsection\label{appX:tab:used} & \cite[Thm.~11.2]{OAI-ERH} (reading: \cite{Eto-ERH}): \eqref{s5:eq:PF} for integral tensors, $B_v(T)$ tensor by tensor, one $\lambda=c/t$ at all finite places, $H$ independent of $\lambda$ and the field; no common law, no local functionals at infinite places & \cite{OAI-ABC} (reading: \cite{Eto-ABC}): local functionals at infinite places \cite[Lemma~9.2]{OAI-ABC}, expected gaps at finite places \cite[Prop.~9.4]{OAI-ABC}, $H$ independent of $\theta$ & \cite{OAI-ASH} (hence \cite{OAI-Beal}), \cite{OAI-EMW}: one realisation within one scale, scales $\lambda_b\to0$ one at a time, integral tensors, the extension of \cite[Prop.~2.5]{OAI-SAC}; one realisation across scales not found & \cite{OAI-RHE}, \cite{OAI-BSD} (reading: \cite{Eto-BSD}): averages independent of $T$, one scale $1/t$ at a time, then $t\to\infty$; whether higher-dimensional apartments are needed is not stated\\
\bottomrule
\end{tabularx}
\end{table}

\emph{Why each form.} Each form answers a need of its source: a functional chosen before the field and the scale (upper-bound), local functionals at the infinite places and two scales (distribution), the evaluation of several tensors at one realisation (law), and averages independent of the tensor in every dimension (fixed-average). \ERH{} enlarges the field and varies $\lambda=c/t$: ``$H$ is chosen once, before the field, the parameter $\lambda$ and the tensor'', and ``a different functional may approach the supremum for each $T$'' \cite[\S4.3]{OAI-ERH}. \cite{OAI-ABC}: ``We fix this $H$ once for $K$. We will use a small $\theta$ for heights and a large one for reduction'' \cite[\S9]{OAI-ABC}; its height estimate \cite[Lemma~9.2]{OAI-ABC} uses local functionals at the infinite places. \cite{OAI-SAC} passes from suprema to laws: with one law per prime ``we can now evaluate all tensors in a construction at the same realization, even at different scales, before taking expectations'' \cite[\S1.2]{OAI-SAC}; \cite{OAI-ASH}: ``we need to encode several measurements of the same value. We can compare them at one realization before taking expectations'' \cite[\S4.2]{OAI-ASH}. \cite{OAI-RHE} averages the local deficit ``over a family fixed independently of $T$'' and needs ``a single choice of functionals on the union of apartments of arbitrarily large dimension'' (\cite{OAI-RHE}, after its Theorem~3.5). The reason given there is that local conditions prescribed separately at each prime leave ``no common space of sections on which to interchange the factors'', so that many intersections, their reductions and their degrees must be kept ``in a single approximation'' (\cite{OAI-RHE}, sketch of Chapter~4); the higher-dimensional apartments serve this simultaneous approximation of filtrations in large tensor powers \cite[Thm.~4.41]{OAI-RHE}, and that they are needed is not shown. \cite{OAI-BSD} uses the same choice for all tensors of its comparison.

We know no single order of strength among the forms: \cref{appX:tab:impl} lists the implications we found, with their scope, and none of the missing implications is known to fail. From bounds for suprema at one scale and one field, \cite[\S3.2.2.1]{OAI-RHE} (as \cite[\S A8]{OAI-ADL}) produces one law per place; that these suprema are the $B_v$ of \cref{s5:thm:input} is our reading. We found no derivation from the upper-bound form of the full form of \cite[Thm.~A.1]{OAI-ADL}, with local functionals at the infinite places. The upper-bound form, the only one used in this paper, gives Alp\"oge's input for the restriction of its functional (\cref{s5:cor:inputD}); the converse uses \cite{Rodgers-R2} (\cref{s5:prop:R2input}).

\subsection{Local and geometric functionals}\label{across:functionals}

At finite places all four forms use local functionals defined by the three rules of \cref{s5:def:tf}: in the plane for the first three and, for the fixed-average form, with an abstract width on sets of points in higher-dimensional apartments, which in the plane with $w=\mw$ gives the same kind (\cref{s5:rem:tf}(a)). \Cref{s5:lem:tfrules} applies to the planar ones. At infinite places the sources use other rules (\cref{s5:rem:tf}(b)), and some consequences change (\cref{across:tab:places}).

\begin{table}[ht]
\centering\scriptsize
\caption{Consequences of the rules at finite and at infinite places. Finite places: \cref{s5:lem:tfrules}. Infinite places: the rules of \cite[Thm.~A.1(2)]{OAI-ADL} and \cite[Thm.~9.1(ii)]{OAI-ABC}.}\label{across:tab:places}
\begin{tabularx}{\textwidth}{@{}>{\raggedright\arraybackslash}p{4.4cm}>{\raggedright\arraybackslash}X>{\raggedright\arraybackslash}X@{}}
\toprule
& finite place & infinite place\\
\midrule
value with all legs at one point & $\lambda\log\|T\|_v$, maximum norm & $\lambda\log\|T\|_2$ (from the rules; the sources state the case of a wire)\\
wire with both ends at one point & $0$ & $\tfrac\lambda2\log q$\\
movement bound & follows from the rules & a separate property in \cite[Thm.~A.1(2)]{OAI-ADL}\\
joint convexity, translation invariance of one functional & follow from the rules & not stated; \ADL{} states translation invariance of the distributions\\
\bottomrule
\end{tabularx}
\end{table}

The same definition, over $\Q$ with the trivial valuation, gives exactly the flats, and the homogeneous ones are the elements of $\Gcl$ (\cref{s3:prop:tfflat}). So the restriction to rational planar tensors of the functional $H$ of \cite[Thm.~1.3]{OAI-SAC}, which \cite{OAI-ASH} and \cite{OAI-EMW} use, is in $\Gcl$; for \cref{s5:thm:input} this is \cref{s3:prop:classes}(c), and for \cite[Thm.~9.1]{OAI-ABC} it holds through \cite[Thm.~A.1(1)]{OAI-ADL}, which includes homogeneity. The $H$ of \cite{OAI-RHE} is built from a minimal modular flat in each dimension (proof of \cite[Thm.~3.27]{OAI-RHE}) and extended to tripods; it is not claimed to be minimal, and we have not compared its restriction to the plane.

\subsection{The common mathematical mechanism}\label{across:properties}

\Cref{fig:across-mech} shows a mechanism that the proofs share; \cref{across:tab:props} gives the places in the sources. It is a common structure, not an identity of proofs, and none of the sources proves that any of its ingredients is necessary for its application; the distinction of \cref{s6:fixed}, items (i)--(iii), applies to each.

\input{figures/fig_across_mech}

\emph{Amplification and additivity.} As in \cref{s5:steps}, the power $T^{\otimes N}$ of a tensor has larger alphabets, and additivity makes its value exactly $N$ times that of $T$, so that an inequality for the power can be read per copy. \ADL{} sets additivity, with monotonicity, as the basic requirement: the quantity to be measured ``is additive under tensor product and cannot increase under the allowed maps. These two requirements still make sense for any number of factors. They are the starting point of the theory of arithmetic tensor geometry'' (\ADL{}, introduction). Additivity also serves the choice of one law for all tensors, through a single product $\prod_iT_i^{\otimes m_i}$ \cite[\S3.2.2.1]{OAI-RHE}, \cite[\S A8]{OAI-ADL}.

\emph{The sum law.} Without the direct-sum rule, $P_v=H+\lambda\log\|\cdot\|_v$ would be a local functional and the product inequality would reduce to the product formula (\cref{s5:def:tf}). With it, a local functional sees cancellation among entries: for $\begin{psmallmatrix}1&1\\1&1+p\end{psmallmatrix}$ it detects a saving that the greatest common divisor of the entries does not see \cite[\S2.5]{OAI-ERH}; and a sum of several components is bounded by their values with a loss depending only on the width and the number of summands (\cref{s5:lem:tfrules}(b)). The sum law also bounds the value of a combination of congruences at different primes (\cref{s6:lem:crt}). At infinite places the rule carries the correction $\lambda/2$, which \ADL{} obtains from ``a parity construction'' (\cite[\S A1]{OAI-ADL}; carried out in \cite[Lemma~A.11 and \S A8]{OAI-ADL}).

\emph{Uniformity and division by the number of copies.} Each proof, or a result that it cites, inserts $N$ copies of a tensor into an inequality and divides by $N$; on Alp\"oge's side the same step occurs in the derivation of \eqref{s5:eq:alpPF} (\cref{s5:steps}). The limit gives the estimate if the error before division is $o(N)$, uniformly in the alphabets, which grow with $N$. This condition is sufficient, and it is the one that the arguments verify; its necessity is not shown. Constant losses and losses of order $\log N$, for instance from polynomially many types, are allowed, and the errors in the sources are of these kinds (\cref{across:tab:props}). \cite{OAI-ABC} states what is at stake: ``The error in this bound is independent of $m$ and $m_*$. Estimating each position separately would allow an extra term proportional to $\log m$, enough to account for the entire gain in the next step'' \cite[\S1]{OAI-ABC}.

\emph{The product inequality and the local estimates.} The product inequality joins the local and the global sides. In \cite[\S4]{OAI-ERH}: ``For a single tensor, Theorem 4.2 bounds the total saving from divisibility at the finite places by the sizes of the coefficients at infinity'' (its Theorem~4.2 is \cref{s5:thm:input}). For a scalar it is the product formula. For an integral tensor each finite term is a saving, and a lower bound for the savings, from the arithmetic of the problem, meets the upper bound given by the size at infinity; in \ERH{} through \cite[Thms.~11.2, 5.5 and~5.6]{OAI-ERH} (\cref{s5:steps}). In \ERH{} the product inequality enters only the upper bound: the construction of \cite[Thm.~5.6]{OAI-ERH} holds for any $H$ as in its Theorem~4.2 and ``requires no prime excess inequality''. In \cite{OAI-ABC} it enters both sides, the upper bound through \cite[Lemma~9.2 and Prop.~9.3]{OAI-ABC} and the passage to residue fields on the lower side through \cite[Prop.~9.4]{OAI-ABC}. In \cite{OAI-RHE} the same comparison of a global lower bound with local upper bounds for one arithmetic degree ``yields enough cancellation in weighted sums of Frobenius traces to rule out zeros off the critical line'' (\cite{OAI-RHE}, abstract). The local functionals measure divisibility at one place compatibly with products, point maps and direct sums; the scale $\lambda$ sets the exchange rate between the size of coefficients and the geometry \cite[\S1.2]{OAI-SAC} (\cref{appX:props}); \ERH{} uses one small $\lambda$, \cite{OAI-ABC} a small and a large one. \phantomsection\label{across:local}The problem-specific lower bounds are not part of arithmetic tensor geometry: in \ERH{} the tag pressure inequality \cite[Thm.~9.2]{OAI-ERH}, which uses Dwork's splitting function; in \cite{OAI-ABC} the decoder of \cite[\S6]{OAI-ABC}; in \cite{OAI-RHE} the harvest inequality \cite[\S3.4.18.4]{OAI-RHE}. The local lower bounds are built on the three rules, not added to them: the Frobenius relation between the evaluations at $u$ and $pu$ gives savings in \cite[Prop.~9.46]{OAI-RHE} and in \cite{OAI-ASH,OAI-Beal} (``tests at $z$ and $pz$ share an input'', \cite[\S1.3]{OAI-Beal}), and the second layer of \cite[Thm.~1.1]{OAI-ASH} over $A_{\mathrm{inf}}$ reads multiplicities (a simple zero contributes nothing, a double zero at an odd prime $n_v\log p$). Neither enters the definition of a tensor functional. \Cref{across:tab:conj} collects, for each conjecture, what arithmetic tensor geometry supplies, the problem-specific construction and how the two are connected.

\input{sections/tab_conj}

\subsection{Existence problems and remaining questions}\label{across:existence}

Two existence problems have to be kept apart. Alp\"oge's proof needs one homogeneous flat in $\Acl_{\mathrm{Alp}}$ (\cref{s5:thm:lsing}), obtained from the root statement through a minimal homogeneous modular flat (\cref{s3:thm:existence}). OpenAI's proofs need a geometric tensor functional with a comparison in one of the forms of \cref{across:forms}, constructed over each totally imaginary field from the modular spectral flats of \cite[Thm.~5.8]{OAI-ATG} as a pointwise minimal functional, modular for $\pB$ \cite[Lemma~A.5]{OAI-ADL}, and in \cite{OAI-RHE} from a minimal modular flat in each dimension; the functionals over $\overline{\Q}$ of \cref{s5:thm:input} and \cite[Thm.~1.3]{OAI-SAC} are limits of the former by compactness, for which neither property is claimed.

\emph{Modularity and minimality.}\phantomsection\label{across:modular}\phantomsection\label{appX:modular} These are tools of the existence proofs, not ingredients of the mechanism of \cref{fig:across-mech}. In the sources we have checked they occur only there: in the proof of \cite[Thm.~5.8]{OAI-ATG} and the results of its Part~II, which assume a modular flat (in \ATG{} in Lemmas~5.3, 5.5 and~5.10, the lower bounds of Part~II and several steps of Part~III); in the construction of $H$ \cite[Lemma~A.5]{OAI-ADL} and the proof of its height estimate \cite[Lemma~A.6]{OAI-ADL}; and in every dimension in the proof of \cite[Thm.~3.27]{OAI-RHE}. Modularity turns a comparison with two kinds of error into an inequality between values (``We will show $D\preceq Y$, contrary to $H(Y)<H(D)$'' \cite[\S A6]{OAI-ADL}); minimality supplies lower bounds (\cite[Lemma~A.5]{OAI-ADL}; proof of \cite[Thm.~3.27]{OAI-RHE}, where ``Minimality already implies homogeneity''). The statements delivered, \cite[Thm.~1.1]{OAI-ATG}, \cite[Thm.~A.1]{OAI-ADL} and \cite[Thm.~3.5]{OAI-RHE}, mention neither; \ERH{}, \cite{OAI-ABC}, \cite{OAI-SAC}, \cite{OAI-ASH}, \cite{OAI-EMW} and \cite{OAI-Beal} use neither; \cite{OAI-ABC} derives a height estimate of the type of \cite[Lemma~A.6]{OAI-ADL} from \cite[Thm.~A.1]{OAI-ADL}, in \cite[Lemma~9.2]{OAI-ABC}; and \cite{OAI-RHE} states that its local maximisation and its choice of laws use no modularity. The preorders differ: \ATG{} uses $\pM$ on rational tensors, \ADL{} the blocked comparison $\pB$ over a number field, and \cite[Def.~3.31]{OAI-RHE} a comparison over a number field with coefficients in $O_K[1/2]$ and no block condition; over $\Q$ the last agrees with $\pM$, as \cite{OAI-RHE} checks in the proof of its Theorem~3.27, hence with $\pA$ on integral tensors (\cref{thm:preorder-eq}); its relation to $\pB$ over a number field is not stated in any source we know, and the result of Gehring cited in \cref{s4:sub:blocked} concerns rational tensors.

For a given functional the problems are linked. The restriction of any functional with the property of \cref{s5:thm:input} lies in $\Acl_1$, gives Alp\"oge's input and is modular by the result of Nilsson cited after \cref{prob:modular}, without \cite{Rodgers-R2} (\cref{s5:prop:inputA1,s5:cor:inputD}); the functional of \ADL{} is modular for $\pB$ by construction anyway. Through \cite[Thms.~3.3 and~2.2]{Rodgers-R2} and the inclusion $\Acl_2\subseteq\Acl_1$ of \cref{s6:prop:versions}, the same holds for the restriction of a functional over a totally imaginary field that admits, at one positive price, a comparison with all four clauses of \cite[Thm.~A.1]{OAI-ADL} \cite[Def.~3.2]{Rodgers-R2}. Conversely, by \cite[Thms.~3.3 and~7.1]{Rodgers-R2}, the distinguished member obtained from Alp\"oge's family lies in $\Acl_2$ and extends to a functional with the property of \cref{s5:thm:input} (\cref{s5:prop:R2input}), not known to agree with that of \ADL{}.

%% file: figures/fig_across_dep.tex
\input{figures/style}
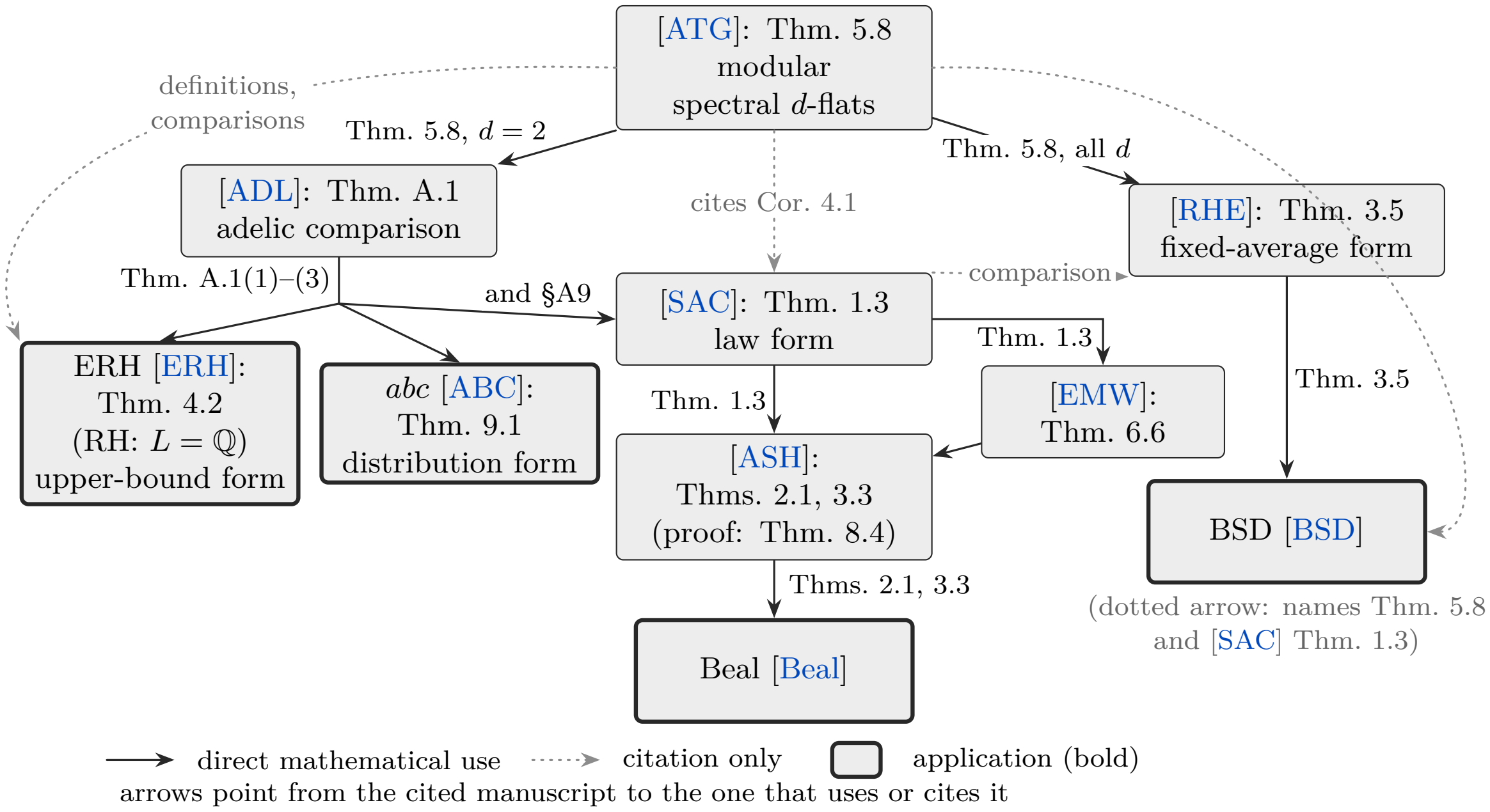
\begin{figure}[tbp]
\centering
\begin{tikzpicture}[fg,yscale=0.8,
  src/.style={fg cited,text width=3.05cm,minimum height=0.95cm},
  app/.style={fg cited,very thick,text width=2.65cm,minimum height=1.05cm},
  lab/.style={font=\scriptsize,fill=white,inner sep=1pt,align=center}]
  \node[src] (atg) at (5.6,0) {\ATG: Thm.~5.8\\ modular spectral $d$-flats};
  \node[src] (adl) at (1.1,-1.85) {\ADL: Thm.~A.1\\ adelic comparison};
  \node[src] (rhe) at (10.9,-2.1) {\cite{OAI-RHE}: Thm.~3.5\\ fixed-average form};
  \node[src] (sac) at (5.6,-3.25) {\cite{OAI-SAC}: Thm.~1.3\\ law form};
  \node[src,text width=2.3cm] (emw) at (9.0,-4.45) {\cite{OAI-EMW}: Thm.~6.6};
  \node[src] (ash) at (5.6,-5.55) {\cite{OAI-ASH}: Thms.~2.1, 3.3\\ (proof: Thm.~8.4)};
  \node[app] (erh) at (-0.75,-4.6) {ERH \ERH: Thm.~4.2\\ (RH: $L=\Q$)\\ upper-bound form};
  \node[app] (abc) at (2.35,-4.6) {$abc$ \cite{OAI-ABC}: Thm.~9.1\\ distribution form};
  \node[app] (beal) at (5.6,-7.8) {Beal \cite{OAI-Beal}};
  \node[app] (bsd) at (10.9,-6.0) {BSD \cite{OAI-BSD}};
  \draw[fg proved] (atg.south west) -- node[lab,pos=0.55,above left=0pt] {Thm.~5.8, $d=2$} (adl.north east);
  \draw[fg proved] (atg) -- node[lab,pos=0.5] {Thm.~5.8, all $d$} (rhe);
  \coordinate (j) at (1.1,-3.05);
  \draw[draw=ink,semithick] (adl.south) -- node[lab,left=1pt] {Thm.~A.1(1)--(3)} (j);
  \draw[fg proved] (j) -- (erh.north);
  \draw[fg proved] (j) -- (abc.north);
  \draw[fg proved] (j) -- node[lab,above=1pt,pos=0.72] {and \S A9} (sac.west);
  \draw[fg cite,draw=fgG] (atg) -- node[lab,pos=0.5,text=black!60] {cites Cor.~4.1} (sac);
  \draw[fg proved] (sac) -- node[lab,pos=0.5,left=1pt] {Thm.~1.3} (ash);
  \draw[fg proved] (sac.east) -| node[lab,pos=0.3,below=1pt] {Thm.~1.3} (emw.north);
  \draw[fg proved] (emw) -- (ash);
  \draw[fg proved] (ash) -- node[lab,pos=0.45,right=3pt] {Thms.~2.1, 3.3} (beal);
  \draw[fg proved] (rhe) -- node[lab,pos=0.5,right=1pt] {Thm.~3.5} (bsd);
  \draw[fg cite,draw=fgG] (sac.north east) -- node[lab,pos=0.55,text=black!60] {comparison} (rhe.south west);
  \draw[fg cite,draw=fgG] (atg.west) .. controls +(-4.8,0.2) and +(-0.6,1.8) .. node[lab,pos=0.35,text=black!60] {definitions,\\ comparisons} (erh.north west);
  \draw[fg cite,draw=fgG] (atg.east) .. controls +(5.0,0.2) and +(1.0,0) .. (bsd.east);
  \node[lab,text=black!60,anchor=north,align=center] at ($(bsd.south)+(0,-0.08)$) {(dotted arrow: names Thm.~5.8\\ and \cite{OAI-SAC} Thm.~1.3)};
  \begin{scope}[shift={(-1.3,-8.95)}]
    \draw[fg proved] (0,0) -- (0.7,0); \node[anchor=west,font=\scriptsize] at (0.8,0) {direct mathematical use};
    \draw[fg cite,draw=fgG] (4.4,0) -- (5.1,0); \node[anchor=west,font=\scriptsize] at (5.2,0) {citation only};
    \node[app,minimum height=3.5mm,text width=5mm,inner sep=0pt] at (7.75,0) {};
    \node[anchor=west,font=\scriptsize] at (8.2,0) {application (bold)};
    \node[anchor=west,font=\scriptsize] at (0,-0.45) {arrows point from the cited manuscript to the one that uses or cites it};
  \end{scope}
\end{tikzpicture}
\caption{Principal dependency paths from \ATG{} to the applications. A solid arrow from $X$ to $Y$ means that $Y$ uses the labelled result of $X$ as a step of its proof; a dotted arrow means that $Y$ cites $X$ only (attribution, definitions, comparison). A path of two or more solid arrows is an indirect dependence. Principal paths only; further results used, the citations of \cite[Cor.~4.1]{OAI-ATG} in \cite{OAI-SAC,OAI-ASH}, and the argument adapted from \ADL{} in \cite{OAI-RHE} are in \cref{appX:tab:dep}.}
\label{fig:across-dep}
\end{figure}

%% file: figures/fig_across_mech.tex
\input{figures/style}
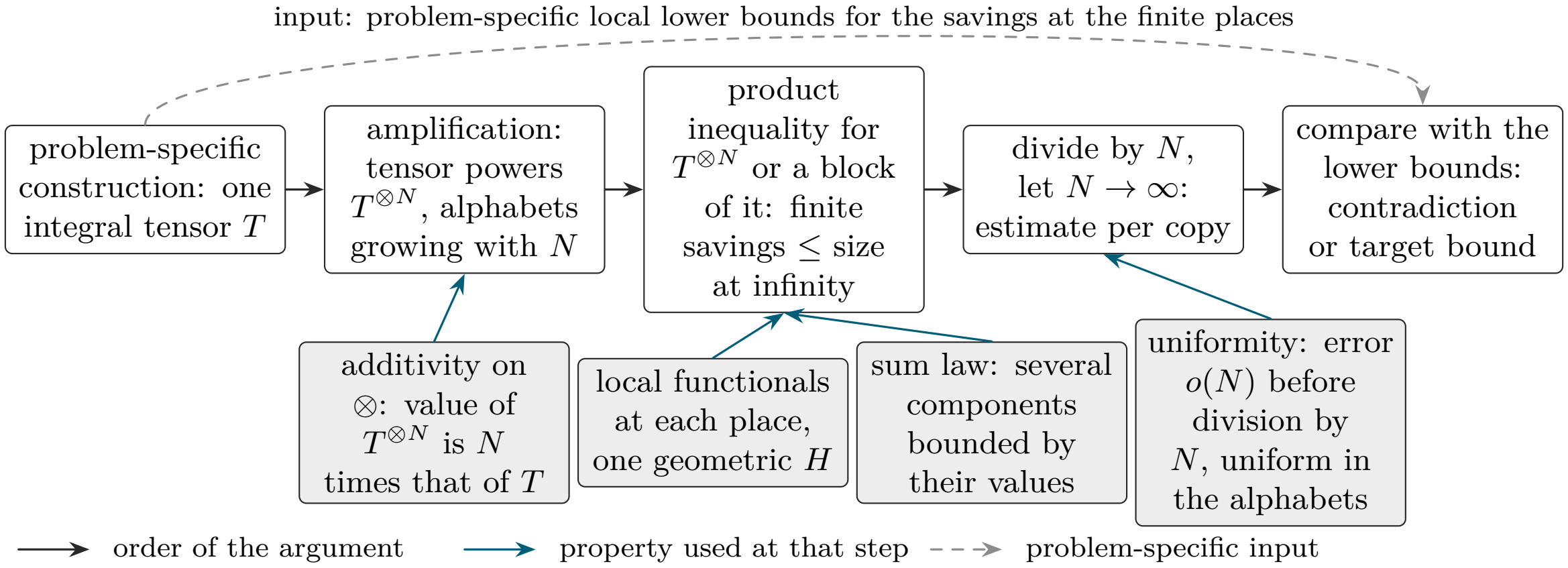
\begin{figure}[tbp]
\centering
\begin{tikzpicture}[fg,
  st/.style={fg box,text width=2.55cm,minimum height=1.15cm},
  pr/.style={fg box,fill=fgFill,text width=2.45cm,minimum height=1.0cm},
  flow/.style={->,draw=ink,semithick},
  use/.style={->,draw=fgA,semithick},
  lab/.style={font=\scriptsize,fill=white,inner sep=1pt,align=center}]
  \node[st] (cons) at (0,0) {problem-specific construction: one integral tensor $T$};
  \node[st] (amp) at (3.15,0) {amplification: tensor powers $T^{\otimes N}$, alphabets growing with $N$};
  \node[st] (pf) at (6.3,0) {product inequality for $T^{\otimes N}$ or a block of it: finite savings $\le$ size at infinity};
  \node[st] (div) at (9.45,0) {divide by $N$, let $N\to\infty$: estimate per copy};
  \node[st] (con) at (12.6,0) {compare with the lower bounds: contradiction or target bound};
  \draw[flow] (cons) -- (amp);
  \draw[flow] (amp) -- (pf);
  \draw[flow] (pf) -- (div);
  \draw[flow] (div) -- (con);
  \draw[->,draw=fgG,semithick,dashed] (cons.north) .. controls +(0,1.0) and +(0,1.0) .. node[lab,pos=0.5,above=1pt,fill=none] {input: problem-specific local lower bounds for the savings at the finite places} (con.north);
  \node[pr] (add) at (2.85,-2.3) {additivity on $\otimes$: value of $T^{\otimes N}$ is $N$ times that of $T$};
  \node[pr] (sum) at (8.35,-2.3) {sum law: several components bounded by their values};
  \node[pr] (loc) at (5.6,-2.3) {local functionals at each place, one geometric $H$};
  \node[pr] (uni) at (11.1,-2.3) {uniformity: error $o(N)$ before division by $N$, uniform in the alphabets};
  \draw[use] (add.north) -- (amp.south);
  \draw[use] (loc.north) -- (pf.south);
  \draw[use] (sum.north) -- (pf.south);
  \draw[use] (uni.north) -- (div.south);
  \begin{scope}[shift={(-1.25,-3.55)}]
    \draw[flow] (0,0) -- (0.7,0); \node[anchor=west,font=\scriptsize] at (0.8,0) {order of the argument};
    \draw[use] (4.4,0) -- (5.1,0); \node[anchor=west,font=\scriptsize] at (5.2,0) {property used at that step};
    \draw[->,draw=fgG,semithick,dashed] (9.0,0) -- (9.7,0); \node[anchor=west,font=\scriptsize] at (9.8,0) {problem-specific input};
  \end{scope}
\end{tikzpicture}
\caption{A mechanism common to the proofs of \cref{fig:across-dep}, as we read them (for the individual proofs see \cite{Eto-ERH,Eto-ABC,Eto-BSD}). Black: order of the argument; blue: step at which a property is used (additivity also when reading per copy); dashed: problem-specific input. The arrows are not implications and do not claim that the properties are necessary; \cref{fig:twosteps} shows the step in the two proofs of ERH. For \cite{OAI-Beal} the tensor steps are those of \cite{OAI-ASH}, which uses \cite{OAI-EMW}. Sources: \cref{across:tab:props}.}
\label{fig:across-mech}
\end{figure}

%% file: sections/tab_conj.tex
\begin{table}[ht]
\centering\scriptsize
\caption{The proofs across the conjectures (manuscript versions), in our reading; no source proves that any ingredient is necessary. Several of OpenAI's proofs also exist as Lean files, which are not sources of this paper. Problem-specific constructions are named only.}\label{across:tab:conj}
\begin{tabularx}{\textwidth}{@{}>{\raggedright\arraybackslash}p{1.9cm}>{\raggedright\arraybackslash}X>{\raggedright\arraybackslash}X>{\raggedright\arraybackslash}X@{}}
\toprule
conjecture (proof) & arithmetic tensor geometry supplies & problem-specific construction & where the two meet\\
\midrule
ERH, RH (\ALP) & a homogeneous flat in $\Acl_{\mathrm{Alp}}$, from the root statement (\cref{s3:thm:existence}) & the number-field argument of \ALP, which receives \eqref{s5:eq:alpPF} as an axiom (\cref{app:sources}) & \eqref{s5:eq:alpPF}, from the uniform estimate on tensor powers divided by the exponent, under the expansion hypothesis (\cref{s5:steps})\\
ERH \cite{OAI-ERH} & upper-bound form, from \cite[Thm.~A.1(1)--(3)]{OAI-ADL} & the tag pressure inequality \cite[Thm.~9.2]{OAI-ERH} & $N$ copies, division by $N$ \cite[Thm.~11.2]{OAI-ERH}; upper bound only\\
RH, $L=\Q$ \cite{OAI-ERH} & \multicolumn{3}{>{\raggedright\arraybackslash}p{12.6cm}@{}}{same upper-bound form, tag pressure argument and connection as the row above; $H$ remains over $\overline{\Q}$}\\
$abc$ \cite{OAI-ABC} & distribution form, from \cite[Thm.~A.1(1)--(3)]{OAI-ADL}, with local functionals at the infinite places & the decoder \cite[\S6]{OAI-ABC} & \cite[Lemma~9.2, Props.~9.3 and~9.4]{OAI-ABC}; both sides\\
RH for elliptic curves \cite{OAI-RHE} & fixed-average form, proved in \cite{OAI-RHE} from \cite[Thm.~5.8]{OAI-ATG} in every dimension & simultaneous approximation \cite[Thm.~4.41]{OAI-RHE}; Frobenius savings \cite[Prop.~9.46]{OAI-RHE}; the harvest inequality \cite[\S3.4.18.4]{OAI-RHE} & \cite[Thm.~3.5]{OAI-RHE} applied to the pressure \cite[Def.~3.9]{OAI-RHE}; cancellation in sums of Frobenius traces\\
BSD, rank \cite{OAI-BSD} & the functional $H$ and the fixed averages of \cite[Thm.~3.5]{OAI-RHE} & its argument for the rank, with phases in the unit quaternions, multiplied by Frobenius at each prime, and the explicit formula & \cite[Thm.~3.5]{OAI-RHE}, with one choice of functionals for all tensors of its comparison\\
Beal \cite{OAI-Beal} & law form, through \cite{OAI-ASH} & tests at $z$ and $pz$ sharing an input, at $2$ and $3$ & the height inequality of \cite{OAI-ASH} against local lower bounds \cite[\S1.3]{OAI-Beal}\\
\bottomrule
\end{tabularx}
\end{table}

%% file: sections/s9_conclusion.tex
\section{Conclusion: what we learned about the integers}\label{sec:conclusion}

\emph{Geometry and arithmetic.} The laws of a flat separate into two layers, and the arithmetic estimate is not known to follow from them. The preflat laws determine the value of a shared label (\cref{s3:thm:meanwidth}) and the maximal value $4\log|Q|$ at the square of every $T_C$ with nonzero rational coefficients, whatever the class of $C$ modulo~$2$ (\cref{thm:copy}). The sum law adds the spectral structure, which controls direct sums, together with joint convexity and translation invariance in the placement (\cref{s3:thm:flatchar}, \cref{app:tiproof}). A geometric functional is invariant under nonzero scalars and under invertible linear maps on the legs, whereas a norm such as $\|T\|_1$ is not; the uniform estimates connect the two through congruences of tensor powers (\cref{s5:divisibility}). The preflat laws do not imply the estimates at several primes, those of $\Acl_1$ and $\Acl_{\mathrm{Alp}}$ (\cref{s6:prop:crofton}); whether the geometric axioms do is Question~L (\cref{prob:central}), and in both proofs a functional satisfying them is provided by an existence theorem.

\emph{The two theories.} The arithmetic inputs of the two proofs are different theorems, a uniform Liouville-type inequality and an adelic comparison, and each proof uses, at one step, an inequality of the shape of the product formula (\cref{s5:steps}). The two theories share their basic notions: on integral tensors Alp\"oge's arithmetic relation coincides with the two-error preorder of \ATG{} (\cref{thm:preorder-eq}), and OpenAI's local functionals at finite places and Alp\"oge's flats are instances of one definition (\cref{s5:def:tf,s3:prop:tfflat}). For a given functional the upper-bound input of OpenAI's proof implies Alp\"oge's input for its restriction (\cref{s5:cor:inputD}); the converse holds, through \cite[Thms.~3.3 and~7.1]{Rodgers-R2}, for elements of $\Acl_2$ (\cref{s5:cor:R2equiv}). The functionals produced by the existence proofs are not known to be equal.

\emph{The common mechanism.} Across OpenAI's proofs, as we read them (\cref{sec:across}), arithmetic tensor geometry combines three things: a geometric quantity, the value of one functional at a fixed placement, additive under tensor products; a spectral structure that controls this value under direct sums; and arithmetic information, a congruence of a tensor power at each prime, made usable by an estimate that is uniform in the alphabets and therefore survives division by the number of copies. The product inequality that carries the third occurs in four forms, with local functionals at the finite places defined by the three rules of one definition.

\emph{Open directions.} Three questions remain; their precise forms are stated where they arise.

Do the geometric axioms force the arithmetic? It is open whether every geometric functional satisfies a uniform Liouville-type estimate (Question~L, \cref{prob:central}) and whether every flat is modular (Question~M, \cref{prob:modular}). The two questions meet at the square, where the exact form of the square lemma is open (\cref{prob:square}, \cref{s8:cor:LM}), and it is not known whether, on rational tensors with at least three legs, the two-error preorder differs from asymptotic restriction (\cref{s4:q:ordinary}).

How far can the existence proofs be simplified? A positive answer to the comparison problem for spectral points on nine points would give Alp\"oge's input from the existence of any flat (\cref{s8:prop:geo}); on OpenAI's side it is open whether every element of $\Acl_{\mathrm{Alp}}$ extends to a functional with the property of the adelic comparison (\cref{s5:connection}).

How are the forms of the product inequality related? The known implications do not arrange the four forms in one order, and no source shows that additivity, the sum law or uniformity is necessary for its application (\cref{across:forms,across:properties}).

\emph{What we learned about the integers.} For a single integer, divisibility by prime powers at all primes together is paid for by its size; this is the product formula. For a placed tensor and a geometric functional $F$, the corresponding statement is the condition of \cref{def:liouville}(b): if, for the primes of a finite set, tensors congruent to the powers of the tensor, one for each prime, have $F$-values lower than those of the powers by a fixed amount per copy, then the combined precision of these congruences, measured per copy, is asymptotically at most the logarithm of the $\ell^1$ norm of the tensor. For the restriction of a functional with OpenAI's upper-bound product inequality this holds with the Euclidean norm (\hyperref[thmF]{Theorem~IV}(b)). At two sites it holds for every geometric functional, since a single minor absorbs the divisibility at all primes at once (\cref{s5:prop:twosites}); beyond two sites it is not known whether the laws of a flat imply it. For integers, divisibility at different primes combines for free; for tensors the Chinese remainder theorem combines the congruences but not the values, and a sum law bounds the value of the combined tensor (\cref{s6:lem:crt}); the preflat laws, which omit it, do not imply the estimate, since the Crofton-type preflat violates it (\cref{s6:prop:crofton}).

%% file: sections/s10_ai_ack.tex
\section*{Acknowledgements}
The author thanks David Gehring for communicating his proof of the inclusion $\pM\subseteq\pB$ (\cref{s4:sub:blocked}, \cite{Gehring-MB}) and his two cases of \cref{s4:q:ordinary} \cite{Gehring-Q47}, and for making the accompanying Lean developments available.

\section*{Use of AI tools}\label{sec:ai}
This work was carried out with AI tools under the author's direction. The reading of the sources (the Lean development \ALP, the OpenAI manuscripts \cite{OAI-ERH,OAI-EUC,OAI-ATG,OAI-ADL,OAI-ABC,OAI-RHE,OAI-BSD,OAI-SAC,OAI-ASH,OAI-EMW,OAI-Beal}, Rodgers' notes \cite{Rodgers-R1,Rodgers-R2} and the preprints of Nilsson and Gehring \cite{Nilsson-PR,Gehring-MB,Gehring-Q47}), the derivations, the exact computations, the Lean formalization and the drafting of this paper were done with Anthropic's Claude models (Claude Fable~5.2 and Claude Opus~5.5, in Claude Code).
A model from another family (OpenAI Codex) was also used to check selected derivations.
The statements described as formalized in \cref{app:repro} have been checked by the Lean kernel.
Any remaining errors are the author's responsibility, and corrections are welcome.

\section*{Data and code availability}
An independent Lean formalization of the results of this paper has been developed using Mathlib alone; its version for the previous release was built successfully in a clean environment, and the files added since were checked one by one with the same toolchain (\cref{app:lean:method}). Its scope, and the results formalized only in files that import Alp\"oge's development or not at all, are described in the introduction and in \cref{app:repro}. The library is currently retained privately pending a final review of its provenance and licensing. Readers interested in the formalization are welcome to contact the author.

%% file: sections/appA_geom.tex
\section{Proofs of the geometric foundations}\label{app:geom}

This appendix gives the proofs of three statements about the functionals of \cref{sec:constructions}: the
mean-width law for preflats (\cref{s3:thm:meanwidth}), in \cref{app:meanwidth}; joint convexity and translation
invariance of flats, in \cref{app:tiproof}; and the comparison of the classes of geometric functionals (\cref{s3:prop:classes,s3:prop:preflat}), in \cref{app:classes}.

\input{sections/appE_meanwidth}
\input{sections/appG_tiproof}
\input{sections/appH_classes}

%% file: sections/appE_meanwidth.tex
\subsection{The mean-width law for preflats}\label{app:meanwidth}

Throughout, $F$ is a preflat. We use only (mono), (mul), (push) and the wire law $d_F(p,q)=|p-q|$, the latter for pairs of points anywhere in the plane, also for points that are not sites of the set under study. The laws (mono), (mul) and (push) are applied only to nonzero tensors; each time this follows from an explicit nonzero entry. We do not use (zero), (add), (const), homogeneity, invariance of $F$ under motions, or convexity of $F$ in the placement; translation invariance and convexity enter only as properties of the mean width $\mw$.

The copying inequality (\cref{appE:copy}) is the construction of \cite[Prop.~5.2]{OAI-EUC}, written over $\Q$ with restrictions in place of a field extension and a closure lemma. The level-set lemma (\cref{appE:level}) is Bini's interpolation argument \cite[Prop.~4.1]{Bini-1980} (see also \cite[Prop.~15.26]{BCS-1997}), applied to the diagonal maps $x\mapsto t^{\varphi_v(x)}$. The triangle bound (\cref{appE:triangle}) is Strassen's restriction of the three wires of a triangle through a set of Behrend \cite{Behrend-1946}, as in \cite{OAI-EUC}, and the use of two far points follows an idea of \cite{OAI-EUC}. We did not find the cutting lemma (\cref{appE:cut}) or its use in the final step in the sources we read, whose proofs pass through convexity in the placement and the sum law; we claim no priority for them.

\emph{Notation.} For a nonempty set $U$ of legs in $V$ and $r\ge1$, $\unit r_U$ is the tensor on $V$ with alphabet $[r]$ at the legs of $U$, a one-letter alphabet at the other legs, and coefficient $1$ exactly when all labels at $U$ agree; so $\unit r_V=\unit r$ and $\EPR_d(u,v)=\unit d_{\{u,v\}}$. A tensor $T$ on $U\subseteq V$ is identified with its extension $T^{\mathrm{ext}}(x)=T(x|_U)$ to $V$ by one-letter alphabets. A finite nonempty set $S\subset\R^2$ is also a placement: one leg at each point of $S$, placed at that point. Put
\[
 \delta(S)=F\placed{\unit2_S}{S}/\log2,\qquad e(S)=\mw(S)-\delta(S).
\]
We write $h_S(u)=\max_{s\in S}\langle s,u\rangle$, $u_\theta=(\cos\theta,\sin\theta)$, $[p,q]$ for a closed segment and $|pq|=|p-q|$. ``Collinear'' includes sets with at most two points.

\subsubsection{Tensor inequalities}

\begin{lemma}[Basic values]\label{appE:basic}
Let $y\colon V\to\R^2$.
\begin{enumerate}[label=\textup{(\alph*)}]
\item If $T\ne0$ is a tensor on $U\subseteq V$, then $F\placed{T^{\mathrm{ext}}}{y}=F\placed{T}{y|_U}$. Renaming legs leaves values unchanged.
\item $F\placed{\unit1}{y}=0$; $F\placed{T}{y}\ge0$ for $T\ne0$; $S\cong T$ with $S,T\ne0$ implies $F\placed{S}{y}=F\placed{T}{y}$. Nonzero tensors on one leg and all-ones tensors have value $0$.
\item $F\placed{\unit q_U}{y}=\delta(y(U))\log q$ for nonempty $U\subseteq V$ and $q\ge1$. In particular $g_F(y)=\delta(y(V))$ and $F\placed{\EPR_d(u,v)}{y}=|y(u)-y(v)|\log d$.
\item $\delta(\{p\})=0$, $\delta(\{p,q\})=|pq|$, and $\delta(A)\le\delta(B)$ for nonempty $A\subseteq B$.
\end{enumerate}
\end{lemma}

\begin{proof}
(a) Let $\iota\colon U\to V$ be the inclusion and fix letters $o_u\in X_u$. By (push), every leg of $\iota_*T$ has the alphabet $Z=\prod_{u\in U}X_u$. The maps $A_v(x,z)=[z(v)=x]\prod_{u\ne v}[z(u)=o_u]$ for $v\in U$ and $A_v(*,z)=[z=o]$ for $v\notin U$ restrict $\iota_*T$ to $T^{\mathrm{ext}}$; the maps $A_v(z,x)=[z(v)=x]$ for $v\in U$ and $A_v(z,*)=1$ for $v\notin U$ restrict $T^{\mathrm{ext}}$ to $\iota_*T$. Apply (mono) twice and (push). Renaming is (push) for a bijection.

(b) $\unit1\otimes\unit1=\unit1$, so (mul) gives $F(\unit1)=2F(\unit1)$. If $T(x^*)\ne0$, the maps $A_v(1,x)=[x=x^*_v]$, one of them multiplied by $T(x^*)^{-1}$, restrict $T$ to $\unit1$. The rest is (mono) in both directions: a nonzero vector and $\unit1$ restrict to each other, and so do the all-ones tensor and $\unit1$.

(c) By (a) we may take $U=V$. Let $S=y(V)$ and $h\colon V\to S$, $h(v)=y(v)$, so that $y=\iota_S\circ h$ with $h$ onto. At $s\in S$ the maps $A_s(i,z_s)=[z_s\text{ is the constant word }i]$ and $A_s(z_s,i)=\prod_{v\in h^{-1}(s)}[z_s(v)=i]$ show $h_*\unit q_V\cong\unit q_S$ (surjectivity of $h$ is used for the first). By (push), $F\placed{\unit q_V}{y}=F\placed{\unit q_S}{S}$. Since $\unit2^{\otimes k}\cong\unit{2^k}$, (mul) gives the value $k\delta(S)\log2$ at $q=2^k$. For $q\ge2$ and $m\ge1$ put $a_m=\lfloor m\log_2q\rfloor$; then $\unit{2^{a_m}}\restr\unit q^{\otimes m}\restr\unit{2^{a_m+1}}$, so $a_m\delta(S)\log2\le mF\placed{\unit q_S}{S}\le(a_m+1)\delta(S)\log2$; let $m\to\infty$. The case $q=1$ is (b), and the value of $\EPR_d$ follows from the wire law.

(d) The first two statements are (b) and the wire law. For $A\subseteq B$ let $\iota\colon A\to B$ be the inclusion. By (push), $F\placed{\iota_*\unit2_A}{B}=\delta(A)\log2$. The tensor $\iota_*\unit2_A$ has the coefficient $[z_a(a)$ is the same for all $a\in A]$, and it is the restriction of $\unit2_B$ by the maps $A_b(z_b,i)=[z_b(b)=i]$ for $b\in A$ and $A_b(z_b,i)=1$ for $b\notin A$. Apply (mono).
\end{proof}

\begin{lemma}[Level sets]\label{appE:level}
Let $T\ne0$ be a tensor on $V$, $y$ a placement, $U\subseteq V$ nonempty, and $\varphi_v\colon X_v\to\Z$ for $v\in U$; put $\varphi_v=0$ for $v\notin U$, $\Phi(x)=\sum_v\varphi_v(x_v)$ and $T^{[N]}(x)=T(x)\,[\Phi(x)=N]$.
\begin{enumerate}[label=\textup{(\alph*)}]
\item If $0\le\Phi\le D$ on the support of $T$, then $T^{[N]}\restr\unit{D+1}_U\otimes T$; hence, if $T^{[N]}\ne0$, $F\placed{T^{[N]}}{y}\le F\placed{T}{y}+\delta(y(U))\log(D+1)$.
\item If $\Phi\ge0$ on the support of $T$ and $T^{[0]}\ne0$, then $F\placed{T^{[0]}}{y}\le F\placed{T}{y}$.
\end{enumerate}
\end{lemma}

\begin{proof}
(a) Choose distinct nonzero $t_0,\dots,t_D\in\Q$; by Vandermonde there are $w_\ell\in\Q$ with $\sum_\ell w_\ell t_\ell^k=[k=N]$ for $0\le k\le D$. Fix $v_0\in U$. At $v\in U$ use the map $(\ell,x')\mapsto[x=x']\,t_\ell^{\varphi_v(x)}$, multiplied by $w_\ell$ at $v_0$; at $v\notin U$ use the identity. The shared label forces one $\ell$ on $U$, so the image at $x$ is $\sum_\ell w_\ell t_\ell^{\Phi(x)}T(x)=T^{[N]}(x)$. Negative local exponents are allowed since $t_\ell\ne0$. The bound follows from (mono), (mul) and \cref{appE:basic}(c).
(b) Let $D=\max\Phi$ on the support of $T$. On $T^{\otimes n}$ use the weights summed over the $n$ copies. On the support of $T^{\otimes n}$ the total weight lies in $[0,nD]$ and vanishes only if it vanishes on every copy, so $(T^{\otimes n})^{[0]}=(T^{[0]})^{\otimes n}$. By (a) and (mul), $nF\placed{T^{[0]}}{y}\le nF\placed{T}{y}+\delta(y(U))\log(nD+1)$; divide by $n$ and let $n\to\infty$.
\end{proof}

Part (b) is the case of monotonicity under degeneration in which the degeneration is given by local weights.

\begin{lemma}[Copying a shared label; after {\cite[Prop.~5.2]{OAI-EUC}}]\label{appE:copy}
Let $I\subseteq J\subset\R^2$ be finite with $|I|=r\ge1$, and let $z\in\R^2\setminus J$. Then
\[
 \delta(J\cup\{z\})+\delta(I)\le\delta(J)+\delta(I\cup\{z\}).
\]
\end{lemma}

\begin{proof}
Write $I=\{p_1,\dots,p_r\}$, fix $q\ge2$ and let all letters range over $\{0,\dots,q-1\}$. The legs are the points of $J\cup\{z\}$. The alphabets carry a letter $h$ at each point of $J\setminus I$, a pair $(h,v_i)$ at $p_i$, and a letter $g$ at $z$. Let $X$ be the tensor with coefficient $[$all letters $h$ agree$]$. It is $\unit q_J$ times the all-ones tensor in the letters $v_i,g$, so $F(X)=\delta(J)\log q$ by (mul) and \cref{appE:basic}(b),(c).

\emph{Step 1.} On $U=I\cup\{z\}$ take the weights $\varphi_{p_1}=q-1-h+(r-1)v_1$, $\varphi_{p_i}=q-1-v_i$ for $i\ge2$, and $\varphi_z=g$. They are nonnegative, and $0\le\Phi\le D=2r(q-1)$. On the support of $X$, $\Phi=r(q-1)+g-h+(r-1)v_1-\sum_{i\ge2}v_i$, so $\Phi=N:=r(q-1)$ if and only if $g=h+\sum_{i\ge2}v_i-(r-1)v_1$. Let $T_1=X^{[N]}$. By \cref{appE:level}(a),
\[
 F(T_1)\le\delta(J)\log q+\delta(I\cup\{z\})\log\big(2r(q-1)+1\big).
\]
\emph{Step 2.} Take $\varphi'_z=g^2$, $\varphi'_{p_1}=-h^2+2(r-1)hv_1$ and $\varphi'_{p_i}=-2hv_i$ for $i\ge2$. On the support of $T_1$ the total is $g^2-h^2-2h(g-h)=(g-h)^2\ge0$, with equality if and only if $g=h$. Let $T_2=T_1^{[0]}$; then $F(T_2)\le F(T_1)$ by \cref{appE:level}(b).

\emph{Step 3.} Take $\psi_{p_i}=v_i^2$ for $i\ge2$ and $\psi_{p_1}=-(r-1)v_1^2$. On the support of $T_2$, where $\sum_{i\ge2}v_i=(r-1)v_1$, the total is $\sum_{i\ge2}(v_i-v_1)^2\ge0$, with equality if and only if all $v_i$ agree. Let $T_3=T_2^{[0]}$; then $F(T_3)\le F(T_2)$. (For $r=1$, Step 1 already forces $g=h$, and Steps 2 and 3 change nothing.)

\emph{Step 4.} The tensor $T_3$ has coefficient $1$ exactly when all $h$ agree, $g=h$ and all $v_i$ agree. After renaming letters it is $\unit q_{J\cup\{z\}}\otimes\unit q_I$. It is nonzero, so $T_2$ and $T_1$ are nonzero as well, as the uses of \cref{appE:level} require. By (mul) and \cref{appE:basic}(c), $F(T_3)=(\delta(J\cup\{z\})+\delta(I))\log q$. Combining the steps, dividing by $\log q$ and letting $q\to\infty$ gives the claim.
\end{proof}

\begin{corollary}[Consequences of copying]\label{appE:submod}
The function $\delta$ has the following properties.
\begin{enumerate}[label=\textup{(\alph*)}]
\item If $A,B\subset\R^2$ are finite and $A\cap B\ne\emptyset$, then $\delta(A\cup B)+\delta(A\cap B)\le\delta(A)+\delta(B)$.
\item For distinct $x_0,\dots,x_k$, $\delta(\{x_0,\dots,x_k\})\le\sum_{i=1}^k|x_{i-1}x_i|$. If $S$ is collinear, $\delta(S)=\operatorname{diam}S$.
\item If $J$ is finite and nonempty and $C\subset\operatorname{conv}J$ is finite, then $\delta(J\cup C)=\delta(J)$.
\end{enumerate}
\end{corollary}

\begin{proof}
(a) Let $B\setminus A=\{z_1,\dots,z_k\}$, $J_i=A\cup\{z_1,\dots,z_i\}$ and $I_i=(A\cap B)\cup\{z_1,\dots,z_i\}$. \Cref{appE:copy} gives $\delta(J_{i+1})-\delta(J_i)\le\delta(I_{i+1})-\delta(I_i)$; sum over $i<k$.
(b) Let $M=\bigotimes_{i=1}^k\EPR_q(x_{i-1},x_i)$, so $F(M)=\sum_i|x_{i-1}x_i|\log q$ by (mul) and \cref{appE:basic}(c). At an interior point $x_i$ the alphabet is $[q]\times[q]$; the map $(j,j')\mapsto[j=j'=m]$ there and the identity at $x_0,x_k$ restrict $M$ to $\unit q$ on all $k+1$ points. If $S$ is collinear with at least two points, order it along its line; the path length is $|pq|$ for the two extreme points $p,q$, and $\delta(S)\ge\delta(\{p,q\})=|pq|$ by \cref{appE:basic}(d).
(c) Let $c\in[p,q]\setminus J$ with $p,q\in J$. By (a) with $A=J$, $B=\{p,q,c\}$, and by (b), $\delta(J\cup\{c\})+|pq|\le\delta(J)+|pq|$; the reverse inequality is \cref{appE:basic}(d). For $z\in\operatorname{conv}J$, Carath\'eodory's theorem \cite[Thm.~1.1.4]{Schneider-2014} gives $z=\alpha a+\beta b+\gamma c$ with $a,b,c\in J$, convex weights; if $\beta+\gamma>0$, the point $z'=(\beta b+\gamma c)/(\beta+\gamma)$ lies on $[b,c]$ and $z$ on $[a,z']$, so $\delta(J)\le\delta(J\cup\{z\})\le\delta(J\cup\{z',z\})=\delta(J)$. Induct over the points of $C$, using $\operatorname{conv}(J\cup C')=\operatorname{conv}J$ for $C'\subseteq\operatorname{conv}J$.
\end{proof}

\begin{lemma}[Triangle bound]\label{appE:triangle}
For pairwise distinct $a,b,c\in\R^2$, $2\delta(\{a,b,c\})\le|ab|+|bc|+|ca|$.
\end{lemma}

\begin{proof}
Let $n\ge6$ and $m=\lfloor n/3\rfloor$. By Behrend \cite{Behrend-1946} there are an absolute $c_0>0$ and $B\subseteq\{0,\dots,m-1\}$ without three-term arithmetic progressions and with $|B|\ge me^{-c_0\sqrt{\log m}}$. Let $M=\EPR_n(a,c)\otimes\EPR_n(a,b)\otimes\EPR_n(b,c)$: the point $a$ carries $(i,j)$, $b$ carries $(j',k)$, $c$ carries $(i',k')$, and $M=[i=i'][j=j'][k=k']$. By (mul) and \cref{appE:basic}(c), $F(M)=(|ac|+|ab|+|bc|)\log n$. Delete letters (a restriction by $0/1$ diagonal maps): keep $(i,j)$ at $a$ with $j-i\in B$, $(j,k)$ at $b$ with $k-j\in B$, and $(i,k)$ at $c$ with $k-i\in2B$. A surviving triple has $b_1+b_2=2b_3$ with $b_1,b_2,b_3\in B$, so $b_1=b_2=b_3=\beta$ and the triple is $(i,i+\beta,i+2\beta)$; all such triples with $0\le i<m$ and $\beta\in B$ survive. Each local pair determines the triple, so the restricted tensor is a sum of $m|B|$ products $e_{a(\sigma)}\otimes e_{b(\sigma)}\otimes e_{c(\sigma)}$ with injective local coordinates, and $\unit{m|B|}$ is a restriction of it. Hence $\delta(\{a,b,c\})\log(m|B|)\le F(M)$, and $\log(m|B|)/\log n\to2$.
\end{proof}

\subsubsection{Plane geometry}

\begin{lemma}[Mean width]\label{appE:width}
Let $S,S'\subset\R^2$ be finite and nonempty.
\begin{enumerate}[label=\textup{(\alph*)}]
\item $\mw(S+c)=\mw(S)$ for $c\in\R^2$, and $\mw(S')=\mw(S)$ if $S\subseteq S'\subseteq\operatorname{conv}S$.
\item $\mw(\{p,q\})=|pq|$; $\mw(S)=\operatorname{diam}S$ if $S$ is collinear; $\mw(\{a,b,c\})=\tfrac12(|ab|+|bc|+|ca|)$. Hence $e=0$ on collinear sets and $e\ge0$ on triangles.
\item \textup{(Cuts.)} Let $f(x)=\langle n,x\rangle-\beta$ with $n\ne0$, $\ell=\{f=0\}$, $H^\pm=\{\pm f\ge0\}$, and let $Z$ be finite with points in both open half-planes. Let $C$ be the set of points $[p,q]\cap\ell$ with $p,q\in Z$, $f(p)>0>f(q)$; put $Z^\pm=(Z\cap H^\pm)\cup C$ and $K=Z^+\cap Z^-=(Z\cap\ell)\cup C$. Then $\mw(Z^+)+\mw(Z^-)=\mw(Z)+\mw(K)$.
\item \textup{(Far points.)} If $S\subset\bar B(c,\rho)$, $\nu$ is a unit vector, $t>\rho$ and $Z_t=S\cup\{c+t\nu,c-t\nu\}$, then $e(Z_t)\le\pi\rho^2/t$.
\end{enumerate}
\end{lemma}

\begin{proof}
(a) $h_{S+c}(u)=h_S(u)+\langle c,u\rangle$ and $\int_0^{2\pi}\langle c,u_\theta\rangle\,d\theta=0$; and $h_{S'}=h_S$.
(b) $\int_0^{2\pi}|\langle v,u_\theta\rangle|\,d\theta=4|v|$. Substituting $\theta\mapsto\theta+\pi$ gives $\mw(S)=\frac14\int_0^{2\pi}(\max_S-\min_S)\langle\cdot,u_\theta\rangle\,d\theta$. For $S\subset p+\R e$ the integrand is $\operatorname{diam}S\cdot|\langle e,u_\theta\rangle|$, and for three points it is $\frac12$ the sum of the three pairwise differences. The last sentence follows with \cref{appE:submod}(b) and \cref{appE:triangle}.
(c) Fix $u$ and let $M^\pm=h_{Z^\pm}(u)$, attained at $x^\pm$. Since $C\subset\operatorname{conv}Z$, $\max(M^+,M^-)=h_Z(u)$. We claim $\min(M^+,M^-)=h_K(u)$. The inequality $\ge$ holds because $K\subseteq Z^\pm$. If $x^+\in\ell$ or $x^-\in\ell$, that point lies in $K$ and $\le$ follows. Otherwise $f(x^+)>0>f(x^-)$, so $x^\pm\in Z$, and $[x^+,x^-]\cap\ell$ is a point of $C\subseteq K$ whose value at $u$ is a convex combination of $M^+$ and $M^-$. Thus $h_{Z^+}+h_{Z^-}=h_Z+h_K$; integrate.
(d) By (a) we may translate by $-c$; then $h_{Z_t-c}(u)=\max\big(h_{S-c}(u),\,t|\langle\nu,u\rangle|\big)$ and $\frac12\int_0^{2\pi}t|\langle\nu,u_\theta\rangle|\,d\theta=2t$, so
\[
 \mw(Z_t)-2t=\tfrac12\int_0^{2\pi}\big(h_{S-c}(u_\theta)-t|\langle\nu,u_\theta\rangle|\big)_+\,d\theta .
\]
The integrand is at most $\rho$, and vanishes unless $|\langle\nu,u_\theta\rangle|<\rho/t$, a set of measure $4\arcsin(\rho/t)\le2\pi\rho/t$. Hence $\mw(Z_t)\le2t+\pi\rho^2/t$, while $\delta(Z_t)\ge\delta(\{c\pm t\nu\})=2t$ by \cref{appE:basic}(d).
\end{proof}

\begin{lemma}[Two facts on finite planar sets]\label{appE:planar}
Let $Z\subset\R^2$ be finite and not collinear.
\begin{enumerate}[label=\textup{(\alph*)}]
\item If $|Z|\ge4$, there are $a\ne b$ in $Z$ such that both open half-planes bounded by the line $ab$ contain points of $Z$.
\item Let $\mathcal H$ be the finite set of closed half-planes $H\supseteq Z$ whose boundary line contains at least two points of $Z$. Then $\bigcap\mathcal H=\operatorname{conv}Z$.
\end{enumerate}
\end{lemma}

\begin{proof}
(a) Choose non-collinear $a,b,c\in Z$ and $d\in Z\setminus\{a,b,c\}$, and write $d=\alpha a+\beta b+\gamma c$ with $\alpha+\beta+\gamma=1$. If a coordinate is negative, say $\alpha<0$, the line $bc$ separates $a$ from $d$. Otherwise at most one coordinate vanishes, since $d$ is not a vertex; say $\beta,\gamma>0$. Then $\det(d-a,b-a)=\gamma\det(c-a,b-a)$ and $\det(d-a,c-a)=-\beta\det(c-a,b-a)$ have opposite signs, so the line $ad$ separates $b$ from $c$.
(b) $\operatorname{conv}Z$ is a convex polygon with nonempty interior whose vertices lie in $Z$, and a convex polygon is the intersection of the closed half-planes bounded by the lines through its edges \cite[\S2.4]{Schneider-2014}. Each such half-plane lies in $\mathcal H$, and each element of $\mathcal H$ contains $\operatorname{conv}Z$.
\end{proof}

\begin{lemma}[Cutting]\label{appE:cut}
In the setting of \cref{appE:width}(c), $e(Z^+)+e(Z^-)\le e(Z)$.
\end{lemma}

\begin{proof}
The intersection $Z^+\cap Z^-=K$ contains $C\ne\emptyset$, so \cref{appE:submod}(a) gives $\delta(Z\cup C)+\delta(K)\le\delta(Z^+)+\delta(Z^-)$. Every point of $C$ lies on a segment between two points of $Z$, so $\delta(Z\cup C)=\delta(Z)$ (\cref{appE:submod}(c)). The set $K$ is collinear, so $\delta(K)=\mw(K)$ (\cref{appE:width}(b)). Subtract from \cref{appE:width}(c).
\end{proof}

\subsubsection{Proof of \texorpdfstring{\cref{s3:thm:meanwidth}}{the theorem}}

\begin{lemma}\label{appE:T1}
For every finite nonempty $Z\subset\R^2$, $e(Z)\ge0$.
\end{lemma}

\begin{proof}
Induction on $|Z|$. If $Z$ is collinear, $e(Z)=0$; if $Z$ is a non-collinear set of three points, use \cref{appE:width}(b). Let $Z$ be non-collinear with $|Z|\ge4$, take $a,b$ from \cref{appE:planar}(a) and cut along $\ell=ab$. Let $e_1\ne e_2$ be the extreme points of the collinear set $K\supseteq\{a,b\}$, and $Y^\pm=(Z\cap\operatorname{int}H^\pm)\cup\{e_1,e_2\}$. Then $Y^\pm\subseteq Z^\pm\subseteq\operatorname{conv}Y^\pm$, so $e(Z^\pm)=e(Y^\pm)$ by \cref{appE:submod}(c) and \cref{appE:width}(a). Since each open side contains a point of $Z$ and $\ell$ contains at least two, $|Y^\pm|\le|Z|-1$. By \cref{appE:cut} and induction, $e(Z)\ge e(Y^+)+e(Y^-)\ge0$.
\end{proof}

\begin{lemma}\label{appE:T2}
For every finite non-collinear $S\subset\R^2$, $e(S)\le0$.
\end{lemma}

\begin{proof}
Let $H_1,\dots,H_k$ be the half-planes of \cref{appE:planar}(b) for $S$, with boundary lines $\ell_i$. Choose $c,\rho$ with $S\subset\bar B(c,\rho)$, a unit vector $\nu$, $t>\rho$, and put $Z_0=Z_t$ as in \cref{appE:width}(d). For $i=1,\dots,k$: if $Z_{i-1}\subseteq H_i$, put $Z_i=Z_{i-1}$. Otherwise orient $\ell_i$ so that $H_i=H^+$. Then $Z_{i-1}$ has a point in the open half-plane opposite to $H_i$, and a point in the interior of $H_i$, because $S\subseteq Z_{i-1}$, $S\subset H_i$ and $S$ is not contained in $\ell_i$. By \cref{appE:cut} and \cref{appE:T1}, $e(Z_{i-1}^+)\le e(Z_{i-1})-e(Z_{i-1}^-)\le e(Z_{i-1})$; put $Z_i=Z_{i-1}^+$. In every step $S\subseteq Z_i\subseteq\operatorname{conv}Z_{i-1}$ and $Z_i\subseteq H_i$. Hence $Z_k\subseteq\operatorname{conv}Z_i\subseteq H_i$ for all $i$, so $S\subseteq Z_k\subseteq\operatorname{conv}S$ by \cref{appE:planar}(b). By \cref{appE:submod}(c) and \cref{appE:width}(a),(d), $e(S)=e(Z_k)\le e(Z_0)\le\pi\rho^2/t$. Let $t\to\infty$.
\end{proof}

\begin{proof}[Proof of \cref{s3:thm:meanwidth}]
By \cref{appE:T1,appE:T2} and \cref{appE:width}(b), $\delta(S)=\mw(S)$ for every finite nonempty $S\subset\R^2$. For $V\ne\emptyset$, $y\colon V\to\R^2$ and $q\ge1$, \cref{appE:basic}(c) gives $g_F(y)=\delta(y(V))=\mw(y)$ and $F\placed{\unit q_V}{y}=\mw(y)\log q$.
\end{proof}

%% file: sections/appG_tiproof.tex
\subsection{Joint convexity and translation invariance of flats}\label{app:tiproof}

Every flat is jointly convex in the placement and translation invariant. Both facts are known: translation invariance is a theorem of Alp\"oge's development \cite{ALP-LEAN}, it is derived from joint convexity in \cite[Prop.~3.8 and Lemma~4.1]{Rodgers-R1} and for the structures of \cite{OAI-EUC}, and \cite[Lemma~4.4]{OAI-ERH} proves joint convexity for geometric tensor functionals. This part gives a self-contained proof, the argument of \cite[Lemma~4.4]{OAI-ERH} written with the laws of \cref{def:flat}. It uses (mono), (mul), (push), the wire law and (add), the last once for two summands, with (const) only for a boundedness statement and (zero) only for the zero tensor. It does not use homogeneity, the mean-width law beyond the values of wires, the spectral structure of \cref{s3:thm:flatchar}, the four-point inequality, or any extension of the functional structure to new points. Since a preflat need not be translation invariant (\cref{appD:laws}), some law beyond the preflat laws has to enter; we do not claim that (add) is necessary.

\begin{theorem}[Joint convexity and translation invariance]\label{app:tiproof:thm}
Let $F$ be a flat, $V$ a finite set and $T$ a tensor on $V$.
\begin{enumerate}[label=\textup{(\alph*)}]
\item For all placements $y^0,y^1\colon V\to\R^2$, $F\placed T{\frac12(y^0+y^1)}\le\frac12F\placed T{y^0}+\frac12F\placed T{y^1}$.
\item For $\lambda\in[0,1]$, $F\placed T{(1-\lambda)y^0+\lambda y^1}\le(1-\lambda)F\placed T{y^0}+\lambda F\placed T{y^1}$.
\item For every placement $y$ and every $c\in\R^2$, $F\placed T{y+c}=F\placed Ty$.
\end{enumerate}
\end{theorem}

\subsubsection{Tools}\label{app:tiproof:tools}
We use the following consequences of the preflat laws; none uses (add). (P0) \emph{Pointwise restriction:} if, for each point $p$, a linear map $M_p$ goes from the legs of $T$ at $p$ under $z$ to the legs of $S$ at $p$ under $z'$ (from $\Q$ if there are none, to $\Q$ if there are none), and $S=(\bigotimes_pM_p)T\ne0$, then $F\placed S{z'}\le F\placed Tz$; this is (push) followed by (mono). (P1) For tensors on disjoint leg sets, $F\placed{S\otimes W}{z\sqcup z'}=F\placed Sz+F\placed W{z'}$, by (push) and (mul). (P2) A two-leg unit tensor $\unit R$ at $p,q$ has value $|p-q|\log R$ \ref{s7:F:pairs}. (P3) $|F\placed Ty-F\placed T{y'}|\le\sum_v|y_v-y'_v|\log|X_v|$ \ref{s7:F:move}. (P4) $F(T^{\otimes n})=nF(T)$, $F\ge0$ on nonzero tensors, and values are invariant under relabelling of alphabets.

\begin{lemma}[Creation and annihilation]\label{app:tiproof:ext}
Let $Q\ge1$, $0\le\ell\le Q$, and let $\Lambda^\ell$ have the basis $e_I$, $I\subseteq[Q]$, $|I|=\ell$. For $i,j\in[Q]$ let $L_i\colon\Lambda^\ell\to\Lambda^{\ell+1}$ and $D_j\colon\Lambda^{\ell+1}\to\Lambda^\ell$ be $L_ie_I=\varepsilon(i,I)e_{I\cup\{i\}}$ for $i\notin I$, $L_ie_I=0$ for $i\in I$, and $D_je_I=\varepsilon(j,I\setminus\{j\})e_{I\setminus\{j\}}$ for $j\in I$, $D_je_I=0$ for $j\notin I$, where $\varepsilon(i,I)=(-1)^{|\{k\in I:k<i\}|}$. Then $D_jL_i+L_iD_j=\delta_{ij}$ on $\Lambda^\ell$, and all entries of $L_i$, $D_j$ are $0$ or $\pm1$.
\end{lemma}
\begin{proof}
This is the anticommutation relation of exterior and interior multiplication; one checks it on $e_I$. For $i=j$ exactly one of the two terms is the identity on $e_I$, depending on whether $i\in I$. For $i\ne j$ both terms vanish unless $i\notin I\ni j$, and then they are $\pm e_{(I\setminus\{j\})\cup\{i\}}$ with opposite signs, since moving $i$ past $j$ changes one sign.
\end{proof}

Put $R=\binom Q\ell$, $R_\pm=\binom Q{\ell\pm1}$.

\begin{lemma}[Choice of the degree]\label{app:tiproof:deg}
If $Q\ge2$ and $|\tau|\le\log Q$, there is $1\le\ell\le Q-1$ with $|\log(R_+/R)-\tau|\le2\log2$ and $|\log(R_-/R)+\tau|\le4\log2$.
\end{lemma}
\begin{proof}
Let $\rho(\ell)=\log\frac{Q-\ell}{\ell+1}$, so that $\log(R_+/R)=\rho(\ell)$ and $\log(R_-/R)=-\rho(\ell-1)$. For $1\le\ell\le Q-1$, $0<\rho(\ell-1)-\rho(\ell)=\log\frac{Q-\ell+1}{Q-\ell}+\log\frac{\ell+1}\ell\le2\log2$; moreover $\rho(1)\ge\log Q-2\log2$ and $\rho(Q-1)=-\log Q$. If $\tau\ge\rho(1)$ take $\ell=1$; otherwise take the largest $\ell\le Q-1$ with $\rho(\ell)\ge\tau$. In both cases $|\rho(\ell)-\tau|\le2\log2$, and $|\rho(\ell-1)-\tau|\le4\log2$.
\end{proof}

\begin{lemma}[One splitting step]\label{app:tiproof:split}
Let $U\ne0$ be a tensor on legs $W$ with a leg $v_1$ of alphabet $[Q]$, $Q\ge2$, let $x_0\ne x_1$ be points, $d=|x_0-x_1|$, and $1\le\ell\le Q-1$. On the legs $W^+=(W\setminus\{v_1\})\sqcup\{\iota,\alpha,\beta\}$, with alphabet $[Q]$ at $\iota$ and the basis of $\Lambda^\ell$ at $\alpha$ and $\beta$, put, with $U_j$ the slice of $U$ at $v_1=j$,
\[
A(i,\alpha,\beta,\cdot)=\sum_j(D_jL_i)_{\beta\alpha}U_j,\qquad B(i,\alpha,\beta,\cdot)=\sum_j(L_iD_j)_{\beta\alpha}U_j,\qquad E(i,\alpha,\beta,\cdot)=U_i\,[\alpha=\beta].
\]
Place the legs of $W\setminus\{v_1\}$ at a common placement $z$, $\alpha$ at $x_0$, $\beta$ at $x_1$, and $\iota$ at a point $q$; write $F(A;q)$ etc.\ for the values. Then:
\begin{enumerate}[label=\textup{(\roman*)}]
\item $A+B=E$, and $A,B\ne0$;
\item $F(E;q)=F(U;v_1\mapsto q)+d\log R$;
\item $F(A;x_e),F(B;x_e)\le F(U;v_1\mapsto x_e)+d\log R$ for $e=0,1$; $F(A;q)\le F(U;v_1\mapsto x_1)+|x_0-q|\log R+|q-x_1|\log R_+$; and $F(B;q)\le F(U;v_1\mapsto x_0)+|x_0-q|\log R_-+|q-x_1|\log R$;
\item $F(E;\pi)\le\max(F(A;\pi),F(B;\pi))+K(\pi)$ for every placement $\pi$ of $W^+$, where $K(\pi)=F(\unit2_{W^+};\pi)$ depends only on $W^+$ and $\pi$.
\end{enumerate}
\end{lemma}
\begin{proof}
(i) $A+B=E$ by \cref{app:tiproof:ext}. If $U_i\ne0$ and $i\notin\alpha$, the only $j$ with $(D_jL_i)_{\alpha\alpha}\ne0$ is $j=i$, with entry $1$, so $A(i,\alpha,\alpha,\cdot)=U_i$; for $B$ take $\alpha\ni i$. (ii) $E$ is $U$, with $v_1$ renamed $\iota$, times $\unit R$ on $\alpha,\beta$; use (P1), (P2). (iii) For the bound on $A$, start from $U$ with $v_1$ at $x_1$, times $\unit R$ on legs at $x_0$ and $q$, times $\unit{R_+}$ on legs at $q$ and $x_1$. At $q$ map the two unit legs $(\rho,\sigma)$ to $i$ with coefficient $(L_i)_{\sigma\rho}$, at $x_1$ map $(v_1,\sigma')=(j,\sigma')$ to $\beta$ with coefficient $(D_j)_{\beta\sigma'}$, and keep the leg at $x_0$ as $\alpha$; the result is $A$, and (P0)--(P2) give the bound. For $B$, start from $U$ at $x_0$, $\unit{R_-}$ at $x_0,q$ and $\unit R$ at $q,x_1$, and use $D_j$ at $x_0$, $L_i$ at $q$. For $q=x_e$ put both maps at $x_e$ and use one unit tensor $\unit R$ between $x_0$ and $x_1$. (iv) is (add), since $A$, $B$ and $A+B$ are nonzero of the same format.
\end{proof}

\subsubsection{Proof of \texorpdfstring{\cref{app:tiproof:thm}}{the theorem}}\label{app:tiproof:proof}
Call a leg $v$ \emph{moving} if $y^0_v\ne y^1_v$ and $|X_v|\ge2$; by (P3) the other legs may be kept at one common position. Let $m=\frac12(y^0+y^1)$. If there is at least one moving leg, fix one, $v_1$, with the others forming $M'$; for $i,j\in\{0,1\}$ let $y^{ij}$ place $v_1$ at $y^i_{v_1}$ and $M'$ according to $y^j$, and put $p_{ij}=F\placed T{y^{ij}}$, $p_{\mathrm{mid}}=F\placed Tm$ and $\Gamma=p_{01}+p_{10}-p_{00}-p_{11}$. We prove (a) by induction on the number $k$ of moving legs; $k=0$ is trivial, and we may assume $T\neq0$.

\emph{One moving leg.} Let $x_e=y^e_{v_1}$, $d=|x_0-x_1|$, $r=|X_{v_1}|$ and $c=p_0-p_1$, where $p_e=F\placed T{y^e}$; then $|c|\le d\log r$ by (P3). Apply \cref{app:tiproof:split} to $U=T^{\otimes n}$, with $Q=r^n$ and $\ell$ from \cref{app:tiproof:deg} for $\tau=nc/d$, and with $\iota$ at the midpoint $q$. By (ii), (iv), (iii) and (P4),
\[
np_{\mathrm{mid}}+d\log R\le\max\Bigl(np_1+d\log R+\tfrac d2\log\tfrac{R_+}R,\ np_0+d\log R+\tfrac d2\log\tfrac{R_-}R\Bigr)+K,
\]
and both terms in the maximum are at most $\frac n2(p_0+p_1)+d\log R+2d\log2$. By \cref{s3:thm:meanwidth}, $K=F(\unit2_{W^+};\pi)=\mw(\pi)\log2$ depends only on the placement $\pi$ of the legs of $W^+$ used here ($z$, $x_0$, $x_1$ and $q$), not on their alphabets $[r^n]$ and $\Lambda^\ell$; since $W^+$ and $\pi$ are independent of $n$, so is $K$; dividing by $n$ and letting $n\to\infty$ gives $p_{\mathrm{mid}}\le\frac12(p_0+p_1)$.

\emph{Several moving legs.} Let $k\ge2$ and assume (a) for fewer than $k$ moving legs. For $0\le t\le\frac14$ let $U_k(t)$ be the statement that $p_{\mathrm{mid}}\le(\frac12-t)(p_{00}+p_{11})+t(p_{01}+p_{10})$ for all $V$, all $T\ne0$, all pairs with exactly $k$ moving legs and every choice of $v_1$; its coefficients are nonnegative. The statement $U_k(\frac14)$ holds: the case of one moving leg, applied to $v_1$ with $M'$ at the midpoint, and then the induction hypothesis for $M'$ give $p_{\mathrm{mid}}\le\frac14(p_{00}+p_{01}+p_{10}+p_{11})$.

We show $U_k(t)\Rightarrow U_k(t/2)$. Let $c=\frac12\bigl((p_{00}-p_{10})+(p_{01}-p_{11})\bigr)$, so $|c|\le d\log r$, and construct $A,B$ as before for $U=T^{\otimes n}$ and $\tau=nc/d$; the leg $\iota$ replaces $v_1$ and moves with it, while $\alpha,\beta$ stay at $x_0,x_1$. So $A$ and $B$ have exactly $k$ moving legs, with $\iota$ first. Let $a_{ij}=(F\placed A{y^{ij}}-d\log R)/n$, and $b_{ij}$ likewise. By (iii), $a_{ij},b_{ij}\le p_{ij}$; with $\iota$ at $x_0$ and $M'$ at its position under $y^1$, $a_{01}\le p_{11}+c+2d\log2/n=p_{01}-\Gamma/2+2d\log2/n$; and with $\iota$ at $x_1$ and $M'$ under $y^0$, $b_{10}\le p_{00}-c+4d\log2/n=p_{10}-\Gamma/2+4d\log2/n$. Apply $U_k(t)$ to $A$; since the coefficients are nonnegative and sum to $1$, the normalisation commutes with it, and
\[
\tfrac1n\bigl(F\placed Am-d\log R\bigr)\le(\tfrac12-t)(p_{00}+p_{11})+t(p_{01}+p_{10})-\tfrac t2\Gamma+\tfrac{2td\log2}n=\tfrac12(p_{00}+p_{11})+\tfrac t2\Gamma+\tfrac{2td\log2}n,
\]
and similarly for $B$, using $b_{10}$, with $4td\log2/n$. By (ii) and (iv) at $m$, $np_{\mathrm{mid}}+d\log R\le\max(F\placed Am,F\placed Bm)+K$, so $p_{\mathrm{mid}}\le\frac12(p_{00}+p_{11})+\frac t2\Gamma+(d\log2+K)/n$; let $n\to\infty$. No case distinction on the sign of $\Gamma$ is needed. Iterating, $U_k(2^{-j}/4)$ holds for all $j$, and $j\to\infty$ gives (a) for $k$ moving legs.

(b) The function $\lambda\mapsto F\placed T{(1-\lambda)y^0+\lambda y^1}$ is midpoint convex by (a) and Lipschitz by (P3), hence convex.

(c) If $V=\emptyset$ there is one placement, and $T=0$ is (zero); let $V\ne\emptyset$, $T\ne0$ and $v_0\in V$. Comparing with the placement of all legs at $y_{v_0}+c'$, where the value is $0$ by (const), (P3) gives $0\le F\placed T{y+c'}\le\sum_v|y_v-y_{v_0}|\log|X_v|$ for every $c'$. The sequence $\varphi_k=F\placed T{y+kc}$, $k\in\Z$, is therefore bounded, and midpoint convex by (a) applied to $y+(k\mp1)c$. Its differences $\varphi_{k+1}-\varphi_k$ are nondecreasing; if one were positive, $\varphi_k\to\infty$ as $k\to\infty$, and if one were negative, as $k\to-\infty$. So $\varphi$ is constant, and $\varphi_1=\varphi_0$. \qed

\smallskip
The proof of (c) uses (a) only for pairs of placements $y$ and $y'$ with $y'_v=y_v+2c$ for $v\in M$ and $y'_v=y_v$ otherwise, which move a subset $M$ of the legs by a common vector $2c$, and the induction stays within this class. The law (add) enters only in \cref{app:tiproof:split}(iv), and only through the fact that its loss is independent of $n$; a sum law with any constant loss depending only on the placement would do, and for preflats such a law implies (add) (\cref{s3:prop:weaksum}). Among preflats, joint convexity implies translation invariance by the argument of (c), which uses only (a), the movement bound and (const), but not conversely: the Crofton-type preflat is translation invariant and not even convex in one leg (\cref{appD:laws}).

%% file: sections/appH_classes.tex
\subsection{Comparison of the classes}\label{app:classes}

\begin{proof}[Proof of \cref{s3:prop:classes}]
(a) Let $F\in\Gcl_{\mathrm{R2}}$ and set $F(0)=0$. Point maps include leg-wise maps, so (mono) follows from (G5). (mul) is (G2). (push) follows from (G1) and (G5): the unused components of the pushed tensor are all-ones vectors, which projection and duplication at a site remove and restore. (const) is (G3), and $d_F=\mathrm{dist}$ by (G7). Homogeneity at $t=0$ follows from (G3). For (add), (G4) gives $R_F(S+T)\le2\max(R_F(S),R_F(T))$, that is, $F(S+T;y)\le\max(F(S;y),F(T;y))+\mw(y)\log2$, and $\mw(y)\log 2=F(\unit2_V;y)$ by (G7); if $\mw(y)=0$ both sides vanish by (G3).

Conversely, let $F\in\Flathom$. A point map at a site is a leg-wise map after regrouping the legs there, so (G5) follows from (mono) and (push). Invariance under nonzero scalars and $F\ge0$ were noted in \cref{s3:ssec:alpoge}, and the rest of (G1) follows from (push). Additivity on products whose leg sets differ follows from (push), which adds trivial legs, and (mul). (G3) is (const), (G6) is homogeneity, and (G7) is \cref{s3:thm:meanwidth}. Finally, let $\mw(y)>0$. By \cref{s3:thm:flatchar}, $R_F(U\oplus U')\le R_F(U)+R_F(U')$, and $U+U'\restr U\oplus U'$ gives (G4). (The soft sum bound in Alp\"oge's development gives the same, \cref{app:dictionary}.)

(b) Let $H$ be a spectral-space structure on the plane over $\Q$, with $H(0):=0$, and let $y$ be a placement with set of sites $S$. If $S$ is a single point, all values at nonzero tensors are $0$ by definition, so every law holds trivially at $y$, and (const) holds. Suppose that $S$ has positive diameter, so that $H(\cdot\,;y)=\delta(S)\log F_S$ with $F_S$ a spectral point on the grouped legs. After grouping, a leg-wise restriction is a local map at each site, so monotonicity and multiplicativity of $F_S$ give (mono) and (mul). For (add), $S+T\restr S\oplus T$ (\cref{s2:ssec:restriction}) and additivity of $F_S$ give $F_S(S+T)\le F_S(S)+F_S(T)\le2\max(F_S(S),F_S(T))$, so $H(S+T;y)\le\max(H(S;y),H(T;y))+\delta(S)\log2$, and $\delta(S)\log 2=H(\unit2_V;y)$ because $F_S(\unit 2)=2$. For (push), group the legs of $h_*T$ and of $T$ at each site: the unused components of $h_*T$ make it, up to equivalence, the grouped $T$ with trivial slots adjoined, and trivial slots leave prices unchanged. The wire law $d_H(p,q)=|p-q|$ is part of the definition. Hence $H$ is a flat.

Let $H$ be homogeneous. By the first part it is a flat, hence a preflat, so \cref{s3:thm:meanwidth} gives $\delta(S)=\mw(S)$ for every finite $S$, and $H(D_S(d))=\mw(S)\log d$; this is (G7), and the analogue \cite[Thm.~5.3]{OAI-EUC} is not needed. At a placement $y$ with $\mw(y)>0$, $H(\cdot\,;y)=\mw(y)\log F_S$, so $R_H=F_S$ on the grouped legs, and (G4) follows from $U+U'\restr U\oplus U'$ and the additivity of $F_S$ on $\oplus$, as in the first part. Laws (G1), (G2), (G3) and (G5) come from the definition (trivial slots, grouping, multiplicativity, value $0$ at one site, monotonicity of $F_S$ under point maps), and (G6) is homogeneity. Thus $\Gcl_{\mathrm{EUC}}\subseteq\Gcl_{\mathrm{R2}}$. Conversely, let $F\in\Gcl_{\mathrm{R2}}$ and let $S$ be a finite set of positive diameter. The case of $\Gcl$ in \cref{s3:thm:core}, whose proof uses only (G2), (G4), (G5), (G7) and binomial grouping, shows that $R_{\iota_S}$ is a spectral point on $S$; by (G7), $F(\unit2_S;\iota_S)=\mw(S)\log2$, so the values on $S$ have the form $\delta(S)\log R_{\iota_S}$ required by \cite[\S2.2]{OAI-EUC}. By (G1) and (G3), trivial slots and grouping leave values unchanged and one site gives $0$. Hence $F$ is a homogeneous spectral-space structure. \cite[Lemma~4.2]{Rodgers-R2} addresses a different question, the recovery of the direct-sum rule on subsets $S'\subsetneq S$ for a function constructed on $S$ alone; here (G4) and (G7) hold at every placement, so that question does not arise.

(c) By \cite[\S4.2]{OAI-ERH}, the laws there imply invariance under nonzero scalars, nonnegativity, vanishing when all legs coincide, the label values $\mw(S)\log r$, and the bound for ordinary sums (the ``fold'' bound), which for two summands is (G4). The remaining laws (G1), (G2), (G5), (G6) are among the defining laws. Restricting from the number field to $\Q$ preserves all of these. The same holds for \cite[Thm.~A.1(1)]{OAI-ADL}, whose list is the same.
\end{proof}

\begin{proof}[Proof of \cref{s3:prop:preflat}]
(a) holds by definition. (b) is the part of the proof of \cref{s3:prop:classes}(a) not concerning (add): (mono) follows from (G5), (mul) is (G2), (push) follows from (G1) and (G5), and $d_F=\mathrm{dist}$ by (G7). (c) is the part of the proof of \cref{s3:prop:classes}(b) not concerning (add). At a placement with one site all values at nonzero tensors vanish; otherwise (mono) and (mul) come from monotonicity and multiplicativity of the spectral point $F_S$, (push) from the invariance under trivial slots, and the wire law is part of the definition. Additivity of $F_S$ on direct sums is not used.
\end{proof}

\begin{remark}[Transfer of results proved for all preflats or all flats]\label{s3:rem:transfer}
Let $\Phi(F)$ be a statement about the values of $F$ at nonzero rational tensors placed in the plane. If $\Phi$ is proved for every preflat, it holds for every flat, for every element of $\Gcl_{\mathrm{R2}}$, for every spectral-space structure on the plane over $\Q$, homogeneous or not (in particular for the prices of \cite[Thm.~1.1]{OAI-EUC} on rational tensors in a plane), and for the restriction of every geometric tensor functional of \cite{OAI-ERH,OAI-ADL}. Only the inclusions into $\PreFlat$ of \cref{s3:prop:preflat} are used, together with \cref{s3:prop:classes}(c) for the last class. The sum law, homogeneity, rotation invariance and the mean-width law are not used. If $\Phi$ is proved only for every flat, for instance with the help of the sum law, it transfers to the same classes through the inclusions into $\Flat$: $\Gcl_{\mathrm{R2}}\subseteq\Flathom\subseteq\Flat$ (the first half of \cref{s3:prop:classes}(a)), spectral-space structures $\subseteq\Flat$ (the first statement of (b)), and (c) followed by the first half of (a). Neither case uses \cite[Thm.~5.3]{OAI-EUC} or \cite[Lemma~4.2]{Rodgers-R2}. The zero convention is immaterial: every law of \cref{def:flat} other than (zero) and (const) concerns nonzero tensors, and (const) at $T=0$ is (zero).

Three kinds of statements do not transfer: statements proved only for \emph{modular} flats (no other functional here is known to be modular); properties that only some constructions have (isometry invariance and extension to Hilbert space in \cite{OAI-EUC} and \cite[Cor.~5.9]{OAI-ATG}, minimality in \cite{ALP-LEAN,OAI-ADL}); and statements about the supremum $\mathcal P$ or about averages over functionals (\cref{s3:ssec:arith}).
\end{remark}

\begin{proof}[Proof of \cref{s3:prop:tfflat}]
(a) Let $F$ be a tensor functional over $(\Q,0)$. With the trivial valuation every rational map is integral; a leg-wise map is a point map after grouping, so (ii) gives (mono). (mul) is (i) for tensors on the same legs, after grouping the legs at each point. (push) follows from grouping; the components of $h_*T$ outside the fibre are all-ones vectors, which point maps with entries $0,1$ remove and restore, as in the proof of \cref{s3:prop:classes}(a). (add) follows from \cref{s5:lem:tfrules}(b) with $M=2$ and from $F(\unit2_V;y)=\mw(y)\log2$ (\cref{s5:lem:tfrules}(a)); (const) and the wire law are \cref{s5:lem:tfrules}(b) and (a).

Conversely let $F$ be a flat. Products on different leg sets reduce to (mul) after (push) inserts trivial legs, and $F(c)=0$ for scalars $c\ne0$ (\cref{s3:ssec:alpoge}); this is (i). Rule (ii) follows from (mono) and (push). For (iii), group the legs at each point of $S$; with trivial legs at the remaining points (push) gives a placement $y$ with $\mw(y)=\mw(S)$, and the direct sum on $S$ is the leg-wise direct sum at $y$ up to integral coordinate embeddings and projections. If $\mw(S)>0$, \cref{s3:thm:flatchar}(b)(iv) gives the value for two summands, and associativity of $\oplus$ gives it for more; if $\mw(S)=0$, (const) gives $\operatorname{soft}_0=\max=0$.

(b) follows from (a) and \cref{s3:prop:classes}(a), since homogeneity is the same condition on both sides. (c) is the part of the proof of (a) that does not concern (add); rule (iii) for the binary unit tensor on $\{p,q\}$ is the wire normalisation $d_F(p,q)=|p-q|$.

For the last statement, restriction from $\overline{\Q}$ to $\Q$ preserves (i)--(iii) and homogeneity, since rational maps are integral for the trivial valuation; then apply (b).
\end{proof}

%% file: sections/appD_examples.tex
\section{Counterexamples and arithmetic estimates}\label{app:examples}

This appendix collects the arguments behind \cref{s4:tab:variants}, the counterexamples and side results summarised in \cref{sec:removing}, and the comparison of $\mathcal P_2$ with $\Gcl$ used in \cref{s3:ssec:arith}.

\subsection{Variants of the arithmetic preorders}\label{appD:variants}

Throughout, $S$ and $T$ are integral unless said otherwise.

\begin{remark}[Variants of the arithmetic preorder]\label{s4:rem:variants}
We record what happens to the relations of \cref{sec:preorders} when single clauses of their definitions are changed; \cref{s4:tab:variants} summarises the results.

\emph{(a) The multiplier.} For every growth class, testing all real $\theta$ in \eqref{s4:eq:pA} is equivalent to testing only $\theta\in\{2^{-kn}:k\in\N\}$. Integer values of $\theta$ alone would make the test empty, since $\theta S^{\otimes n}$ is then integral.

\emph{(b) The growth class.} The relation $S\pO{\Opoly A}T$ is equivalent to the uniform version of $\pM$ in which $N\le a_\varepsilon c^A$ and $K\le K_\varepsilon c$; this follows by tracking the constants in the proofs of \cref{thm:preorder-eq}(a) and (b), in which $c$ and $C$ are linear functions of each other. \Cref{def:pM} does not control $N(\varepsilon,c)$ in $c$, which is why the comparison of $\pA$ with the polynomial classes is open (\cref{s4:tab:variants}).  

\emph{(c) The height bound.} Without the bound $\htt\le Kn$ the relation collapses. For rational $X$ and $Y\ne0$ and all $c,n$, one can write $X^{\otimes n}=P+G+L$ with $P$ a rank-one dyadic restriction of one copy of $Y^{\otimes n}$, $G\in2^{cn}\Z$ and $|L|\le2^{-cn}$: choose real vectors $u_v$ with algebraically independent coordinates; the coordinates of $\bigotimes_vu_v$ are then linearly independent over $\Q$, so by Kronecker's theorem (a line in $\R^D$ whose direction has coordinates linearly independent over $\Q$ is dense modulo every lattice $c\Z^D$) the line through $\bigotimes_vu_v$ is dense modulo $2^{cn}\Z^D$, and one approximates through one nonzero entry of $Y^{\otimes n}$. The heights obtained are not $O(n)$. With the height bound, $\unit2\not\pM\unit1$ on two legs: if $I_N=P+G+L$ with $N=2^n$, $\rk P\le m\le2^{\varepsilon n}$ and heights at most $Kn$, then $P+L=I_N-G$ is an integral matrix congruent to $I_N$ modulo~$2$, so $|\det(P+L)|\ge1$; but all singular values of $P+L$ are at most $2^{O_K(n)}$ and all but $m$ of them are at most $N2^{-cn}$, so for $c=2$ and $\varepsilon<1$ the product tends to $0$. By \cref{thm:preorder-eq}(a), $\unit2\not\pA\unit1$, while the variant without heights relates them; so \cref{thm:preorder-eq}(b) fails for that variant. With only one of the two errors, the relation without heights is still monotone for flattening ranks. 

The real error matters only when the heights keep pace with the precision. Suppose that $S^{\otimes n}=P+G+L$, where $S$, $T$ and $G$ are integral, $P$ is the restriction of $\unit m\otimes T^{\otimes n}$ by maps with dyadic entries of height at most $H$, and $|L|\le2^{-p}$ with $|V|H<p$. Then $L=0$: the entries of $2^{|V|H}P$ are integers, so $2^{|V|H}L$ is an integral tensor whose entries have absolute value less than~$1$. In \cref{def:pM}, where $H=Kn$ and $p=cn$, the real error therefore vanishes whenever $|V|K<c$. This does not show that the real error can be dispensed with in $\pM$.

\emph{(d) All archimedean places.} The blocked comparison of \ADL{} (\cref{s4:sub:blocked}) requires the low error to be small at every archimedean place of a number field $L$. Requiring it at one place $v_0$ only makes the relation total when $\sqrt2\in L$ and $v_0(\sqrt2)=\sqrt2$: the unit $u=\sqrt2-1$ satisfies $u^{2^k}\equiv1\pmod{2^k\Z[\sqrt2]}$ and $|u|_{v_0}<1$, so $X^{\otimes n}=(1-u^{2^{cn}})X^{\otimes n}+u^{2^{cn}}X^{\otimes n}$ is a high error plus a low error. The product formula excludes this when all places are required. We make no claim for fields not containing $\sqrt2$.

\emph{(e) Function fields.} Over $k[t,t^{-1}]$, $k$ infinite, take the high error in $t\,k[t]$, the low error in $t^{-1}k[t^{-1}]$, and measure heights by exponents of $t$. Then the relation with both errors equals asymptotic restriction over $k$: Lagrange interpolation at $O(n)$ values $t=\lambda\in k^\times$ extracts the coefficient of $t^0$. Over $\Z[1/2]$ no such evaluation exists. This explains why the argument does not transfer to the integers; it is not evidence of a separation. 
\end{remark}

\begin{proof}[Proof sketch of \cref{s4:prop:ordinary}]
Fix $j$ with $S^{\otimes j}\restr\unit{K_j}\otimes T^{\otimes j}$ and $\log K_j<\varepsilon j/3$. Write $n=jt+r$ and use $S^{\otimes r}\restr\unit{\rho^r}\otimes T^{\otimes r}$, $\rho$ the tensor rank of $S$, for the remainder. The resulting rational maps have numerators and denominators $2^{O(n)}$. Rounding all entries to $O(n)$ binary places gives a low error only. If $S$ and $T$ are dyadic, replace instead the odd part of each denominator by an integer inverse modulo $2^{cn+O(n)}$; the difference is dyadic and $2$-adically small, so this gives a high error only. For non-dyadic $S$ the high-error variant fails: $\frac13\unit1\restr\unit1$, but $3^{-n}$ is not a dyadic number plus an element of $2^{cn}\Z$.
\end{proof}

For Strassen's upper support functionals $\zeta^\theta$ \cite[\S2]{Strassen-1991} (for any number of legs, \cite[Def.~2.3, Thm.~2.4]{CVZ-2018}) one inequality towards \cref{s4:q:ordinary} can be shown: if $\unit R\pM Y$, then $R\le\min_\theta\zeta^\theta(Y)$. The argument uses Siegel's lemma in the form of Bombieri and Vaaler \cite{BombieriVaaler}; we do not reproduce it. 

\subsection{The blocked comparison}\label{s4:sub:blocked}
\ADL{} fixes a totally imaginary number field $L$ and defines a \emph{blocked comparison} $X\pB Y$ \cite[\S A2]{OAI-ADL}, a two-error comparison of the shape \eqref{s4:eq:pM} with further conditions: (B1) the low error is small at every archimedean place; (B2) the local maps are integral and the scalars dyadic; (B3) the maps act on blocks of bounded size, (B4) taken from a finite list; and (B5) all this holds for every partition of $[n]$ into seeds of bounded size. As in \ADL{}, the test is applied to integral representatives: for rational $X,Y$ we read $X\pB Y$ as $aX\pB bY$ for nonzero rationals $a,b$ with $aX,bY$ integral. Remove (B3)--(B5) and keep an exponential bound on the archimedean sizes of the map entries. On rational tensors on at least two points the result is exactly $\pM$: project $\mathcal O_L\to\Z$ onto the coordinate of $1$ in an integral basis, which needs (B1). Hence $\pB\subseteq\pM$, using also that $\pM$ is unchanged when $X$ and $Y$ are multiplied by nonzero rationals \cite[\S2]{Gehring-MB}, which is also the lemma following the definition in \cite[\S A2]{OAI-ADL}. The converse inclusion has been proved by Gehring \cite{Gehring-MB}: for rational tensors $X,Y$ and every number field $K$, $X\pM Y$ if and only if $aX\pB bY$ over $K$ for any (equivalently, some) nonzero rationals $a,b$ with $aX,bY$ integral; the blocked witnesses can be taken with integer matrices and one dyadic denominator per power, and the reverse implication is the projection argument above. In particular the relation does not depend on the field. \cite{Gehring-MB} gives a Lean formalization of both directions; it is not part of the library described in \cref{app:repro}. No result of this paper depends on it. Both relations keep both errors, so \cref{s4:q:ordinary} is unaffected; on rational tensors with at least three legs it asks equivalently whether $\pB$ equals $\asym$.

\subsection{Witnesses for the laws}\label{appD:laws}

\emph{(mono).} For a variant of the class used in another part of Alp\"oge's development (functions of tensors with a common alphabet), the $\ell^1$ norm of the coefficients is a counterexample, but only at a configuration in which points coincide.

\emph{(mul), abstract.} On four abstract points $x,y,v,u$ in cyclic order, without Euclidean normalisation, let $F^\theta$ be the quantum functional \cite[Cor.~3.31]{CVZ-2018} of the grouped four-party tensor with $\theta=(\tfrac12,0,\tfrac12,0)$, let $\theta'=(0,\tfrac12,0,\tfrac12)$, and put $F=\max(\log F^\theta,\log F^{\theta'})$, $R=\max(F^\theta,F^{\theta'})$. The laws (zero), (mono), (push), (add), (const) survive the maximum, but (mul) does not. For (add), the points without legs are one-letter parties: if $c>0$ is the weight that $\theta$ gives to the points with legs and $\hat\theta$ the normalised restriction of $\theta$ to them, then $F^\theta=(F^{\hat\theta})^c$, so $F^\theta(S+T)\le F^\theta(S\oplus T)\le2^c\max(F^\theta(S),F^\theta(T))$ and $2^c=F^\theta(\unit2_V)$ (our observation, cf.\ \cite[Lemma~4.10]{BCFLN-2604}); both sides vanish if only one point carries legs or $c=0$. Then $R(\EPR_{xv}\oplus\EPR_{yu})=3<4$, so $\oplus$-additivity fails; the graph tensor $\EPR_{xv}\otimes\EPR_{yu}$ has value $\log2$ instead of $2\log2$; and the wire distances are $1$ on the diagonals and $\tfrac12$ on the sides, so the four-point inequality fails ($2>1$).

\emph{(push).} On two legs put $F\placed{T}{y}=\delta(y_a,y_b)\log\rk T$, with $\delta\ge0$ symmetric and vanishing on the diagonal, and $F\equiv0$ on all other leg sets. This satisfies (zero), (mono), (mul), (add), (const), but not (push). For arbitrary $\delta$ the triangle and four-point inequalities for $d_F=\delta$ can fail; for $\delta(p,q)=|p-q|$ the mean-width law fails at three points, where $F$ vanishes.

\emph{(add), concrete.} Let $\mathrm{Cr}\placed{T}{y}=\int\log\rk_\ell T\,d\mu(\ell)$, where $\rk_\ell T$ is the rank of the flattening separating the legs on the two sides of the line $\ell$ and $\mu$ is the motion-invariant measure on lines normalised so that the lines separating $p$ and $q$ have measure $|p-q|$. Up to the base of the logarithm, $\mathrm{Cr}$ is the integrated logarithmic rank of \cite[\S2]{OAI-ATG}, defined there with Gaussian thresholds; the normalisations agree, two sites at distance $d$ contributing $d$ times the logarithm of the rank between them. \ATG{} integrates cut-by-cut lower bounds for ranks with it and observes that the integral over cuts does not give the sum law needed for a trace. What we add is its place among the laws of \cref{def:flat}. It satisfies (zero), (mono), (mul), (push), (const), the Euclidean normalisation and homogeneity, so it is a preflat. It also satisfies the mean-width law, as \cref{s3:thm:meanwidth} requires; this can also be seen directly, since every line that separates the sites has rank $q$ for $\unit q$, and the lines meeting a convex set $K$ have measure $\mw(K)$ (the Cauchy--Crofton formula in this normalisation). On an equilateral triangle $a,b,c$ of side $1$, $\mathrm{Cr}(T)=\tfrac12\sum_{v}\log\rk_vT$. With alphabets $[n],[2n],[n]$ put $S=\sum_{i\le n}e_i(a)e_i(b)e_1(c)$ and $T=\sum_{j\le n}e_1(a)e_{n+j}(b)e_j(c)$. Then $S+T$ has flattening ranks $(n,2n-1,n)$, and (add) would require $n^2(2n-1)\le8n^2$, false for $n\ge5$. For $S\oplus T$ with $n=2$ the ranks are $(3,4,3)$, product $36$, whereas $\oplus$-additivity would require $32$; so at this placement $\exp(\mathrm{Cr}/\mw)$ is $\oplus$-superadditive but not a spectral point. The same phenomenon is described on three collinear points in \cite[\S2]{OAI-ATG} and on a square in \cite[\S1.1]{OAI-EUC}. Hence $\mathrm{Cr}\in\PreFlat\setminus\Flat$. Its behaviour under the Liouville-type estimates is stated in \cref{s6:crofton} and proved in \cref{appD:arith}.

\emph{Joint convexity, concrete.} Every flat is jointly convex in the placement (\cref{app:tiproof}); $\mathrm{Cr}$ is not, even when a single leg moves. Take legs $A,B,C,D$, the set $\mathcal W=\{111,112,121,211,212\}\subset\{1,2\}^3$, and $T=\sum_{w\in\mathcal W}e_{w_1}(A)\,e_{w_2}(B)\,e_{w_3}(C)\,e_w(D)$, where $D$ has alphabet $\mathcal W$. Since the letter at $D$ determines the word, the flattening separating a set $J\subseteq\{A,B,C\}$ from the other legs has rank $|\pi_J(\mathcal W)|$, the number of restrictions of words of $\mathcal W$ to $J$: $\rk_B=2$, $\rk_{AB}=\rk_{BC}=3$, $\rk_{ABC}=5$. For legs at points $x_vu$ of a line $\R u$, every line meeting $\R u$ in one point induces a threshold cut, so $\mathrm{Cr}\placed{T}{xu}=\int_\R\log\rk_{\{v:\,x_v>t\}}T\,dt$. With $A,B$ at $2$ and $C,D$ at $0$, and with $B,C$ at $2$ and $A,D$ at $0$, the value is $2\log3$; at the midpoint ($A=C=1$, $B=2$, $D=0$) it is $\log5+\log2=\log10>\log9$. Keeping $B,C,D$ at $2,1,0$ and moving $A$ to $t$, the value is piecewise linear in $t$ with slope $\log\frac53$ on $(0,1)$ and $\log\frac32<\log\frac53$ on $(1,2)$, so its value at $1$ exceeds the mean of its values at $\frac12$ and $\frac32$ by $\frac14\log\frac{10}9$. By the movement bound \ref{s7:F:move}, both failures persist after a small perturbation into general position. Hence joint convexity, and even convexity in one leg, does not follow from the preflat laws with homogeneity and invariance under motions; since $\mathrm{Cr}$ is translation invariant, translation invariance does not imply convexity either.

\emph{Translation invariance, concrete.} Every flat is translation invariant (\cref{app:tiproof}); a preflat need not be, even if it is homogeneous and invariant under the group $O(2)$ of rotations and reflections about the origin. Write the lines as $\ell(\varphi,s)=\{x:\langle x,u_\varphi\rangle=s\}$ with $u_\varphi=(\cos\varphi,\sin\varphi)$, $\varphi\in[0,2\pi)$, $s\in\R$, and the measure $\frac14\,d\varphi\,ds$, which counts every line twice and gives measure $|p-q|$ to the lines separating $p$ and $q$; so $\mathrm{Cr}=\frac14\iint\log\rk_{A(\varphi,s)}\,ds\,d\varphi$ with $A(\varphi,s)=\{v:\langle y_v,u_\varphi\rangle<s\}$. A pair $(\varphi,s)$ with $s>0$ describes a line not through the origin together with its normal pointing away from the origin, and every such line arises exactly once in this way; this description is preserved by $O(2)$. For $s>0$ group the legs into three parties, $L=\{v:\langle y_v,u_\varphi\rangle<s\}$, $S=\{v:s\le\langle y_v,u_\varphi\rangle\le2s\}$ and $R=\{v:\langle y_v,u_\varphi\rangle>2s\}$, a party without legs having a one-letter alphabet, and let $T_{\varphi,s}$ be the resulting three-party tensor. Let $E$ be the lower quantum functional $E_\theta$ of \cite[Def.~3.3]{CVZ-2018} on three-party tensors over $\C$, with $\theta=(\frac12,0,\frac12)$ on $(L,S,R)$ and natural logarithms. Put $F_{\mathrm{rot}}(0;y)=0$ and, for $T\ne0$,
\[
F_{\mathrm{rot}}\placed{T}{y}=\tfrac14\int_0^{2\pi}\!\!\int_\R f_T(\varphi,s)\,ds\,d\varphi,\qquad f_T(\varphi,s)=\begin{cases}\log\rk_{A(\varphi,s)}T,&s\le0,\\ \frac14\log\rk_{A(\varphi,s)}T+E(T_{\varphi,s}),&s>0.\end{cases}
\]
We use four properties of $E$. (Q1) $E$ is nonincreasing under restriction by maps on the parties \cite[Thm.~3.5(4)]{CVZ-2018}; restrictions over $\Q$ are restrictions over $\C$. (Q2) $E(S\otimes T)=E(S)+E(T)$. (Q3) $E(\EPR_2)$ is $\frac12\log2$ between $L$ and $S$ or between $S$ and $R$, and $\log2$ between $L$ and $R$. (Q4) $E(W)=\log4$ for the tensor $W$ below. The inequality $\ge$ in (Q2) is elementary (marginals of product states are products); the inequality $\le$ is the subadditivity of $E_\theta$ on tensor products, \cite[Thm.~3.16(3)]{CVZ-2018} together with \cite[Thm.~3.30]{CVZ-2018}, which identifies $E_\theta$ with the upper functional for this $\theta$; it is the one deep input, and in \cite{CVZ-2018} it rests on \cite[Lemma~3.21]{CVZ-2018} and on the description of entanglement polytopes \cite[Thm.~3.29]{CVZ-2018}. (Q3) and (Q4) we prove from the definition. From (Q1)--(Q3), a squeeze between powers of $2$ gives: if at most two parties $i\ne j$ have alphabets with more than one letter, then $E=(\theta_i+\theta_j)\log r$ with $r$ the rank of the $i|j$ flattening; in particular $E=\frac12\log\rk_{L|SR}+\frac12\log\rk_{LS|R}$ in that case.

The integrand takes finitely many values, it is bounded by $2\sum_v\log|X_v|$, and it vanishes for $|s|>\max_v|y_v|$, so $F_{\mathrm{rot}}$ is finite. (mono) and (mul) hold at every $(\varphi,s)$, for flattening ranks and by (Q1), (Q2) for $E$; for (push), the integrand depends only on the tensor grouped by parties, coincident legs lie in the same party, and regrouping changes the grouped tensor only by reordering factors and adjoining unused coordinates, which are restriction equivalences. For a wire $\EPR_2(p,q)$, by (Q3) the term $E$ is $\log2\,\bigl(\frac12[\ell(\varphi,s)\text{ separates }p,q]+\frac12[\ell(\varphi,2s)\text{ separates }p,q]\bigr)$; substituting $s'=2s$ in the last term, the separating lines with $s>0$ receive the weight $\frac14+\frac12+\frac14=1$, so $F_{\mathrm{rot}}(\EPR_2(p,q))=|p-q|\log2$. Hence $F_{\mathrm{rot}}$ is a preflat. It is homogeneous (substitute $s=ts'$), invariant under rotations (which shift $\varphi$) and under reflections (which act by $\varphi\mapsto2\psi-\varphi$), and it satisfies the mean-width law, as \cref{s3:thm:meanwidth} requires.

It is not translation invariant. The same substitution gives
\[
F_{\mathrm{rot}}=\mathrm{Cr}-\tfrac14\int_0^{2\pi}\!\!\int_0^\infty\mathrm{gap}\,ds\,d\varphi,\qquad \mathrm{gap}=\tfrac12\log\rk_{A(\varphi,s)}+\tfrac12\log\rk_{A(\varphi,2s)}-E(T_{\varphi,s}),
\]
and $\mathrm{gap}=0$ unless $L$, $S$ and $R$ all contain legs. Take legs $a,m,b$ at $y_a=(0,0)$, $y_m=(1,0)$, $y_b=(6,0)$ and $T=\EPR_4(m,b)\oplus\EPR_4(a,m)$, with alphabets of sizes $5,8,5$. If $\cos\varphi\le0$, all legs lie in $L$. If $c=\cos\varphi>0$, the projections $0<c<6c$ of $a,m,b$ are ordered, so all three parties contain legs exactly when $L=\{a\}$, $S=\{m\}$, $R=\{b\}$, that is, for $s\in[c/2,c]$. There $T_{\varphi,s}$ is the tensor $W=\sum_{i\le4}e_0\otimes s_i\otimes f_i+\sum_{j\le4}e_j\otimes s'_j\otimes f_0\in\C^5\otimes\C^8\otimes\C^5$ (orthonormal bases), both flattening ranks are $5$, and $\mathrm{gap}=\log5-\log4$ by (Q4). Since $\int_{\cos\varphi>0}\frac12\cos\varphi\,d\varphi=1$, $\mathrm{Cr}\placed{T}{y}-F_{\mathrm{rot}}\placed{T}{y}=\frac14\log\frac54$. After the translation by $(6,0)$ the projections are $6c,7c,12c$, and $L=\{a\}$, $R=\{b\}$ would need $6c<s<6c$; so $\mathrm{gap}=0$ everywhere. As $\mathrm{Cr}$ is translation invariant,
\[
F_{\mathrm{rot}}\placed{T}{y+(6,0)}-F_{\mathrm{rot}}\placed{T}{y}=\tfrac14\log\tfrac54>0 .
\]
For (Q4), the unit vector $W/\sqrt8$ has marginals $\mathrm{diag}(\frac12,\frac18,\frac18,\frac18,\frac18)$ at $L$ and at $R$, of entropy $\log4$, so $E(W)\ge\log4$. Conversely, let $\psi$ be the normalisation of $(A\otimes B\otimes C)W$ with $A,B,C$ invertible, let $P$ be the orthogonal projection onto $(Cf_0)^\perp$ and $Q$ the one onto $\C Ae_0$. Since $(1\otimes1\otimes P)$ kills the second sum and the first has its $L$-component in $\C Ae_0$, $\operatorname{tr}(P\rho_R)=\|(Q\otimes1\otimes P)\psi\|^2\le\operatorname{tr}(Q\rho_L)$, so the largest eigenvalues satisfy $\nu_L+\nu_R\ge1$. A distribution on five points with largest probability $p$ has entropy at most $f(p)=h(p)+(1-p)\log4$, which is concave and decreasing on $[\frac15,1]$, so the value of $\psi$ is at most $\frac12(f(\nu_L)+f(\nu_R))\le f(\frac12)=\log4$. (This agrees with $\oplus$-additivity of $E$ \cite[Cor.~3.31]{CVZ-2018}, which is not used.) For (Q3), the normalised $\EPR_2$ has uniform marginals of rank $2$ at its two parties and a pure marginal at the third, and the marginal at a party of any vector of the orbit has rank at most the corresponding flattening rank.

By \cref{app:direct:sh}, $F_{\mathrm{rot}}$ violates (SH). It is not a flat, by \cref{app:tiproof} and also directly: at $y$, where $\mw(y)=6$, the values are $5\log4$ for $\EPR_4(m,b)$, $\log4$ for $\EPR_4(a,m)$ and $6\log5-\frac14\log\frac54$ for $T$, so $R_y(T)=5(\frac45)^{1/24}>4^{5/6}+4^{1/6}$, against \cref{s3:thm:flatchar}(b). A simpler example cannot use flattening ranks alone: a preflat that is, at every placement, a real linear combination of logarithms of flattening ranks equals $\mathrm{Cr}$, because the coefficients are determined by the values on unit tensors carried by subsets of the legs (Möbius inversion over these subsets).

\emph{Mean-width law.} For a finite planar set $A$ let $\delta_\varepsilon(A)=\tfrac12\int_0^{2\pi}h_A(\theta)(1+\varepsilon\cos3\theta)\,d\theta$, $|\varepsilon|\le1$. It depends only on the convex hull, is translation invariant, Minkowski additive, monotone, and $\delta_\varepsilon(\{p,q\})=|p-q|$, because $\max(0,\cos)$ has no Fourier component of order $3$. For the equilateral triangle of circumradius $1$, $\delta_\varepsilon=\tfrac{3\sqrt3}2(1+\varepsilon/8)$, whereas the mean width is $\tfrac{3\sqrt3}2$. Conversely, under these conditions $\delta=\mw$ as soon as $\delta(A)\le\mw(A)$ for every triangle, and for triangles $g_F(y)\le\mw(y)$ follows from Strassen's asymptotic subrank of $2\times2$ matrix multiplication \cite{Strassen-1987,Strassen-1988}. For $\varepsilon\ne0$, $\delta_\varepsilon$ exceeds half the perimeter on an equilateral triangle or on its rotation by $60^\circ$, so it violates the triangle bound of \cref{appE:triangle}; it is therefore not $g_F$ for any preflat $F$, consistently with \cref{s3:thm:meanwidth}.

\emph{Integrality.} The number $2^b/3^c$ is divisible by $2^b$ in $\Z_{(2)}$ while it can be smaller than $1$, and for matrices with $F=\log\rk$ the matrix $\mathrm{diag}(1,\tfrac14)$ violates the rational analogue of \cite[Thm.~2.2(i)]{Rodgers-R2}. If the primes of the denominators are added to the finite places, the adelic form survives.

\subsection{The Crofton-type functional and the Liouville-type estimates}\label{appD:arith}

Norms are those of the coefficient arrays, so $\|\cdot\|_1$ and $\|\cdot\|_2$ are the same for all flattenings of a tensor and multiplicative under $\otimes$. The lines separating at least two sites of $y$ have measure $\mw(y)$ (\cref{appD:laws}); on the other lines the integrand of $\mathrm{Cr}$ vanishes at nonzero tensors. Write $\ytri$ for the equilateral triangle of side $1$ with vertices $a,b,c$, where $\mathrm{Cr}(T)=\frac12(\log\rk_aT+\log\rk_bT+\log\rk_cT)$ (\cref{appD:laws}).

We use \cref{s5:prop:minor}(a), which holds for composite moduli.

\begin{proof}[Proof of \cref{s6:prop:crofton}]
(a) Fix a line $\ell$ separating two sites of $y$, and let $R_\ell=\rk_\ell(X^{\otimes m})=\rk_\ell(X)^m$ (the flattening of $X^{\otimes m}$ is a Kronecker power) and $S_\ell=\rk_\ell(Y)$. A nonzero minor $D$ of order $R_\ell$ of the flattening of $X^{\otimes m}$ is divisible by $M^{(R_\ell-S_\ell)^+}$ (\cref{s5:prop:minor}(a)), and $1\le|D|\le\|X^{\otimes m}\|_2^{R_\ell}=\|X\|_2^{mR_\ell}$ by Hadamard's inequality. Hence $(R_\ell-S_\ell)^+\log M\le mR_\ell\log\|X\|_2$, that is, $S_\ell/R_\ell\ge1-\lambda>0$. So $Y\ne0$, and $\log\rk_\ell Y-m\log\rk_\ell X\ge\log(1-\lambda)$ on every such line. Integrating over these lines, of measure $\mw(y)$, and using (mul) for $\mathrm{Cr}(X^{\otimes m})$ gives (a).

(b) Let $s<\mathrm{Cr}\placed Xy$, and suppose that for infinitely many $m$ there are an integer $M_m\ge2$ and an integral $Y_m\equiv X^{\otimes m}\pmod{M_m}$ with $\mathrm{Cr}\placed{Y_m}y\le ms$ if $Y_m\ne0$. If $\frac1m\log M_m\ge\log\|X\|_2+\eta$ for some $\eta>0$ and infinitely many of these $m$, then $\lambda\le\lambda^*=\log\|X\|_2/(\log\|X\|_2+\eta)<1$, since $\|X\|_2\ge1$, and (a) gives $m(\mathrm{Cr}\placed Xy-s)\le-\mw(y)\log(1-\lambda^*)$ for infinitely many $m$, which is false. So $\limsup_m\frac1m\log M_m\le\log\|X\|_2\le\log\|X\|_1$. With $M_m=p^{b_m}$ this is the condition of $\Acl_1$ for $|P|=1$; with $M_m=\prod_pp^{b_{p,m}}$ and one tensor it is the composite form; applied to each prime separately it bounds $\limsup\frac1m\max_pb_{p,m}\log p$ by $\log\|X\|_2$. (The $m$ with $M_m=1$ contribute nothing.) For $\Acl_2$, apply (a) with $m=1$ and $M=p^J$: then $\lambda=1-\delta<1$, so $B\ne0$ and $\mathrm{Cr}(B)\ge\mathrm{Cr}(X)+\mw(y)\log\delta$, that is, $u\ge\delta$, and $2^\delta\le1+\delta\le1+3u$ for $0<\delta\le1$. If $y$ has two sites, $\mathrm{Cr}$ is the distance times the logarithm of the rank, and the conclusion of $\Acl_1$ with $\log\|X\|_2$ is the two-site argument of \cref{s5:twosites}, which uses only this formula.

(c) Let $n\ge3$, let $p\ne q$ be primes, $k\ge1$, and $X=q^kS+p^kT$ at $\ytri$, with $S$, $T$ and the alphabets $[n],[2n],[n]$ of \cref{appD:laws}. The supports of $S$ and $T$ at $b$ are disjoint, so the entries of $X$ lie in $\{0,p^k,q^k\}$, $\|X\|_1=n(p^k+q^k)$, and the flattening ranks are $(n,2n-1,n)$, as for $S+T$; thus $\mathrm{Cr}(X)=\frac12\log(n^2(2n-1))$. Expanding,
\[
X^{\otimes m}=\sum_{A\subseteq[m]}q^{k(m-|A|)}p^{k|A|}\,S^{\otimes([m]\setminus A)}\otimes T^{\otimes A},
\]
with $T$ in the positions of $A$, and the terms have pairwise disjoint supports at $b$. Fix $0<\rho<\frac{n-1}n$ and let $Y_{p,m}$ and $Y_{q,m}$ be the sums of the terms with $|A|<\rho m$, resp.\ $|[m]\setminus A|<\rho m$. Each is the image of $X^{\otimes m}$ under a coordinate projection at $b$, so its flattening ranks are at most those of $X^{\otimes m}$; it is nonzero, and $Y_{p,m}\equiv X^{\otimes m}\pmod{p^{k\lceil\rho m\rceil}}$, $Y_{q,m}\equiv X^{\otimes m}\pmod{q^{k\lceil\rho m\rceil}}$. The letter of a term at $c$ is $1$ in the positions outside $A$, so the nonzero rows of the $c$-flattening of $Y_{p,m}$ are indexed by words $w\in[n]^m$ with fewer than $K=\lceil\rho m\rceil$ letters different from $1$. We count them by a Chernoff-type bound: for $0<t\le1$, writing $\nu(w)$ for the number of letters of $w$ different from $1$, every such word has $t^{\nu(w)-K}\ge1$, so
\[
\rk_c Y_{p,m}\le\#\{w:\nu(w)<K\}\le t^{-K}\sum_{w\in[n]^m}t^{\nu(w)}=t^{-K}\bigl(1+(n-1)t\bigr)^m\le t^{-1}r(t)^m,
\]
where $r(t)=t^{-\rho}(1+(n-1)t)$,
since $K\le\rho m+1$. As $r(1)=n$ and $\frac{d}{dt}\log r(t)\big|_{t=1}=\frac{n-1}n-\rho>0$, there is $t\in(0,1)$ with $r(t)<n$. The same bound holds for $\rk_aY_{q,m}$. With $\varepsilon=\frac12\log(n/r(t))>0$ this gives $\mathrm{Cr}(Y_{p,m}),\mathrm{Cr}(Y_{q,m})\le m(\mathrm{Cr}(X)-\varepsilon)+\frac12\log\frac1t$, so $s=\mathrm{Cr}(X)-\varepsilon/2$, $P=\{p,q\}$ and $b_{p,m}=b_{q,m}=k\lceil\rho m\rceil$ satisfy the hypotheses of $\Acl_1$ for all large $m$, while $\frac1m\sum_{P}b_{\cdot,m}\log(\cdot)\to k\rho\log(pq)$. So $\Acl_1$ fails as soon as $k\rho\log(pq)>\log(n(p^k+q^k))$. For $n=10$, $\rho=\frac45$, $p=2$, $q=3$ and $k=8$ this is $6^{32}>68170^5$, which holds. Here we take $t=\frac9{10}$: then $r(t)^5=(\frac{10}9)^4(\frac{91}{10})^5<10^5$, that is, $91^5<9^4\cdot10^6$, and $\varepsilon=\frac12\log\frac{10}{r(9/10)}=0.0050\ldots$

For $\Acl_{\mathrm{Alp}}$ (whose definition asks for a $C$ for every $\vartheta>0$) take $\vartheta=10^{-7}$ and any $C$, and $x=3^kS+2^kT$ with $n=10$; the vertices of $\ytri$ may be placed at $(0,0),(1,0),(\frac12,\frac{\sqrt3}2)$, in the closed unit disc. Let $N=\log2000$ (the box is the whole alphabet), let $\{2,3\}$ be the set of primes, $\rho=\frac45$, $t=\frac9{10}$ and $\varepsilon$ as above, $s=\mathrm{Cr}(x)-\varepsilon/2$, $h=k\log3$, $b_p=k\lceil\rho m\rceil$, the tensors $Y_{p,m}$ above, and $k\ge CN/(\rho\log6-\log3)$, where $\rho\log6-\log3=0.334\ldots$ The entries of $x^{\otimes m}$ and of the $Y_{p,m}$ are at most $3^{km}=e^{hm}$, and $3^{km}e^{CNm}\le6^{k\rho m}\le\prod_pp^{b_p}$. The rank bound above is independent of $k$, so $\mathrm{Cr}(Y_{p,m})\le ms$ for all large $m$. The conclusion of $\Acl_{\mathrm{Alp}}$ would be $\mathrm{Cr}(x)-\vartheta N\le s$, but $\vartheta N=7.6\ldots\cdot10^{-7}<\varepsilon/2=0.0025\ldots$; here $N$, $\varepsilon$ and $s$ are independent of $k$.

(d) For $c<2$ choose $n$ and $\rho<\frac{n-1}n$ with $2\rho>c$, take $k=1$ and primes $p<q\le2p$ (Bertrand); then $\rho\log(pq)/\log(n(p+q))\to2\rho$ as $p\to\infty$, so the example of (c) violates the bound with the constant $c$. With the constant $2$ the bound is (b).

(e) Joint convexity fails by \cref{appD:laws}. The functional $\mathrm{Cr}$ violates (add) at $\ytri$ (\cref{appD:laws}), so by \cref{s3:prop:weaksum} it violates there each of the weakened laws listed in that proposition.
\end{proof}

\begin{proof}[Proof of \cref{s6:lem:crt}]
The congruence is the Chinese remainder theorem. Terms with $Y_{p,m}=0$ contribute nothing. If $Y_{p,m}\ne0$, then $R(e_pY_{p,m})=R(Y_{p,m})\le e^{ms/\mw(y)}$ by scalar invariance, and subadditivity gives $R(Z_m)\le|P|\,e^{ms/\mw(y)}$; so $F(Z_m)\le ms+\mw(y)\log|P|\le ms'$ for $s'=\frac12(s+F\placed Xy)<F\placed Xy$ and large $m$ whenever $Z_m\neq0$. Conversely, a single tensor congruent modulo $\prod_pp^{b_{p,m}}$ may be used for every $p$. A loss $e^{o(m)}$ instead of $|P|$ in the bound for $R(Z_m)$ would suffice.
\end{proof}

\noindent For $\mathrm{Cr}$ the bound fails: in (c), with $\rho>\frac12$, the tensor $Z_m$ is $X^{\otimes m}$ with its blocks rescaled by positive integers, and adding $Y_{p,m}$ and $Y_{q,m}$ restores the ranks at $a$ and $c$ that each had lost, as in the failure of (add) in \cref{appD:laws}.

\subsection{The upper envelope}\label{appD:envelope}

\begin{proposition}[The envelope]\label{s3:prop:envelope}
Assume Lemmas~2.3 and~5.1 of \cite{OAI-EUC}. Then, on rational tensors in the plane, $\mathcal P_2$ coincides with the pointwise supremum of $\Gcl$.
\end{proposition}

\begin{proof}[Proof sketch]
A system entering $\mathcal P_2$ can be homogenised by letting $t\to\infty$ in $H(T;tx)/t$ as in \cite[Lemma~5.1]{OAI-EUC}. This quotient is nondecreasing in $t$, so the values can only increase, and the limit is homogeneous, hence (on rational tensors in the plane) an element of $\Gcl$ by \cref{s3:prop:classes}. Conversely, an element of $\Gcl$ extends to complex tensors by \cite[Lemma~2.3]{OAI-EUC} and so enters $\mathcal P_2$.
\end{proof}

\subsection{Consequences of the geometric laws alone}\label{appD:free}

\begin{proposition}[Lower semicontinuity in a fixed format; cf.\ the closure lemma of \cite{OAI-EUC} and {\cite[Cor.~2.4]{CHNVZ}}]\label{s6:prop:lsc}
Fix a format, a placement $y$ and $c\in\R$. For every geometric functional $F$, the set $\{T:\ T=0\ \text{or}\ F\placed{T}{y}\le c\}$ is Zariski closed. In particular the values of $F$ on that format form a well-ordered set.
\end{proposition}
\begin{proof}
If $T\ne0$ lies in the Zariski closure of a set $\mathcal A$ of nonzero tensors with $F\le c$, then $T^{\otimes n}$ lies in the span of $\{U^{\otimes n}:U\in\mathcal A\}$, of dimension at most $\binom{n+D-1}{D-1}$ ($D$ the number of entries). Iterating the sum law, with scalar invariance and (mul), gives $nF(T)\le nc+O(\log\binom{n+D-1}{D-1})$; divide by $n$.
\end{proof}

The number of terms grows with $D$, so nothing uniform in the alphabets follows. On two points the uniform estimate reduces to the matrix inequality \eqref{s5:eq:matrix} (\cref{s3:thm:twopoint}); on collinear points the values are also determined (\cref{s3:rem:explicit}).

\begin{proposition}[Convexity]\label{s6:prop:convex}
The class $\Gcl$ is convex if and only if $|\Gcl|\le1$.
\end{proposition}
\begin{proof}
Let $H_0\ne H_1$ in $\Gcl$, $H_t=(1-t)H_0+tH_1$, $0<t<1$, and $S$ with $a=R_{H_0}(S)\ne b=R_{H_1}(S)$ at some placement; then $R_{H_t}=R_{H_0}^{1-t}R_{H_1}^t$. Elements of $\Gcl$ are $\oplus$-additive (\cref{s3:thm:core}), so by the strict H\"older inequality $R_{H_t}(S\oplus\unit1)=(a+1)^{1-t}(b+1)^t>a^{1-t}b^t+1$, and $H_t\notin\Gcl$.
\end{proof}

\noindent A reduction to extreme points is available only for the larger class without the sum law.

\begin{proposition}[Loss-exponent dichotomy; after {\cite[Thm.~2.2]{Rodgers-R2}}]\label{s6:prop:dichotomy}
Let $F\in\Gcl_{\mathrm{R2}}$ and fix a prime $p$. Either $F\in\Acl_2$, so that $u\ge(2^\delta-1)/3$ with an absolute constant; or there are $\delta_0>0$, $d>0$ and integral congruent pairs $(X_k,B_k)$ with $\delta_k\ge\delta_0$ and $u_k\le e^{-dk}/(1-e^{-dk})$, in formats of tensor powers whose numbers of entries $N_k$ grow exponentially in $k$. Hence any lower bound $u\ge\varphi_{\delta_0}(N)$ valid for $\delta\ge\delta_0$, with $\log\varphi_{\delta_0}(N)/\log N\to0$, already implies $F\in\Acl_2$.
\end{proposition}
This reformulates the proof of \cite[Thm.~2.2, (iv)$\Rightarrow$(i)]{Rodgers-R2} (pp.~5--6). If the uniform estimate fails, the loss is polynomial along a family of tensor powers ($u_k\le N_k^{-e}$, $e>0$); intermediate exponents and formats outside the family are not excluded.

%% file: sections/appA_maps.tex
\section{Exact tensor transformations at the square}\label{app:maps}

This appendix keeps the four legs at the vertices of the square $\ysq$ and asks how large a pair of diagonal EPR
pairs can be obtained from a few copies of $\Tk{\kappa}$ by maps on these legs. The constructions give lower bounds
for $F(\Tk{\kappa})$, which are superseded by \cref{thm:copy}; they concern a different question, exact extraction, measured by the extraction rate $r(\kappa)$ of
\cref{s8:rate-known}, on which \cref{thm:copy} says nothing: its proof uses a fifth site and auxiliary wires, and
it gives no restriction at the four vertices. Throughout, $F$ is a flat, neither modular nor homogeneous; the value
statements hold with the same proofs for every preflat. Notation is that of \cref{sec:square}.

\emph{Checking the data.} Every identity of this appendix is checked by a pure-Python script with exact rational arithmetic,
which builds each tensor densely from its definition; the identities behind \cref{thm:A,thm:B,thm:cz4x11} are
moreover part of the formalization (\cref{app:repro}). \emph{Conventions.}\label{app:sec:conv}
Legs are ordered $(a,a',b,b')$. A word $x=x_1\cdots x_n\in\{0,1\}^n$ is identified with the integer
$\sum_l x_l2^{l-1}$. A map on a leg is a matrix with rows indexed by the target alphabet and
columns by the source alphabet, so that $S=(\bigotimes_vA_v)T$ means $S(j)=\sum_x\prod_vA_v(j_v,x_v)\,T(x)$
(\cref{def:restriction}). All statements are symmetric under $a\leftrightarrow a'$, $b\leftrightarrow b'$, except
the position of the auxiliary EPR pair in \cref{s7:lem:teleport,thm:B}, which sits on the edge $a'b'$.

\subsection{Tools}\label{app:sec:tools}

\begin{lemma}[Power lemma]\label{lem:power}
Let $T$ be a nonzero rational tensor on the legs $a,a',b,b'$, with arbitrary finite alphabets, and let
$n,M_1,M_2\ge1$.
\begin{enumerate}[label=(\alph*)]
\item If $\Xsq{M_1,M_2}\restr T^{\otimes n}$, then $nF(T)\ge2\log M_1+2\log M_2$.
\item If $W$ is a nonzero tensor on the same legs and $\Xsq{M_1,M_2}\degen T^{\otimes n}\otimes W$, then
  $nF(T)+F(W)\ge2\log M_1+2\log M_2$.
\end{enumerate}
\end{lemma}
\begin{proof}
By~\ref{s7:F:mono} (resp.~\ref{s7:F:degen}), \ref{s7:F:mul} and~\ref{s7:F:pairs}.
\end{proof}

\begin{lemma}[Diagonal-type restriction]\label{s7:lem:diag}
Let $C$ be an $N\times N$ rational matrix. Let $\sigma\colon[N]\to[M_1]$ and $\tau\colon[N]\to[M_2]$ be maps
(groupings of rows and of columns), and let $p,q\colon[N]\to\Q$ be weights. Put
\[
  B_{ik}=\sum_{x\in\sigma^{-1}(i)}\ \sum_{y\in\tau^{-1}(k)}p(x)\,q(y)\,C_{xy}\qquad(i\in[M_1],\ k\in[M_2]),
\]
and suppose $B_{ik}=u_iw_k$ with all $u_i,w_k\ne0$. Define maps on single legs by
\[
  A_a e_x=e_{\sigma(x)},\quad A_{a'}e_x=\tfrac{p(x)}{u_{\sigma(x)}}\,e_{\sigma(x)},\quad
  A_b e_y=e_{\tau(y)},\quad A_{b'}e_y=\tfrac{q(y)}{w_{\tau(y)}}\,e_{\tau(y)} .
\]
Then $(A_a\otimes A_{a'}\otimes A_b\otimes A_{b'})\,T_C=\Xsq{M_1,M_2}$. In particular $\Xsq{M_1,M_2}\restr T_C$.
\end{lemma}

\begin{proof}
Each index $x$ goes to a single group, so the outputs on $a$ and $a'$ coincide, and likewise on $b,b'$; hence
$T_C=\sum_{x,y}C_{xy}e_xe_xe_ye_y$ is mapped to $\sum_{i,k}\frac{B_{ik}}{u_iw_k}e_ie_ie_ke_k=\Xsq{M_1,M_2}$.
\end{proof}

So a diagonal-type restriction is a weighted grouping of the rows and columns of $C$ whose block-sum matrix $B$
has rank one and no zero entry. Without merging (all groups singletons) it gains nothing (\cref{s8:nomerge}).

\begin{proposition}[Rank bound]\label{s7:prop:rank}
If $C$ is an invertible $N\times N$ rational matrix, $M_1,M_2\ge1$, and $\Xsq{M_1,M_2}\restr T_C$ by any maps on single
legs, then $M_1+M_2\le N+1$.
\end{proposition}

\begin{proof}
Write $P_x=(A_ae_x)(A_{a'}e_x)^{\mathsf T}$ ($M_1\times M_1$) and $R_y=(A_be_y)(A_{b'}e_y)^{\mathsf T}$ ($M_2\times M_2$).
The restriction says $\sum_{x,y}C_{xy}P_x\otimes R_y=I_{M_1}\otimes I_{M_2}$. Let $\mathsf P$ and $\mathsf R$ be the
matrices with columns $\operatorname{vec}P_x$ and $\operatorname{vec}R_y$. Then
$\mathsf P\,C\,\mathsf R^{\mathsf T}=\operatorname{vec}I_{M_1}(\operatorname{vec}I_{M_2})^{\mathsf T}$ has rank one, so
Sylvester's inequality gives $\rk\mathsf P+\rk\mathsf R\le N+1$. Moreover $\operatorname{vec}I_{M_1}$ lies in the column
space of $\mathsf P$, so $I_{M_1}$ is a linear combination of $\rk\mathsf P$ matrices of rank at most~$1$ and
$\rk\mathsf P\ge M_1$. Likewise $\rk\mathsf R\ge M_2$.
\end{proof}

The condition $M_1,M_2\ge1$ cannot be omitted, since $\Xsq{0,M}=0$. The bound concerns exact restrictions from
$T_C$ alone, not degenerations. For $C=C_\kappa^{\otimes n}$, invertible for $\kappa\ne1$ since $\det
C_\kappa=\kappa-1$, it reads $M_1+M_2\le2^n+1$; for $n=3$ the largest product on this line is $4\cdot5=20$. For large
$n$ it allows $\frac1n\log_2(M_1M_2)$ close to~$2$, so it does not stand in the way of an extraction rate~$2$.

\subsection{Two EPR pairs from three copies}\label{app:sec:A}

\begin{theorem}[Two EPR pairs from three copies]\label{thm:A}
Let $\kappa\in\Q$, $\kappa\ne0$, $\kappa\ne-1$. Then $\Xsq{4,5}\restr\Tk{\kappa}^{\otimes3}$ over~$\Q$, and for
every flat~$F$, $F(\Tk{\kappa})\ge\tfrac23\log20\approx2.8813\,\log2$.
\end{theorem}

\begin{proof}
Write the alphabet as words $x\in\{0,1\}^3$. Then $\Tk{\kappa}^{\otimes3}=T_C$ with $C(x,y)=\kappa^{z(x,y)}$,
$z(x,y)=\#\{l: x_l=y_l=0\}$. Apply \cref{s7:lem:diag} with $M_1=4$, $M_2=5$ and the data of \cref{app:tab:A}, where
$D:=\kappa^2+4\kappa+1$. The column groups are $\tau^{-1}(0)=\{000\}$, $\tau^{-1}(1)=\{100,011\}$,
$\tau^{-1}(2)=\{010,101\}$, $\tau^{-1}(3)=\{001,110\}$, $\tau^{-1}(4)=\{111\}$ (the middle groups are the pairs
$\{y,\bar y\}$ of complementary words), all with weight $q=1$. For a row $x$ let $\rho(x)_k=\sum_{y\in\tau^{-1}(k)}
\kappa^{z(x,y)}$. For $x=110$, $\kappa^{z(x,y)}=\kappa^{[y_3=0]}$, and each complementary pair contains exactly one word
with $y_3=0$; hence $\rho(110)=\rho(101)=\rho(011)=v:=(\kappa,1+\kappa,1+\kappa,1+\kappa,1)$. For the five rows of
the group $\sigma=0$, the weighted sum $-2\rho(000)+(\kappa+1)(\rho(100)+\rho(010)+\rho(001))+\kappa(\kappa+1)\rho(111)$
equals $Dv$: in column~$0$, $-2\kappa^3+3(\kappa+1)\kappa^2+\kappa(\kappa+1)=D\kappa$; in column~$1$ (and by
symmetry $2,3$), $-2(\kappa^2+\kappa)+(\kappa+1)(\kappa^2+1+4\kappa)+2\kappa(\kappa+1)=(\kappa+1)D$; in column~$4$,
$-2+3(\kappa+1)+\kappa(\kappa+1)=D$. So $B_{ik}=D\,v_k$, i.e.\ $u_i=D$ and $w=v$. Now $D\ne0$ for rational
$\kappa$, since $(\kappa+2)^2=3$ has no rational solution, and $v$ has no zero entry exactly when $\kappa\ne0,-1$.
The leg maps are $A_ae_x=e_{\sigma(x)}$, $A_{a'}e_x=\frac{p(x)}{D}e_{\sigma(x)}$, $A_be_y=e_{\tau(y)}$,
$A_{b'}e_y=\frac1{v_{\tau(y)}}e_{\tau(y)}$. \Cref{s7:lem:diag} gives the restriction and \cref{lem:power}(a) with $n=3$ the bound.
\end{proof}

\begin{table}[ht]
\centering\small
\caption{Data for \cref{thm:A}: group $\sigma(x)$, weight $p(x)$ on the leg $a'$, and column-group sums $\rho(x)$ of each row word $x$.}
\label{app:tab:A}
\begin{tabular}{@{}cccccccc@{}}
\toprule
$x$ & $\sigma(x)$ & $p(x)$ & $\rho(x)_0$ & $\rho(x)_1$ & $\rho(x)_2$ & $\rho(x)_3$ & $\rho(x)_4$\\
\midrule
$000$ & $0$ & $-2$ & $\kappa^3$ & $\kappa^2+\kappa$ & $\kappa^2+\kappa$ & $\kappa^2+\kappa$ & $1$\\
$100$ & $0$ & $\kappa+1$ & $\kappa^2$ & $\kappa^2+1$ & $2\kappa$ & $2\kappa$ & $1$\\
$010$ & $0$ & $\kappa+1$ & $\kappa^2$ & $2\kappa$ & $\kappa^2+1$ & $2\kappa$ & $1$\\
$001$ & $0$ & $\kappa+1$ & $\kappa^2$ & $2\kappa$ & $2\kappa$ & $\kappa^2+1$ & $1$\\
$111$ & $0$ & $\kappa(\kappa+1)$ & $1$ & $2$ & $2$ & $2$ & $1$\\
\midrule
$110$ & $1$ & $D$ & $\kappa$ & $1+\kappa$ & $1+\kappa$ & $1+\kappa$ & $1$\\
$101$ & $2$ & $D$ & $\kappa$ & $1+\kappa$ & $1+\kappa$ & $1+\kappa$ & $1$\\
$011$ & $3$ & $D$ & $\kappa$ & $1+\kappa$ & $1+\kappa$ & $1+\kappa$ & $1$\\
\bottomrule
\end{tabular}
\end{table}

The script checks $B=D\,(1,1,1,1)^{\mathsf T}v$ as an identity of polynomials in~$\kappa$, all $400$ entries of the
contracted tensor as polynomials, and the normalised maps exactly at eight rational values of~$\kappa$. For $\kappa=3$ one may use the integer
weights $p=(-1,2,2,1,2,1,1,6)$ (in the order $x=0,\dots,7$), with $u=(11,1,1,1)$, $w=(3,4,4,4,1)$ and $B=u\,w^{\mathsf
T}$, checked by the script.

\begin{remark}[The shape of the construction]\label{s7:rem:shapeA}
The complementary pairs make three rows of $\rho$ equal to~$v$; the other five rows form one group whose weighted
sum must be proportional to~$v$. Weights symmetric in the positions $1,2,3$ give three unknowns and three distinct
equations, with determinant $(\kappa-1)^3(\kappa^2+4\kappa+1)$, so for $\kappa\ne1$ the weights above are the unique
symmetric solution. For $\kappa=-1$ the entries $1+\kappa$ of $v$ vanish, and as $\kappa\to-1$ the weights $1/v_k$
blow up.
\end{remark}

\begin{corollary}[Twenty is optimal for three copies]\label{cor:three-copy}
Let $\kappa\in\Q\setminus\{0,1,-1\}$. Among the pairs of positive integers $(M_1,M_2)$ with
$\Xsq{M_1,M_2}\restr\Tk{\kappa}^{\otimes3}$ over~$\Q$, the largest value of $M_1M_2$ is~$20$, attained by $(4,5)$ and
$(5,4)$ and by no other pair. Consequently $\tfrac23\log20$ is the best lower bound for $F(\Tk{\kappa})$ that
\cref{lem:power}(a) gives with $n=3$.
\end{corollary}
\begin{proof}
Since $\kappa\ne1$, $C_\kappa^{\otimes3}$ is invertible, and \cref{s7:prop:rank} gives $M_1+M_2\le9$; for positive
integers this forces $M_1M_2\le20$, with equality only for $(4,5)$ and $(5,4)$. \Cref{thm:A} gives $(4,5)$, and
exchanging $a\leftrightarrow b$, $a'\leftrightarrow b'$ turns $T_C$ into $T_{C^{\mathsf T}}$, which gives $(5,4)$ as
$C_\kappa$ is symmetric. With $n=3$, \cref{lem:power}(a) yields $F(\Tk{\kappa})\ge\frac23\log(M_1M_2)$, and the right-hand side is at most $\frac23\log 20$.
\end{proof}

The corollary concerns exact restrictions from exactly three copies to two diagonal EPR pairs; it says nothing about
larger powers, degenerations, restrictions assisted by unit tensors or auxiliary EPR pairs, or $r(\kappa)$. For $\kappa\ne1$ the rank bound gives $M_1M_2\le2$ from one copy and $M_1M_2\le6$ from
two, hence value bounds of at most $2\log2$ and $\log6$, both below $2\sqrt2\log2$. For $\kappa=-1$ it still gives
$M_1M_2\le20$ from three copies; three copies beat the two-point bound of \cref{s7:rem:twopoint} only if
$M_1M_2>2^{3\sqrt2}\approx18.9$, which leaves only $(4,5)$ and $(5,4)$, and whether
$\Xsq{4,5}\restr\Tk{-1}^{\otimes3}$ holds is not known. (Contracting $b,b'$ of $\Tk{-1}$ with weights $(1,2)$ gives
$\Xsq{2,1}\restr\Tk{-1}$, hence $\Xsq{4,2}\restr\Tk{-1}^{\otimes3}$.)

\subsection{The CZ tensor}\label{app:sec:B}

For $\kappa=-1$ the best pure restriction we know uses four copies and stays below $2\sqrt2\log2$
(\cref{thm:cz4x11}). The bound $2\sqrt2\log2$ is passed by spending an auxiliary EPR pair along an edge and allowing a
degeneration (\cref{fig:extract}(b)); no leg moves, and the value $\sqrt2\log2$ of the auxiliary pair is paid in the bound. \Cref{fig:extract}(a) shows the restriction of \cref{thm:A}, with the data of \cref{app:tab:A}.

\input{figures/fig_extract}

\begin{lemma}[An auxiliary EPR pair removes the sign]\label{s7:lem:teleport}
The tensor $\Xsq{2}$ is a restriction of $\Tk{-1}\otimes\EPR_2(a',b')$, where $\EPR_2(a',b')$ is an EPR pair along the edge from $a'=(1,0)$ to
$b'=(0,1)$ (the legs $a,b$ of this factor have a one-letter alphabet). Hence
$F(\Tk{-1})\ge(4-\sqrt2)\log2\approx2.586\log 2$ for every flat~$F$.
\end{lemma}
\begin{proof}
The source is $\sum_{x,y,e}(-1)^{(1-x)(1-y)}e_x(a)\otimes e_{(x,e)}(a')\otimes e_y(b)\otimes e_{(y,e)}(b')$. Map
$e_{(x,e)}\mapsto(-1)^{(1-x)(1-e)}e_x$ at $a'$ and $e_{(y,e)}\mapsto[y=e]\,e_y$ at $b'$. The sign cancels and
$\Xsq{2}$ remains. The value follows from \cref{lem:power}(a), \ref{s7:F:mul} and $F(\EPR_2(a',b'))=\sqrt2\log 2$.
\end{proof}

The auxiliary pair is used up: it does not reappear in the output. So this is not a catalytic restriction in the
sense of \cref{def:asymprestr}, and the same holds for \cref{thm:B}, which spreads one auxiliary pair over two
copies, at the price of exactness and of the target $\Xsq{3,4}$ instead of $\Xsq{4,4}$.

\begin{theorem}[An EPR-assisted degeneration for the CZ tensor]\label{thm:B}
Let $S=\Tk{-1}^{\otimes2}\otimes\EPR_2(a',b')$, with the auxiliary EPR pair along the edge from $a'=(1,0)$ to
$b'=(0,1)$. Then $\Xsq{3,4}\degen S$ over~$\Q$, by maps of degree~$1$ in~$\varepsilon$. Consequently, for every
flat~$F$,
\[
  F(T_{\mathrm{CZ}})=F(\Tk{-1})\ \ge\ \log12-\tfrac{\sqrt2}{2}\log2\ \approx\ 2.8779\,\log2\ >\ 2\sqrt2\,\log 2 .
\]
\end{theorem}

\begin{proof}
The legs of $S$ have alphabets of sizes $4,8,4,8$: at $a$ and $b$ a word $y\in\{0,1\}^2$, at $a'$ and $b'$ a pair
$(y,e)$ with $e\in\{0,1\}$ the index of the auxiliary pair. Thus
$S=\sum_{x,y,e}c(x,y)\,e_x(a)\otimes e_{(x,e)}(a')\otimes e_y(b)\otimes e_{(y,e)}(b')$ with
$c(x,y)=(-1)^{\#\{l:x_l=y_l=0\}}$, $32$ nonzero entries. On each leg take $A_v(\varepsilon)=\tfrac12(M^0_v+\varepsilon
M^1_v)$ with the integer matrices of \cref{app:tab:K2} ($28$ nonzero entries), whose rows are the targets $j\in\{0,1,2\}$ at $a,a'$ and $j\in\{0,1,2,3\}$ at $b,b'$. For a target index $(j_a,j_{a'},j_b,j_{b'})$ the output
entry is $\sum c(x,y)\,A_a(j_a,x)\,A_{a'}(j_{a'},(x,e))\,A_b(j_b,y)\,A_{b'}(j_{b'},(y,e))$ over the $32$ triples
$(x,y,e)$. Its constant term vanishes at all $3\cdot3\cdot4\cdot4=144$ entries, and its coefficient of $\varepsilon$
is $1$ when $j_a=j_{a'}$ and $j_b=j_{b'}$ and $0$ otherwise; after clearing the factors $\tfrac12$ these are
$2\times144$ identities between integers. The coefficients of $\varepsilon^2$ and $\varepsilon^3$ have $12$ and $4$
nonzero entries, and there is no $\varepsilon^4$ term. This is $\Xsq{3,4}\degen S$ (\cref{def:degeneration}). The
same maps give no degeneration for $\kappa=1$ or $\kappa=3$: the constant term is nonzero.

By \cref{lem:power}(b) with $n=2$ and $W=\EPR_2(a',b')$, $2F(\Tk{-1})+\sqrt2\log2\ge F(\Xsq{3,4})=2\log12$; divide
by~$2$. The comparison with $2\sqrt2$ follows from $\log_212=2+\log_23$, $3^{13}=1594323>2^{20}=1048576$ (so
$\log_23>20/13$) and $\sqrt2<1.4143$.
\end{proof}

\begin{table}[ht]
\centering\small
\setlength{\tabcolsep}{4pt}
\caption{The degeneration $\Xsq{3,4}\degen\Tk{-1}^{\otimes2}\otimes\EPR_2(a',b')$ of \cref{thm:B}: the matrices
$M^0_v+\varepsilon M^1_v$; a dot means~$0$. Columns $y=00,10,01,11$ (for $a',b'$, then $e=0,1$).}
\label{app:tab:K2}
\begin{tabular}{@{}l*{8}{c}@{}}
\toprule
leg $a'$ & $00,0$ & $00,1$ & $10,0$ & $10,1$ & $01,0$ & $01,1$ & $11,0$ & $11,1$\\
\midrule
$j=0$ & $\cdot$ & $\cdot$ & ${-}2+4\varepsilon$ & $1$ & $\cdot$ & $1$ & $\cdot$ & $\cdot$ \\
$j=1$ & $\cdot$ & ${-}8\varepsilon$ & $\cdot$ & $\cdot$ & $\cdot$ & $\cdot$ & $\cdot$ & $\cdot$ \\
$j=2$ & $\cdot$ & $\cdot$ & $\cdot$ & $\cdot$ & $\cdot$ & $\cdot$ & $8\varepsilon$ & ${-}4\varepsilon$ \\
\midrule
leg $b'$ & $00,0$ & $00,1$ & $10,0$ & $10,1$ & $01,0$ & $01,1$ & $11,0$ & $11,1$\\
\midrule
$j=0$ & $\cdot$ & $\cdot$ & $12\varepsilon$ & $1$ & $\cdot$ & $\cdot$ & $\cdot$ & $\cdot$ \\
$j=1$ & $1$ & $1+10\varepsilon$ & $\cdot$ & $\cdot$ & $\cdot$ & $\cdot$ & $\cdot$ & $\cdot$ \\
$j=2$ & $\cdot$ & $\cdot$ & $\cdot$ & $\cdot$ & $4\varepsilon$ & ${-}1$ & $4\varepsilon$ & $4\varepsilon$ \\
$j=3$ & $\cdot$ & $\cdot$ & $\cdot$ & $\cdot$ & $\cdot$ & $\cdot$ & ${-}1{-}6\varepsilon$ & ${-}1$ \\
\bottomrule
\end{tabular}
\qquad
\begin{tabular}{@{}l*{4}{c}@{}}
\toprule
leg $a$ & $00$ & $10$ & $01$ & $11$\\
\midrule
$j=0$ & $\cdot$ & $1+8\varepsilon$ & $1$ & $\cdot$ \\
$j=1$ & $2$ & $\cdot$ & $\cdot$ & $\cdot$ \\
$j=2$ & $\cdot$ & $\cdot$ & $\cdot$ & ${-}4$ \\
\midrule
leg $b$ & $00$ & $10$ & $01$ & $11$\\
\midrule
$j=0$ & $\cdot$ & $1$ & $\cdot$ & $\cdot$ \\
$j=1$ & ${-}1$ & $\cdot$ & $\cdot$ & $\cdot$ \\
$j=2$ & $\cdot$ & $\cdot$ & ${-}1$ & $\cdot$ \\
$j=3$ & $\cdot$ & $\cdot$ & $\cdot$ & $1$ \\
\bottomrule
\end{tabular}
\end{table}

\begin{remark}[The cost of the auxiliary pair]\label{s7:rem:catalyst}
An auxiliary EPR pair of dimension~$2$ costs $\sqrt2\log2$ along an edge. One pair per copy gives $4-\sqrt2$
(\cref{s7:lem:teleport}); one pair for two copies costs $\tfrac{\sqrt2}{2}\log2$ per copy, and the target $\Xsq{3,4}$ is
worth $\log_212\approx3.585$ (in units of $\log2$) per copy. At $a$ and $b$ the source has alphabet size~$4$, so
$M_1,M_2\le4$; from $\Tk{-1}^{\otimes2}$ alone, \cref{s7:prop:rank} allows at most $M_1M_2=6$. We know of no
counting argument that singles out $(3,4)$; the data were found by numerical search and then made exact over~$\Q$.
\end{remark}

\begin{remark}[A pure restriction from four copies of the CZ tensor]\label{thm:cz4x11}\label{app:sec:cz}
For every flat $F$, $4F(T_{\mathrm{CZ}})\ge2\log4+2\log11$, i.e.\
$F(T_{\mathrm{CZ}})\ge\tfrac12\log44\approx2.730\log2$, from $\Xsq{4,11}\restr T_{\mathrm{CZ}}^{\otimes4}$. This is a
diagonal-type restriction (\cref{s7:lem:diag}) with $C(x,y)=(-1)^{x\cdot y}$ on $\{0,1\}^4$, $N=16$. Rows: weight~$1$
on every word, groups
\begin{align*}
  \sigma^{-1}(0)&=\{0000,0001,1111\}, & \sigma^{-1}(1)&=\{1000,0101,0011\},\\
  \sigma^{-1}(2)&=\{0100,1100,0010,1001,1101\}, & \sigma^{-1}(3)&=\{1010,0110,1110,1011,0111\},
\end{align*}
with $u=(1,1,-1,-1)$. Columns, with the weight $q(y)$ in brackets: $T_0=\{1000[6]\}$ (the word $0000$ has weight
$0$), $T_1=\{0100[6]\}$, $T_2=\{0001[-6]\}$, $T_3=\{0101[6]\}$, $T_4=\{1101[-6]\}$, $T_5=\{0011[6]\}$,
$T_6=\{1011[-6]\}$, $T_7=\{1111[6]\}$, $T_8=\{0010[2],1010[2],1001[-2]\}$, $T_9=\{1100[3],0111[3]\}$,
$T_{10}=\{0110[3],1110[-3]\}$, with $w_k=6$ for all~$k$. Then $B=u\,w^{\mathsf T}$ ($44$ integer identities; the script also
checks all $16\cdot121=1936$ entries of the contracted tensor). It satisfies
$4+11\le17$, as \cref{s7:prop:rank} requires. The bound is weaker than $2\sqrt2\log2$; numerical searches found no better pure restriction.

\end{remark}

\subsection{The extraction rate}\label{app:sec:rate}

Recall the extraction rate $r(\kappa)$ of \cref{s8:rate-known}, where $\unit J$ is the unit tensor on the four legs.

\begin{proposition}[Extraction rate and asymptotic restriction]\label{s8:prop:rate}
Let $\kappa\in\Q^\times$.
\begin{enumerate}[label=\textup{(\alph*)}]
\item\label{s8:rate} $r(\kappa)\le2$, and $F(\Tk{\kappa})\ge2\,r(\kappa)\log2$ for every flat~$F$.
\item $r(\kappa)=2$ if and only if $\Xsq2\asym\Tk{\kappa}$.
\end{enumerate}
In particular, $r(\kappa)=2$ implies $F(\Tk\kappa)=4\log2$ for every flat~$F$.
\end{proposition}

\begin{proof}
If $\Xsq{M_1,M_2}\restr\unit J\otimes\Tk\kappa^{\otimes n}$, comparing the ranks of the flattenings separating $a$
(resp.\ $b$) from the other legs gives $M_1,M_2\le J2^n$.

(a) This gives $\frac1n\log_2(M_1M_2)\le2+2\eta$, hence $r(\kappa)\le2$. As in \cref{lem:power}, and by the
mean-width law (\cref{s3:thm:meanwidth}; $\mw(\ysq)=2\sqrt2$),
$2\log(M_1M_2)\le F(\unit J)+nF(\Tk\kappa)\le2\sqrt2\,\eta n\log2+nF(\Tk\kappa)$. Divide by $n$, take the supremum
and let $\eta\to0$.

(b) If $\Xsq2\asym\Tk\kappa$, then $\Xsq{2^n,2^n}\restr\unit{r_n}\otimes\Tk\kappa^{\otimes n}$ with
$r_n=2^{o(n)}$ (\cref{def:asymprestr}), and the rate is~$2$. Conversely let $r(\kappa)=2$, $\rho<2$ and $\eta>0$.
There are $n,J,M_1,M_2$ as in the definition with $M_1M_2\ge2^{\rho n}$, and tensor powers give the same for $tn$,
$J^t$, $M_i^t$. By the flattening bound $M_i\ge2^{(\rho-1-\eta)n}$, so with $k_t=\lfloor(\rho-1-\eta)tn\rfloor$,
$\Xsq2^{\otimes k_t}\restr\unit{J^t}\otimes\Tk\kappa^{\otimes tn}$. For a spectral point $\varphi$ on the four legs
(\cref{def:spectrum}) this gives $\varphi(\Xsq2)^{k_t}\le J^t\varphi(\Tk\kappa)^{tn}$; taking $tn$-th roots and
$t\to\infty$, $\varphi(\Xsq2)^{\rho-1-\eta}\le2^{\eta}\varphi(\Tk\kappa)$. Letting $\rho\to2$ and $\eta\to0$ gives
$\varphi(\Xsq2)\le\varphi(\Tk\kappa)$ for every $\varphi$, and Strassen's duality theorem (\cref{s2:thm:duality})
gives $\Xsq2\asym\Tk\kappa$. The last statement follows from (a) and \cref{thm:upper4}.
\end{proof}

So a proof of $r(\kappa)<2$ is the same as a spectral point $\varphi$ of $4$-leg tensors with
$\varphi(\Tk\kappa)<\varphi(\Xsq2)$. By \cref{thm:copy} such a $\varphi$ would not be the square value of any
preflat. The converse of \cref{s8:prop:rate}, that $F(\Tk\kappa)=4\log2$ for every flat implies
$r(\kappa)=2$, is not known. A strict gap between $\asym$ and $\pM$ on this family would need $\Xsq2\pM\Tk\kappa$ and
$r(\kappa)<2$; neither is known for any $\kappa\ne1$. The restrictions above give $r(\kappa)\ge\tfrac13\log_2
20\approx1.441$ for $\kappa\in\Q\setminus\{0,-1\}$ (\cref{thm:A}) and $r(-1)\ge\tfrac14\log_2 44\approx1.365$
(\cref{thm:cz4x11}); \cref{thm:B} uses a degeneration and an auxiliary pair and bounds $F$, not $r(-1)$.

No known spectral point separates $\Xsq2$ from $\Tk\kappa$. Flattening ranks do not: for $\kappa\ne0$ every
flattening rank of $\Tk\kappa^{\otimes n}$ is at least that of $\Xsq{2^n}$. The spectral points of
\cite{BCFLN-2604} for tensors of order at least~$4$ do not settle this. The family $S_p$ of
\cite[Prop.~3.8]{BCFLN-2604}, with the legs $A,B,C,D$ read as $a,b,a',b'$, is a tensor $T_C$ with
$c_{00}=c_{11}=\sqrt{p/2}$ and $c_{01}=c_{10}=\sqrt{(1-p)/2}$, equivalent over $\R$ by \cref{s7:lem:normal} to
$\Tk{p/(1-p)}$, so it covers $\kappa\in(0,\infty)$ and not the CZ tensor. For $\kappa=-1$ all bipartite marginals of
$\tfrac12\Tk{-1}$ are proportional to projections (a direct computation), so \cite[Prop.~4.2--4.3]{BCFLN-2604} determine the extended
spectral points there, and by the argument of \cite[Rem.~4.5]{BCFLN-2604} they do not separate $\Xsq2$ from
$\Tk{-1}$. For $|\kappa|\ne1$, $\Tk\kappa$ is outside that class, and their results do not determine the extended
points there; the lower quantum functional is not a spectral point
\cite[Thm.~3.14]{BCFLN-2604}.

\begin{remark}[Spectral points and a large deficit]\label{s7:rem:few}
Let $\varphi$ be a spectral point on the four legs, $\delta>0$, and $n\ge1$ with $\frac1n\log(n+1)<\delta$. Then
$\varphi(\Tk\kappa)\le e^{-\delta}\varphi(\Xsq2)$ for at most $n$ rational numbers $\kappa$. Indeed, suppose
$\kappa_0,\dots,\kappa_n$ are distinct with this property; none of them is $1$. Every entry of $\Tk
t^{\otimes n}$ is a polynomial of degree at most $n$ in $t$, and Lagrange interpolation gives
$\Xsq2^{\otimes n}=\sum_j\ell_j(1)\,\Tk{\kappa_j}^{\otimes n}$ with $\ell_j(1)\ne0$. A sum of tensors of one format is
a restriction of their direct sum, so $\varphi(\Xsq2)^n\le\sum_j\varphi(\Tk{\kappa_j})^n\le(n+1)e^{-n\delta}
\varphi(\Xsq2)^n$, a contradiction. This is a quantitative form of \cite[Cor.~2.4]{CHNVZ} on the line
$\kappa\mapsto\Tk\kappa$: the argument is the first step of the proof of \cite[Thm.~2.2]{CHNVZ}, with $n+1$ nodes on a
line in place of a spanning set of a symmetric power. It does not say that the set of $\kappa$ with
$\varphi(\Tk\kappa)<\varphi(\Xsq2)$ is finite. For spectral points that do not come from flats it is the only
restriction we know on where a separating point could fall short.
\end{remark}

Call a restriction
$\Xsq{M_1,M_2}\restr\Tk\kappa^{\otimes n}$ \emph{diagonal without merging} if every leg map sends each basis vector
to a multiple of a single basis vector, and distinct surviving basis vectors go to distinct ones.

\begin{proposition}[No gain without merging]\label{s8:nomerge}
Let $\kappa\in\Q\setminus\{0,1\}$. Every diagonal restriction without merging
$\Xsq{M_1,M_2}\restr\Tk\kappa^{\otimes n}$ has $M_1M_2\le 2^n$.
\end{proposition}
\begin{proof}
Only the entries of $\Xsq{M_1,M_2}$ at the positions $(i,i,k,k)$ are needed. Since $\Tk\kappa^{\otimes n}$ vanishes
unless the indices at $a,a'$ agree and those at $b,b'$ agree, and each output index has at most one preimage under
the map at $a$ and at most one under the map at $a'$, the value $1$ at $(i,i,k,k)$ forces these two preimages to be
the same word; likewise at $b,b'$. Hence such a restriction picks sets $S,T\subseteq\{0,1\}^n$ with $|S|=M_1$,
$|T|=M_2$, and scalings, such that the submatrix $(\kappa^{w(x,y)})_{x\in S,y\in T}$ has rank one and no zero entries.
Here $w(x,y)=\langle\bar x,\bar y\rangle$, with $\bar x$ the indicator vector of the zeros of $x$. If $|\kappa|\ne1$,
taking logarithms of absolute values, rank one forces $\langle\bar x-\bar x',\bar y-\bar y'\rangle=0$ over $\R$ for
$x,x'\in S$, $y,y'\in T$; if $\kappa=-1$, the same orthogonality holds over $\F_2$. The spans of $\bar S-\bar S$ and
$\bar T-\bar T$ are orthogonal, so their dimensions add up to at most $n$, and an affine subspace of dimension $d$
contains at most $2^d$ points of the cube $\{0,1\}^n$.
\end{proof}

For $\kappa=-1$ the bound also follows from Lindsey's lemma \cite[Lemma~14.5]{Jukna-2011}: the sum of the entries of an $a\times b$ submatrix of an $N\times N$ Hadamard matrix is at most $\sqrt{abN}$ in absolute value. The matrix $((-1)^{w(x,y)})_{x,y}$ is a Hadamard matrix with $N=2^n$; a submatrix of rank one with entries $\pm1$ becomes the all-ones matrix after changes of sign of rows and columns, which preserve the Hadamard property, so that $ab\le\sqrt{abN}$ and $ab\le N$. The
restrictions behind \cref{thm:A,thm:cz4x11} merge rows or columns with weights (for example $M_1M_2=44>16$ at
$n=4$), and that is how they get past this bound.

\subsection{Smaller identities}\label{app:sec:small}
The following are checked by the script only; their proofs in \cref{sec:square} are short enough to check by hand:
the distances of \cref{def:square}; \cref{s7:lem:normal} on $200$ random rational $2\times2$ matrices; the cluster
identity~\eqref{s7:eq:cluster} with constant~$4$, and the same operation sending the graph state of the two
disjoint edges $a'\!-\!a$ and $b\!-\!b'$ to $4\Xsq{2}$; the exchange of basis vectors sending $T_{\mathrm{CZ}}$ to
$\Tk{-1}$; the identity of \cref{s7:lem:teleport}; the determinant of \cref{s7:rem:shapeA}; that $sC_{r/s}$ has odd
entries for odd $r,s$; and the numerical values in \cref{fig:bounds}.

\subsection{Why the copying argument stops}\label{app:sec:stops}
The following two observations are summarised in \cref{s8:obstructions}.

\begin{remark}[No same-format degeneration to $T_C$]\label{s8:rem:samefmt}
Let $W_2'=\Xsq2+2e_{0101}+2e_{1010}$ be the basis-exchanged form of $W_2$ in \cref{s7:rem:twopoint}. Group the legs as $(a,b)\,|\,(a',b')$ and let $K$ be the resulting $4\times4$ flattening; put $K^\sharp=JK^{\mathsf T}J$ with $J=\varepsilon\otimes\varepsilon$ and $\varepsilon=\left(\begin{smallmatrix}0&1\\-1&0\end{smallmatrix}\right)$. The characteristic polynomial of $K^\sharp K$ is $(x-9)(x-1)^3$ for $W_2'$, whereas for every $T_C$ with nonzero entries it is $(x-c_{00}c_{11})^2(x-c_{01}c_{10})^2$, a perfect square. Under local invertible maps its $i$-th coefficient is multiplied by the $i$-th power of the product of the four determinants, and the same holds in the limit of a degeneration whose limit tensor has invertible flattening $K$; so being a perfect square is preserved, and no degeneration within the format $2\times2\times2\times2$, even over $\overline{\Q}$, takes $W_2'$ to any $T_C$. The $\mathrm{SL}_2^4$-invariants of degrees $4$ and $6$ also exclude $\Xsq2$ and every $\Tk\kappa$ from the orbit closure of $W_2'$. A proof of \cref{prob:square} for $W_2'$ along the lines of \cref{thm:copy} would therefore need auxiliary sites or an asymptotic restriction, not a degeneration at the four vertices.
\end{remark}

\begin{remark}[Known spectral points do not separate]\label{s8:rem:cone}
For every grouping of the four legs, the flattening ranks, the quantum functionals \cite{CVZ-2018} and Strassen's upper support functionals \cite{Strassen-1991} give every integral $U\equiv\Xsq Q\pmod 2$ at least the value of $\Xsq Q$. Hence if the restriction of a preflat to the square lies in the cone generated by these functionals (nonnegative combinations and pointwise limits), that preflat satisfies the exact form of \cref{prob:square}; we do not claim that every element of the cone extends to a preflat over all placements. This is weak evidence for the exact form: the restriction of a flat to the square is not of this form, since for $|Q|\ge11$ every flat gives the sum of the two edge-pair tensors a value below $4\log|Q|$, while every functional in this cone gives it at least its value at $\Xsq Q$, which is $4\log|Q|$ for the restriction of a preflat. A counterexample to the exact form would have to be a flat that is not modular and whose restriction to the square lies outside this cone.
\end{remark}

\subsection{Certificates and lifting}\label{app:sec:cert}
This remark belongs to the discussion of the square test problem in \cref{s8:touchstone}.

\begin{remark}[Certificates and lifting]\label{s8:snf}\label{s8:certificates}\label{s8:arith-degen}
A certificate for $\Xsq2\pM\Tk\kappa$ (\cref{def:pM}) at precision $c$ writes $\Xsq2^{\otimes n}=P+G+L$, with $P$ a
restriction of at most $2^{\varepsilon n}$ copies of $\Tk\kappa^{\otimes n}$ by dyadic maps of height $O(n)$,
$G\in2^{cn}\Z$ and $|L|\le2^{-cn}$. If every leg map is diagonal ($e_x\mapsto\lambda(x)e_x$) and $L=0$, then for odd
$\kappa\ne1$, with $v=v_2(\kappa-1)$, the least number of copies is exactly $\sum_{k<cn/v}\binom nk$, exponential in
$n$: $P=T_{C\circ M}$ with $C=C_\kappa^{\otimes n}$ and $M$ integral of rank at most the number of copies,
$M\equiv C^{\circ-1}\pmod{2^{cn}}$ ($\circ$ the entrywise product), and the invariant factors of $C^{\circ-1}$ over
$\Z_{(2)}$ are $2^{v|S|}$, $S\subseteq\{1,\dots,n\}$; expanding $\Xsq2=\Tk\kappa-(\kappa-1)e_{0000}$ gives a matching
construction (we confirmed the count by exact computation for $n\le4$). With relabelling of basis vectors the
lower bound is open.

One can also read $(\mathrm{Ex})$ as a lifting statement: every integral tensor whose reduction modulo~$2$ equals that
of $\Xsq Q$ has the value of $\Xsq Q$. Modularity implies it (\cref{thm:exact}); whether lifting for all integral
models implies modularity is open, and the naive form ``$U\equiv X\pmod p\Rightarrow F(U)\ge F(X)$'' is false for
every functional ($X=\operatorname{diag}(1,2)$, $U=\operatorname{diag}(1,0)$, $p=2$). For $|Q|\ge11$ the
$\GL_Q(\Q)^4$-orbit of $W_Q$ (\cref{s7:rem:twopoint}) contains no integral tensor congruent to $\Xsq Q$ modulo~$2$,
since every flat has $F(W_Q)<4\log|Q|$, $F$ is constant on the orbit, and a modular flat exists
(\cref{s3:ssec:existence,thm:exact}); we know no algebraic proof of this. Sheshadri \cite{Sheshadri-2612} studies the
asymptotic spectrum of tensors over a commutative ring ordered by exact restriction, without real error, heights or
placements; none of his results gives the comparison that $(\mathrm{Ex})$ requires.
\end{remark}

%% file: figures/fig_extract.tex
\input{figures/style}
\begin{figure}[tbp]
\centering
\begin{tikzpicture}[fg,scale=0.92]
  \def\fgsquare#1#2#3#4#5#6{%
    \begin{scope}[shift={#1},scale=0.95]
      \draw[fg ghost] (-1,0)--(0,-1)--(1,0)--(0,1)--cycle;
      \draw[#3] (-1,0)--(1,0);
      \draw[#4] (0,-1)--(0,1);
      \node[fg leg,label={left:$a$}]   (#2a)  at (-1,0) {};
      \node[fg leg,label={right:$a'$}] (#2a') at (1,0) {};
      \node[fg leg,label={below:$b$}]  (#2b)  at (0,-1) {};
      \node[fg leg,label={above:$b'$}] (#2b') at (0,1) {};
      \node[anchor=south,inner sep=1pt,fill=white] at (-0.6,0.06) {#5};
      \node[anchor=west,inner sep=1pt,fill=white] at (0.06,-0.55) {#6};
    \end{scope}}
  \node[fg panel] at (-1.45,3.05) {(a)};
  \fgsquare{(0,0.55)}{sA}{fgA,semithick}{fgB,semithick}{$x$}{$y$}
  \node[fg note,anchor=north,align=center] at (0,-0.75) {$\Tk{\kappa}^{\otimes3}=T_{C}$,\\ $C=C_\kappa^{\otimes3}$;\\ alphabets $\{0,1\}^3$};
  \begin{scope}[shift={(4.05,2.05)},x=0.68cm,y=-0.46cm]
    \foreach \w [count=\j] in {000,100,011,010,101,001,110,111}
      \node[fgB,inner sep=1pt] at (\j-0.5,-0.5) {$\w$};
    \foreach \g/\c in {0/0.5,1/2,2/4,3/6,4/7.5}
      \node[fgB] at (\c,-1.5) {$\g$};
    \node[fgB,anchor=east] at (-0.05,-1.5) {$\tau$:};
    \def\fgrow#1#2#3#4{%
      \node[anchor=east,fgA] at (-0.05,#1-0.5) {$#2$};
      \node[anchor=east] at (-1.25,#1-0.5) {$#3$};
      \foreach \e [count=\j] in {#4} {
        \ifnum\e=0 \node at (\j-0.5,#1-0.5) {$1$};\fi
        \ifnum\e=1 \node at (\j-0.5,#1-0.5) {$\kappa$};\fi
        \ifnum\e>1 \node at (\j-0.5,#1-0.5) {$\kappa^{\e}$};\fi
      }}
    \fgrow{1}{000}{-2}{3,2,1,2,1,2,1,0}
    \fgrow{2}{100}{\kappa{+}1}{2,2,0,1,1,1,1,0}
    \fgrow{3}{010}{\kappa{+}1}{2,1,1,2,0,1,1,0}
    \fgrow{4}{001}{\kappa{+}1}{2,1,1,1,1,2,0,0}
    \fgrow{5}{111}{\kappa(\kappa{+}1)}{0,0,0,0,0,0,0,0}
    \fgrow{6}{110}{D}{1,1,0,1,0,0,1,0}
    \fgrow{7}{101}{D}{1,1,0,0,1,1,0,0}
    \fgrow{8}{011}{D}{1,0,1,1,0,1,0,0}
    \draw[ink] (0,0) rectangle (8,8);
    \foreach \c in {1,3,5,7} \draw[fgB,semithick] (\c,-1.1)--(\c,8);
    \foreach \r in {5,6,7} \draw[fgA,semithick] (0,\r)--(8,\r);
    \draw[decorate,decoration={brace,amplitude=3pt},fgA] (8.15,0.05)--(8.15,4.95) node[midway,right=3pt] {$\sigma{=}0$};
    \node[anchor=west,fgA] at (8.15,5.5) {$\sigma{=}1$};
    \node[anchor=west,fgA] at (8.15,6.5) {$\sigma{=}2$};
    \node[anchor=west,fgA] at (8.15,7.5) {$\sigma{=}3$};
    \node[anchor=south] at (-1.95,-0.05) {$p(x)$};
    \node[anchor=south,fgA] at (-0.6,-0.05) {$x$};
    \node[anchor=north,align=center] at (4,8.2)
      {entry $\kappa^{z(x,y)}$, \ $z(x,y)=\#\{l:x_l=y_l=0\}$,\ \ $D=\kappa^2+4\kappa+1$};
  \end{scope}
  \draw[->,semithick] (10.95,0.55) -- (11.75,0.55);
  \fgsquare{(13.2,0.55)}{sT}{fg eprA}{fg eprB}{$\EPR_4$}{$\EPR_5$}
  \node[fg note,anchor=north,align=center] at (13.2,-0.75) {$\Xsq{4,5}=\EPR_4(a,a')\otimes\EPR_5(b,b')$};
  \node[anchor=north,align=left,text width=14.2cm] at (6.75,-2.2)
    {Rows (legs $a,a'$): $\sigma$ groups the $8$ words into one weighted group of $5$ and three singletons; at $a'$ the
     weight $p(x)/D$. \ Columns (legs $b,b'$): $\tau$ groups them as $000\mid\{100,011\}\mid\{010,101\}\mid\{001,110\}\mid111$;
     at $b'$ the weight $1/v_\tau$. With the weights $p(x)$ each block sum is $D\,v_\tau$, $v=(\kappa,1{+}\kappa,1{+}\kappa,1{+}\kappa,1)$:
     a rank-one matrix without zero entries for $\kappa\ne0,-1$. Hence $3F(\Tk{\kappa})\ge2\log4+2\log5$.};
  \begin{scope}[yshift=-6.15cm]
    \node[fg panel] at (-1.45,1.75) {(b)};
    \fgsquare{(0,0)}{sB}{fgA,semithick}{fgB,semithick}{}{}
    \draw[fg aux] (sBa') -- (sBb');
    \node[anchor=south west,text=fgG,inner sep=1pt] at (0.62,0.55) {$\EPR_2(a',b')$};
    \node[fg note,anchor=north,align=center] at (0,-1.3) {$\Tk{-1}^{\otimes2}\otimes\EPR_2(a',b')$;\\ local dimensions $4,8,4,8$};
    \draw[->,semithick] (2.15,0) -- node[below=2pt,align=center] {degeneration $\degen$, maps\\ $\tfrac12(M^0_v+\varepsilon M^1_v)$ (\cref{app:tab:K2})} (5.95,0);
    \fgsquare{(7.85,0)}{sC}{fg eprA}{fg eprB}{$\EPR_3$}{$\EPR_4$}
    \node[fg note,anchor=north,align=center] at (7.85,-1.3) {$\Xsq{3,4}=\EPR_3(a,a')\otimes\EPR_4(b,b')$};
    \node[anchor=west,align=left] at (10.3,0.1)
      {EPR-assisted degeneration:\\ the auxiliary pair on the\\ edge $a'b'$ is consumed;\\[3pt]
       $2F(\Tk{-1})+\sqrt2\log2$\\ \quad${}\ge2\log3+2\log4$};
  \end{scope}
\end{tikzpicture}
\caption{Extracting two EPR pairs at the square by maps on single legs: (a) \cref{thm:A}, rows and columns of $C_\kappa^{\otimes3}$ reordered by groups; (b) \cref{thm:B}, with one auxiliary EPR pair (grey).}
\label{fig:extract}
\end{figure}

%% file: sections/appF_direct.tex
\section{A direct route from \texorpdfstring{$(\Acl_1)$}{(A1)} to \texorpdfstring{$(\mathrm{Ex})$}{(Ex)}}\label{app:direct}

This appendix proves $(\Acl_1)\Rightarrow(\mathrm{Ex})$ for flats, \cref{prop:chain}(b), without passing through
$(\mathrm{Mod}_2^{\mathrm{free}})$. We fix one $g\times g$ grid of translated copies of the
square, expand the grid tensor into words, and apply $(\Acl_1)$ once, at the grid placement. Besides the preflat laws
the proof uses (add) once, to sum over the types of words, and translation invariance, in a one-sided form for the
given tensor. It does not use Strassen's duality, the mean-width law, homogeneity, or modularity. For flats, translation invariance is a theorem (\cref{app:tiproof}), proved through joint convexity in the placement, which uses (add) again.

The grid, the expansion into words and the dyadic truncation follow the idea of the proof of Alp\"oge's square lemma
(\cref{app:sources}); the binomial grouping is that of \cite[\S2.2]{OAI-EUC}, and the balanced binary tree under
(add) that of \cite[\S2.1]{Rodgers-R2}, as in the proof of \cref{s3:thm:flatchar}. What the proof adds is that for $(\Acl_1)$ one fixed grid with cells of unit size and one
application of the estimate suffice: $(\Acl_1)$ only asks that the exponent of the modulus exceed the
fixed threshold $\log_2\|S\|_1$ for one tensor $S$, whereas $(\mathrm{Mod}_2^{\mathrm{free}})$ asks for every
precision for a fixed pair of tensors.

\emph{Status.} \Cref{app:direct:thm} (the local form) is proved here; the global form \cref{app:direct:cor}(b) and \cref{app:direct:sh} are also formalized (\cref{app:repro}).

\subsection{Statement}\label{app:direct:statement}

Let $Q$ be a finite set with $|Q|\ge2$, $u=\log|Q|$, and let $U$ be an integral tensor on $Q^4$ (legs $a,a',b,b'$)
with $U\equiv\Xsq Q\pmod 2$. Then $Z=\frac12(\Xsq Q-U)$ is integral and $\Xsq Q=U+2Z$; $U\neq0$, since the entries of
$U$ on the support of $\Xsq Q$ are odd.

\emph{The grid.} Fix $g\ge1$. The cells are $s=(i,j)\in[g]^2=\{0,\dots,g-1\}^2$, with translation vectors
$c_s=(2i,2j)$. The \emph{seams} are the points $h_{i,j}=(2i-1,2j)$ ($0\le i\le g$, $0\le j<g$) and
$v_{i,j}=(2i,2j-1)$ ($0\le i<g$, $0\le j\le g$). The corners of cell $s=(i,j)$ are $h_{i,j},h_{i+1,j},v_{i,j},v_{i,j+1}$,
the points of $\ysq+c_s$ at $a,a',b,b'$. Let $\mathcal J_g$ be the set of seams, used as legs, and $z_g$ the placement
of each seam at itself. The \emph{boundary} seams $h_{0,j},h_{g,j},v_{i,0},v_{i,g}$ are corners of one cell, the others
(\emph{interior} seams) of exactly two. For a finite set $A$, the \emph{grid tensor} $S_g(A)$ on $\mathcal J_g$ is the
product of the $2g$ chords $\EPR_A(h_{0,j},h_{g,j})$ and $\EPR_A(v_{i,0},v_{i,g})$, with a one-letter alphabet at the
interior seams; put $S_g=S_g(Q)$.

We say that $F$ satisfies $(\Acl_1)$ \emph{at} $(X,y)$ if the condition of \cref{def:liouville}(b) holds for this
nonzero integral $X$ at the placement $y$, with $P=\{2\}$ and every real $s<F\placed{X}{y}$.

\begin{theorem}[$(\Acl_1)$ at a grid implies the exact value]\label{app:direct:thm}
Let $F$ be a preflat satisfying \textup{(add)}, for instance a flat, and let $Q$, $U$ be as above. Suppose that
\begin{enumerate}[label=\textup{(\roman*)}]
\item $F\placed{U}{\ysq+c}\le F\placed{U}{\ysq}$ for every $c\in2\Z^2$, and
\item $F$ satisfies $(\Acl_1)$ at $(S_g,z_g)$ for infinitely many $g$.
\end{enumerate}
Then $F(U)=4\log|Q|$ holds.
\end{theorem}

\begin{corollary}\label{app:direct:cor}
The direct route gives the following.
\textup{(a)} Every flat in $\Acl_1$ satisfies $(\mathrm{Ex})$.
\textup{(b)} Every preflat that satisfies \textup{(add)}, lies in $\Acl_1$ and is translation invariant satisfies
$(\mathrm{Ex})$; translation invariance may be replaced by \textup{(SH)} of \cref{app:direct:sh}.
\end{corollary}

\begin{proof}
(b) An element of $\Acl_1$ satisfies $(\Acl_1)$ at every $(S_g,z_g)$, and translation invariance gives (i) for every
$U$; for (SH) use \cref{app:direct:sh}. (a) Every flat is a preflat satisfying (add), and every flat is translation
invariant (\cref{app:tiproof:thm}(c)). In Alp\"oge's development \cite{ALP-LEAN} and in \cite[Lemma~4.1]{Rodgers-R1} this is derived from joint
convexity of $y\mapsto F\placed{T}{y}$ on $(\R^2)^V$ (\cite[Prop.~3.8]{Rodgers-R1}; for the structures of
\cite{OAI-EUC}, the same argument uses its joint-convexity proposition), which contains convexity of
$c\mapsto F\placed{T}{y+c}$, and the bound $F\placed{T}{y+c}\le\sum_v|y_v|\log|X_v|$ obtained by moving every leg to $c$ (\ref{s7:F:move}), since a
bounded convex function on a line is constant. Homogeneity is not used in either proof. Apply (b).
\end{proof}

\begin{lemma}[Sub-homogeneity implies translation invariance]\label{app:direct:sh}
Let $F$ be a preflat satisfying \textup{(SH)}: $F\placed{T}{p+t(y-p)}\le t\,F\placed{T}{y}$ for all placed tensors,
all $p\in\R^2$ and $t\in(0,1]$. Then $F\placed{T}{y+c}=F\placed{T}{y}$ for all $T$, $y$ and $c\in\R^2$.
\end{lemma}

\begin{proof}
Let $T\ne0$ and $\lambda\in(0,1)$; put $p=c/\lambda$ and $y'=y/(1-\lambda)$, so that $p+(1-\lambda)(y'-p)=y+c$. By (SH)
and \ref{s7:F:move},
$F\placed{T}{y+c}\le(1-\lambda)F\placed{T}{y'}\le(1-\lambda)F\placed{T}{y}+\lambda\sum_v|y_v|\log|X_v|$. Let
$\lambda\to0$, and exchange the roles of $y$ and $y+c$.
\end{proof}

\noindent The argument, a scaling about a moving centre combined with the transport bound, is close to the proof of the
homogenisation lemma in \cite{OAI-EUC}, where the monotonicity of $F\placed{T}{ty}/t$ is combined with the same bound.
Every flat satisfies (SH), by joint convexity of $y\mapsto F\placed{T}{y}$ on $(\R^2)^V$ (\cref{app:tiproof:thm}(b);
Alp\"oge's development; \cite[Prop.~3.8]{Rodgers-R1}) and (const). A preflat need not: the preflat $F_{\mathrm{rot}}$ of
\cref{appD:laws}, homogeneous and invariant under $O(2)$, is not translation invariant, so by \cref{app:direct:sh}
it violates (SH).

\subsection{Grid, words and values}\label{app:direct:lemmas}

For a family $\Omega=(\Omega_s)_{s\in[g]^2}$ of tensors on $a,a',b,b'$, with alphabet $A$ at each leg, let $\bigotimes_s\Omega_s$ be the tensor on the disjoint union of
the leg sets of the cells, and let $h$ send leg $l$ of cell $s$ to the seam at $\ysq(l)+c_s$. Let $\mathrm{Bl}(\Omega)$ be the
tensor on $\mathcal J_g$ whose alphabet at a seam $p$ is the product of the alphabets of the legs in $h^{-1}(p)$ ($A\times A$
at an interior seam, $A$ at a boundary seam) and whose entries are the corresponding entries of $\bigotimes_s\Omega_s$. It
differs from $h_*\bigl(\bigotimes_s\Omega_s\bigr)$ only by unused coordinates, on which the entries are constant, so the two
are restrictions of each other and (push) applies to $\mathrm{Bl}(\Omega)$. The \emph{contraction}
$\Gamma$ acts leg by leg: at an interior seam, a corner of $s$ and $s'$, it is the map $A\times A\to\{\ast\}$,
$(x,x')\mapsto[x=x']$; at a boundary seam it is the identity. It is a restriction with integer matrices.

\begin{lemma}\label{app:direct:grid}
With the notation above, the following hold.
\textup{(a)} $\Gamma\bigl(\mathrm{Bl}(\Xsq A,\dots,\Xsq A)\bigr)=S_g(A)$, and $S_g(Q^n)$ is $S_g^{\otimes n}$ up to
relabelling of the alphabets.
\textup{(b)} $S_g$ is integral, $\|S_g\|_1=|Q|^{2g}$ and $F\placed{S_g}{z_g}=4g^2u$ for every preflat $F$.
\textup{(c)} If every $\Omega_s$ is nonzero, then $F\placed{\mathrm{Bl}(\Omega)}{z_g}=\sum_sF\placed{\Omega_s}{\ysq+c_s}$.
\textup{(d)} For every $c\in\R^2$ and every tensor $T$ on $a,a',b,b'$ with alphabet $A$ at each leg,
$F\placed{T}{\ysq+c}\le4\log|A|$.
\end{lemma}

\begin{proof}
(a) An entry of $\mathrm{Bl}(\Xsq A,\dots)$ is a product of one factor for each row and one for each column of cells;
in row $j$ it is $\prod_{i<g}[x^{(i)}_{h_{i,j}}=x^{(i)}_{h_{i+1,j}}]$, where $x^{(i)}$ is the component of cell
$(i,j)$. The contraction identifies the two components at each interior seam and sums over them; along the chain
$h_{0,j},\dots,h_{g,j}$ the result is $[x_{h_{0,j}}=x_{h_{g,j}}]$. Columns are treated in the same way. The second
statement holds because $\EPR_{Q^n}=\EPR_Q^{\otimes n}$ up to relabelling. (b) $\|\EPR_Q\|_1=|Q|$ and the $\ell^1$ norm is
multiplicative. The $2g$ chords join pairwise disjoint pairs of seams and have length $2g$, so \ref{s7:F:pairs} gives
$2g\cdot2g\cdot u$; legs with a one-letter alphabet are irrelevant, by (push). (c) By (push), the value is
$F\placed{\bigotimes_s\Omega_s}{z_g\circ h}$, and $z_g\circ h$ places the legs of cell $s$ at $\ysq+c_s$; since the cells have
disjoint legs, (mul) and (push) give the sum. (d) Move the four legs to $c$, at distance $1$ each, where the value is $0$,
using \ref{s7:F:move}, as in \cref{thm:upper4}.
\end{proof}

For $n\ge1$ and $0\le k\le n$ let $\mathrm{Sym}_k=\sum_{I\subseteq[n],\,|I|=k}U^{\otimes([n]\setminus I)}\otimes
Z^{\otimes I}$, the tensor on $a,a',b,b'$ with alphabet $Q^n$ that has $Z$ in the positions $I$ and $U$ elsewhere.

\begin{lemma}\label{app:direct:words}
With the notation above, the following hold.
\textup{(a)} $\Xsq{Q^n}=\Xsq Q^{\otimes n}=\sum_{k=0}^n2^k\,\mathrm{Sym}_k$.
\textup{(b)} If $\mathrm{Sym}_k\ne0$, then for every placement $y$ of $a,a',b,b'$,
$F\placed{\mathrm{Sym}_k}{y}\le F\placed{\unit{\binom nk}}{y}+(n-k)F\placed{U}{y}+kF\placed{Z}{y}$.
\textup{(c)} $\log\binom nk\le nt+k\log(1/t)$ for $0<t\le1$.
\textup{(d)} If $F$ satisfies \textup{(add)}, $W_1,\dots,W_M$ have the same format, $M\le2^j$, and
$F\placed{W_i}{y}\le B$ for all nonzero $W_i$ with $B\ge0$, then $F\placed{\sum_iW_i}{y}\le B+j\,F\placed{\unit2}{y}$.
\end{lemma}

\begin{proof}
(a) Expand $(U+2Z)^{\otimes n}$ multilinearly. (b) Every summand arises from $W_0=U^{\otimes(n-k)}\otimes Z^{\otimes k}$ by
one permutation of the $n$ coordinates applied at all four legs, a restriction. If $T_\ell=(\bigotimes_vA^{(\ell)}_v)W_0$
for $\ell\le J$, then $\sum_\ell T_\ell=(\bigotimes_vB_v)(\unit J\otimes W_0)$ with $B_v(e_\ell\otimes x)=A^{(\ell)}_vx$.
Hence $\mathrm{Sym}_k\restr\unit{\binom nk}\otimes W_0$, and (mono), (mul) give the bound. (c) $\binom nkt^k\le(1+t)^n\le
e^{nt}$. (d) Induction on $j$: split the sum into two halves with at most $2^{j-1}$ terms; if both halves and the sum are
nonzero use (add), and otherwise the claim is immediate, since nonzero tensors have nonnegative values and $F(0)=0$.
\end{proof}

\subsection{Proof of the theorem}\label{app:direct:proof}

\begin{proof}[Proof of \cref{app:direct:thm}]
By \cref{thm:upper4}, which holds for preflats (\cref{s7:sec:toolkit}), $F(U)\le4u$. If $Z=0$ then $U=\Xsq Q$ and
$F(U)=4u$ by \cref{thm:value-X}. Let $Z\ne0$ and suppose $\delta=4u-F(U)>0$. Put $t=\min(1,\delta/12)$ and
$L=\log(1/t)$. Choose $g$ as in (ii) so large that $4(L+u)(2gu/\log2+1)<g^2\delta/3$, and an integer $r$ with
$2gu<r\log2\le2gu+\log2$; then $4(L+u)r<g^2\delta/3$.

For $n\ge1$ a \emph{type} is a map $\mu\colon[g]^2\to\{0,\dots,n\}$; put $|\mu|=\sum_s\mu_s$ and
$\mathrm{Bl}_\mu=\mathrm{Bl}\bigl((\mathrm{Sym}_{\mu_s})_s\bigr)$. Since an entry of $\mathrm{Bl}(\Omega)$ is a product of
entries of the $\Omega_s$, \cref{app:direct:words}(a) and \cref{app:direct:grid}(a) give
\[
S_g(Q^n)=\Gamma\bigl(\mathrm{Bl}(\Xsq{Q^n},\dots,\Xsq{Q^n})\bigr)=\sum_\mu2^{|\mu|}\,\Gamma(\mathrm{Bl}_\mu).
\]
Let $Y_n=\sum_{|\mu|<rn}2^{|\mu|}\,\Gamma(\mathrm{Bl}_\mu)$. Since $U$, $Z$ and the matrices of $\Gamma$ are integral, $Y_n$
is integral and $Y_n\equiv S_g(Q^n)\pmod{2^{rn}}$; after relabelling, $Y_n$ is congruent to $S_g^{\otimes n}$.

Let $|\mu|<rn$ with $\Gamma(\mathrm{Bl}_\mu)\ne0$; then every $\mathrm{Sym}_{\mu_s}$ is nonzero. By invariance under nonzero
scalars \ref{s7:F:mul}, (mono), \cref{app:direct:grid}(c), \cref{app:direct:words}(b), \cref{app:direct:grid}(d),
hypothesis (i) and \cref{app:direct:words}(c),
\begin{align*}
F\placed{2^{|\mu|}\Gamma(\mathrm{Bl}_\mu)}{z_g}
&\le\sum_s\Bigl(4\log\tbinom n{\mu_s}+(n-\mu_s)F\placed{U}{\ysq+c_s}+4u\,\mu_s\Bigr)\\
&\le\sum_s\bigl(4nt+4L\mu_s+nF(U)+4u\,\mu_s\bigr)
 =g^2n\bigl(4t+F(U)\bigr)+4(L+u)|\mu|\\
&<n\bigl(g^2(4t+F(U))+4(L+u)r\bigr)\le n\bigl(4g^2u-\tfrac13g^2\delta\bigr),
\end{align*}
using $F(U)\ge0$, $4t\le\delta/3$ and $F(U)=4u-\delta$; this bound is nonnegative, since $\delta\le4u$ by $F(U)\ge0$. There are at most $(n+1)^{g^2}\le2^{j_n}$ types, with
$j_n=\lceil g^2\log_2(n+1)\rceil$, so \cref{app:direct:words}(d) gives
\[
F\placed{Y_n}{z_g}\le n\bigl(4g^2u-\tfrac13g^2\delta\bigr)+j_n\,F\placed{\unit2}{z_g}\le n\,s_0,\qquad
s_0=4g^2u-\tfrac16g^2\delta,
\]
for all $n\ge N$, since $j_n=O(\log n)$. By \cref{app:direct:grid}(b), $s_0<F\placed{S_g}{z_g}$. Apply (ii) with $X=S_g$,
$y=z_g$, $P=\{2\}$, the exponents $b_{2,n}=rn$ and the tensors $Y_n$ for $n\ge N$: it gives
$r\log2\le\log\|S_g\|_1=2gu$, contrary to the choice of $r$. Hence $\delta=0$.
\end{proof}

The proof uses translation invariance only through (i). We do not know whether it can be dropped for preflats.

%% file: sections/appM_minorants.tex
\section{Proofs for \texorpdfstring{\cref{s8:mm}}{Section 8.3}}\label{app:mm}

This appendix contains the proofs of the statements of \cref{s8:mm} whose proofs are long, the construction of the family $\mathcal R^{\mathrm{sq}+}$, and two remarks on spectral points. The notation is that of \cref{s8:mm}.

\subsection{Pointwise minorants and finite minorants}\label{app:mm:minorants}

\begin{proof}[Proof of \cref{s8:lem:max}]
One direction is clear. Suppose that every $H\in\mathcal C$ has a placed tensor $x_H$ with $H(x_H)>G(x_H)$. The sets $\{H':H'(x_H)>G(x_H)\}$ are open and cover $\mathcal C$, so there are finitely many placed tensors $x_1,\dots,x_k$ such that the continuous function $H\mapsto\max_i\bigl(H(x_i)-G(x_i)\bigr)$ is positive on $\mathcal C$; let $\delta>0$ be its minimum. Write $x_i=\placed{T_i}{y_i}$ with $y_i\colon V_i\to P$; then $T_i\ne0$, since otherwise $H(x_i)=0=G(x_i)$ by (zero). Let $V$ be the disjoint union of the $V_i$, $y$ the placement of $V$ that restricts to $y_i$, and $\tilde T_i$ the tensor $T_i$ regrouped along the inclusion $V_i\to V$; by (push), $F\placed{\tilde T_i}{y}=F(x_i)$ for every functional structure $F$. Put $b_i=G(x_i)+\delta/2>0$ (values of functional structures on nonzero tensors are nonnegative), $b=\max_ib_i$, and for $n\in\N$ let $m_i=\lfloor n/b_i\rfloor$ and
\[
w_n=\tilde T_1^{\otimes m_1}\oplus\dots\oplus\tilde T_k^{\otimes m_k},
\]
a direct sum on the leg set $V$. Applying (add) along a binary tree, with $S\oplus T=(S\oplus0)+(0\oplus T)$ and $S\oplus0$, $S$ restrictions of each other, gives
\[
G\placed{w_n}{y}\le\max_i m_iG(x_i)+\lceil\log_2k\rceil\,G\placed{\unit2_V}{y}\le n+c_G,
\]
with $c_G$ independent of $n$. For $H\in\mathcal C$ choose $i$ with $H(x_i)\ge G(x_i)+\delta=b_i+\delta/2$. The $i$-th summand is a restriction of $w_n$, so (mono) and (mul) give
\[
H\placed{w_n}{y}\ge m_iH(x_i)\ge\Bigl(\frac{n}{b_i}-1\Bigr)\Bigl(b_i+\frac\delta2\Bigr)\ge n+\frac{\delta n}{2b}-b-\frac\delta2 .
\]
For $n$ large the right side exceeds $n+c_G$ for every $H\in\mathcal C$, so the placed tensor $\placed{w_n}{y}$ violates the condition.
\end{proof}

\begin{proof}[Proof of \cref{s8:lem:ext}]
If $H\le G$ with $H\in\Flathm$, the restriction of $H$ to $\Lambda$ lies in every $\mathcal K_{\Lambda,\gamma}$. Conversely, $\mathcal K_{\Lambda,\gamma}$ is compact. Its defining conditions are closed under pointwise convergence. Its values are bounded: a nonzero $T$ is a restriction of a unit tensor $\unit R_V$, and $\unit 2_V$ placed into $\Lambda$ is a restriction of a product of binary EPR pairs along a spanning tree of the image, so $f(T)$ is bounded independently of $f$ by (mono), (mul) and a bound on $d_f$; on the non-diagonal pairs $d_f$ is at most Euclidean, and on the diagonals it is at most the sum over two sides of the square, by the triangle inequality for $d_f$ (a lemma of Alp\"oge's development). Hence the hypothesis and compactness give $f\in\mathcal K_{\Lambda,\gamma}$ with $f(x)\le G(x)$ for each $x$, and \cref{s8:lem:max} with $P=\Lambda$ gives $f_{\Lambda,\gamma}\in\mathcal K_{\Lambda,\gamma}$ with $f_{\Lambda,\gamma}\le G$ on placements into $\Lambda$. For $\kappa>0$ and $\gamma=\gamma(\kappa)$, the extension step gives homogeneous modular flats $F'_{\Lambda,\kappa}$ with $F'_{\Lambda,\kappa}\placed Ty\le G\placed Ty+\kappa N(T)$ for placements $y$ into $\Lambda$ in the unit disc. Order the pairs $(\Lambda,\kappa)$ by $\Lambda\subseteq\Lambda'$ and $\kappa'\le\kappa$, and let $H$ be a cluster point of the net $(F'_{\Lambda,\kappa})$ in the compact set $\Flathm$. For a placed tensor $\placed Ty$ choose $r>0$ such that $y/r$ has image in the unit disc. Once $\Lambda$ contains the image of $y/r$, homogeneity gives $F'_{\Lambda,\kappa}\placed Ty\le G\placed Ty+r\kappa N(T)$, and in the limit $H\placed Ty\le G\placed Ty$.
\end{proof}

\begin{proof}[Proof of \cref{thm:MMR}]
The first direction is shown in \cref{s8:mm}. Conversely, let $G$ be homogeneous with $(\mathrm{Mod}^X)$; we use the condition at the square $c'$, where the value of $\Xsq2^{\otimes k}$ is $32k\log2$. Suppose the condition of \cref{s8:lem:ext} fails for some $\Lambda$, $\gamma$, $x$ and $\kappa'$. Regroup $x$ to a tensor $T_x$ on the leg set $\Lambda$, placed by the identity, and multiply it by a positive integer so that it is integral; neither step changes any value. Since $\mathcal K_{\Lambda,\gamma}$ increases with $\gamma$, the condition fails for every smaller $\gamma$ as well, so we may assume $\gamma\le32$. Put $\sigma=32-\gamma/2$, so that $16\le\sigma<32$, and choose rationals $r_{pq}$, for the pairs $\{p,q\}\subseteq\Lambda$ other than the diagonals, and $r_x$ with
\[
\frac{\sigma}{|p-q|}\le r_{pq}<\frac{32}{|p-q|},\qquad \frac{\sigma\log2}{G(x)+\kappa'}\le r_x<\frac{32\log2}{G(x)}
\]
(the right bound for $r_x$ is $\infty$ if $G(x)=0$). With a common denominator $B$ put $a_{pq}=Br_{pq}$, $a_x=Br_x$, and let $L_1,\dots,L_r$ be the nonzero integral tensors $\EPR_2(p,q)^{\otimes a_{pq}}$ and $T_x^{\otimes a_x}$ on $\Lambda$.

Let $f$ be a modular functional structure on $\Lambda$; we claim $f(\Xsq2^{\otimes B})\le\max_if(L_i)$. If $f(\Xsq2)=0$ this is clear. Otherwise, after multiplying $f$ by a positive constant, which preserves the laws and modularity, $d_f(c'_1,c'_3)+d_f(c'_2,c'_4)=\sigma$, so $f(\Xsq2^{\otimes B})=B\sigma\log2$. If every $f(L_i)$ were at most $B\sigma\log2$, then $d_f(p,q)\le\sigma/r_{pq}\le|p-q|$ for the non-diagonal pairs and $f(x)\le\sigma\log2/r_x\le G(x)+\kappa'$, so $f$ would be an element of $\mathcal K_{\Lambda,\gamma}$ excluded by assumption. This proves the claim. With (mul) and (mono) it gives $f(\Xsq2^{\otimes nB})\le f\bigl(\bigoplus_iL_i^{\otimes n}\bigr)$ for every $n\ge1$ and every modular $f$ on $\Lambda$, and the duality theorem for $\pA$ gives $\Xsq2^{\otimes nB}\pA\bigoplus_iL_i^{\otimes n}$.

On the other hand $G(L_{pq})=a_{pq}|p-q|\log2<32B\log2$ and $G(T_x^{\otimes a_x})=a_xG(x)<32B\log2$. With $\varepsilon=32B\log2-\max_iG(L_i)>0$, the sum law along a binary tree gives
\[
G\Bigl(\bigoplus_iL_i^{\otimes n}\Bigr)\le n\max_iG(L_i)+\lceil\log_2r\rceil\,G\placed{\unit2_\Lambda}{\mathrm{id}}=32nB\log2-n\varepsilon+c,
\]
which is less than $32nB\log2$ for large $n$, contradicting $(\mathrm{Mod}^X)$. Hence the condition of \cref{s8:lem:ext} holds, and $G$ has a modular minorant.
\end{proof}

\subsection{The error-tolerant square lemma}\label{app:mm:err}

\begin{proof}[Proof of \cref{thm:ErrMod}]
Let $\Lambda\supseteq\{c_1,\dots,c_4\}$ be finite, $q\ge2$, and $T\ne0$ integral on $\Lambda$ with $S:=\Xsq{q}\pA T$, where $\Xsq q$ sits on the vertices of $\ysq$ with one-point alphabets elsewhere; we show $G\placed{T}{\mathrm{id}}\ge4\log q$, which for $q=2^k$ is $(\mathrm{Mod}^X)$. Fix $\eta\in(0,1]$ and $C\ge6\log q$. By \cref{def:pA} with $\theta=\tfrac12$, for all large $n$
\[
\tfrac12S^{\otimes n}=D_n+Z_n+E_n,\qquad D_n=\sum_{j\le J}2^{-h_j}\Big(\bigotimes_vB_{j,v}\Big)T^{\otimes n},
\]
with $J\le e^{\eta n}$, sign maps $B_j$, $Z_n$ integral and $|E_n|\le e^{-Cn}\le q^{-6n}$. The tensors $D_n$ and $Z_n$ have the alphabets of $S^{\otimes n}$: $Q=[q]^n$ at the four vertices and one point elsewhere. Regarded as tensors on the four legs of $\ysq$, they satisfy the hypotheses of \cref{s5:prop:square} for $\Xsq{Q}$, with $|D_n|\le J\|T\|_1^n\le|Q|^{k'}$ by (E3), where $k'=(1+\log\|T\|_1)/\log q$ does not depend on $n$; and $D_n\ne0$, since $|\tfrac12-Z_n(z)-E_n(z)|\ge\tfrac12-e^{-Cn}>0$ at an entry $z$ in the support of $\Xsq Q$. By invariance under the insertion of trivial legs (the law (G1) of \cref{def:geomfunctional}, which for flats follows from (push)), the value of $D_n$ on $\Lambda$ at the identity is its value at $\ysq$, so $(\mathrm{Err})$ gives $G\placed{D_n}{\mathrm{id}}\ge(4-\varepsilon)\,n\log q$ for large $n$. On the other hand, by (E1) and (E2), $D_n$ is a restriction of $\unit J\otimes T^{\otimes n}$, so by (mono), (mul) and $\unit J\restr\unit2^{\otimes\lceil\log_2J\rceil}$,
\[
G\placed{D_n}{\mathrm{id}}\le\Big\lceil\frac{\eta n}{\log 2}\Big\rceil G\placed{\unit2_\Lambda}{\mathrm{id}}+nG\placed{T}{\mathrm{id}} .
\]
Dividing by $n$ and letting $n\to\infty$, then $\varepsilon,\eta\to0$, gives $G\placed{T}{\mathrm{id}}\ge4\log q$.

For the equivalences: (ii)$\Rightarrow$(i) is clear, (i)$\Rightarrow$(iii) was just shown, (iii)$\Leftrightarrow$(iv) is \cref{thm:MMR}, and (iv)$\Rightarrow$(ii) applies the square lemma to the modular minorant $H$: its conclusion is a lower bound for values and passes from $H$ to $G\ge H$.
\end{proof}

Since $(\mathrm{Mod}^X)$ is stated at $\ysq$, no rescaling is needed in this proof; in the proof of \cref{thm:MMR} the condition is moved to the square of the development by the map $p\mapsto8p+(0,-3)$, under which homogeneity and translation invariance multiply all values by~$8$. Only the integrality of $Z_n$ was used, not the high $2$-adic precision that $\pA$ provides; the integral error term can be large (compare \cite[\S7]{Gehring-MB}; the proof above does not depend on that reference).

\subsection{Eight and nine points}\label{app:mm:eight}

\begin{proof}[Proof of \cref{s8:thm:eight}]
Choose $\kappa>0$ with $\kappa N(D)<(4-\varepsilon)\log|Q|-s$, let $\gamma=\gamma(\kappa)$ be as in the extension step, decreased if necessary so that $\gamma\le32$ (the extension step remains valid for smaller $\gamma$, since $\mathcal K_{\Lambda,\gamma}$ shrinks), and $\sigma=32-\gamma/2$. Choose rationals $r_{pq}\in[\sigma/|p-q|,32/|p-q|)$ and $r_D\in[\sigma\log2/s,32\log2/s]$, and a common denominator $B$, and put $a_{pq}=Br_{pq}$, $a=Br_D$; the two inequalities hold. Suppose the relation fails for some $n$. By the duality theorem for $\pA$ there is a modular functional structure $f$ on $\Lambda_8$ with $f(X'^{\otimes nB})>f(\text{right side})\ge n\max_if(L_i)$, where the $L_i$ are $\EPR_2(p,q)^{\otimes a_{pq}}$ and $(dD)^{\otimes a}$. Then $f(X')>0$; normalise $f$ so that $d_f(c'_1,c'_3)+d_f(c'_2,c'_4)=\sigma$. Now $a_{pq}d_f(p,q)\log2<B\sigma\log2$ gives $d_f(p,q)<\sigma/r_{pq}\le|p-q|$, and $af(D)<B\sigma\log2$ gives $f\placed{D}{\mathrm{id}}<\sigma\log2/r_D\le s$; by (push), this is the value of $D$ as a tensor on four legs placed at $c_1,\dots,c_4$. So $f\in\mathcal K_{\Lambda_8,\gamma}$, and the extension step gives a homogeneous modular flat $H$ with $H\placed{D}{\ysq}\le f\placed{D}{\mathrm{id}}+\kappa N(D)<(4-\varepsilon)\log|Q|$, since the points of $\ysq$ lie in the closed unit disc. This contradicts the square lemma for $H$.
\end{proof}

\begin{proof}[Proof of \cref{s8:cor:eight}]
(a) Let $G$ be monotone for $\mathcal R^{\mathrm{sq}}$ and take $D$, $s$ as in \cref{s8:thm:eight}. Since $d_G$ is Euclidean, $G(L_{pq})=a_{pq}|p-q|\log2<32B\log2$. If $aG\placed{D}{\ysq}<32B\log2$, the sum law along a binary tree gives $G(\text{right side})<32nB\log2=G(X'^{\otimes nB})$ for large $n$, contradicting monotonicity. Hence $G\placed{D}{\ysq}\ge(B/a)\,32\log2\ge s$, and $s<(4-\varepsilon)\log|Q|$ was arbitrary. The left sides of $\mathcal R^{\mathrm{sq}}$ have the same value for all flats, which gives upward closedness, and $\mathcal R^{\mathrm{sq}}\subseteq\pA$ gives the last claim.

(b) Every flat is monotone for $\asym$, so (a) applies to every flat; \cref{s8:cor:ErrMod}(a) gives $(\mathrm{MM})$ and \cref{prop:chain}(a) gives $(\mathrm{Ex})$. If a flat exists, so does a homogeneous flat below it, and $\Flathom$ has a minimal element $G_0$ by Zorn's lemma; $G_0$ satisfies $(\mathrm{Err})$ and is therefore modular by \cref{s8:cor:ErrMod}(b), hence a minimal element of $\Flathm$, and the downstream part of Alp\"oge's existence proof puts it in $\Acl_{\mathrm{Alp}}$ (\cref{s8:prop:MMinput}). Neither step uses the root statement.

(c) The relations in $\mathcal R^{\mathrm{sq}}$ have the form of $(\mathrm{Q}_X)$, after renaming the points (the relations $\pA$ and $\asym$ do not depend on the positions of the legs).
\end{proof}

\smallskip
\noindent\emph{The family $\mathcal R^{\mathrm{sq}+}$.}\label{app:mm:sqplus} The family $\mathcal R^{\mathrm{sq}+}$ adds to the constraints of \cref{s8:thm:eight} the pairs involving $O$ and lower bounds for the two diagonals of $\ysq$. Fix rationals $\gamma,\gamma'$ with $\gamma/32<\gamma'\le\varepsilon/4$ (so $\gamma<8\varepsilon<32$, since only $\varepsilon<4$ matters), put $\sigma=32-\gamma/2$ and $\delta_1=(32/\sigma-1)/3$, and choose rationals
\[
\alpha_{pq}\in\Bigl[\tfrac{(1+\delta_1)|p-q|}{32},\tfrac{(1+2\delta_1)|p-q|}{32}\Bigr],\qquad \alpha_D\in\Bigl[\tfrac{s}{32\log2},\tfrac{s}{\sigma\log2}\Bigr],\qquad \beta=\tfrac{2-\gamma'}{\sigma},
\]
for the non-diagonal pairs and for $D$, a rational $A\ge\max(\alpha_{pq},\alpha_D,\beta)$ and a natural number $B$ making $B\alpha_{pq}$, $B\alpha_D$, $B\beta$ and $BA$ integral. With $P_{pq}=\EPR_2(p,q)$, $P_D=dD$ ($d$ as in \cref{s8:thm:eight}) and $Y_1,Y_2$ the binary EPR pairs on the two diagonals of $\ysq$, put
\[
W=X'^{\otimes BA}\otimes Y_1^{\otimes B}\otimes Y_2^{\otimes B},\quad
A_i=P_i^{\otimes B}\otimes X'^{\otimes B(A-\alpha_i)}\otimes Y_1^{\otimes B}\otimes Y_2^{\otimes B},\quad
A'_j=X'^{\otimes B(A+\beta)}\otimes Y_{3-j}^{\otimes B},
\]
so that, for $f$ a functional structure or the logarithm of a subadditive spectral point, $f(A_i)-f(W)=B(f(P_i)-\alpha_if(X'))$ and $f(A'_j)-f(W)=B(\beta f(X')-f(Y_j))$. The relations of $\mathcal R^{\mathrm{sq}+}$ are $W^{\otimes n}\preceq\bigoplus_iA_i^{\otimes n}\oplus\bigoplus_jA'^{\otimes n}_j$ on $\Lambda^+$, for all $n$.

\begin{proof}[Proof of \cref{s8:prop:geo}]
For $f$ as above, the identities show that some $A_i$ or $A'_j$ has $f$-value larger than $f(W)$ exactly when one of the constraints $f(P_i)\le\alpha_if(X')$, $f(Y_j)\ge\beta f(X')$ fails strictly.

(a) If a relation fails, the duality theorem for $\pA$ gives a modular functional structure $f$ on $\Lambda^+$ with $f(W)>f(A_i)$ and $f(W)>f(A'_j)$ for all $i,j$, so $f$ satisfies all constraints strictly. If $f(X')=0$, then $f(A_i)-f(W)=Bf(P_i)\ge0$ for every $i$, a contradiction. Otherwise, after normalising $f(X')=\sigma\log2$, the constraints give $d_f(p,q)\le|p-q|$ for the non-diagonal pairs and $f(D)\le s$, and the diagonals of the square $c'$ sum to $\sigma\ge32-\gamma$. The extension step with $\kappa=\varepsilon/9$ gives a homogeneous modular flat $H$ with $H\placed D\ysq\le s+\kappa N(D)<(4-\varepsilon/2)\log|Q|$, contradicting the square lemma with $\varepsilon/2$.

(b) For a flat $G$, $d_G$ is Euclidean, and by the left ends of the intervals for $\alpha_{pq}$ and the choice of $\beta$ all constraints except the one for $D$ hold strictly. If $G\placed D\ysq<s$, the constraint for $D$ holds strictly too, and the sum law along a binary tree gives $G(\text{right side})<G(W^{\otimes n})$ for large $n$. Hence $G\placed D\ysq\ge s$ for every admissible $s$.

(c) A relation of $\mathcal R^{\mathrm{sq}+}$ holds for $\asym$ for all $n$ if and only if $\log\varphi(W)\le\max(\log\varphi(A_i),\log\varphi(A'_j))$ for every $\varphi\in\Spec^{\le}(\Lambda^+)$: subadditive spectral points are monotone for $\asym$ and subadditive on the direct sum, and conversely $\Spec\subseteq\Spec^{\le}$ and Strassen's duality apply. If $(\mathrm{Q}_{\mathrm{sq}^+})$ holds, take $\gamma,\gamma'\le\gamma_0(\varepsilon/2)$, the corresponding $q_0(k,\varepsilon/2)$, and $\eta<\min(\delta_1,(32\gamma'-\gamma)/(2\sigma))$. Then every $\varphi\in\Gamma_\eta$ satisfies all constraints except the one for $D$ strictly, so the constraint for $D$ holds: $\hat f_\varphi(D)\ge\alpha_D\cdot32\log2\ge s$ for every admissible $s<(4-\varepsilon/2)\log|Q|$. Conversely, if $(\mathrm{A}_{\mathrm{geo}})$ holds with $\eta=\eta(\varepsilon/2)$ and $q_0(k,\varepsilon/2)$, choose $\gamma_0$ so small that every $\varphi$ satisfying the constraints other than the one for $D$ lies in $\Gamma_\eta$, and $32/(32-\gamma_0/2)<(4-\varepsilon/2)/(4-\varepsilon)$. Then $\alpha_D\cdot32\log2\le(32/\sigma)s<\hat f_\varphi(D)$, so the term of $D$ is not smaller than $W$; for points with $t_\varphi=0$, $\log\varphi(A_i)-\log\varphi(W)=B\log\varphi(P_i)\ge0$, since $\varphi(P)\ge\varphi(\unit1)=1$ for every nonzero $P$.

The consequences follow from (b) applied to every flat, \cref{s8:cor:ErrMod}(a) and the argument of \cref{s8:cor:eight}(b).
\end{proof}

\begin{remark}[The copying theorem at spectral points]\label{s8:rem:copyspec}
The proof of \cref{thm:copy} works at every subadditive spectral point. Let $\Lambda$ be a finite set containing $c_1,\dots,c_4$ and $O$, let $\varphi\in\Spec^{\le}(\Lambda)$, and let $C$ be a rational $Q\times Q$ matrix with no zero entry. Then
\[
\varphi(\Xsq Q)^2\le\varphi(T_C)\prod_{v}\varphi(\EPR_Q(O,v)),
\]
the product running over the four vertices. Indeed, the source of the construction is a restriction of $T_C\otimes\bigotimes_v\EPR_L(O,v)$; the degeneration is respected, since the lowest coefficient of a polynomial family of degree at most $eN$ is a rational combination of $eN+1$ evaluations, so that the $N$-th power of the target is a restriction of $\unit{eN+1}\otimes S^{\otimes N}$; the wire values are kept as $\varphi(\EPR_L(O,v))$ with $L\le4|Q|$; and the powers $C^{\otimes r}$ remove the constant. Since $\varphi(\EPR_Q(p,q))=|Q|^{d_\varphi(p,q)}$, it follows that $\varphi(T_C)\ge\varphi(\Xsq Q)$ whenever $O$ is a midpoint of both diagonals for $d_\varphi$, and that $\hat f_\varphi(T_C)\ge(4-12\eta)\log|Q|$ for $\varphi\in\Gamma_\eta$. In particular the tensors $T_C$ without zero entries, among them the tensors $\Tk\kappa$, are not obstructions to $(\mathrm{A}_{\mathrm{geo}})$.
\end{remark}

\begin{remark}[What remains of $(\mathrm{A}_{\mathrm{geo}})$]\label{s8:rem:geo-rest}
Write $2D=\Xsq Q-2Z-2L$ with $Z$ integral and $|L|\le|Q|^{-6}$; since $|2L|<1$, the entries of $2D$ on the support of $\Xsq Q$ are nonzero. If $2D$ has no nonzero entries outside the support, it is a tensor $T_C$ and \cref{s8:rem:copyspec} gives the bound of $(\mathrm{A}_{\mathrm{geo}})$ on $\Gamma_\eta$ uniformly. The same holds if the positions $(i,i',j,j')$ of the nonzero entries outside the support satisfy $f(i)-f(i')+g(j)-g(j')>0$ for some integer functions $f,g$ on $Q$ (a degeneration onto the support), and if there is a set $S\subseteq Q$ with $\log(|Q|-|S|)\ge(1-\varepsilon')\log|Q|$ such that every nonzero entry outside the support has some coordinate in $S$ (the restriction to $Q\setminus S$ leaves a tensor $T_C$). What these methods leave are tensors whose entries outside the support are spread densely. Two families are the smallest examples: $\tfrac12W_2'^{\otimes l}$, and $\tfrac12U_{\delta_l}^{\otimes l}$ with
\[
U_\delta=\Xsq2+\delta\,(e_{0101}+e_{1010}),\qquad \delta_l\in\Q,\ |\delta_l|\le2^{1-6l},
\]
so that $W_2'=U_2$. Hence $(\mathrm{A}_{\mathrm{geo}})$ implies that $\hat f_\varphi(W_2')\ge(4-\varepsilon)\log2$ on $\Gamma_\eta$, and that $\hat f_\varphi(U_\delta)\ge(4-\varepsilon)\log2$ on $\Gamma_\eta$ for rationals $|\delta|\le2^{1-6l}$ and large $l$. Within the format $2\times2\times2\times2$, $W_2'$ and $U_\delta$ ($\delta\ne0,\pm2$) do not degenerate to each other, by the invariant of \cref{s8:rem:samefmt} and, for $\delta=\pm1$, by a rank argument. We know no reduction of the general dense case to the two families, and the converse implications are not known.
\end{remark}

%% file: sections/appR_repro.tex
\section{Formal verification and the sources}\label{app:repro}

\subsection{The independent library}\label{app:lean}\label{app:lean:indep}
Many of the results of this paper are formalized in a Lean library that uses only Mathlib. It was written from the
definitions of this paper and does not import Alp\"oge's development or any file built on it. Its definitions
(tensors, restriction, degeneration, regrouping, placements and mean width, the laws of \cref{def:flat}, preflats and
flats, the preorders of \cref{sec:preorders}, Liouville families and the classes $\Acl_1$, $\Acl_{\mathrm{Alp}}$, and
the properties of \cref{s8:chain,app:direct}) are our transcriptions. A Lean check certifies the Lean statement, not
the sentence of the paper, and it does not certify that a transcription renders Alp\"oge's or OpenAI's definitions
faithfully; that is argued in the text (\cref{sec:constructions,sec:preorders}). All declarations use only the
standard axioms \texttt{propext}, \texttt{Classical.choice} and \texttt{Quot.sound}. This is a different matter from
the absence of external mathematical results: where a Lean theorem depends on such a result, the result is an explicit
hypothesis of the theorem, a definition of a proposition, not an axiom.

The results fall into four groups: formalized in the independent library without hypotheses; formalized there with a named external theorem as hypothesis; formalized only in files that import Alp\"oge's development; and proved on paper only. The comparison of \cref{sec:across}, which is not a result with a proof, is listed last.

\emph{Unconditional.} The comparison of the preorders (\hyperref[thmA]{Theorem~III}, \cref{thm:preorder-eq})
and modularity in terms of $\pM$ (\cref{s4:cor:modular}); the inclusion $\Flat\subseteq\PreFlat$, the mean-width law for
preflats, the characterization of flats among preflats and the weakened sum laws at their thresholds
(\hyperref[thmB]{Theorem~I}, \cref{s3:thm:meanwidth,s3:thm:flatchar,s3:prop:weaksum}); the Crofton-type preflat, its
invariances, its failure of (add) and of joint convexity, and parts (a), (c), (e) of \cref{s6:prop:crofton}; the
divisibility of minors (\cref{s5:prop:minor}) and the Chinese remainder step (\cref{s6:lem:crt}); the values at the
square, including the copying theorem (\hyperref[thmC]{Theorem~II}, \cref{thm:value-X,thm:upper4,thm:copy}), except the clause of \hyperref[thmC]{Theorem~II} on the cluster state $|P_4\rangle$, which passes through \cref{s7:lem:cluster}; the
explicit restrictions and degenerations of \cref{app:maps} except \cref{thm:cz4x11}; the rate bound
\cref{s8:prop:rate}(a); the direct route $(\Acl_1)\Rightarrow(\mathrm{Ex})$ (\cref{app:direct}, \cref{prop:chain}(b)) and joint convexity and translation invariance of flats
(\cref{app:tiproof}); the implication $(\Acl_1)\Rightarrow(\mathrm{Mod}_2^{\mathrm{free}})$ of \cref{prop:chain}(c); for tensors over $\Q$ at a prime $p$, \cref{s5:def:tf}, part (a) of \cref{s5:lem:tfrules}, the two-term case of the sum bound and the lower bound by entries in part (b), and \cref{s3:prop:tfflat}(a); the implication $(\Acl_1)\Rightarrow(\mathrm{Mod})$ of Nilsson \cite{Nilsson-PR} cited after \cref{prob:modular}, for flats and in its per-placement form with $\Acl_1$ required only for the prime $2$;
and the $\Acl_1$ clauses of \cref{s8:cor:LM}.

\emph{Conditional on named external theorems.} The implication $(\mathrm{Mod}_2^{\mathrm{free}})\Rightarrow(\mathrm{Ex})$
of \cref{prop:chain}(c) is formalized assuming Strassen's duality theorem (\cref{s2:thm:duality}) and the value bound
of the cell-subdivision step in the proof of Alp\"oge's square lemma, a theorem of his development restated in our
notation. The implications that pass from $\Acl_{\mathrm{Alp}}$, or from a Liouville family, to $\Acl_1$ (in
\cref{s5:thm:lsing,s5:cor:input,s6:prop:versions} and the $\Acl_{\mathrm{Alp}}$ clauses of \cref{s8:cor:LM}) assume
the estimate of \cref{s5:thm:A1} (all but its last sentence), which is derived from theorems of Alp\"oge's development and for which this
paper gives no proof; the converse implications are unconditional. The functional $F_{\mathrm{rot}}$ of \cref{appD:laws} is treated assuming
the properties of the quantum functional of \cite{CVZ-2018} used there; no quantum functional is constructed in Lean.
We do not claim unconditional independent formalizations of these statements.

\emph{Source-dependent only.} A second set of Lean files imports a compiled copy of Alp\"oge's development and checks
statements against his own objects (for OpenAI's definitions only through our transcription). Some statements are
formalized only there, among them the two-leg case of \cref{s3:thm:twopoint} for flats, the inclusion of $\asym$ in $\preceq_{\mathsf O}$ for integral $T\ne0$
and every growth class $\mathsf O$ (\cref{s4:sub:ordinary}), \cref{s4:prop:ordasym},
\cref{s7:lem:cluster,s7:lem:normal} (for flats only), \cref{thm:exact} and \cref{s7:cor:odd}, \cref{prop:chain}(a), the unconditional forms of $(\mathrm{Mod}_2^{\mathrm{free}})\Rightarrow
(\mathrm{Ex})$, of \cref{s5:thm:A1} and of the $\Acl_{\mathrm{Alp}}$ case of \cref{s8:cor:LM}(a), part (b) of
\cref{s8:cor:LM}, \cref{thm:cz4x11}, and the transfer to the structures of \EUC{} (\cref{s3:prop:preflat}(c),
\cref{s7:cor:transfer}), \cref{thm:sqmod} and \cref{prop:sqpre} together with the duality theorem for $\preceq_{\mathrm{sq}}$ used in its proof, the second route for the duality step of the existence proof described in \cref{app:sources} (its final statement reaches a homogeneous flat in $\Acl_{\mathrm{Alp}}$, and its import closure has been rechecked from scratch by Lean's independent kernel checker), \cref{s8:lem:max,thm:MM}, \cref{thm:MMR} as stated, at the square $\ysq$, \cref{s4:lem:sqcont}, \cref{s8:lem:ext}, \cref{s8:prop:MMinput}, \cref{thm:ErrMod} (its first implication for every flat), \cref{s8:cor:ErrMod}, \cref{s8:thm:eight}, \cref{s8:cor:Q47R}, \cref{s8:cor:eight} except the implication from a positive answer to \cref{s4:q:ordinary}, and \cref{s8:prop:geo} with its consequences, for the subadditive class $\Spec^{\le}$. Thus every theorem, proposition, corollary and lemma added in \cref{s4:sub:square,s8:mm} is formalized in this layer, except \cref{s4:lem:sqpush}, which restates a lemma of Alp\"oge's development and the law (push), and the one-line implication just mentioned; the remarks of these subsections and the remark on $r(\kappa)$ in \cref{sec:square} are not formalized. These files are not part of the independent library, and the statements formalized only in this layer have no
independent formalization.

\emph{Paper only.} The other results are proved on paper only; among them \cref{s5:prop:inputA1,s5:cor:inputD,s5:prop:R2input,s5:cor:R2equiv}, the other parts of \cref{s5:lem:tfrules} (general number fields, completions, the movement bound, joint convexity), \cref{s3:prop:classes}, \cref{s4:prop:ordinary},
\cref{s3:prop:preflat}(b), the inclusion $\Acl_2\subseteq\Acl_1$ of \cref{s6:prop:versions}, part (d) and the
statements about $\Acl_2$ and two sites of \cref{s6:prop:crofton}, the $\Gcl_{\mathrm{R2}}$ part of
\cref{s7:cor:transfer}, \cref{s8:prop:rate}(b), \cref{s8:rem:copyspec,s8:rem:geo-rest}, \cref{rem:sqnarrow}, the remark on $r(\kappa)$ in \cref{sec:square}, and the statement that the downstream part of Alp\"oge's proof uses
the tensor part only through a Liouville family, which rests on our reading of the development. A statement-by-statement
account, with the scope of each Lean statement where it differs from the paper, is kept with the library.

\emph{Not results with proofs.} The comparison in \cref{sec:across} is an analysis of the sources, based on our reading. The theorems of
Alp\"oge's development that we cite (\cref{app:dictionary}) are his, not formalizations of ours.

\subsection{Versions and the build}\label{app:lean:method}
All Lean files use Lean \texttt{v4.34.1} and Mathlib at commit \texttt{d13f23b723b8a846827a245b89c10fc7d3f11612}.
The library builds with \texttt{lake build} (9010 jobs) from an empty directory that contains no path to Alp\"oge's development,
so that an import of it would fail, and it contains no \texttt{sorry}, \texttt{admit}, \texttt{native\_decide} or new
axioms; all 380 \texttt{\#print axioms} outputs of its audit files list only the three standard axioms. A record of
this clean build is kept with the library. The files added for this version (the tensor functionals of \cref{s5:def:tf} and the implication $(\Acl_1)\Rightarrow(\mathrm{Mod})$) were checked file by file with the same toolchain and pinned Mathlib, with the same axiom audit; the clean build above predates them. A clean build certifies
the Lean statements; it is not an independent check that every statement matches the paper or the sources. The
exact identities of \cref{app:maps} are also checked by a pure-Python script with exact rational arithmetic that does
not read the Lean files.

\subsection{Correspondence with the sources}\label{app:dictionary}
The identifiers of Alp\"oge's development are obfuscated, so the text uses mathematical names: \emph{functional
structure} and \emph{flat} (\cref{def:flat}), \emph{homogeneous} and \emph{modular} flat, the \emph{arithmetic
relation} $\pA$ (\cref{def:pA}), \emph{Liouville family} (\cref{def:liouville-family}) and \emph{Alp\"oge's square
lemma} (\cref{s5:prop:square}). These names are ours. In his development the six laws of \cref{def:flat} are the six
fields of the functional structure, in this order; a flat adds the field $d_F=\mathrm{dist}$; homogeneity and
modularity are separate predicates; and a Liouville family has no modularity field. The legs of the square are
indexed there by $(i,s)\in\{0,1\}\times\{\mathrm{false},\mathrm{true}\}$ and placed at $\pm e_i$, with $+$ for
$\mathrm{true}$; our $a,a',b,b'$ are $(0,\mathrm{false})$, $(0,\mathrm{true})$, $(1,\mathrm{false})$,
$(1,\mathrm{true})$. Besides the three displayed theorems (\cref{s3:thm:fourpoint,s3:thm:existence,s5:prop:square}), the root
statement behind \cref{s3:thm:existence} and the mean-width law for flats, the following facts that we
use are theorems of the December 2026 version of the development: the values of products of EPR pairs, moving legs
and monotonicity under degeneration ((T3)--(T5) of \cref{s7:sec:toolkit}), that degeneration implies asymptotic
restriction, the soft sum bound, that every flat lies above a homogeneous flat, the cell-subdivision step, the statements of the step of \cref{s5:steps} on Alp\"oge's side, the theorems from which \cref{s5:thm:A1} is
derived (the general estimate of that step and \cref{s3:thm:existence}), and translation invariance of flats. \Cref{appR:tab:dict} gives
the corresponding notions of the other sources.

\emph{Settings.}\phantomsection\label{s3:ssec:table} The sources differ in their settings. Coefficients: $\Q$ in \ALP{} and \RodII{}; any field in \EUC; $\Q$ for the modular points and $\C$ for $\mathcal P$ in \ATG; a totally imaginary number field in \ADL{} and $\overline\Q$ in \cite[Thm.~4.2]{OAI-ERH}. Positions: $\R^2$ in \ALP, \ADL, \ERH, \RodII; a real Hilbert space in \EUC; $\R^d$ and real Hilbert spaces in \ATG. The zero tensor has value $0$ in \ALP{} and $-\infty$ elsewhere. The sum law, the wire law and the mean-width law are axioms in some sources and theorems in others, which leaves the class unchanged (\cref{s3:prop:classes}). Homogeneity is an axiom in \ERH, \ADL{} and \RodII{}, and the functionals that the existence proofs construct are homogeneous in every source. Beyond membership in $\Gcl$, the constructions impose arithmetic conditions: monotonicity for $\pA$ in the choice of Alp\"oge's family, for $\pM$ in \ATG{} and for $\pB$ in \ADL{}, and minimality in \ALP{} and \ADL{}; \EUC{} and \RodII{} impose none (\cref{sec:erh}).

{\footnotesize
\renewcommand{\arraystretch}{1.1}
\begin{longtable}{@{}>{\raggedright\arraybackslash}p{4.1cm}>{\raggedright\arraybackslash}p{6.1cm}>{\raggedright\arraybackslash}p{4.9cm}@{}}
\caption{Notation of the paper and of the sources.}\label{appR:tab:dict}\\
\toprule
This paper & OpenAI & Rodgers \\
\midrule
\endfirsthead
\toprule
This paper & OpenAI & Rodgers \\
\midrule
\endhead
\bottomrule
\endfoot
tensor (\cref{def:tensor}) & tensor \cite[\S2.1]{OAI-EUC}; array of coefficients \cite[\S A1]{OAI-ADL} & tensor \cite[Def.~3.2]{Rodgers-R1}; array \cite[\S2.1]{Rodgers-R2} \\
placed tensor $\placed Ty$ (\cref{def:placement}) & placement $x$, price $H(T;x)$ \cite[\S2.2]{OAI-EUC}; placed tensor \cite[\S A1]{OAI-ADL} & positioned tensor \cite[Def.~3.2]{Rodgers-R1}; format \cite[\S2.1]{Rodgers-R2} \\
restriction $S\restr T$ (\cref{def:restriction}) & restriction \cite[\S2.1]{OAI-EUC}; integral maps \cite[\S4.2]{OAI-ERH} & restriction by rational matrices \cite[Def.~3.2]{Rodgers-R1}; point map \cite[p.~8]{Rodgers-R2} \\
regrouping $h_*T$; direct sum $\oplus$ & grouping legs at a point; direct sum with separate blocks at every site & $f_*T$ \cite[Def.~3.2]{Rodgers-R1}; direct sum \cite[p.~8]{Rodgers-R2} \\
unit tensor $\unit r$; $\EPR_d(u,v)$ (\cref{def:EPR}) & $\Delta_S(q)$, wire $E_{ab}(q)$ \cite[\S2]{OAI-EUC}; $D_S(q)$ \cite[\S A1]{OAI-ADL} & $\mathbf d_m$ \cite{Rodgers-R1}; $D_S(d)$, $D_{\{x,y\}}(d)$ \cite{Rodgers-R2} \\
degeneration $S\degen T$ (\cref{def:degeneration}) & border case of closure at a fixed placement \cite[Lemma~2.1]{OAI-EUC} & --- \\
mean width $\mw$ (\cref{def:meanwidth}) & $W(S)$ \cite[\S1]{OAI-EUC}, \cite[\S4.2]{OAI-ERH}, \cite[\S A1]{OAI-ADL}; $\Delta(S)$ \cite{OAI-ATG} & $G(S)$ \cite[\S2.1]{Rodgers-R2} \\
spectral point (\cref{def:spectrum}) & spectral point \cite[\S2.1]{OAI-EUC}, \cite[\S4.2]{OAI-ERH} & spectral point \cite[\S4]{Rodgers-R2} \\
laws of \cref{def:flat}; $g_F$, $d_F$ & $\delta(S)$, $d(a,b)$ \cite[\S2.2]{OAI-EUC} & laws (i)--(vi), $g_\Psi$, $d_\Psi$ \cite[Def.~3.2]{Rodgers-R1} \\
flat; homogeneity & spectral flat \cite[\S1]{OAI-EUC}; \cite[Thm.~1.1(3)]{OAI-EUC}, \cite[Thm.~A.1(1)]{OAI-ADL} & flat, homogeneity \cite[Def.~3.2]{Rodgers-R1} \\
$\Gcl$ (\cref{def:geomfunctional}) & geometric tensor functional \cite[\S4.2]{OAI-ERH}, \cite[\S A1]{OAI-ADL}, \cite[\S1]{OAI-ATG} & \cite[Def.~3.1]{Rodgers-R2} \\
$\pA$ (\cref{def:pA}); $\pM$ (\cref{def:pM}) & two-error preorder \cite[\S5.1]{OAI-ATG} & $\preccurlyeq_{\mathcal O}$ with $\mathcal O_\infty$ \cite[Def.~3.2]{Rodgers-R1} \\
modular flat (\cref{def:modular}) & modular spectral point \cite[\S5.1]{OAI-ATG} & $\mathcal O$-monotone \cite[Def.~3.2]{Rodgers-R1} \\
block comparison $\pB$ & blocked comparison \cite[\S A2]{OAI-ADL} & --- \\
Liouville family (\cref{def:liouville-family}) & minimal modular functional \cite[\S A2]{OAI-ADL} & distinguished member \cite[Thm.~4.12]{Rodgers-R1} \\
Liouville-type estimate (\cref{def:liouville}) & \cite[Thm.~A.1(3)]{OAI-ADL}; two-error bound \cite[\S1]{OAI-ATG} & (2.3), (2.6) of \cite{Rodgers-R2} \\
existence (\cref{s3:thm:existence}) & \cite[Thm.~1.1]{OAI-EUC} (ordinary); \cite[Thm.~5.8]{OAI-ATG} (modular) & --- \\
square $\ysq$, $\Xsq Q$ (\cref{def:square}) & frame $\pm e_1,\pm e_2$ \cite[\S8]{OAI-ATG}; product of two shared labels & --- \\
\midrule
\multicolumn{3}{@{}l}{\emph{Sets and norms, notation of this paper}}\\
$\fX=(X_v)_{v\in V}$, $k^{\fX}$ (\cref{def:tensor}) & \multicolumn{2}{@{}>{\raggedright\arraybackslash}p{11.2cm}@{}}{format on the legs $V$; the tensors of format $\fX$ over the commutative ring $k$, so that $\Z^{\fX}$ and $\Z[1/2]^{\fX}$ are the integral and the dyadic tensors} \\
$\Tn{k}(V)$ & \multicolumn{2}{@{}>{\raggedright\arraybackslash}p{11.2cm}@{}}{all tensors over $k$ on the legs $V$, of any format; the domain of a spectral point and of $R_y$ is $\Tn{\Q}(V)$} \\
$\Tpl{k}(P)$ (\cref{def:placement}) & \multicolumn{2}{@{}>{\raggedright\arraybackslash}p{11.2cm}@{}}{all tensors over $k$ placed in $P$; flats and preflats are functions on $\Tpl{\Q}(\R^2)$, tensor functionals over $(k,\nu)$ are functions on $\Tpl{k}(\R^2)$ with values in $\R\cup\{-\infty\}$} \\
$\supp(T)$; $\|T\|_1$, $\|T\|_2$ (\cref{def:tensor}) & \multicolumn{2}{@{}>{\raggedright\arraybackslash}p{11.2cm}@{}}{support; $\ell^1$ and Euclidean norm of the array of coefficients} \\
$\|T\|_v$, $\|T\|_\nu$ (\cref{s5:inputs}, before \cref{s5:def:tf,s5:lem:tfrules}) & \multicolumn{2}{@{}>{\raggedright\arraybackslash}p{11.2cm}@{}}{maximum of the absolute values of the coefficients at a finite place $v$, respectively of $e^{-\nu(T(x))}$; at an infinite place $\|T\|_v$ is the Euclidean norm of the array} \\
$\Flat$, $\Flathom$, $\Flatmod$, $\Flathm$, $\PreFlat$ (\cref{def:flat,def:preflat}) & \multicolumn{2}{@{}>{\raggedright\arraybackslash}p{11.2cm}@{}}{flats; homogeneous, modular, homogeneous modular flats; preflats. $\Gcl_{\mathrm{Alp}}=\Flathom$ is used when the classes of the sources are compared, and $\mathcal K$ denotes the family of a Liouville family} \\
\end{longtable}}

\input{sections/appS_sources}

%% file: sections/appS_sources.tex
\subsection{The two proofs in the sources}\label{app:sources}

This subsection collects the details of the sources behind \cref{s5:inputs,s5:steps}: how the cited statements are proved there, which tools the existence proofs use, and which links we have not traced.

\emph{Layers.} In Alp\"oge's development the layers below the complex analysis are a positivity argument of Landau type, a model built from ultraproducts and a central limit theorem, a layer of duality and Liouville-type estimates, and the root statement below. On OpenAI's side, the tensor inputs of \ERH{} besides the theorem of \ADL{} are results of ordinary spectral geometry from \EUC{}: \ERH{} uses Strassen's restriction, degeneration and duality and \EUC{} Lemmas~2.1--2.3, Prop.~3.3, Cor.~3.4, Thms.~4.3, 5.3 and Prop.~5.2. \Cref{fig:dependency} shows the two dependency chains; on OpenAI's side the existence proof uses \EUC{} (finite fields and iterated limits, no arithmetic preorder), the modular spectral flats of \ATG{} and the blocked comparison and minimality of \ADL. The dashed arrow marks an open question: whether the functional of \cite{OAI-EUC}, built without any arithmetic condition, satisfies a uniform Liouville-type estimate.  

\input{figures/fig_dependency}

\emph{The root statement and the existence theorem.} Number the vertices of a four-cycle $0,1,2,3$ cyclically (so that $\{0,2\}$ and $\{1,3\}$ are the diagonals $\{a,a'\}$ and $\{b,b'\}$ of \cref{sec:intro}), give each the alphabet $[2^N]$, and let $X_N(x)=1$ if $x_0=x_2$ and $x_1=x_3$ and $0$ otherwise; these are EPR pairs on the two diagonals. A \emph{four-cycle network} of type $(N,p,h)$, $0\le p\le N$, consists of four arrays with entries in $\{-1,0,1\}$, one at each vertex, each with the vertex's index and two bond indices shared with the neighbouring vertices. The bonds on the edges $01$ and $23$ have dimension $2^p$, those on $12$ and $30$ dimension $2^{N-p}$, and the value of the network at $x$ is the contraction over all bonds, multiplied by $2^{-h}$.

\begin{theorem}[Alpöge's existence theorem; \ALP{}]\label{s3:thm:existence}
Suppose there are $\delta>0$ and $C$ such that for infinitely many $N$ and every $J\le2^{\delta N}$, no sum of $J$ four-cycle networks approximates $2^{-CN}X_N$ modulo integers to precision $2^{-2CN}$ at every entry \textup{(}the root statement\textup{)}. Then a Liouville family exists.
\end{theorem}

The root statement is itself a theorem of \cite{ALP-LEAN}, proved by a parity argument, so a Liouville family exists without hypotheses. Washburn \cite{Washburn-2612} gives a paper proof that this root statement is equivalent to \texttt{NoCrossing} in OpenAI's Lean library. This equivalence concerns the statements in the two formal libraries, rather than the existence arguments in the manuscripts analysed in \cref{sec:across}. The bond constraint matters: every network has rank at most $2^{2(N-p)}$ across the cut $\{0,1\}|\{2,3\}$ and at most $2^{2p}$ across $\{1,2\}|\{3,0\}$, while $X_N$ has rank $2^{2N}$ across both. From the root statement one obtains a flat that is monotone for $\pA$, so the set $\Flathm$ is closed and nonempty, and Zorn's lemma gives a minimal element $F$ of it; the Liouville family of the development has $\mathcal K=\Flathm$. The envelope estimate is then proved for $F$ by combining the Chinese remainder theorem, a duality theorem for $\pA$ and a substitution lemma, which rescales $F$ affinely and applies Alp\"oge's square lemma.

\emph{A second route for the duality step.} The passage from the root statement to a homogeneous modular flat uses Alp\"oge's duality theorem for $\pA$. We have re-proved this passage with the duality theorem for the preorder $\preceq_{\mathrm{sq}}$ of \cref{prop:sqpre} in its place: the root statement, used unchanged, gives a homogeneous flat monotone for $\preceq_{\mathrm{sq}}$, which is modular by \cref{thm:sqmod,prop:sqpre}, and the rest of the argument then yields a Liouville family and a homogeneous flat in $\Acl_{\mathrm{Alp}}$ as before. This is a second proof of the same statement, not an existence theorem under a weaker hypothesis: the flats monotone for $\preceq_{\mathrm{sq}}$ are exactly the modular flats. Only the duality step differs; the input is Alp\"oge's. The second route is formalized against his development (\cref{app:repro}).

\emph{Where modular monotonicity and minimality are used.} In our reading of the development, modularity is used essentially once, in Alp\"oge's square lemma (\cref{s5:prop:square}). Its only other use is the membership $F\in\mathcal K$, where an envelope hypothesis is instantiated at $G=F$; that step works for any family containing $F$. Inside the square lemma, modularity is applied in a single step: it turns a relation $S\pA T_1^{\otimes(2m+1)}\otimes T_2^{\otimes\beta}$ between three auxiliary tensors into an inequality between their values. Minimality is used downstream once: the \emph{isolation lemma} of the development deduces from minimality and closedness of $\mathcal K$ that every $G\in\mathcal K$ close to $F$ on a suitable finite list satisfies $G(x)\ge F(x)-\varepsilon$, which turns the envelope estimate into an estimate for $F$.

\emph{The proof of the square lemma.} The proof writes $2D=\Xsq{Q}-L_1-L_2$ with $L_1$ small and $L_2=2Z$ even, and builds three tensors: $S$ (chords and long diagonals of the square), $T_1$ (translates of $D$) and $T_2$ (EPR pairs on pairs of lattice points). General inequalities for flats bound $F(S)$ from below and $F(T_1)$, $F(T_2)$ from above. The relation $S\pA T_1^{\otimes(2m+1)}\otimes T_2^{\otimes\beta}$ is proved by an explicit certificate. Its only arithmetic step, the \emph{cell-subdivision step}, cuts the square into cells carrying copies of $\Xsq{Q}=2D+L_1+L_2$. Words with many letters $L_2$ are divisible by a large power of $2$, and words with many letters $L_1$ are small, so the single congruence modulo $2$ is amplified to high $2$-adic precision. If the relation could be replaced by ordinary asymptotic restriction, the lemma would hold for every flat (\cref{s4:prop:ordasym}); the certificate, however, uses the congruence, and no such replacement is known.

A single use of modularity does not give a modularity-free existence proof. Run in the family $\mathcal K'$ of all homogeneous flats, the existence proof has, in our reading, exactly one gap: the conclusion of \cref{s5:prop:square} for the minimal element of $\mathcal K'$ and its affine rescalings. If that conclusion, with errors, held for every flat, the minimal elements of $\mathcal K'$ would lie in $\Acl_{\mathrm{Alp}}$; this conditional argument re-proves lemmas of the development that are private there. 

\emph{The theorems behind \cref{s5:thm:A1}.} Its estimate (all but its last sentence) is the general form of the estimate used in step~(2) below, with the size certificate $\|X\|_1$ and a trivial expansion hypothesis; its last sentence is \cref{s3:thm:existence} together with the root statement. Both specialisations are checked in Lean files that import Alp\"oge's development (\cref{app:lean}).

\emph{The step on Alp\"oge's side.} Let $F$ be the distinguished member of a Liouville family. For a prime $p$, a temperature $\tau>0$ with $\mw(y)\le\tau$ and a tensor $T$, consider decompositions $T=\sum_jt_j$ into nonzero tensors $t_j$ and integers $m_j$ (possibly negative) with $|t_j(x)|_p\le p^{-m_j}$ for every entry, and let $\operatorname{sm}_p(T)$ be the infimum of $\tau\log\sum_j\exp\bigl((F(t_j)-m_j)/\tau\bigr)$. Put $F_p(T)=\inf_n\operatorname{sm}_p(T^{\otimes n})/n$. Let $O$ be a nonzero integral tensor whose alphabets are products $Z_v\times W_v$, with a size certificate $e^h$, let $\varepsilon_0>0$ and $j\ge0$. The expansion hypothesis says that every flat $G'$ with $G'(O;y)\ge F(O;y)-\varepsilon_0$ satisfies
\[
G'(O;y)+\left(\sum_v\log|W_v|-j\right)\mw(k)\ \le\ G'(\widetilde O_A;y+k)
\]
for every finite set $A$ and every map $k\colon A\to\R^2$, where $\widetilde O_A$ repeats each leg $v$ of $O$ diagonally in copies $(v,a)$ placed at $y_v+k_a$, and $\mw(k)$ is the mean width of the points $k_a$. The slack $j$ is not determined by the alphabets; it enters only through this hypothesis. The derivation of \eqref{s5:eq:alpPF} has four steps. (1) By a lemma of the development, for large $n$ there are integral $U_p\equiv O^{\otimes n}\pmod{p^{b_p}}$ with $F(U_p)\le nF(O)-\eta$ whenever $U_p\ne0$, and $b_p\ge n(F(O)-F_p(O)-\vartheta)-\eta$. (2) The general form of the estimate behind \cref{s5:thm:A1}, in which the size certificate replaces $\|X\|_1$ and the expansion hypothesis, which passes to $O^{\otimes n}$, controls the alphabets, applied to $O^{\otimes n}$ with all $p\in P$ at once, gives $(1-\vartheta)\sum_{p\in P} b_p\log p\le nh+nj+\log2$. (3) Substitute the lower bound for $b_p$. (4) Divide by $n$, let $n\to\infty$ and then $\vartheta\to0$. In our reading of the development, the number-field argument that receives \eqref{s5:eq:alpPF} as an axiom never sees a tensor.

\emph{The step on OpenAI's side.} The integer model of \cite[\S\S1.2, 2.1]{OAI-ERH} gives $\sum_{p\le M}\sum_{j\le M}\lfloor j/p\rfloor\log p\le\binom{M+1}2\log H$ together with Mertens' bound, and the saving from $z^p\equiv z\pmod p$ is $d_p\log p$ per power, $d_p=(p-1)/p^2$. In the proof of the activation inequality, the near-optimal sector $A$ is chosen in characteristic zero and inserted into \eqref{s5:eq:PF} (numbered (4.4) in \cite{OAI-ERH}):
\[
0\ \le\ \frac1N\left[\sum_{v\ \mathrm{finite}}n_v\bigl(B_v(A)-H(A)\bigr)+\lambda\sum_{v\mid\infty}n_v\log\|A\|_v\right],\qquad\lambda=c/t .
\]
The unselected finite places contribute at most $0$. At each selected place the local comparison bounds $B_v(A)-H(A)$ by minus the certified saving up to an error $o_t(1)$, uniformly over the admissible functionals; after the supremum at each $t$ and the barred limit in $t$, the inequality is divided by $c$ and $c\downarrow0$, so that the saving appears as the derivative at $0$ of the barred pressure increment. At the infinite places $\log\|A\|_v$ is bounded by the sizes of the inputs and the binomial coefficients of the powers. This gives the activation inequality \cite[(11.5)]{OAI-ERH}. With (11.7) \cite[Cor.~11.3]{OAI-ERH} it says that only an exponentially small fraction of the available degree can carry a signal whose savings exceed its height; the argument continues in \cref{s5:steps}.

\emph{Links not traced.} We have checked the statements in both chains and the steps displayed above against the sources. We have not checked how the product inequality of Alp\"oge's arithmetic model enters the final one-sided bound for the Chebotarev-weighted smoothed prime sum, whether the expansion hypothesis holds automatically, or for which $O$ and $j$ it is invoked downstream; on OpenAI's side we have not checked the local comparison \cite[(11.6)]{OAI-ERH}, which rests on Thm.~9.2, Cor.~9.4, Thm.~10.1 and Lemma~12.2 of \cite{OAI-ERH}, nor the proofs of \cite[Lemma~3.3, Thm.~5.6]{OAI-ERH} and \cite[Thm.~A.1]{OAI-ADL}.

%% file: figures/fig_dependency.tex
\input{figures/style}
\begin{figure}[tbp]
\centering
\begin{tikzpicture}[fg,
  al/.style={fg lean,text width=5.0cm},
  oa/.style={fg cited,text width=5.0cm},
  ro/.style={fg cited,text width=2.8cm},
  row/.style={rotate=90,anchor=center,text=black!65,font=\footnotesize\itshape}]
  \node[al] (aD) at (3.55,0) {homogeneous flats $\Gcl_{\mathrm{Alp}}$;\\ relation $\pA$; modular monotonicity};
  \node[al,below=6mm of aD] (aR) {root statement on the four-cycle (\cref{s3:thm:existence})};
  \node[al,below=4mm of aR] (aK) {$\mathcal K=\Flathm$ closed, nonempty;\\ a minimal $F\in\mathcal K$ (Zorn's lemma)};
  \node[al,below=4mm of aK] (aS) {substitution lemma and square lemma (\cref{s5:prop:square}): modular
                                  monotonicity used once; integers enter in one step};
  \node[al,below=4mm of aS] (aL) {envelope estimate: a Liouville family $(\mathcal K,F,\Lambda)$;\\
                                  \mbox{$F\in\Acl_{\mathrm{Alp}}$} and \mbox{$F\in\Acl_1$} (\cref{s5:thm:A1})};
  \node[al,below=6mm of aL] (aI) {one Liouville family $\Longleftrightarrow$ one homogeneous flat in
                                  $\Acl_{\mathrm{Alp}}$ (\cref{s5:thm:lsing}); minimality is a field of the
                                  family, vacuous for $\mathcal K=\{F\}$};
  \node[al,below=6mm of aI] (aE) {ERH (machine-checked in \cite{ALP-LEAN})};
  \coordinate (xO) at (13.35,0); \coordinate (xM) at (8.15,0); \coordinate (xL) at (0.35,0);
  \coordinate (x0) at (0.1,0); \coordinate (x1) at (16.1,0);
  \node[oa] (oD)  at (aD -| xO) {geometric tensor functionals;\\ $\pM$ \cite{OAI-ATG}; \ $\pB$ \cite{OAI-ADL}};
  \node[oa] (oE)  at (aR -| xO) {\cite{OAI-EUC}: an ordinary $H_{\mathrm{EUC}}\in\Gcl$\\ (finite fields, limits; no preorder)};
  \node[oa] (oM)  at (aK -| xO) {\cite{OAI-ATG}: modular spectral flats;\\ existence redone among modular points};
  \node[oa] (oA)  at (aS -| xO) {\cite[\S A2]{OAI-ADL}: a minimal $\pB$-modular\\ functional on the plane};
  \node[oa] (oT)  at (aI -| xO) {\cite[Thm.~A.1(1)--(3)]{OAI-ADL}, restated as \cite[Thm.~4.2]{OAI-ERH}:
                                      adelic comparison for one $H$ (\cref{s5:thm:input})};
  \node[oa] (oEr) at (aE -| xO) {ERH \cite{OAI-ERH}};
  \node[ro] (r71) at (aK -| xM) {\cite[Thm.~7.1]{Rodgers-R2}: a distinguished\\ $H\in\Acl_2$ from Alp\"oge's family};
  \node[fg box,text width=2.8cm] (Aq) at (aL -| xM) {$\Acl$: uniform Liouville-type\\ estimate (\cref{def:liouville})};
  \node[ro] (r33) at (aI -| xM) {\cite[Thm.~3.3(c)]{Rodgers-R2}: $\Acl_2$ $\Rightarrow$ the input\\ for an extension (\cref{s5:prop:R2input})};
  \node[font=\small,above=2mm of aD] (hA) {Alp\"oge \cite{ALP-LEAN}};
  \node[font=\small] at (hA -| xO) {OpenAI \cite{OAI-EUC,OAI-ATG,OAI-ADL,OAI-ERH}};
  \foreach \u/\v [count=\i] in {aD/aR,aL/aI,aI/aE} {
    \coordinate (s\i) at ($(\u.south)!0.5!(\v.north)$);
    \draw[fgG,very thin] (s\i -| x0) -- (s\i -| x1);
  }
  \coordinate (l1) at (aD); \coordinate (l2) at ($(aR.north)!0.5!(aL.south)$);
  \coordinate (l3) at (aI); \coordinate (l4) at (aE);
  \node[row] at (l1 -| xL) {definitions};
  \node[row] at (l2 -| xL) {existence proof};
  \node[row] at (l3 -| xL) {input to ERH};
  \node[row] at (l4 -| xL) {target};
  \foreach \u/\v in {aD/aR,aR/aK,aK/aS,aS/aL,aL/aI,aI/aE,oD/oE,oE/oM,oM/oA,oT/oEr}
    \draw[fg cite] (\u) -- (\v);
  \draw[fg cite] (oA) -- node[right=2pt,align=left,fill=white,inner sep=1pt] {proof of\\ \cite[Thm.~A.1]{OAI-ADL}} (oT);
  \draw[fg cite] (aK.east) -- (r71.west);
  \draw[fg cite] (r71) -- node[right=2pt,fill=white,inner sep=1pt] {$\Acl_2\neq\emptyset$} (Aq);
  \draw[fg cite] (r33.east) -- (oT.west);
  \draw[fg proved] (oT.north west) .. controls +(-1.2,0.9) and +(1.0,0) .. node[pos=0.3,right=2pt,fill=white,inner sep=1pt,align=left,font=\scriptsize] {restriction in $\Acl_1$\\ (\cref{s5:prop:inputA1})} (Aq.east);
  \draw[fg open] (oE.west) .. controls +(-0.75,-0.4) and +(0.6,0.6) .. node[pos=0.5,text=fgB,fill=white,inner sep=1pt,align=center] {$H_{\mathrm{EUC}}$\\ $\in\Acl$\,?} (Aq.north east);
  \begin{scope}[shift={($(aE.south)+(-3.25,-0.7)$)}]
    \node[fg lean,minimum width=7mm,minimum height=3.5mm,inner sep=0pt] at (0.35,0) {};
    \node[anchor=west] at (1.2,0) {machine-checked};
    \node[fg cited,minimum width=7mm,minimum height=3.5mm,inner sep=0pt] at (6.55,0) {};
    \node[anchor=west] at (7.4,0) {unrefereed preprint, cited};
    \draw[fg cite] (0,-0.55) -- (0.7,-0.55); \node[anchor=west] at (1.2,-0.55) {cited, or from a cited theorem};
    \draw[fg proved] (6.2,-0.55) -- (6.9,-0.55); \node[anchor=west] at (7.4,-0.55) {proved here};
    \draw[fg open] (12.0,-0.55) -- (12.7,-0.55); \node[anchor=west] at (12.8,-0.55) {open};
  \end{scope}
\end{tikzpicture}
\caption{Dependency chains of the two ERH proofs, from the definitions to the input of the number-theoretic part. Thick boxes: machine-checked in \cite{ALP-LEAN}; shaded: unrefereed preprints. Several of OpenAI's proofs also exist as Lean files; this paper uses only the manuscripts. The middle column relates the two inputs: the solid arrow is \cref{s5:prop:inputA1}, the dotted arrows depend on \cite{Rodgers-R2}.}
\label{fig:dependency}
\end{figure}
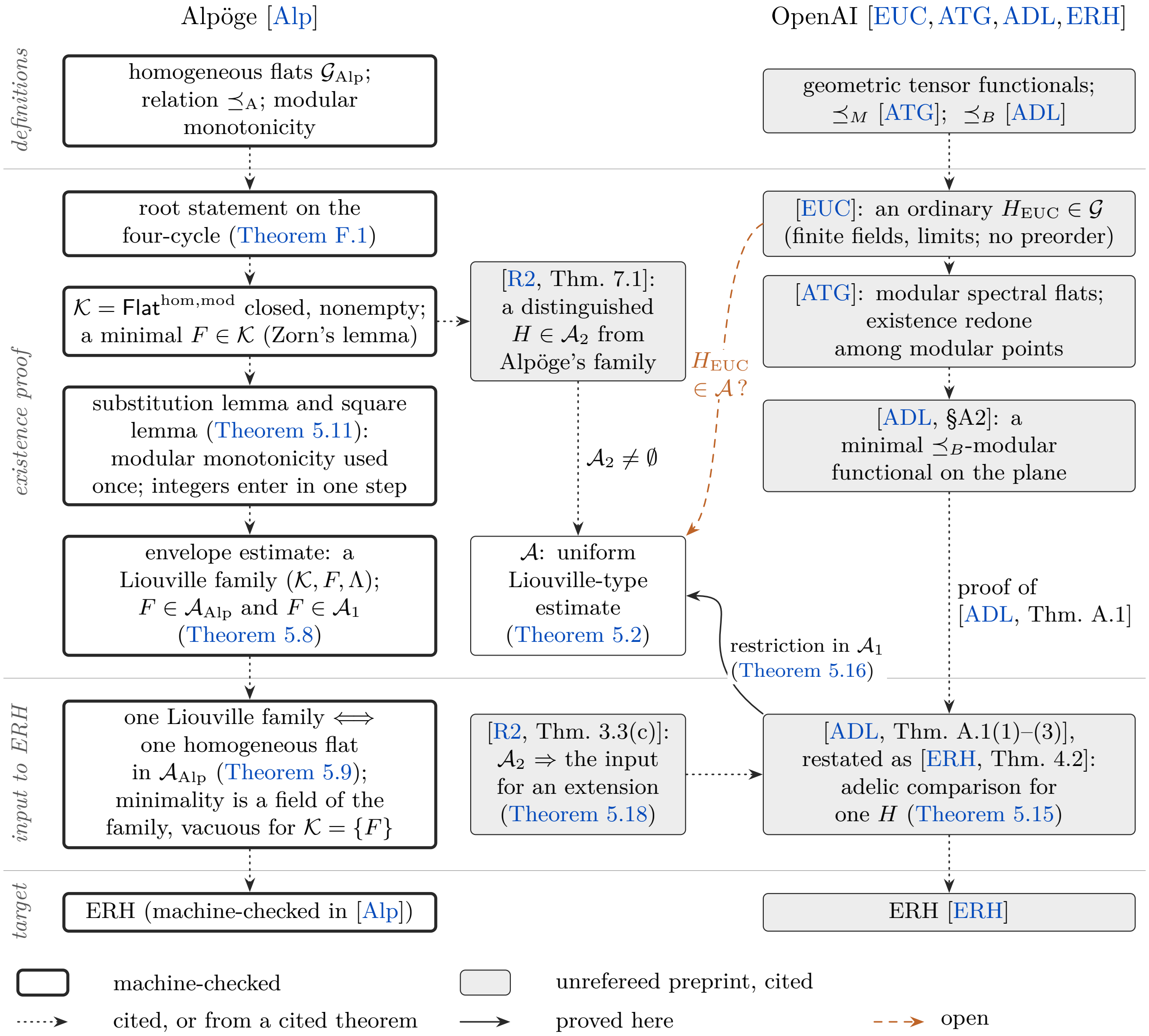

%% file: sections/appX_across.tex
\section{Details for \texorpdfstring{\cref{sec:across}}{the comparison across the proofs}}\label{app:across}

\subsection{The four forms in full}\label{appX:forms}

In \cref{appX:tab:forms}, $h_\infty(T)=[K:\Q]^{-1}\sum_{\sigma\colon K\hookrightarrow\C}\log\|\sigma T\|_2$ \cite[\S1.2]{OAI-SAC}, the archimedean term of \eqref{s5:eq:PF} for $\lambda=1$. In the fixed-average form the direct-sum rule uses the Gaussian width in a common apartment; outside it a sum of $m$ terms exceeds the largest value by $O_S(\log m)$, uniformly in dimension and functional \cite[Thm.~3.5(2)]{OAI-RHE}.

\needspace{14\baselineskip}
{\scriptsize\setlength{\tabcolsep}{3pt}
\begin{longtable}{@{}>{\raggedright\arraybackslash}p{1.6cm}>{\raggedright\arraybackslash}p{3.24cm}>{\raggedright\arraybackslash}p{3.24cm}>{\raggedright\arraybackslash}p{3.24cm}>{\raggedright\arraybackslash}p{3.24cm}@{}}
\caption{The four forms in full. Scales, tensors and what the applications use are in \cref{across:tab:forms}. Scale $\lambda$ ($\theta$ in \cite{OAI-ABC}, $1/t$ in \cite{OAI-RHE}); $n_v$ local degree over global degree; $\|\cdot\|_v$ maximum norm at finite, Euclidean norm at infinite places.}\label{appX:tab:forms}\\
\toprule
& Upper-bound form \cite[Thm.~4.2]{OAI-ERH} & Distribution form \cite[Thm.~9.1]{OAI-ABC} & Law form \cite[Thm.~1.3]{OAI-SAC} & Fixed-average form \cite[Thm.~3.5]{OAI-RHE}\\
\midrule
\endfirsthead
\toprule
& Upper-bound form \cite[Thm.~4.2]{OAI-ERH} & Distribution form \cite[Thm.~9.1]{OAI-ABC} & Law form \cite[Thm.~1.3]{OAI-SAC} & Fixed-average form \cite[Thm.~3.5]{OAI-RHE}\\
\midrule
\endhead
Hypotheses & none & $K$ totally imaginary & none & a number field $K\subset\overline{\Q}$ and embeddings $K\hookrightarrow\C_p$ inducing the finite places\\
$H$ & one, over $\overline{\Q}$, geometric & one for each $K$, over $K$; homogeneity is not restated (it is in \cite[Thm.~A.1(1)]{OAI-ADL}) & one, over $\overline{\Q}$, geometric & one, over $\overline{\Q}$, geometric \\
Local side & for each $L$, $\lambda$ and finite $v$, a set of tensor functionals at $(v,\lambda)$; $B_v(T)$ is their supremum, tensor by tensor & for each $\theta$ and each place $v$, finite or infinite, a probability distribution of local functionals over $K_v$ & for each prime $p$, one Borel law on pairs $(v,P_1)$, $v\mid p$ a place of $\overline{\Q}$ & for each finite $v$ and integer $t\ge1$, a family $P_{v,t}$ with a fixed average $\mathbb E$ (positive, normalised, possibly only finitely additive)\\
Infinite places & only through $\lambda\log\|T\|_v$ & local functionals with direct-sum rule $\operatorname{soft}_{\mw(S)+\theta/2}$ & only through $\lambda h_\infty(T)$ & only through $t^{-1}\sum_\sigma n_\sigma\log\|\sigma T\|_2$\\
Conclusion & $P_v\le H+\lambda\log\|\cdot\|_v$, and \eqref{s5:eq:PF} & $P_v\le H+\theta\log\|\cdot\|_v$ on the support; $\sum_vn_v(\mathbb EP_v(T)-H(T))\ge0$ over all places & $P_\lambda\le H$ on the support, for all $T$ and $\lambda$ at once; $\sum_p\mathbb E_{\lambda,p}[H(T)-P_\lambda(T)]\le\lambda h_\infty(T)$ & $P_{v,t}\le H$ on $v$-integral tensors; $\sum_{v\in S_f}n_v(H(T)-\mathbb EP_{v,t}(T))\le t^{-1}\sum_\sigma n_\sigma\log\|\sigma T\|_2$\\
Order of choices & $H$; then $L$, $\lambda$, $v$; then the set of $P_v$; the supremum depends on $T$ & $K$; then $H$; then, for each $\theta$, the distributions; then $T$ & $H$ and one law per prime, before $K$, $\lambda$ and $T$ & as stated: $K$, then $H$; in the proof $H$ is chosen over $\overline{\Q}$ first; the families and averages before $T$\\
\bottomrule
\end{longtable}}

\subsection{Dependencies}\label{appX:dep}

\Cref{appX:tab:dep} lists, for each manuscript, the results used as steps and the citations only. The indirect dependences on \ATG{} follow the solid paths of \cref{fig:across-dep}: \ERH{}, \cite{OAI-ABC}, \cite{OAI-SAC}, \cite{OAI-ASH} and \cite{OAI-EMW} depend on the results of \ATG{} used by \ADL{}, in particular \cite[Thm.~5.8 ($d=2$)]{OAI-ATG}, through the proof of \cite[Thm.~A.1]{OAI-ADL}; \cite{OAI-BSD} on \cite[Thm.~5.8]{OAI-ATG} in every dimension, through the proof of \cite[Thm.~3.27]{OAI-RHE}; and \cite{OAI-Beal} on \cite[Thm.~5.8 ($d=2$)]{OAI-ATG}, through \cite[Thm.~8.4]{OAI-ASH}, \cite[Thm.~1.3]{OAI-SAC} and \cite[Thm.~A.1]{OAI-ADL}.

{\scriptsize\setlength{\tabcolsep}{3pt}
\begin{longtable}{@{}>{\raggedright\arraybackslash}p{1.75cm}>{\raggedright\arraybackslash}p{7.6cm}>{\raggedright\arraybackslash}p{6.0cm}@{}}
\caption{Dependence on \ATG{} and \ADL{}: principal cited results used as steps (not every lemma) and citations only. Indirect dependences: see the text.}\label{appX:tab:dep}\\
\toprule
Manuscript & Direct use & Direct citation of \ATG{} only\\
\midrule
\endfirsthead
\toprule
Manuscript & Direct use & Direct citation of \ATG{} only\\
\midrule
\endhead
\ERH{} (RH: $L=\Q$) & \cite[Thm.~A.1(1)--(3)]{OAI-ADL}, in the proof of \cite[Thm.~4.2]{OAI-ERH} (\cref{s5:thm:input}) & definitions \cite[\S\S1.1, 3.1]{OAI-ATG}; comparisons with \cite[App.~A, App.~B, \S16.1]{OAI-ATG}\\
\cite{OAI-ABC} & \cite[Thm.~A.1(1)--(3)]{OAI-ADL}, restated as \cite[Thm.~9.1]{OAI-ABC} & none (\ATG{} is not cited)\\
\cite{OAI-RHE} & \cite[Thm.~5.8]{OAI-ATG} in every dimension; \cite[Def.~5.1, Lemma~5.3, Thm.~4.2, Thm.~B.1, \S B.4]{OAI-ATG}; the argument of the proof of \cite[Thm.~B.12]{OAI-ADL} & \cite[Lemmas~5.2, 5.5, Prop.~5.7, \S\S5.3, 16.1, B.5]{OAI-ATG} (comparison); \cite[Lemma~A.5, \S\S A7--A9]{OAI-ADL} and \cite[Thm.~1.3]{OAI-SAC} are cited for comparison\\
\cite{OAI-BSD} & \cite[Thm.~3.5]{OAI-RHE} & \cite[Thm.~5.8]{OAI-ATG} and \cite[Thm.~1.3]{OAI-SAC}, named as used by \cite{OAI-RHE} and by a companion paper on Tate--Shafarevich groups\\
\cite{OAI-Beal} & \cite[Thms.~2.1 and~3.3, Lemmas~2.2 and~2.4]{OAI-ASH} & none (\ATG{}, \ADL{}, \cite{OAI-SAC} are not cited)\\
\midrule
\ADL{} & \cite[Thm.~5.8 ($d=2$), \S5.1, Lemmas~5.3, 5.5, Prop.~5.7, Prop.~3.1, Lemma~3.2, Prop.~3.3, Thms.~3.4, 4.2, Thm.~A.1, Thm.~B.1]{OAI-ATG}; the arguments of \cite[\S8.2]{OAI-ATG} and of the proof of \cite[Cor.~8.4]{OAI-ATG} are adapted & \cite[Thms.~8.1 and~16.4]{OAI-ATG}\\
\cite{OAI-SAC} & \cite[Thm.~A.1(1)--(3), \S A9]{OAI-ADL} & introduction, \cite[Cor.~4.1, App.~A, Thm.~B.1]{OAI-ATG}; the bound of Cor.~4.1 is reproved in \cite[Props.~3.5, 3.17]{OAI-SAC}\\
\cite{OAI-ASH} & \cite[Thm.~1.3, Def.~1.2, Lemma~2.1, Prop.~2.5, Thm.~2.11, Prop.~3.17]{OAI-SAC}; \cite[Thm.~6.6]{OAI-EMW} & \cite[Cor.~4.1]{OAI-ATG} (``see'')\\
\cite{OAI-EMW} & \cite[Thm.~1.3]{OAI-SAC} & none (\ATG{} is not cited)\\
\bottomrule
\end{longtable}}

\subsection{Implications between the forms}\label{appX:impl}

In \cref{appX:tab:impl}, the implication from \eqref{s5:eq:PF} for suprema to one Radon law per place \cite[\S3.2.2.1]{OAI-RHE} relates to \cref{s5:thm:input} as follows. Its admissibility condition is \eqref{s5:eq:pupper}, its archimedean term is that of \eqref{s5:eq:PF}, and in the plane its class of local functionals is that of \cref{s5:def:tf}; so its hypothesis is the bound for integral tensors that \cite[\S4.3]{OAI-ERH} derives from \cref{s5:thm:input}. This is our reading of the definitions; \cite{OAI-RHE} carries out the argument for its own $H$.

{\scriptsize\setlength{\tabcolsep}{3pt}
\begin{longtable}{@{}>{\raggedright\arraybackslash}p{3.9cm}>{\raggedright\arraybackslash}p{2.95cm}>{\raggedright\arraybackslash}p{8.12cm}@{}}
\caption{Known implications between the forms. ``Not found'': we found no derivation in the sources of \cref{appX:tab:dep}; this does not assert that none exists.}\label{appX:tab:impl}\\
\toprule
From $\Rightarrow$ to & Where & Scope\\
\midrule
\endfirsthead
\toprule
From $\Rightarrow$ to & Where & Scope\\
\midrule
\endhead
\cite[Thm.~A.1(1)--(3)]{OAI-ADL} $\Rightarrow$ distribution form & \cite[\S9]{OAI-ABC} & a restatement for one $K$; the homogeneity of $H$, translation invariance of the distributions, continuity, plurisubharmonicity and \cite[Thm.~A.1(4)]{OAI-ADL} are not restated\\
\cite[Thm.~A.1(1)--(3)]{OAI-ADL} for all totally imaginary fields $\Rightarrow$ upper-bound form & proof of \cite[Thm.~4.2]{OAI-ERH} & restriction to subfields, a witness at least the expectation at each finite place, compactness over fields; the local functionals at infinite places are discarded\\
\cite[Thm.~A.1]{OAI-ADL} $\Rightarrow$ law form & proof of \cite[Thm.~1.3]{OAI-SAC} & the Radon laws of \cite[\S A9]{OAI-ADL} and compactness give one law per prime over $\overline{\Q}$; homogeneity of $H$ couples the scales\\
per-scale laws in every dimension \cite[Thms.~3.27 and~3.43]{OAI-RHE} $\Rightarrow$ fixed-average form & proof of \cite[Thm.~3.5]{OAI-RHE} & extension to tripods, then conditioning on the place\\
\eqref{s5:eq:PF} for suprema of admissible local functionals, at finite places, for integral tensors and one scale $\Rightarrow$ one Radon law per place at that scale & \cite[\S3.2.2.1]{OAI-RHE}, ``Choosing the laws simultaneously''; the same mechanism in \cite[\S A8]{OAI-ADL}, adapted from the proof of \cite[Cor.~8.4]{OAI-ATG} & separation theorem and additivity on tensor products; no modularity is used; one scale and one field; the archimedean side stays a size term; relation to \cref{s5:thm:input}: see the text\\
integral local bound $P\le H$ $\Rightarrow$ $P\le H+\lambda\log\|\cdot\|_v$ for all tensors & \cref{s5:lem:tfrules}(g) & one functional at a time\\
upper-bound form $\Rightarrow$ the restriction $H_\Q$ lies in $\Acl_1\subseteq\Acl_{\mathrm{Alp}}$ and is modular & \cref{s5:prop:inputA1,s5:cor:inputD} & for a given $H$; no result of \cite{Rodgers-R2} is used\\
\cite[Thm.~3.3(c)]{Rodgers-R2} $\Rightarrow$ upper-bound form for the extension $h$ & \cref{s5:prop:R2input} & for $H$ satisfying \cite[Def.~3.1]{Rodgers-R2} and (2.3) of \cite{Rodgers-R2}; depends on these unrefereed notes; $h$ is not identified with the functional of \ADL{}\\
\midrule
upper-bound form $\Rightarrow$ \cite[Thm.~A.1]{OAI-ADL} with local functionals at infinite places & not found & the proof of \cite[Lemma~9.2]{OAI-ABC} uses these functionals\\
fixed-average form $\Rightarrow$ law form & not found & a fixed average need not be a Borel law, and only the scales $1/t$ occur\\
law form $\Rightarrow$ fixed-average form in the plane & not found & conditioning the law on the place, as in the proof of \cite[Thm.~3.5]{OAI-RHE}, may give it; we have not checked this. Neither statement is a special case of the other as stated: the law form is planar, the fixed-average form allows apartments of unbounded dimension \cite[Def.~3.1]{OAI-RHE}\\
\bottomrule
\end{longtable}}

\subsection{Where the properties are used}\label{appX:props}

\Cref{across:tab:props} gives, for each property, the places in the sources.

{\scriptsize\setlength{\tabcolsep}{3pt}
\begin{longtable}{@{}>{\raggedright\arraybackslash}p{2.6cm}>{\raggedright\arraybackslash}p{12.58cm}@{}}
\caption{Where the properties of \cref{fig:across-mech} are used in the sources.}\label{across:tab:props}\\
\toprule
Property & Where it is used\\
\midrule
\endfirsthead
\toprule
Property & Where it is used\\
\midrule
\endhead
additivity on tensor products & tensor powers in \cite[\S11]{OAI-ERH}, \cite[Lemma~9.2, Prop.~9.3]{OAI-ABC}, \cite[Def.~3.9]{OAI-RHE}, \cite[\S5.5]{OAI-ASH}; the choice of one law in \cite[\S A8]{OAI-ADL} and \cite[\S3.2.2.1]{OAI-RHE}\\
direct-sum rule & \cite[\S4.2, Lemma~4.3]{OAI-ERH}, \cite[Lemma~9.2, Props.~9.3, 9.4]{OAI-ABC}, \cite[Def.~3.25(3)]{OAI-RHE}, \cite[Def.~1.2(iii)]{OAI-SAC}\\
uniformity; division by the number of copies & \cite[Thm.~11.2]{OAI-ERH} (``Divide the product inequality by $N$''; error $o_t(1)$ after division, uniformly in the admissible functionals); \cite[Lemma~9.2]{OAI-ABC} (``Divide by $m$ and let it tend to infinity''; ``The number of points is independent of $m$''); \cite[\S3.2.2.1]{OAI-RHE} (a loss $O(\log m)$ from polynomially many types in the short decompositions of $T^m$), controlled by \cite[Thm.~3.5(2)]{OAI-RHE}, with values per copy in the pressure \cite[Def.~3.9]{OAI-RHE}; \cite[\S5.5]{OAI-ASH} ($\mw(S_R)A\log(k+1)$ before division by $k$, extending \cite[Lemma~6.12]{OAI-EMW}); \cite[\S A8]{OAI-ADL} (polynomially many types)\\
product inequality & \cite[Thm.~11.2]{OAI-ERH}, \cite[Lemma~9.2, Prop.~9.4]{OAI-ABC}, \cite[Thm.~3.5]{OAI-RHE}, the proof of \cite[Thm.~8.4]{OAI-ASH}\\
local functionals & finite places in all proofs; infinite places in \cite[Lemma~9.2]{OAI-ABC}, where the change from the maximum norm to the Euclidean norm costs half the logarithm of the number of entries, absorbed later in the proof \cite[\S11]{OAI-ABC}; the scale: ``To scale the weight of the coefficients by a factor $\lambda$, we first divide all distances by $\lambda$ and then multiply the entire value by $\lambda$'' \cite[\S1.2]{OAI-SAC}\\
modularity & existence proofs of \ATG{}, \ADL{} and \cite{OAI-RHE} only (\cref{across:modular})\\
minimality & \cite[Lemma~A.5, proof of Lemma~A.7]{OAI-ADL}; proof of \cite[Thm.~3.27]{OAI-RHE}\\
\bottomrule
\end{longtable}}